\documentclass[reqno,11pt]{amsart}
\usepackage{amssymb, amsmath,latexsym,amsfonts,amsbsy, amsthm, mathrsfs, cancel}
 \usepackage{ulem}
\usepackage{color}
\def\red{\color{black}}
\def\blue{\color{black}}
\def\green{\color{black}}
\usepackage{txfonts}
\usepackage[T1]{fontenc}
\usepackage{hyperref}
\hypersetup{hidelinks}
\usepackage[norefs,nocites]{refcheck}
\usepackage{tikz}
\usetikzlibrary{arrows,chains,matrix,positioning,scopes}
\makeatletter
\tikzset{join/.code=\tikzset{after node path={
\ifx\tikzchainprevious\pgfutil@empty\else(\tikzchainprevious)
edge[every join]#1(\tikzchaincurrent)\fi}}}
\makeatother

\tikzset{>=stealth',every on chain/.append style={join},
         every join/.style={->}}
\tikzstyle{labeled}=[execute at begin node=$\scriptstyle, execute at end node=$]

\allowdisplaybreaks[4]

\newtheorem{theorem}{Theorem}[section]

\newtheorem{lemma}[theorem]{Lemma}
\newtheorem{proposition}[theorem]{Proposition}
\newtheorem{corollary}[theorem]{Corollary}
\newtheorem{remark}[theorem]{Remark}

\def\nn{\nonumber}

\def\bS{\mathbb S}

\def\la{\lambda}

\def\t{\tilde}
\def\q{\quad}

\def\th{\theta}
\def\g{\gamma}

\def\dl{\delta}

\def\i{\infty}
\def\e{\epsilon}

\def\f{\frac}

\def\al{\alpha}

\def\O{\Omega}

\def\s{\sqrt}
\def\be{\begin{equation}}
\def\ee{\end{equation}}
\def\bes{\begin{equation*}}
\def\ees{\end{equation*}}
\def\balid{\begin{aligned}}
\def\ealid{\end{aligned}}
\def\bl{\boldsymbol}

\begin{document}
\title[Vanishing viscosity and low Mach number limits in a disk]
{ Vanishing viscosity and low Mach number limits of the steady compressible Navier--Stokes--Fourier system in a disk}

\author{Chen Gao}
\address[C. Gao]{School of Mathematical Sciences, University of Science and Technology of China, Hefei 230026, China}
\email{gaochen@amss.ac.cn}

\author{Xinghong Pan}
\address[X. Pan]{School of Mathematics and Key Laboratory of MIIT, Nanjing University of Aeronautics and Astronautics, Nanjing 211106, China}
\email{xinghong\_87@nuaa.edu.cn}

\author{Zhouping Xin}
\address[Z. Xin]{The Institute of Mathematical Sciences and Department of Mathematics, The Chinese University of Hong Kong, Shatin, NT, Hong Kong}
\email{zpxin@ims.cuhk.edu.hk}

\author{Jianfeng Zhao}
\address[J. Zhao]{School of Mathematics and Information Science, Center for Applied Mathematics of Guangxi, Post-doctoral Research Station of the First-level Discipline in Mathematics, Guangxi University, Nanning, 530004, China}
\email{zhaojianfeng@amss.ac.cn}
\begin{abstract}
%
{ We study the vanishing viscosity limit of the steady compressible Navier--Stokes--Fourier system in a disk with prescribed total mass.
The wall velocity and temperature are small periodic perturbations of constants.
Since all inviscid streamlines are closed, the angular velocity and temperature of the limiting rigid rotation are not prescribed data: they are selected by the viscous--thermal boundary layer. The Euler density is then determined by radial force balance and the prescribed total mass.
For a strictly subsonic rotation, we construct the solution and establish the validity of the leading Euler--Prandtl approximation.
{ The proof constructs a composite Euler--Prandtl approximation and closes remainder estimates uniformly in the Mach parameter, starting with coupled estimates for the pressure gradient, the tangential derivatives of the velocity and the temperature. To recover the angular mean of the wall density without a prescribed wall value, we use entropy and total enthalpy identities with weights depending on the stream function of the mass flux.
The resulting cancellations improve the powers of viscosity in the estimates for the weighted temperature and velocity means compared with a direct energy bound.
A sharp boundary trace estimate then completes the higher-order diffusion estimates while saving one pressure derivative.}
 The same estimates also yield a quantitative low Mach number limit, uniformly in the viscosity.}
\end{abstract}



\maketitle

\setcounter{equation}{0}

\numberwithin{equation}{section}

\tableofcontents

\section{Introduction}

{
Consider a heat-conducting gas confined to a disk, with tangential velocity and temperature prescribed at the wall. We ask how these boundary data determine the interior flow as viscosity and heat conductivity tend to zero. The steady Euler equations leave this question open: even with fixed total mass, they admit isothermal rigid rotations with different angular velocities and temperatures, all satisfying impermeability. Since the inviscid streamlines are closed, there is no inlet at which to prescribe either interior constant. For wall data close to constants corresponding to a strictly subsonic rotation, we construct a steady flow in which a thin viscous--thermal layer selects both constants through its far-field limits. At leading order, the layer carries the angular variation of the wall data, while the selected rotation and temperature determine the radial density profile through pressure balance and the mass constraint.
\par}

{
We make this selection mechanism quantitative for the steady compressible Navier--Stokes--Fourier system with prescribed total mass. For any strictly subsonic base rotation and sufficiently small wall perturbations, we construct strong solutions and prove that their leading Euler--Prandtl expansion has an $O(\epsilon)$ error in $L^\infty$ throughout the disk. The constants may depend on the subsonic gap and are uniform in the Mach parameter. The same analysis gives a quantitative low Mach number limit uniform in viscosity, so that taking the two limits in either order leads to the same interior flow.
\par}

Let $m>0$ be the square of the reference Mach number, and let $\epsilon^2$ be the factor multiplying viscosity and heat conduction. In the unit disk $\Omega=\{(x,y):x^2+y^2<1\}$, write $\rho^{\epsilon,m},\boldsymbol u^{\epsilon,m},\tau^{\epsilon,m},p^{\epsilon,m}$ for the density, velocity, temperature, and pressure, respectively. Set $\bS(\bl u^{\epsilon,m})=(\nabla \bl u^{\epsilon,m}+(\nabla \bl u^{\epsilon,m})^T)/2$. {\blue The steady compressible Navier--Stokes--Fourier system for a heat-conducting ideal gas is as follows:}
\begin{equation}\label{cns}
{\left\{\begin{aligned}
 &\operatorname{div}(\rho^{\epsilon,{\blue m}}\boldsymbol u^{\epsilon,{\blue m}})=0,\\
 &\rho^{\epsilon,{\blue m}}(\boldsymbol u^{\epsilon,{\blue m}}\cdot\nabla)\boldsymbol u^{\epsilon,{\blue m}}
     +m^{-1}\nabla p^{\epsilon,{\blue m}}
   =\epsilon^2\{\mu\Delta\boldsymbol u^{\epsilon,{\blue m}}+
                  (\lambda+\mu)\nabla\operatorname{div}\boldsymbol u^{\epsilon,{\blue m}}\},\\
 &C_v\rho^{\epsilon,{\blue m}}\boldsymbol u^{\epsilon,{\blue m}}\cdot\nabla\tau^{\epsilon,{\blue m}}+
     p^{\epsilon,{\blue m}}\operatorname{div}\boldsymbol u^{\epsilon,{\blue m}}-\kappa\epsilon^2\Delta\tau^{\epsilon,{\blue m}}=m\epsilon^2\{2\mu|\bS(\boldsymbol u^{\epsilon,{\blue m}})|^2+
                         \lambda|\operatorname{div}\boldsymbol u^{\epsilon,{\blue m}}|^2\},\\
 &\boldsymbol u^{\epsilon,{\blue m}}|_{r=1}=(\alpha+\delta f(\theta))\boldsymbol e_\theta,\qquad
   \tau^{\epsilon,{\blue m}}|_{r=1}=\beta+\delta g(\theta).
\end{aligned}\right.}
\end{equation}
{\blue See, e.g. \cite{Feireisl2004,FeireislNovotny2017} for its thermodynamic formulation and the weak solution theory.} Here $\mu,\lambda$ are the viscosity coefficients, $\kappa$ is the heat conductivity, and $C_v$ is the specific heat at constant volume. We use polar coordinates $(x,y)=r(\cos\theta,\sin\theta)$ with unit vectors
$\boldsymbol e_r=(\cos\theta,\sin\theta)$, $\boldsymbol e_\theta=(-\sin\theta,\cos\theta)$.  Taking $m=1$ gives the equations without low Mach number scaling.

Let $\alpha,\beta>0$, let $\delta>0$ be the perturbation amplitude, and let $f,g$ be smooth functions on $\mathbb T=\mathbb R/(2\pi\mathbb Z)$. We assume that both have mean zero,
\[
\int_0^{2\pi}f(\theta)\,d\theta
=\int_0^{2\pi}g(\theta)\,d\theta=0.
\]

The equation of state and the assumptions on the physical constants are
\be
 {p^{\epsilon,{\blue m}}=R\rho^{\epsilon,{\blue m}}\tau^{\epsilon,{\blue m}},\qquad
 R,C_v,\mu,\kappa>0,\quad \lambda+\mu\geq0,\quad
 \gamma=1+\frac R{C_v}.}
\ee
At fixed entropy the derivative of pressure with respect to density is $\gamma R\tau^{\epsilon,{\blue m}}$. With the velocity scale in \eqref{cns}, the square of the local Mach number is
\be
 {\frac{m|\boldsymbol u^{\epsilon,{\blue m}}|^2}{\gamma R\tau^{\epsilon,{\blue m}}}.}
\ee
The subsonic condition is $m|\boldsymbol u^{\epsilon,{\blue m}}|^2<\gamma R\tau^{\epsilon,{\blue m}}$. For $m=1$ and constant wall data, it reduces to $\alpha^2<\gamma R\beta$. We prescribe the total mass $M>0$ by
\[
 \int_0^1\int_{\mathbb T}\rho^{\epsilon,{\blue m}}(\theta,r)\,r\,d\theta\,dr=M .
\]

Write $\boldsymbol u^{\epsilon,{\blue m}}=u^{\epsilon,{\blue m}}\boldsymbol e_\theta+v^{\epsilon,{\blue m}}\boldsymbol e_r$.
In polar coordinates, \eqref{cns} becomes
{\small
\begin{equation}\label{cnspolar}
\left \{
\begin {aligned}
 &(r\rho^{\e,{\blue m}} v^{\e,{\blue m}})_{,r}+(\rho^{\e,{\blue m}} u^{\e,{\blue m}})_{,\th}=0,\\
 &\rho^{\e,{\blue m}} u^{\e,{\blue m}} u^{\e,{\blue m}}_{,\theta}+r\rho^{\e,{\blue m}} v^{\e,{\blue m}} u^{\e,{\blue m}}_{,r}
   +\rho^{\e,{\blue m}} u^{\e,{\blue m}} v^{\e,{\blue m}}+{m^{-1}}p^{\e,{\blue m}}_{,\theta}\\
 &\quad-\mu\e^2\left(\frac{u^{\e,{\blue m}}_{,\theta\theta}}r+ru^{\e,{\blue m}}_{,rr}
   +u^{\e,{\blue m}}_{,r}+\frac{2v^{\e,{\blue m}}_{,\theta}}r-\frac{u^{\e,{\blue m}}}r\right)
   -(\la+\mu)\e^2\frac{u^{\e,{\blue m}}_{,\theta\theta}+(rv^{\e,{\blue m}})_{,\theta r}}r=0,\\
 &\rho^{\e,{\blue m}} u^{\e,{\blue m}} v^{\e,{\blue m}}_{,\theta}+r\rho^{\e,{\blue m}} v^{\e,{\blue m}} v^{\e,{\blue m}}_{,r}
   -\rho^{\e,{\blue m}}(u^{\e,{\blue m}})^2+{m^{-1}}rp^{\e,{\blue m}}_{,r}\\
 &\quad-\mu\e^2\left(\frac{v^{\e,{\blue m}}_{,\theta\theta}}r+rv^{\e,{\blue m}}_{,rr}
   +v^{\e,{\blue m}}_{,r}-\frac{2u^{\e,{\blue m}}_{,\theta}}r-\frac{v^{\e,{\blue m}}}r\right)
   -(\la+\mu)\e^2r\left(\frac{(rv^{\e,{\blue m}})_{,r}+u^{\e,{\blue m}}_{,\theta}}r\right)_{,r}=0,\\
 &C_v\rho^{\e,{\blue m}} u^{\e,{\blue m}}\tau^{\e,{\blue m}}_{,\theta}
   +C_vr\rho^{\e,{\blue m}} v^{\e,{\blue m}}\tau^{\e,{\blue m}}_{,r}
   +p^{\e,{\blue m}}\{u^{\e,{\blue m}}_{,\theta}+(rv^{\e,{\blue m}})_{,r}\}
   -\kappa\e^2\left(\frac{\tau^{\e,{\blue m}}_{,\theta\theta}}r
      +r\tau^{\e,{\blue m}}_{,rr}+\tau^{\e,{\blue m}}_{,r}\right)\\
 &\quad={m}\bigg[2\mu\e^2\left\{r(v^{\e,{\blue m}}_{,r})^2
   +\frac{(u^{\e,{\blue m}}_{,\theta}+v^{\e,{\blue m}})^2}r
   +\frac{(v^{\e,{\blue m}}_{,\theta}-u^{\e,{\blue m}}+ru^{\e,{\blue m}}_{,r})^2}{2r}\right\}
   +\lambda\e^2\frac{\{u^{\e,{\blue m}}_{,\theta}+(rv^{\e,{\blue m}})_{,r}\}^2}r\bigg],\\
 &v^{\e,{\blue m}}\big|_{r=1}=0,\qquad u^{\e,{\blue m}}\big|_{r=1}=\al+\dl f(\th),
 \qquad {\tau^{\e,{\blue m}}\big|_{r=1}={\beta+\dl g}(\th)}.
\end{aligned}
\right.
\end{equation}
}

{\blue Here and below, the comma subscripts denote partial derivatives: $f_{,r}=\partial_rf$ and $f_{,\theta}=\partial_\theta f$.}


For $m>0$, write the pressure as
\begin{equation}\label{lm-pressure-normalization}
 {p^{\e,m}=P^{\e,m}+m\Pi^{\e,m},\qquad P^{\e,m}=\frac1{|\Omega|}{\int_0^1\int_{\mathbb T}} p^{\e,m}{\,r\,d\theta\,dr},
 \qquad{\int_0^1\int_{\mathbb T}}\Pi^{\e,m}{\,r\,d\theta\,dr}=0.}
\end{equation}
{\blue The decomposition \eqref{lm-pressure-normalization} is the standard one in low Mach number theory. }

Using the continuity equation and the equation of state, we write the energy equation as
\begin{equation}\label{lm-enthalpy}
 C_p\rho^{\epsilon,{\blue m}}\boldsymbol u^{\epsilon,{\blue m}}\cdot\nabla\tau^{\epsilon,{\blue m}}-m\boldsymbol u^{\epsilon,{\blue m}}\cdot\nabla\Pi^{\epsilon,m}
 -\kappa\epsilon^2\Delta\tau^{\epsilon,{\blue m}}={m\epsilon^2\{2\mu|\bS(\boldsymbol u^{\epsilon,{\blue m}})|^2+\lambda|\operatorname{div}\boldsymbol u^{\epsilon,{\blue m}}|^2\}},
\end{equation}
where
\bes
C_p=C_v+R.
\ees
{\blue Then the system \eqref{cns} becomes
\begin{equation}\label{cns-1}
{\left\{\begin{aligned}
 &\operatorname{div}(\rho^{\epsilon,{\blue m}}\boldsymbol u^{\epsilon,{\blue m}})=0,\\
 &\rho^{\epsilon,{\blue m}}(\boldsymbol u^{\epsilon,{\blue m}}\cdot\nabla)\boldsymbol u^{\epsilon,{\blue m}}
     +\nabla \Pi^{\epsilon,{\blue m}}
   =\epsilon^2\{\mu\Delta\boldsymbol u^{\epsilon,{\blue m}}+
                  (\lambda+\mu)\nabla\operatorname{div}\boldsymbol u^{\epsilon,{\blue m}}\},\\
 & C_p\rho^{\epsilon,{\blue m}}\boldsymbol u^{\epsilon,{\blue m}}\cdot\nabla\tau^{\epsilon,{\blue m}}-m\boldsymbol u^{\epsilon,{\blue m}}\cdot\nabla\Pi^{\epsilon,m}
 -\kappa\epsilon^2\Delta\tau^{\epsilon,{\blue m}}={m\epsilon^2\{2\mu|\bS(\boldsymbol u^{\epsilon,{\blue m}})|^2+\lambda|\operatorname{div}\boldsymbol u^{\epsilon,{\blue m}}|^2\}},\\
 &\boldsymbol u^{\epsilon,{\blue m}}|_{r=1}=(\alpha+\delta f(\theta))\boldsymbol e_\theta,\qquad
   \tau^{\epsilon,{\blue m}}|_{r=1}=\beta+\delta g(\theta).
\end{aligned}\right.}
\end{equation}

 In particular, at $m=0$, the equation becomes a pure transport--diffusion equation for the temperature, with no coupling to the pressure gradient. We write the zero Mach number equations, with the fields $\rho^{\epsilon,0},\boldsymbol u^{\epsilon,0},\tau^{\epsilon,0}$ and the pressures $P^{\epsilon,0},\Pi^{\epsilon,0}$ carrying the superscript $(\epsilon,0)$ explicitly, as}
\begin{equation}\label{lm-zero-system}
{\blue \left\{\begin{aligned}
 &\operatorname{div}(\rho^{\epsilon,0}\boldsymbol u^{\epsilon,0})=0,\qquad R\rho^{\epsilon,0}\tau^{\epsilon,0}=P^{\epsilon,0},\\
 &\rho^{\epsilon,0}(\boldsymbol u^{\epsilon,0}\cdot\nabla)\boldsymbol u^{\epsilon,0}+\nabla\Pi^{\epsilon,0}
   =\epsilon^2\{\mu\Delta\boldsymbol u^{\epsilon,0}+(\lambda+\mu)\nabla\operatorname{div}\boldsymbol u^{\epsilon,0}\},\\
 &C_p\rho^{\epsilon,0}\boldsymbol u^{\epsilon,0}\cdot\nabla\tau^{\epsilon,0}-\kappa\epsilon^2\Delta\tau^{\epsilon,0}=0,\\
 &\boldsymbol u^{\epsilon,0}|_{r=1}=(\alpha+\delta f)\boldsymbol e_\theta,\qquad \tau^{\epsilon,0}|_{r=1}=\beta+\delta g,\\
 &P^{\epsilon,0}=RM\left(\int_0^1\int_{\mathbb T}(\tau^{\epsilon,0})^{-1}r\,d\theta\,dr\right)^{-1},
 \qquad \int_0^1\int_{\mathbb T}\Pi^{\epsilon,0}\,r\,d\theta\,dr=0 .
\end{aligned}\right.}
\end{equation}

The leading Euler flow is
\begin{equation}\label{euler-core}
 {(u_m^e,v_m^e,\tau_m^e)=(\tilde\alpha_m r,0,\tilde\beta_m),
 \qquad p_m^e=R\tilde\beta_m\rho_m^e.}
\end{equation}

{\blue This is the selection mechanism advertised above: the periodic Prandtl problem determines the two constants $(\tilde\alpha_m,\tilde\beta_m)$. Once they are known, substituting \eqref{euler-core} into the radial momentum equation in \eqref{cnspolar} gives, at leading order, the balance $(p_m^e)'=m\rho_m^e\tilde\alpha_m^2r$ between the pressure gradient and the centrifugal force; combining it with the equation of state and the mass constraint then gives}
\begin{equation}\label{euler-core-mass}
 {\rho_m^e(r)=
 \frac{M\exp\{m\tilde\alpha_m^2r^2/(2R\tilde\beta_m)\}}
 {2\pi\displaystyle\int_0^1
        \exp\{m\tilde\alpha_m^2s^2/(2R\tilde\beta_m)\}s\,ds}.}
\end{equation}
By \eqref{lm-pressure-normalization}, we have $(\Pi_m^e)'=(p_m^e)'/m$ for $m>0$. After cancellation of $m$, the following formula also determines the leading dynamic pressure at $m=0$.
\begin{equation}\label{euler-dynamic-pressure}
 {(\Pi_m^e)'=\tilde\alpha_m^2\rho_m^e r,
 \qquad{\int_0^1\int_{\mathbb T}}\Pi_m^e{\,r\,d\theta\,dr}=0.}
\end{equation}

{\blue In general this Euler flow does not satisfy the prescribed wall velocity and temperature. To repair the mismatch, we zoom in near the wall with the stretched variable $Y=(r-1)/\epsilon\le0$ and add a boundary layer there.}
Denote the full leading profiles by $\bar u_p^{(0)},\bar\tau_p^{(0)},\bar\rho_p^{(0)}$. The normal velocity has leading term $\epsilon\bar v_p^{(1)}$. We suppress the subscript $m$ in the Prandtl equations below. The profiles are $2\pi$-periodic in $\theta$ and satisfy
{
\begin{equation}\label{leading-prandtl-system}
\left\{
\begin{aligned}
 &(\bar\rho_p^{(0)}\bar u_p^{(0)})_{,\theta}
       +(\bar\rho_p^{(0)}\bar v_p^{(1)})_{,Y}=0,\\
 &\bar\rho_p^{(0)}
 \big(\bar u_p^{(0)}\bar u_{p,\theta}^{(0)}
       +\bar v_p^{(1)}\bar u_{p,Y}^{(0)}\big)
       -\mu\bar u_{p,YY}^{(0)}=0,\\
 &C_p\bar\rho_p^{(0)}
 \big(\bar u_p^{(0)}\bar\tau_{p,\theta}^{(0)}
       +\bar v_p^{(1)}\bar\tau_{p,Y}^{(0)}\big)
       -\kappa\bar\tau_{p,YY}^{(0)}
       ={m}\mu|\bar u_{p,Y}^{(0)}|^2,\\
 &\bar\rho_p^{(0)}=\rho^e(1)
       \dfrac{\t\beta}{\bar\tau_p^{(0)}},
\end{aligned}\right.
\end{equation}
}
The wall and far-field matching conditions are

\begin{equation}\label{leading-prandtl-data}
\begin{gathered}
 \bar u_p^{(0)}(\theta,0)=\alpha+\delta f(\theta),\qquad
 {\bar\tau_p^{(0)}(\theta,0)={\beta+\delta g}(\theta),\qquad}
 \bar v_p^{(1)}(\theta,0)=0,\\
 (\bar u_p^{(0)},\bar\tau_p^{(0)})(\theta,Y)
\longrightarrow(\t\alpha,\t\beta)\quad\text{as }Y\to-\infty .
\end{gathered}
\end{equation}

{ Here $\rho^e(1)$ is the wall density of the outer flow, to be determined. The total pressure in the leading layer is the constant $R\tilde\beta\rho^e(1)$. Its value is not prescribed at the wall. We first choose the density scale and solve for $\tilde\alpha,\tilde\beta$. The mass constraint \eqref{euler-core-mass} then determines $\rho^e(1)$.}
Subtracting the far-field values gives the decaying Prandtl correctors
\begin{equation}\label{leading-prandtl-corrections}
 {(u_p^{(0)},\tau_p^{(0)},\rho_p^{(0)})
 =(\bar u_p^{(0)}-\tilde\alpha,\ \bar\tau_p^{(0)}-\tilde\beta,\
   \bar\rho_p^{(0)}-\rho^e(1)).}
\end{equation}
{ Denote the far-field value of the full normal profile by $v_{p,\infty}^{(1)}(\theta)=\lim_{Y\to-\infty}\bar v_p^{(1)}(\theta,Y)$. It matches the first Euler correction to the normal velocity. The decaying corrector is $v_p^{(1)}=\bar v_p^{(1)}-v_{p,\infty}^{(1)}$.}

Choose a smooth radial cutoff $0\le\chi\le1$ with $\chi=0$ on $r\le1/2$ and $\chi=1$ on $r\ge3/4$.

Define the background Mach number $\mathfrak{M}:=\f{\alpha}{\s{\gamma R \beta}}.$

\begin{theorem}{\blue\label{main-theorem}}
Assume {\blue $\mathfrak{M}<1$}. There are constants $\delta_0,\epsilon_0,C>0$ such that the following holds for all $0\leq m\le1$, $\delta\le\delta_0$, and $0<\epsilon\le\epsilon_0$. System \eqref{cns} for $m>0$ and system \eqref{lm-zero-system} for $m=0$ admit strong solutions of total mass $M$ satisfying
\[
 \rho^{\epsilon,m},\,{\blue \tau^{\epsilon,m}}>0,\qquad
 ({\blue \boldsymbol u^{\epsilon,m}},{\blue \tau^{\epsilon,m}})\in H^3(\Omega),\qquad
 (\rho^{\epsilon,m},\Pi^{\epsilon,m})\in H^2(\Omega).
\]
\textup{(i)} For each $m>0$, the solution and the leading profiles at the same $m$ satisfy
\begin{equation}\label{main-uniform-approximation}
{\begin{aligned}
 &\|u^{\epsilon,m}-\tilde\alpha_m r
              -\chi(r)u_{p,m}^{(0)}(\theta,Y)\|_{L^\infty}
 +\|v^{\epsilon,m}\|_{L^\infty}\\
 &\quad+\|{\blue \tau^{\epsilon,m}}-\tilde\beta_m
              -\chi(r)\tau_{p,m}^{(0)}(\theta,Y)\|_{L^\infty}\\
 &\quad+\|\rho^{\epsilon,m}-\rho_m^e
              -\chi(r)\rho_{p,m}^{(0)}(\theta,Y)\|_{L^\infty}
 +\|\Pi^{\epsilon,m}-\Pi_m^e\|_{L^\infty}
 \le C\epsilon.
\end{aligned}}
\end{equation}
Estimate \eqref{main-uniform-approximation} holds throughout $0<m\le1$, with $C$ independent of $m,\epsilon$. Moreover, $|\tilde\alpha_m-\alpha|+|\tilde\beta_m-\beta|\le C\delta^2$.

\textup{(ii)} At the same $\epsilon$, the compressible and zero Mach number solutions satisfy
\begin{equation}\label{main-uniform-mach}
{\|{\blue \boldsymbol u^{\epsilon,m}-\boldsymbol u^{\epsilon,0}}\|_{L^\infty}
 +\|{\blue \tau^{\epsilon,m}-\tau^{\epsilon,0}}\|_{L^\infty}
 +\|\rho^{\epsilon,m}-\rho^{\epsilon,0}\|_{L^\infty}
 \le Cm.}
\end{equation}
The constant {\blue $C$} is independent of $m,\epsilon$.

%


\end{theorem}


\begin{corollary}\label{cor:zero-mach-boundary-layer}
Letting $m\rightarrow 0^+$ in Theorem~\ref{main-theorem}\textup{(i)} gives the boundary layer expansion for the zero Mach number system \eqref{lm-zero-system}. The $L^\infty$ error is bounded by $C\epsilon$. The interior Euler flow is
\[
 (\tilde\alpha_0r\boldsymbol e_\theta,\tilde\beta_0,M/\pi).
\]
The leading Prandtl correctors $(u_{p,0}^{(0)},\tau_{p,0}^{(0)},\rho_{p,0}^{(0)})$ are determined by \eqref{leading-prandtl-system} at $m=0$. They vanish at infinity and, when added to the interior flow, satisfy the original wall data.
\end{corollary}

\begin{remark}\label{rem:constant-wall-temperature}
If $g\equiv0$, then {\blue $\tau^{\epsilon,0}\equiv\beta$} and $\rho^{\epsilon,0}\equiv M/\pi$. Thus \eqref{lm-zero-system} reduces to the incompressible Navier--Stokes equations with constant density. By Theorem~\ref{main-theorem}\textup{(ii)} and convergence of the leading profiles, we may let $m\to0$ in the compressible estimate \eqref{main-uniform-approximation}. This gives the incompressible boundary layer expansion for the same wall velocity,
\begin{equation}\label{eq:constant-temperature-incompressible-expansion}
 {\bigl\|{\blue \boldsymbol u^{\epsilon,0}}
 -\bigl(\tilde\alpha_0r+\chi(r)u_{p,0}^{(0)}(\theta,Y)\bigr)\boldsymbol e_\theta
 \bigr\|_{L^\infty(\Omega)}\le C\epsilon.}
\end{equation}

{ This recovers the Prandtl--Batchelor expansion established by Fei, Gao, Lin, and Tao \cite{FGLT2023} for the incompressible Navier--Stokes equations in a disk.}

\end{remark}

{\blue
\begin{remark}\label{rem:thermally-insulated-walls}
If the wall is thermally insulated, $\partial_n\tau=0$, then, for any $\epsilon>0$ and any smooth steady solution with $\rho,\tau>0$, the steady entropy balance and the impermeability condition give
\[
 \int_\Omega\left[
 \kappa\frac{|\nabla\tau|^2}{\tau^2}
 +\frac{m}{\tau}\left\{2\mu|\bS(\boldsymbol u)|^2
 +\lambda|\operatorname{div}\boldsymbol u|^2\right\}
 \right]dx=0.
\]
For $m>0$, this identity, together with the temperature equation, forces constant temperature and rigid rotation. Hence nonconstant tangential wall velocities are incompatible with a smooth positive steady solution under thermal insulation.
\end{remark}
}

\begin{remark}\label{rem:incompressible-endpoint}
Denote the leading composite profile by
\begin{equation}\label{lm-endpoint-leading-fields}
{Z_{ep,m}^\epsilon=
 \big((\tilde\alpha_m r+\chi u_{p,m}^{(0)})\boldsymbol e_\theta,
       \tilde\beta_m+\chi\tau_{p,m}^{(0)},
       \rho_m^e+\chi\rho_{p,m}^{(0)}\big).}
\end{equation}
Adding the difference estimate in Theorem~\ref{main-theorem}\textup{(ii)} to the boundary layer error in \textup{(i)} at $m=0$ gives
\begin{equation}\label{lm-theorem-joint}
{\|({\blue \boldsymbol u^{\epsilon,m},\tau^{\epsilon,m}},\rho^{\epsilon,m})
       -Z_{ep,0}^\epsilon\|_{L^\infty}\le C(\epsilon+m).}
\end{equation}

{The estimate \eqref{lm-theorem-joint} indicates that the double limits in $\e$ and $m$ are independent of the path between $\e$ and $m$, and the iterated limits agree in the $L^\i$ sense.}
\end{remark}

{\blue
\begin{remark}
Accompanied by the main result obtained in Theorem \ref{main-theorem}, we have also solved the vanishing-viscosity-limit problems for the system \eqref{cns} in an annulus or exterior disk, which will be presented in our future papers.
\end{remark}
}

{\blue
As in the incompressible problem, the vanishing viscosity limit requires stability estimates for the velocity and vorticity in the presence of large boundary layer gradients. The compressible system additionally requires control of the density, which has neither a diffusive term nor a prescribed wall value. With closed streamlines, this control must come from the coupled equations and the total mass constraint. The temperature develops a thermal boundary layer and couples to both the velocity and density, so the estimates for all three fields must be closed together. Their uniformity in the Mach parameter also permits a quantitative comparison with the zero Mach number solution.
\par}

\subsection*{Strategy of Proof}
 The proof first builds an approximate solution and then closes the error it leaves. Sections~\ref{sec:leading-prandtl}--\ref{sec:profile-construction} construct an approximate solution that satisfies the wall data, the state law, the prescribed total mass, and the continuity equation exactly, and whose momentum and temperature residuals are $O(\epsilon^L)$ uniformly in $m$. Section~\ref{sec:remainder} writes the remainder as the solution of a linear system driven by these residuals; the density carries no boundary condition and no diffusive term. The core of the paper is a uniform a priori estimate for this linear system, closed in the three estimates described below; Section~\ref{sec:dls-linear-solvability} converts it into solvability, and Section~\ref{sec:nonlinear-closure} recovers the nonlinear solution by a fixed point. A section-by-section map of the same argument is given in the part ``Arrangement of the paper'' below.

{\blue
The remainder estimates have three parts. Here $(\rho,\boldsymbol u,\tau,p)$ denote the remainders, the subscript $0$ denotes the angular mean, and $p_\neq=p-p_0$.

\emph{(i) Tangential derivatives and pressure.} A new ingredient beyond the incompressible argument is a weighted estimate of $\nabla(p_\neq/m)$ adapted to the rotating Euler flow. This pressure estimate and the tangential velocity and temperature estimates are designed to close together. Suitable tests of the momentum and temperature equations cancel the main coupling terms and control $(\rho^eu+u^e\rho)_\theta$ and $(C_p\rho^e\tau-p)_\theta$. These combinations control the pressure gradient, which then gives separate bounds for the tangential derivatives of the velocity, temperature, and density. The pressure equation is uniformly elliptic because strict subsonicity gives
\[
 1-\frac{m(u^e)^2}{\gamma R\tilde\beta}\ge c_*>0.
\]
This is what allows the proof to cover every background Mach number $\mathfrak M<1$.

\emph{(ii) The density mean.} The key idea here is to recover the density mean through weighted integral identities. The total mass gives only an integral condition on the density, and no density value is prescribed at the wall. The tangential estimates control the nonzero angular modes but leave the mean undetermined. Using the state law, the mass condition, and the angular mean of the normal momentum equation, we express $\rho_0(1)$ in terms of a weighted temperature mean and an $m$-weighted velocity mean, together with controlled errors. A direct use of the Poincar\'e inequality gives only
\[
 \epsilon\left|\int_0^1r\tau_0(r)\,dr\right|^2
 \le C\epsilon^{-1}\mathbb E,
 \qquad
 \mathbb E:=\epsilon^2\|\nabla(\boldsymbol u,\tau)\|_{L^2(\Omega)}^2.
\]
The extra factor $\epsilon^{-1}$ is too large to close the estimates.

We use the entropy and total enthalpy identities to estimate these means. For the full fields $(\varrho,\boldsymbol U,T)$, write $\varrho\boldsymbol U=\nabla^\perp\Phi$. Mass conservation and impermeability give
\[
 \int_\Omega F(\Phi)\varrho\boldsymbol U\cdot\nabla h\,dx=0.
\]
The inviscid terms take this form with $h=C_v\log T-R\log\varrho$ or $h=m|\boldsymbol U|^2/2+C_pT$. Linearizing these identities removes the leading Euler contributions. The Euler defects left in the interior are $O(\delta\epsilon^3)$ by the profile equations, so extracting the means from the terms carrying $\epsilon^2$ introduces no extra viscous loss.

The radial weights are chosen so that heat conduction gives the required temperature means. We impose $F(0)=0$ when constructing the weights; the resulting factor $F(\Phi^a)=O(1-r)$ combines with the layer decay to control the near-wall terms. The temperature estimate bounds $\sqrt\epsilon$ times the required mean by small multiples of the controlled energy norms and source terms, saving one power of $\epsilon$ in the squared estimate compared with the direct Poincar\'e bound. A similar argument combining the momentum and internal energy equations gives the velocity mean through the total enthalpy identity, with the same gain in $\epsilon$; the temperature term in this identity is controlled by the preceding temperature mean estimate. Combining the two mean estimates controls $\rho_0(1)$; the mean normal momentum equation and the state law then give the density mean throughout the disk.

\emph{(iii) Normal and higher-order derivatives.} The equations and the viscous and thermal energies give the normal derivatives of the velocity and temperature. We allow fixed losses of powers of $\epsilon$ in these bounds and keep track of the different weights for tangential and normal derivatives. Integration by parts produces wall terms, which we estimate directly as products using a special trace lemma. This lemma uses the available tangential bounds and normal dissipation, and requires only first derivatives of the pressure. It avoids an extra derivative and an additional loss of powers of $\epsilon$, so the higher-order bounds can close with the first two parts.
\par}

{\blue
\emph{Uniformity as $m\to0$.} The fixed-$m$ energy pairing uses a thermal weight proportional to $1/m$ to cancel the leading pressure work, but this also amplifies source terms and coefficient errors, so the bounds lose uniformity. For small $m$, we instead use the enthalpy equation to estimate the tangential temperature derivative. Its pressure derivatives carry no $1/m$, whereas the coupled pressure estimate controls the nonzero angular pressure gradient divided by $m$. Testing by the tangential temperature derivative cancels diffusion and yields a small coefficient proportional to $m$ plus the perturbation size, apart from source terms. This controls the pressure work and closes the energy and pressure estimates together without a singular thermal weight.
\par}

{\blue\subsection*{ Review of the literature}

{\blue
\emph{Closed-streamline flows.} Batchelor \cite{Batchelor1956} showed that, in the high Reynolds number limit, a two-dimensional steady incompressible flow whose streamlines are nested closed curves has constant vorticity in the interior. Feynman and Lagerstrom \cite{FeynmanLagerstrom1956} pointed out the constraints imposed by the boundedness of the domain, and Wood \cite{Wood1957} derived the relation that determines the angular velocity of the resulting rigid rotation in a disk from the wall velocity. For nearly circular cavities, van Wijngaarden \cite{VanWijngaarden2007} used torque balance across the boundary layer to derive an approximation for the uniform core vorticity.

Grimshaw \cite{Grimshaw1969} obtained an isothermal, constant-vorticity core for nearly incompressible two-dimensional flow with nested closed streamlines and determined its constants from boundary data through a boundary-layer approximation in a circular cell. Guderley \cite{Guderley1977} derived viscous and thermal compatibility conditions for compressible cores with closed streamlines.

Matsuda, Hashimoto, and Takeda \cite{MatsudaHashimotoTakeda1976} showed that the core and sidewall layer must be determined together in a gas centrifuge with an insulated sidewall. Brouwers \cite{Brouwers1978} studied perturbations of isothermal rigid rotation, while Park and Hyun \cite{ParkHyun2004} examined thermal boundary layers driven by azimuthally varying wall temperatures.

For a disk with wall velocity close to a constant, Kim studied the boundary-layer asymptotics and finite-Reynolds-number corrections to the core vorticity \cite{Kim1998}, and proved existence and uniqueness of the periodic Prandtl layer \cite{Kim2000}. Fei, Gao, Lin, and Tao \cite{FGLT2023} constructed higher-order Euler--Prandtl profiles and justified the expansion for the corresponding Navier--Stokes flow. The annulus was treated in \cite{FGLTAnnulus2024}. Vanishing viscosity limits in related stationary geometries were obtained in a horizontally periodic strip \cite{FeiPZ:2026} and outside a rotating disk \cite{PanZ:2025}.
\par}

\emph{Steady Prandtl expansions for prescribed outer flows.} When the outer flow is given in advance, Prandtl's theory \cite{Prandtl1904} explains how the viscous flow meets the wall data. Guo and Nguyen \cite{GuoNguyen2017} justified the expansion above a moving plate; Iyer \cite{Iyer2017} treated a sector outside a rotating disk, where curvature enters the equations; G\'erard-Varet and Maekawa \cite{GerardVaretMaekawa2019} proved $H^1$ stability for steady shear profiles; and Guo and Iyer \cite{GuoIyer2023} justified the expansion on a short tangential interval, including the Blasius layer. Gao and Zhang \cite{GaoZhang2023} removed the length restriction for concave shear profiles by estimating the ratio of the remainder stream function to the approximate tangential velocity, and extended the method to non-shear outer flows \cite{GaoZhang2024NonShear}; for a convergent channel, Gao and Xin \cite{GaoXin2026Channel} used a favorable pressure gradient to justify the expansion. Iyer and Masmoudi \cite{IyerMasmoudi2021,IyerMasmoudi2026} constructed the Euler--Prandtl correctors and justified the expansion on the entire tangential half-line.

\emph{Compressible boundary layers.} For the compressible Prandtl equations, Wang, Xie, and Yang \cite{WangXieYang2015} proved local well-posedness under a monotonicity condition, Gong, Guo, and Wang \cite{GongGuoWang2016} studied steady and unsteady boundary layers, and Zou \cite{Zou2023} proved regularity up to the wall for steady barotropic layers under a favorable pressure gradient. For isentropic shear layers in a periodic half-plane, Li, Yang, and Zhang \cite{LiYangZhang2025} obtained estimates that are uniform as the Mach number tends to zero. For non-isentropic fluids, Guo and Wang constructed the coupled velocity--thermal Prandtl layer \cite{GuoWang2025Layer} and justified the steady Navier--Stokes--Fourier expansion for small background Mach numbers, with an insulated wall or a prescribed wall temperature \cite[Theorem~1.1]{GuoWang2025Expansion}. In all these works the outer flow is prescribed, so the boundary layer does not select the interior state; in the present paper, by contrast, the closed streamlines force the layer itself to select the rotation and the temperature of the core, and the expansion is proved uniformly in $m\in[0,1]$ together with the quantitative $O(m)$ low Mach number limit.

\emph{Low Mach number limits.} The classical time-dependent theory is due to Klainerman and Majda \cite{KlainermanMajda1981,KlainermanMajda1982}, Lions and Masmoudi \cite{LionsMasmoudi1998}, and M\'etivier and Schochet \cite{MetivierSchochet2001}. For heat-conducting flow, Alazard \cite{Alazard2006LM} obtained estimates uniform in the Mach number on a bounded time interval and proved the low Mach number limit in the whole space, allowing large temperature variations; Huang, T.-Y. Wang, and Y. Wang \cite{HuangWangWang2017LM} obtained a diffusion wave limit in one dimension; and Huang, W. Wang, and Y. Wang \cite{HuangWangWang2024LM} proved a quantitative low Mach number limit in bounded domains for steady flows driven by the wall temperature. For the stationary Navier--Stokes equations, Beir\~ao da Veiga \cite{Beirao1987} proved existence of strong solutions near a state at rest, Dou, Jiang, Jiang, and Yang \cite{DouJiangJiangYang2015} proved the low Mach number limit with large external forces, Guo, Jiang, and Zhou \cite{GuoJiangZhou2015} treated channel flows, Feireisl and Novotn\'y \cite{FeireislNovotny2018} constructed weak solutions, and Hashimoto and Matsumura \cite{HashimotoMatsumura2023} proved the radially symmetric inviscid limit.}

{\blue

\subsection*{Arrangement of the paper}

The argument follows a fixed chain of six steps; each section below removes one specific obstacle, and each later section uses only the output of the preceding ones.

\begin{enumerate}
\item[\textbf{(L1)}] \emph{Profiles.} Sections~\ref{sec:leading-prandtl} and~\ref{sec:profile-construction} construct an approximate solution $(\rho^a,\boldsymbol u^a,\tau^a)$ that satisfies the wall data, the state law, the prescribed total mass, and the continuity equation exactly, and whose momentum and temperature residuals are $O(\epsilon^L)$ uniformly in $m$.
\item[\textbf{(L2)}] \emph{The remainder system.} Section~\ref{sec:remainder} writes the difference between the exact solution and the approximate one as the solution of a linear system driven by these residuals. The pressure is represented through the mean-zero dynamic pressure $\Pi$, so that the system also makes sense at $m=0$.
\item[\textbf{(L3)}] \emph{A priori estimates.} Sections~\ref{sec:detailed-positive-pressure-general}, \ref{sec:detmean-general}, and~\ref{sec:dehg-energy-high-general-RCv} close an estimate for the remainder that is independent of both $\epsilon$ and $m$. Each of the three sections controls the quantities that the previous one could not: positivity controls angular derivatives and the pressure gradient, the mean estimates control the angular means and the wall value $\rho_0(1)$, and the energy estimates close the bootstrap up to the $H^3\times H^2$ level.
\item[\textbf{(L4)}] \emph{Linear solvability.} Section~\ref{sec:dls-linear-solvability} upgrades the a priori estimate to existence and uniqueness for the linear problem. No boundary condition is imposed on the density, and the transport structure of the mass equation is kept in divergence form.
\item[\textbf{(L5)}] \emph{Fixed point.} Section~\ref{sec:nonlinear-closure} recovers the exact nonlinear solution by a contraction argument in which only the velocity multiplying the density is frozen in the mass flux; at the fixed point the full nonlinear mass flux is restored, so that the continuity equation holds exactly.
\item[\textbf{(L6)}] \emph{Parameter comparison.} The same contraction, run simultaneously at two Mach parameters $m$ and $n$, yields the $O(|m-n|)$ comparison that gives part (ii) of Theorem~\ref{main-theorem}.
\end{enumerate}

}

\section{The leading non-isentropic Prandtl layer}
\label{sec:leading-prandtl}

{\blue This section carries out step (L1) at leading order. Since the wall data differ from the rigid rotation, a boundary layer of thickness $O(\epsilon)$ is required; since the streamlines of the rigid rotation are closed, the layer cannot be solved with prescribed far-field values, and its two far-field constants $(\tilde\alpha_m,\tilde\beta_m)$ must be selected together with the profiles. The outputs of the section are the leading layer, the selected constants, and the wall density $\rho_m^e(1)$ determined by the total mass. Proposition~\ref{prop:leading-mach-convergence} records their Lipschitz dependence on $m$, which step (L6) needs later.}

{\blue
Write the angular mean and the part with zero angular mean as
\[
 h_0=(h)_0=\frac1{2\pi}\int_{\mathbb T}h\,d\theta,\qquad h_\neq=h-h_0.
\]
 Let $m>0$. Set $r=1+\epsilon Y$ in \eqref{cns} and substitute the leading inner profiles
$(\bar u_p^{(0)},\epsilon\bar v_p^{(1)},\bar\tau_p^{(0)},\bar\rho_p^{(0)})$.
The normal momentum equation gives $p_{p,Y}^{(0)}=0$. Matching at infinity yields
\[
 p_p^{(0)}=0,\qquad
 R\bar\rho_p^{(0)}\bar\tau_p^{(0)}=p^e(1)=R\tilde\beta\rho^e(1).
\]
The terms of order zero in the continuity equation, the tangential momentum equation, and the enthalpy equation \eqref{lm-enthalpy} give
the first three equations of \eqref{leading-prandtl-system}. The wall and far-field conditions are given in \eqref{leading-prandtl-data}.
We first fix the Euler density $\rho^e(1)>0$ at the wall and solve for the velocity and temperature. We then determine this density from the total mass.}


{\blue Throughout this section the leading profiles, the selected constants, and the wall density depend on the Mach parameter $m$; to simplify the notation we suppress this dependence and write $\bar u_p^{(0)},\bar v_p^{(1)},\bar\tau_p^{(0)},\bar\rho_p^{(0)}$, $\tilde\alpha,\tilde\beta$, and $\rho^e(1)$ in place of $\bar u_{p,m}^{(0)},\bar v_{p,m}^{(1)},\bar\tau_{p,m}^{(0)},\bar\rho_{p,m}^{(0)}$, $\tilde\alpha_m,\tilde\beta_m$, and $\rho_m^e(1)$. The dependence on $m$ is restored in Proposition~\ref{prop:leading-mach-convergence}.}

\subsection{Solution of the leading Prandtl equations}

Use the mass flux stream function as the normal coordinate. By the continuity equation and $\bar v_p^{(1)}(\theta,0)=0$,
\begin{equation}\label{mass-von-mises}
 \psi(\theta,Y)=\int_0^Y
 \bar\rho_p^{(0)}\bar u_p^{(0)}(\theta,z)\,dz,\qquad
 \psi_Y=\bar\rho_p^{(0)}\bar u_p^{(0)},\qquad
 \psi_\theta=-\bar\rho_p^{(0)}\bar v_p^{(1)} .
\end{equation}
For sufficiently small $\delta$, the quantity $\bar\rho_p^{(0)}\bar u_p^{(0)}$ is bounded above and away from zero. Thus $Y\mapsto\psi$ is invertible, and
\[
 \partial_Y=\bar\rho_p^{(0)}\bar u_p^{(0)}\partial_\psi,\qquad
 \bar u_p^{(0)}\left.\partial_\theta\right|_Y+\bar v_p^{(1)}\partial_Y
 =\bar u_p^{(0)}\left.\partial_\theta\right|_\psi .
\]
Dividing the tangential momentum and temperature equations in \eqref{leading-prandtl-system} by
$\bar\rho_p^{(0)}\bar u_p^{(0)}$ gives
\begin{equation}\label{von-mises-prandtl}
 \left\{
\begin{aligned}
 &\bar u_{p,\theta}^{(0)}
       -\mu\partial_\psi\{\bar\rho_p^{(0)}\bar u_p^{(0)}
                    \bar u_{p,\psi}^{(0)}\}=0,\\
 &C_p\bar\tau_{p,\theta}^{(0)}
       -\kappa\partial_\psi\{\bar\rho_p^{(0)}\bar u_p^{(0)}
                    \bar\tau_{p,\psi}^{(0)}\}
       ={m}\mu\bar\rho_p^{(0)}\bar u_p^{(0)}
                    |\bar u_{p,\psi}^{(0)}|^2 .
\end{aligned}\right.
\end{equation}
In the $(\theta,\psi)$ coordinates, angular derivatives are taken at fixed $\psi$.
Write $\mathbb R_-=(-\infty,0)$ and $z_\infty=\lim_{\psi\to-\infty}z(\cdot,\psi)$. For each nonnegative integer $s$, set
\begin{equation}\label{prandtl-weighted-norm}
 [z]_{s,\sigma}^2=\|z_\infty\|_{H^s(\mathbb T)}^2+
 \sum_{2j+k\le2s}
 {\int_{-\infty}^0\int_{\mathbb T}
 e^{-2\sigma\psi}\big|\partial_\theta^j\partial_\psi^k(z-z_\infty)\big|^2
 \,d\theta\,d\psi} .
\end{equation}
 In $2j+k$, one $\theta$ derivative has the same order as two $\psi$ derivatives. The far-field tangential velocity and temperature are constants. The far-field normal velocity may depend on $\theta$.

\begin{lemma}\label{periodic-parabolic-inverse}
Suppose $a$ has fixed positive lower and upper bounds, and let $s\ge3$ be an integer. Choose $\sigma>0$ sufficiently small in terms of these bounds. The constant $C$ below depends only on $s,\sigma$ and the two bounds. Suppose $F$ decays exponentially as $\psi\to-\infty$ and $[F]_{s-1,\sigma}<\infty$. The problem
\begin{equation*}
 z_{,\theta}-az_{,\psi\psi}=F,\qquad
 z(\theta,0)=0,\qquad \psi<0,
\end{equation*}
has a unique solution in the class $[z]_{s,\sigma}<\infty$ with constant limit at infinity, and
\begin{equation}\label{periodic-parabolic-bound}
 [z]_{s,\sigma}\le C[F]_{s-1,\sigma}.
\end{equation}
If $h$ has mean zero, the solution of
\[
 z_\theta-az_{\psi\psi}=0,\qquad
 z(\theta,0)=h(\theta),\qquad z(\theta,-\infty)=0
\]
satisfies
\begin{equation}\label{periodic-parabolic-boundary}
 [z]_{s,\sigma}\le C\|h\|_{H^s(\mathbb T)}.
\end{equation}
\end{lemma}

\begin{proof}
The mean solves $-az_0''=F_0$. The wall condition and $z_0'(-\infty)=0$ give
\begin{equation}\label{linear-prandtl-zero-mode}
 z_\infty=-\frac1a\int_{-\infty}^0\psi F_0(\psi)\,d\psi,
 \qquad
 z_\infty-z_0(\psi)
 =\frac1a\int_{-\infty}^{\psi}(\psi-\eta)F_0(\eta)\,d\eta .
\end{equation}
For $k=0,1$, the Cauchy inequality and a change in the order of integration give
\[
 \int_{-\infty}^0 e^{-2\sigma\psi}
 \left|\int_{-\infty}^{\psi}(\psi-\eta)^kF_0(\eta)\,d\eta\right|^2\,d\psi
 \le \sigma^{-2k-2}\int_{-\infty}^0e^{-2\sigma\eta}|F_0(\eta)|^2\,d\eta.
\]
Using the far-field formula in \eqref{linear-prandtl-zero-mode} and the identity $z_0''=-F_0/a$, we obtain
{
\begin{align*}
 &|z_\infty|+\sum_{k\le2s}
 \left(\int_{-\infty}^0\int_{\mathbb T}
 e^{-2\sigma\psi}|\partial_\psi^k(z_0-z_\infty)|^2\,d\theta\,d\psi\right)^{1/2}\\
 &\qquad\le C\sum_{k\le2s-2}
 \left(\int_{-\infty}^0\int_{\mathbb T}
 e^{-2\sigma\psi}|\partial_\psi^kF_0|^2\,d\theta\,d\psi\right)^{1/2}.
\end{align*}
}

For the part with zero mean, set $w=e^{-\sigma\psi}z_{\neq}$. It satisfies
\[
 w_\theta-aw_{\psi\psi}
 =e^{-\sigma\psi}F_{\neq}+2a\sigma w_\psi+a\sigma^2w.
\]
Testing the equation with $w_\theta,w$ in turn and integrating gives
\begin{align*}
 &\int_{-\infty}^0\int_{\mathbb T}(w_\theta-aw_{\psi\psi})w_\theta\,d\theta\,d\psi
 =\int_{-\infty}^0\int_{\mathbb T}
   (e^{-\sigma\psi}F_{\neq}+2a\sigma w_\psi+a\sigma^2w)w_\theta\,d\theta\,d\psi,\\
 &\int_{-\infty}^0\int_{\mathbb T}(w_\theta-aw_{\psi\psi})w\,d\theta\,d\psi
 =\int_{-\infty}^0\int_{\mathbb T}
   (e^{-\sigma\psi}F_{\neq}+2a\sigma w_\psi+a\sigma^2w)w\,d\theta\,d\psi .
\end{align*}
After integration by parts, the left-hand sides are
$\int_{-\infty}^0\int_{\mathbb T}|w_\theta|^2\,d\theta\,d\psi$ and
$a\int_{-\infty}^0\int_{\mathbb T}|w_\psi|^2\,d\theta\,d\psi$.
By the {Poincar\'e} inequality and the equation,
{
\begin{align*}
 &\int_{-\infty}^0\int_{\mathbb T}
 \bigl(|w|^2+|w_\theta|^2+|w_\psi|^2+|w_{\psi\psi}|^2\bigr)\,d\theta\,d\psi\\
 &\qquad\le C\int_{-\infty}^0\int_{\mathbb T}
 |w_\theta-aw_{\psi\psi}|^2\,d\theta\,d\psi.
\end{align*}
}
For sufficiently small $\sigma$, we can absorb the terms $2a\sigma w_\psi+a\sigma^2w$. Thus
{
\begin{align*}
 &\int_{-\infty}^0\int_{\mathbb T}e^{-2\sigma\psi}
 \bigl(|z_\neq|^2+|z_{\neq,\theta}|^2
       +|z_{\neq,\psi}|^2+|z_{\neq,\psi\psi}|^2\bigr)\,d\theta\,d\psi\\
 &\qquad\le C\int_{-\infty}^0\int_{\mathbb T}
 e^{-2\sigma\psi}|F_\neq|^2\,d\theta\,d\psi.
\end{align*}
}
The same estimate holds for $\partial_\theta^jz_{\neq}$ with $0\le j\le s-1$. The equation gives the remaining normal derivatives successively,
\[
 a\partial_\theta^j\partial_\psi^{k+2}z_{\neq}
 =\partial_\theta^{j+1}\partial_\psi^kz_{\neq}
  -\partial_\theta^j\partial_\psi^kF_{\neq}.
\]
Applying this identity for all indices satisfying $2j+k+2\le2s$ bounds all the derivatives in \eqref{prandtl-weighted-norm} and proves \eqref{periodic-parabolic-bound}.

Fourier expansion gives existence for smooth data. The general result follows by density, and \eqref{periodic-parabolic-bound} gives uniqueness.

For $h_0=0$, the function $z-e^\psi h$ vanishes at the wall and has source term $e^\psi(ah-h_\theta)$. Taking $\sigma<1$ in \eqref{periodic-parabolic-bound} gives \eqref{periodic-parabolic-boundary}.
\end{proof}

For each integer $s\ge3$, the product rule and the Sobolev inequality give
\begin{equation}\label{prandtl-product-estimate}
 [\phi_1\phi_2]_{s,\sigma}
 \le C[\phi_1]_{s,\sigma}[\phi_2]_{s,\sigma}.
\end{equation}
For profiles with constant limits at infinity, products involving derivatives also satisfy
\[
 [\phi_1\partial_\theta\phi_2]_{s-1,\sigma}
 +[(\partial_\psi\phi_1)(\partial_\psi\phi_2)]_{s-1,\sigma}
 \le C[\phi_1]_{s,\sigma}[\phi_2]_{s,\sigma}.
\]
To obtain these estimates, subtract the far-field limits and put the weight on a decaying factor. We also use the corresponding Lipschitz estimates for smooth compositions.

\begin{proposition}\label{leading-prandtl-solvability}
Fix any wall density $\rho^e(1)>0$. For sufficiently small $\delta$, problem \eqref{leading-prandtl-system}--\eqref{leading-prandtl-data} has a unique small solution. The smallness threshold and the estimates are uniform for $0\le m\le1$. Its far-field constants $\tilde\alpha,\tilde\beta$ are independent of the choice of $\rho^e(1)$. Once the mass $M$ is prescribed, \eqref{euler-core-mass} determines the density scale. For any fixed finite set of derivative orders, there is an exponent $\eta>0$ independent of $m$ such that
\begin{align}
 &{{\left(\int_{-\infty}^0\int_{\mathbb T}
 e^{-2\eta Y}\big|\partial_\theta^j\partial_Y^k
   (u_p^{(0)},\tau_p^{(0)},\rho_p^{(0)}{,v_p^{(1)}})\big|^2\,d\theta\,dY\right)^{1/2}}
       \le C_{j,k}\delta,}\label{leading-layer-bound}\\
 &\bar u_p^{(0)}\ge\frac{\alpha}{2},\qquad
   \bar\tau_p^{(0)}\ge\frac{\beta}{2},\qquad
 |\t\alpha-\alpha|+|\t\beta-\beta|\le C\delta^2.\label{leading-layer-positive}
\end{align}

The continuity equation also gives $\bar v_p^{(1)}$,

\bes
\bar v_p^{(1)}=-\f{1}{\bar \rho_p^{(0)}}\int^Y_0(\bar \rho_p^{(0)}\bar u_p^{(0)})_\th d\bar Y,
\ees

where the far-field value $v_{p,\infty}^{(1)}(\theta)$ has zero angular mean.
\end{proposition}

\begin{proof}
To remove the prescribed wall values, first solve the constant-coefficient equations
\[
\left\{
\begin{aligned}
 &(b_f)_\theta-\mu\rho^e(1)\alpha(b_f)_{\psi\psi}=0,
 &&b_f(\theta,0)=f(\theta),\quad b_f(\theta,-\infty)=0,\\
 &(b_g)_\theta-\frac{\kappa\rho^e(1)\alpha}{C_p}(b_g)_{\psi\psi}=0,
 &&b_g(\theta,0)=g(\theta),\quad b_g(\theta,-\infty)=0.
\end{aligned}
\right.
\]
Lemma~\ref{periodic-parabolic-inverse} gives $[b_f]_{s,\sigma}+[b_g]_{s,\sigma}\le C\|(f,g)\|_{H^s}$.
Set
\[
 \bar u_p^{(0)}=\alpha+\delta b_f+u,\qquad
 {\bar\tau_p^{(0)}={\beta+\delta b_g}+\tau .}
 \]
The functions $u,\tau$ vanish at the wall and tend to $\tilde\alpha-\alpha$ and $\tilde\beta-\beta$, respectively.  Multiply the first equation in \eqref{von-mises-prandtl} by $\alpha\bar\tau_p^{(0)}/(\tilde\beta\bar u_p^{(0)})$ and the second by the same factor divided by $C_p$. Both diffusion coefficients are then constant.

To define the iteration, take $(\widehat u,\widehat\tau)$ with zero wall values, constant limits at infinity, and $[\widehat u]_{s,\sigma}+[\widehat\tau]_{s,\sigma}\le C_0\delta^2$. For this pair, set
\[
 U=\alpha+\delta b_f+\widehat u,\qquad
 {T=\beta+\delta b_g+\widehat\tau.}
\]
The product estimates give
\begin{equation}\label{leading-prandtl-coefficient-bound}
 \left[1-\frac{\alpha T}{{(\beta+\widehat\tau_\infty)U}}\right]_{s,\sigma}
 +\left[\frac{U_\psi}{U}-\frac{T_\psi}{T}\right]_{s-1,\sigma}
 \le C\bigl(\delta+[\widehat u]_{s,\sigma}
                         +[\widehat\tau]_{s,\sigma}\bigr).
\end{equation}
The diffusion coefficients below are $\mu\rho^e(1)\alpha$ and $\kappa\rho^e(1)\alpha/C_p$. Both have uniform positive lower and upper bounds when the chosen density scale varies in a compact subinterval of the positive real axis. The functions $\delta b_f,\delta b_g$ that extend the wall data are of order $O(\delta)$ and are independent of $m$. The coefficient of viscous heating satisfies $0\le m\le1$. For $(\widehat u,\widehat\tau)$ in this ball, define $(u,\tau)$ by
\begin{equation*}
 \left\{
 \begin{aligned}
  u_\theta-\mu\rho^e(1)\alpha u_{\psi\psi}
  ={}&\left(1-\frac{\alpha T}{{(\beta+\widehat\tau_\infty)U}}\right)U_\theta
   +\mu\rho^e(1)\alpha
       \left(\frac{U_\psi}{U}-\frac{T_\psi}{T}\right)U_\psi,\\
  \tau_\theta-\frac{\kappa\rho^e(1)\alpha}{C_p}\tau_{\psi\psi}
  ={}&\left(1-\frac{\alpha T}{{(\beta+\widehat\tau_\infty)U}}\right)T_\theta
   +\frac{\kappa\rho^e(1)\alpha}{C_p}
       \left(\frac{U_\psi}{U}-\frac{T_\psi}{T}\right)T_\psi
   +{m}\frac{\mu\rho^e(1)\alpha}{C_p}|U_\psi|^2,\\
  u(\theta,0)=\tau(\theta,0)&=0.
 \end{aligned}\right.
\end{equation*}
Lemma~\ref{periodic-parabolic-inverse} together with \eqref{prandtl-product-estimate} and \eqref{leading-prandtl-coefficient-bound} gives
\begin{align*}
 [u]_{s,\sigma}+[\tau]_{s,\sigma}
 &\le C\bigl(\delta+[\widehat u]_{s,\sigma}
                    +[\widehat\tau]_{s,\sigma}\bigr)^2,\\
 [u_1-u_2]_{s,\sigma}+[\tau_1-\tau_2]_{s,\sigma}
 &\le C\bigl(\delta+C_0\delta^2\bigr)
 \bigl([\widehat u_1-\widehat u_2]_{s,\sigma}
       +[\widehat\tau_1-\widehat\tau_2]_{s,\sigma}\bigr).
 \end{align*}
Choose $C_0$ sufficiently large and then $\delta$ sufficiently small. The first estimate shows that the iteration maps the ball of radius $C_0\delta^2$ into itself, and the second gives a contraction.
The first estimate also bounds any sufficiently small solution by $O(\delta^2)$. Taking the far-field limits of the fixed point gives
\[
 \tilde\alpha=\alpha+u_\infty,\qquad
 \tilde\beta=\beta+\tau_\infty,\qquad
 |\t\alpha-\alpha|+|\t\beta-\beta|\le C\delta^2.
\]

The weighted Sobolev bound gives $\bar u_p^{(0)}\ge\alpha/2$ and $\bar\tau_p^{(0)}\ge\beta/2$. The inverse coordinate $Y$ is given by
\[
 Y(\theta,\psi)=\int_0^\psi
 \frac{\bar\tau_p^{(0)}(\theta,z)}
 {\rho^e(1)\tilde\beta\bar u_p^{(0)}(\theta,z)}\,dz .
\]
By the uniform positive upper and lower bounds on $\psi_Y=\bar\rho_p^{(0)}\bar u_p^{(0)}$,

\[
 c_*|Y|\le|\psi(\theta,Y)|\le C_*|Y|,
 \qquad e^{-\eta Y}\le e^{-\sigma\psi(\theta,Y)/2},
 \qquad 0<\eta\le\sigma c_*/2.
\]
The same bounds show that $dY/d\psi$ is uniformly bounded. The coefficients in the chain rule and their derivatives of each fixed order are bounded. Any polynomial factor can be absorbed by reducing the exponent slightly. The exponential estimates in mass coordinates therefore give the corresponding estimates for velocity and temperature in $Y$. The density correction is

\[
 \rho_p^{(0)}=-\frac{\rho^e(1)}{\bar\tau_p^{(0)}}
                    (\bar\tau_p^{(0)}-\tilde\beta).
\]
It satisfies the same bounds. The equations give the remaining normal derivatives of each fixed order. This proves the estimates in \eqref{leading-layer-bound} for the tangential velocity, temperature, and density. The continuity equation determines $\bar v_p^{(1)}$. Since $(\bar\rho_p^{(0)}\bar u_p^{(0)})_\theta$ decays exponentially, the integral defining the normal velocity has a limit at infinity, which gives $v_{p,\infty}^{(1)}$, and
\[
 \bar v_p^{(1)}-v_{p,\infty}^{(1)}
 =-\frac1{\bar\rho_p^{(0)}}
   \int_{-\infty}^Y(\bar\rho_p^{(0)}\bar u_p^{(0)})_{,\theta}
       (\theta,z)\,dz
 +\rho^e(1)v_{p,\infty}^{(1)}
  \left(\frac1{\bar\rho_p^{(0)}}-\frac1{\rho^e(1)}\right).
\]
For the tail integral in the first term, use

\begin{align*}
 &\int_{-\infty}^0\int_{\mathbb T}e^{-2\eta Y}
 \left|\int_{-\infty}^Y f(\theta,z)\,dz\right|^2\,d\theta\,dY\\
 &\qquad\le\eta^{-2}\int_{-\infty}^0\int_{\mathbb T}
 e^{-2\eta Y}|f(\theta,Y)|^2\,d\theta\,dY,\qquad\eta>0,
\end{align*}
with $f=(\bar\rho_p^{(0)}\bar u_p^{(0)})_\theta$.
The difference of the reciprocal densities in the second term equals $-\rho_p^{(0)}/(\bar\rho_p^{(0)}\rho^e(1))$ and is controlled by the exponential bound on the density.
To estimate $\partial_\theta^jv_p^{(1)}$, take $j+1$ angular derivatives of the mass flux in the tail integral. Differentiation in $Y$ then gives the integrand. For fixed $j,k$, this proves the estimate for $v_p^{(1)}$ in \eqref{leading-layer-bound}. Since $(\bar\rho_p^{(0)}\bar v_p^{(1)})_0=0$ and $\bar\rho_p^{(0)}\to\rho^e(1)>0$, we obtain $(v_{p,\infty}^{(1)})_0=0$.

It remains to determine the Euler wall density $\rho^e(1)$. For $c>0$, consider the scaling
\[
 (\bar\rho_p^{(0)},\bar u_p^{(0)},\bar v_p^{(1)},
   \bar\tau_p^{(0)})(\theta,Y)
 \longmapsto
 (c^2\bar\rho_p^{(0)},\bar u_p^{(0)},c^{-1}\bar v_p^{(1)},
   \bar\tau_p^{(0)})(\theta,cY)
\]
{Each term in the first three equations of \eqref{leading-prandtl-system} acquires a factor of $c^2$. The wall density $\rho^e(1)$ and the pressure in the layer are also multiplied by $c^2$. The wall and far-field values of the velocity and temperature are unchanged. For $\rho^e(1)$ in any compact subinterval of $(0,\infty)$, we may use the same exponential weight and smallness threshold. Uniqueness of the small solution now shows that $(\tilde\alpha,\tilde\beta)$ is independent of the choice of $\rho^e(1)$.}

The mass constraint \eqref{euler-core-mass} gives positive upper and lower bounds on the actual wall density $\rho_m^e(1)$ that are independent of $m$. If the chosen density is $M/\pi$, take
\[
 c=\sqrt{\frac{\rho_m^e(1)}{M/\pi}},
\]
in the scaling above. This gives the Prandtl solution that matches the Euler wall density. Its total pressure in the layer is $R\tilde\beta_m\rho_m^e(1)$.
\end{proof}

Proposition~\ref{prop:leading-mach-convergence} records that the entire leading construction depends on the Mach number in a Lipschitz way.

\begin{proposition}\label{prop:leading-mach-convergence}
For any $m,n\in[0,1]$, the two far-field constants selected by the Prandtl problem satisfy
\begin{equation}\label{lm-selected-continuity}
 |\tilde\alpha_m-\tilde\alpha_n|+|\tilde\beta_m-\tilde\beta_n|\le C|m-n|\delta^2.
\end{equation}
For each fixed nonnegative integer $s$, there is a positive exponent $\eta$ independent of $m,n$ such that
\begin{align}\label{lm-leading-profile-difference}
 &\bigl\|e^{-\eta Y}
 (u_{p,m}^{(0)}-u_{p,n}^{(0)},\,
  \tau_{p,m}^{(0)}-\tau_{p,n}^{(0)},\,
  \rho_{p,m}^{(0)}-\rho_{p,n}^{(0)},\,
  v_{p,m}^{(1)}-v_{p,n}^{(1)})\bigr\|_{H^s(\mathbb T\times\mathbb R_-)}
 \notag\\[-1mm]
 &\qquad+
 \|v_{p,\infty,m}^{(1)}-v_{p,\infty,n}^{(1)}\|_{H^s(\mathbb T)}
 \le C_s|m-n|\,\delta.
\end{align}
The Euler density and the dynamic pressure of zero mean also satisfy, for each fixed $k$,
\begin{equation}\label{lm-core-parameter-difference}
 \|{\rho_m^e}-{\rho_n^e}\|_{C^k(\overline\Omega)}
 +\|\Pi_m^e-\Pi_n^e\|_{C^k(\overline\Omega)}
 \le C_k|m-n|.
\end{equation}
The limiting Euler profiles are
\begin{equation}\label{lm-endpoint-core}
 U_0^e=\tilde\alpha_0r \boldsymbol e_\theta,\quad T_0^e=\tilde\beta_0,\quad {\rho_0^e}=M/\pi,
 \qquad \Pi_0^e=\frac{M\tilde\alpha_0^2}{2\pi}(r^2-1/2).
\end{equation}
The flow \eqref{lm-endpoint-core} is the outer Euler flow of the zero Mach number system \eqref{lm-zero-system}. The limiting Prandtl profile is the unique small solution of the boundary layer equations obtained by expanding this system near $r=1$. These are equations \eqref{leading-prandtl-system}--\eqref{leading-prandtl-data} at $m=0$.
In particular, the right-hand side of its temperature equation vanishes, and
\begin{equation}\label{lm-endpoint-layer-density}
 \bar\rho_{p,0}^{(0)}
 =\frac{M\tilde\beta_0}{\pi\bar\tau_{p,0}^{(0)}},\qquad
 \rho_{p,0}^{(0)}
 =\frac M\pi\left(\frac{\tilde\beta_0}{\bar\tau_{p,0}^{(0)}}-1\right).
\end{equation}
\end{proposition}
\begin{proof}
Fix $0<m,n\le1$. Take the two wall densities $\rho_m^e(1)$ and $\rho_n^e(1)$ determined by the total mass $M$. Compare the two Prandtl solutions at the same $(\theta,Y)$ and set
\[
\begin{aligned}
 (U_j,T_j)&=(\bar u_{p,j}^{(0)},\bar\tau_{p,j}^{(0)}),\qquad j=m,n,\\
 (w,t)&=(U_m-U_n,T_m-T_n),\quad
 (w_\infty,t_\infty)=(\tilde\alpha_m-\tilde\alpha_n,\tilde\beta_m-\tilde\beta_n).
\end{aligned}
\]
Below, take an integer $s\ge4$ and replace $\psi$ by $Y$ in \eqref{prandtl-weighted-norm}.
Divide the tangential momentum equation by $\alpha\rho_j^e(1)$ and the temperature equation by $C_p\alpha\rho_j^e(1)$. Set
\[
 A_j=1-\frac{\tilde\beta_jU_j}{\alpha T_j},\qquad
 B_j=\frac{\bar\rho_{p,j}^{(0)}\bar v_{p,j}^{(1)}}
              {\alpha\rho_j^e(1)}
     =\int_0^Y\partial_\theta A_j(\theta,z)\,dz.
\]

The integral formula for $B_j$ follows from the continuity equation and the zero normal velocity at the wall. Subtracting the two systems gives

\begin{equation}\label{lm-prandtl-difference-equations}
 \left\{\begin{aligned}
 &w_\theta-\frac{\mu}{\alpha\rho_m^e(1)}w_{YY}=F_u,\\
 &t_\theta-\frac{\kappa}{C_p\alpha\rho_m^e(1)}t_{YY}=F_T,\\
 &w(\theta,0)=t(\theta,0)=0,
 \end{aligned}\right.
\end{equation}

where

\begin{align*}
 F_u={}&A_mw_\theta+(A_m-A_n)U_{n,\theta}
        -B_mw_Y-(B_m-B_n)U_{n,Y}\\
 &+\frac\mu\alpha
       \left(\frac1{\rho_m^e(1)}-\frac1{\rho_n^e(1)}\right)U_{n,YY},\\
 F_T={}&A_mt_\theta+(A_m-A_n)T_{n,\theta}
        -B_mt_Y-(B_m-B_n)T_{n,Y}\\
 &+\frac\kappa{C_p\alpha}
       \left(\frac1{\rho_m^e(1)}-\frac1{\rho_n^e(1)}\right)T_{n,YY}\\
 &+\frac\mu{C_p\alpha}
       \left\{\frac m{\rho_m^e(1)}|U_{m,Y}|^2
              -\frac n{\rho_n^e(1)}|U_{n,Y}|^2\right\}.
\end{align*}

We estimate the two right-hand sides. Taking differences of $A_j,B_j$ gives

\begin{equation}\label{lm-prandtl-coefficient-differences}
\begin{aligned}
 A_m-A_n
 &=-\frac{\tilde\beta_mw}{\alpha T_m}
   +\frac{\tilde\beta_mU_nt}{\alpha T_mT_n}
   -\frac{U_nt_\infty}{\alpha T_n},\\
 B_m-B_n
 &=\int_0^Y\partial_\theta(A_m-A_n)(\theta,z)\,dz.
\end{aligned}
\end{equation}

The far-field value of $A_j$ is the constant $1-\tilde\alpha_j/\alpha$. Hence

\[
 B_j(\theta,-\infty)=-\int_{-\infty}^0\partial_\theta A_j(\theta,z)\,dz,
 \qquad
 B_j(\theta,Y)-B_j(\theta,-\infty)
 =\int_{-\infty}^Y\partial_\theta A_j(\theta,z)\,dz.
\]

Use the weighted Cauchy inequality for the far-field integral and the exponentially weighted Hardy inequality for the tail. With no $Y$ derivative, the angular derivative of order $s-1$ of $B_j$ is controlled by the angular derivative of order $s$ of $A_j$. With at least one $Y$ derivative, we have

\[
 \partial_\theta^\ell\partial_Y^kB_j
 =\partial_\theta^{\ell+1}\partial_Y^{k-1}A_j,
 \qquad k\ge1.
\]

This gives $[B_j]_{s-1,\sigma}\le C_s[A_j]_{s,\sigma}$. The same bound holds for the difference of two sets of coefficients. The smallness and positive lower bounds of the profiles, together with the product estimates, give

\begin{align*}
 &[A_j]_{s,\sigma}+[B_j]_{s-1,\sigma}
   +[U_j-\tilde\alpha_j]_{s,\sigma}+[T_j-\tilde\beta_j]_{s,\sigma}\le C_s\delta,\\
 &[A_m-A_n]_{s,\sigma}+[B_m-B_n]_{s-1,\sigma}
   \le C_s\bigl([w]_{s,\sigma}+[t]_{s,\sigma}\bigr).
\end{align*}

The viscous heating term in $F_T$ can be written as

\[
\begin{aligned}
 &\frac m{\rho_m^e(1)}|U_{m,Y}|^2
       -\frac n{\rho_n^e(1)}|U_{n,Y}|^2\\
 &\quad=\frac m{\rho_m^e(1)}(U_{m,Y}+U_{n,Y})w_Y
       +\frac{m-n}{\rho_m^e(1)}|U_{n,Y}|^2\\
 &\qquad\quad+n\left(\frac1{\rho_m^e(1)}
                        -\frac1{\rho_n^e(1)}\right)|U_{n,Y}|^2.
\end{aligned}
\]

By the leading profile estimates, the three terms in the difference of the heat sources contribute $C_s\delta[w]_{s,\sigma}$, $C_s|m-n|\delta^2$, and $C_s\delta^2|\rho_m^e(1)-\rho_n^e(1)|$, respectively. Split $B_j$ into its angle-dependent far-field value and its decaying part. Both multiply a decaying velocity or temperature derivative. The difference of the diffusion coefficients multiplies a second derivative of a known profile. Hence
\begin{equation}\label{lm-prandtl-source-difference}
\begin{aligned}
 [F_u]_{s-1,\sigma}+[F_T]_{s-1,\sigma}
 \le{}& C_s\delta\bigl([w]_{s,\sigma}+[t]_{s,\sigma}\bigr)\\
 &+C_s\delta\,|\rho_m^e(1)-\rho_n^e(1)|
   +C_s|m-n|\delta^2.
\end{aligned}
\end{equation}
The two diffusion coefficients have uniform positive lower and upper bounds. Using \eqref{periodic-parabolic-bound} and absorbing the first term gives

\begin{equation}\label{lm-leading-contraction}
 [w]_{s,\sigma}+[t]_{s,\sigma}
 \le C_s\bigl(\delta\,|\rho_m^e(1)-\rho_n^e(1)|
                       +|m-n|\delta^2\bigr).
\end{equation}

The same calculation applies if both auxiliary Prandtl problems are solved with wall density $M/\pi$. The density difference on the right-hand side of \eqref{lm-leading-contraction} then vanishes. By \eqref{prandtl-weighted-norm} and \eqref{lm-leading-contraction},
\[
 |\tilde\alpha_m-\tilde\alpha_n|+|\tilde\beta_m-\tilde\beta_n|
 =|w_\infty|+|t_\infty|
 \le [w]_{s,\sigma}+[t]_{s,\sigma}\le C_s|m-n|\delta^2 .
\]
Proposition~\ref{leading-prandtl-solvability} shows that the two far-field constants for each solution are independent of the chosen wall density. Thus \eqref{lm-selected-continuity} holds. Returning to the solutions with prescribed mass $M$, use \eqref{euler-core-mass} to estimate the difference of the actual wall densities. Substitution into \eqref{lm-leading-contraction} gives
\[
 \begin{aligned}
 |\rho_m^e(1)-\rho_n^e(1)|
 &\le C\bigl(|m-n|+|\tilde\alpha_m-\tilde\alpha_n|+|\tilde\beta_m-\tilde\beta_n|\bigr)
 \le C|m-n|,\\
 [w]_{s,\sigma}+[t]_{s,\sigma}&\le C_s|m-n|\,\delta .
 \end{aligned}
\]

This estimates the differences of the velocity and temperature correctors at the same $Y$, since

\[
 u_{p,m}^{(0)}-u_{p,n}^{(0)}=w-w_\infty,
 \qquad
 \tau_{p,m}^{(0)}-\tau_{p,n}^{(0)}=t-t_\infty.
\]

The equation of state and the continuity equation give the density correction and the full normal velocity,

\[
 \rho_{p,j}^{(0)}=-\frac{\rho_j^e(1)(T_j-\tilde\beta_j)}{T_j},
 \qquad
 \bar v_{p,j}^{(1)}=\frac{\alpha T_j}{\tilde\beta_j}B_j.
\]

On subtracting the density formulas, one term is the difference of the wall densities times a temperature corrector of size $O(\delta)$. The remaining terms are controlled by $t-t_\infty$ and $t_\infty$. For the normal velocity, write
\[
\begin{aligned}
 v_{p,\infty,j}^{(1)}(\theta)&=\alpha B_j(\theta,-\infty),\\
 v_{p,j}^{(1)}(\theta,Y)
 &=\frac{\alpha T_j}{\tilde\beta_j}\bigl(B_j(\theta,Y)-B_j(\theta,-\infty)\bigr)
   +\frac{\alpha(T_j-\tilde\beta_j)}{\tilde\beta_j}B_j(\theta,-\infty).
\end{aligned}
\]
Taking the difference and using $[B_m-B_n]_{s-1,\sigma}$ bounds the differences of the normal velocities and their far-field values. Recovering this velocity requires one more angular derivative, so the estimate with one additional input derivative gives \eqref{lm-leading-profile-difference}. Use \eqref{lm-selected-continuity}, {\eqref{euler-core-mass}}, and $(\Pi_m^e)'=\tilde\alpha_m^2\rho_m^e r$ to take the difference of the densities. Choosing the primitive of the pressure gradient difference to have zero mean gives \eqref{lm-core-parameter-difference}.

The difference estimates imply convergence of the profiles as $m\to0$. Equations \eqref{euler-core}--\eqref{euler-dynamic-pressure} then give \eqref{lm-endpoint-core}. To identify the limit, write the Euler equations for the zero Mach number system \eqref{lm-zero-system},
\begin{equation}\label{lm-endpoint-euler-system}
 \left\{\begin{aligned}
 &\operatorname{div}(\rho U)=0,\qquad R\rho T=P,\\
 &\rho(U\cdot\nabla)U+\nabla\Pi=0,\qquad U\cdot\nabla T=0,\\
 &U\cdot n|_{\partial\Omega}=0,\qquad
   {\int_0^1\int_{\mathbb T}}\rho{\,r\,d\theta\,dr}=M,\qquad{\int_0^1\int_{\mathbb T}}\Pi{\,r\,d\theta\,dr}=0.
 \end{aligned}\right.
\end{equation}
The flow \eqref{lm-endpoint-core} with $P=RM\tilde\beta_0/\pi$ satisfies this system.

Set $r=1+\epsilon Y$ in \eqref{lm-zero-system} and expand near the wall. The leading physical pressure is $RM\tilde\beta_0/\pi$. The normal momentum equation and matching to the outer flow give the constant $\Pi_0^e(1)$ for the leading dynamic pressure. Its tangential gradient therefore vanishes. Denote the full leading profiles by $(\bar u,\bar T,\bar\rho)$. The normal velocity has leading term $\epsilon\bar v$. The zero Mach number Prandtl equations are
\begin{equation}\label{lm-endpoint-prandtl-system}
 \left\{\begin{aligned}
 &(\bar\rho\bar u)_\theta+(\bar\rho\bar v)_Y=0,\\
 &\bar\rho(\bar u\bar u_\theta+\bar v\bar u_Y)
                    -\mu\bar u_{YY}=0,\\
 &C_p\bar\rho(\bar u\bar T_\theta+\bar v\bar T_Y)
                    -\kappa\bar T_{YY}=0,\\
 &\bar\rho\bar T=M\tilde\beta_0/\pi.
 \end{aligned}\right.
\end{equation}
At $Y=0$, we have $(\bar u,\bar T,\bar v)=(\alpha+\delta f,\beta+\delta g,0)$.
As $Y\to-\infty$, we have $(\bar u,\bar T)\to(\tilde\alpha_0,\tilde\beta_0)$, and the normal velocity matches the first Euler correction to the normal velocity.
These are precisely equations \eqref{leading-prandtl-system}--\eqref{leading-prandtl-data} at $m=0$. The convergence above allows us to pass to the limit in the equations and wall data. Uniform exponential decay gives the far-field condition. By uniqueness of the small solution, the limit is the Prandtl profile of the zero Mach number system. Its density is given by \eqref{lm-endpoint-layer-density}.
\end{proof}

Proposition~\ref{prop:leading-mach-convergence} also gives
\[
 \|Z_{ep,m}^\epsilon-Z_{ep,0}^\epsilon\|_{L^\infty}\le Cm,
\]
where $C$ is independent of $\epsilon$.

\section{Euler--Prandtl expansion and profile construction}
\label{sec:profile-construction}

{\blue This section completes step (L1) to any finite order. The recursion follows one pattern at every order: a coercive equation for the mass flux determines the nonzero angular modes of the Euler correction, the far-field constants of the corresponding Prandtl layer select the wall means, and the mass normalization fixes the radial means. Lemma~\ref{lem:profile-two-order-triangularity} guarantees that these choices do not disturb the compatibility conditions two orders later, so the induction closes. The section ends with a correction of the finite sum that makes the state law, the total mass, and the continuity equation exact.}

We use the following expansion in powers of $\epsilon$.
{
\begin{align}
 \rho^\e&\sim\sum_{j\ge0}\e^j
   \{\rho_e^{(j)}(\theta,r)+\rho_p^{(j)}(\theta,Y)\},\nn\\
 u^\e&\sim\sum_{j\ge0}\e^j\{u_e^{(j)}(\theta,r)+u_p^{(j)}(\theta,Y)\},\nn\\
 v^\e&\sim\sum_{j\ge1}\e^j\{v_e^{(j)}(\theta,r)+v_p^{(j)}(\theta,Y)\},
   \label{expansion}\\
 \tau^\e&\sim\sum_{j\ge0}\e^j\{\tau_e^{(j)}(\theta,r)+\tau_p^{(j)}(\theta,Y)\},\nn\\
 p^\e&\sim\sum_{j\ge0}\e^j\{p_e^{(j)}(\theta,r)+p_p^{(j)}(\theta,Y)\},
\nn
\end{align}}

The leading Euler coefficients are
{
\begin{equation}\label{leading-euler-coefficient-identification}
 (\rho_e^{(0)},u_e^{(0)},v_e^{(0)},\tau_e^{(0)},p_e^{(0)})
 {=(\rho_m^e,u_m^e,0,\tau_m^e,p_m^e),}
\end{equation}
}
where the right-hand side is given by \eqref{euler-core}.
Hereafter, $[\,\cdot\,]_j$ denotes the coefficient of $\epsilon^j$, $f_e^\epsilon=\sum_{a\ge0}\epsilon^a f_e^{(a)}$ denotes the Euler series for each variable, and $\boldsymbol u_e^{(a)}=u_e^{(a)}\boldsymbol e_\theta+v_e^{(a)}\boldsymbol e_r$.

For $j\ge1$, we construct the profiles of order $j$ as follows.
\begin{enumerate}
\item Use the normal trace of the preceding Prandtl layer to determine the nonzero Euler modes of order $j$. Provisionally set the velocity and temperature zero modes to zero. Recover the pressure and density from the radial momentum equation, the equation of state, and the mass condition, then solve the Prandtl equations at the same order with the resulting wall data. Take the far-field constants as the Euler wall means, subtract them from the layer profiles, and correct for the pressure change.
\item With these two wall values, take the provisional Euler velocity mean proportional to $r$ and the temperature mean constant. Solve the auxiliary Euler equations of order $j+1$. Substitute the resulting profiles into the two mean conditions at order $j+2$ and solve for the radial zero modes of order $j$ with the wall values held fixed.
\item Update the pressure and boundary layer at order $j$ and the normal trace and mass data at the next order. Solve the Euler equations of order $j+1$ again. We show below that this leaves the right-hand sides of the two mean conditions unchanged. The current normal momentum equation determines the layer pressure at the next order, after which we can solve the Prandtl equations of order $j+1$.
\end{enumerate}
{\red Thus the far-field constants of the Prandtl profiles of order $j$ determine the angular means of the Euler tangential velocity and temperature at the wall at order $j$. With these two wall values, the compatibility conditions at order $j+2$ determine how the angular means in $0<r<1$ depend on $r$.}{\blue In short, at each order the same chain repeats: the far-field constants of the order-$j$ Prandtl profiles determine the wall values of the Euler angular means, and the compatibility conditions two orders later then determine how these means depend on $r$ in the interior. This is the closed-streamline mechanism at higher order.}
To construct the expansion through order $N$, we still use an auxiliary Euler solution of order $N+1$ to select the zero modes of order $N$. The Prandtl equations are needed only through order $N$.

\subsection{The first-order Euler correction}

We determine the first-order correction from the radial mass flux. Write
\begin{equation}\label{first-euler-sound-flux}
 H=\rho_e^{(0)}r v_e^{(1)}.
\end{equation}
{\blue Solving for the mass flux $H$ rather than for the individual components is natural: the tangential momentum and the energy equations are transport equations along the closed streamlines of the rigid rotation, and eliminating them reduces the first-order Euler system to a single elliptic equation for $H$. Its coercivity constant is exactly the strict subsonic gap $c_e^2-(u^e)^2\ge\sigma_*$, which is why the subsonic assumption enters the proof at this very point.}
The first-order Euler system is
{
\begin{equation}\label{euler1}
\left\{
\begin{aligned}
 &\rho_e^{(0)}u_e^{(0)}u_{e,\theta}^{(1)}
   +2\rho_e^{(0)}u_e^{(0)}v_e^{(1)}
   +\frac1m p_{e,\theta}^{(1)}=0,\\
 &\rho_e^{(0)}u_e^{(0)}v_{e,\theta}^{(1)}
   -2\rho_e^{(0)}u_e^{(0)}u_e^{(1)}
   -(u_e^{(0)})^2\rho_e^{(1)}+\frac rm p_{e,r}^{(1)}=0,\\
 &C_v\rho_e^{(0)}u_e^{(0)}\tau_{e,\theta}^{(1)}
   +p_e^{(0)}\{u_{e,\theta}^{(1)}
                   +(rv_e^{(1)})_{,r}\}=0,\\
 &(\rho_e^{(0)}u_e^{(1)}
       +\rho_e^{(1)}u_e^{(0)})_{,\theta}
       +(r\rho_e^{(0)}v_e^{(1)})_{,r}=0,\\
 &p_e^{(1)}=R\{\rho_e^{(0)}\tau_e^{(1)}
                     +\t\beta\rho_e^{(1)}\}.
\end{aligned}\right.
\end{equation}
}
The matching condition at the boundary is
\begin{equation}\label{first-normal-matching}
 v_e^{(1)}(\theta,1)=v_{p,\infty}^{(1)}(\theta),\qquad
 (v_{p,\infty}^{(1)})_0=0 .
\end{equation}
Hence
\[
 H(\theta,1)=\rho_e^{(0)}(1)v_{p,\infty}^{(1)}(\theta).
\]
Averaging the continuity equation \eqref{euler1}$_4$ gives
\[
 \partial_r\int_0^{2\pi}H(\theta,r)\,d\theta=0.
\]
Regularity at the center gives $H\to0$ and hence $(H)_0=0$. Substituting the equation of state into the tangential momentum equation and solving together with the temperature and continuity equations gives the angular derivatives
{
\begin{align}
 u_{e,\theta}^{(1)}
 &=\frac{m(\g+1)(u_e^{(0)})^2v_e^{(1)}
       -{\gamma R\tilde\beta}H_r/\rho_e^{(0)}}
       {{\gamma R\tilde\beta}-m(u_e^{(0)})^2},\nn\\
 \tau_{e,\theta}^{(1)}
 &=\frac{m u_e^{(0)}
 \{R\t\beta H_r/\rho_e^{(0)}
   -[m(u_e^{(0)})^2+R\t\beta]v_e^{(1)}\}}
 {C_v\{{\gamma R\tilde\beta}-m(u_e^{(0)})^2\}},\label{euler1b}\\
 \rho_{e,\theta}^{(1)}
 &=\frac{m u_e^{(0)}
       \{H_r-(\g+1)\rho_e^{(0)}v_e^{(1)}\}}
       {{\gamma R\tilde\beta}-m(u_e^{(0)})^2},\nn\\
 p_{e,\theta}^{(1)}
 &=\frac{m u_e^{(0)}
 \{{\gamma R\tilde\beta}H_r-\rho_e^{(0)}
 [m(\g-1)(u_e^{(0)})^2+2{\gamma R\tilde\beta}]v_e^{(1)}\}}
 {{\gamma R\tilde\beta}-m(u_e^{(0)})^2}.\nn
\end{align}
}
Set
{
\begin{equation}\label{euler-BC}
\begin{aligned}
 \mathfrak k&=\frac{\gamma R\tilde\beta}
 {\gamma R\tilde\beta-m(u_e^{(0)})^2},
 &\mathfrak k-1&=\frac{m(u_e^{(0)})^2}
 {\gamma R\tilde\beta-m(u_e^{(0)})^2},\\
 W&=\exp\!\left(\frac{m\tilde\alpha^2r^2}
 {2\gamma R\tilde\beta}\right),
 &\mathfrak kW'&=\frac{\mathfrak k-1}{r}W.
\end{aligned}
\end{equation}
}
The pressure formula becomes
{
\[
 p_{e,\theta}^{(1)}=m\tilde\alpha
 \left\{\mathfrak k rH_r-
 [2+(\gamma+1)(\mathfrak k-1)]H\right\}.
\]
}
Substitute this identity and \eqref{euler1b} into the angular derivative of the radial momentum equation. Using
\[
 r\mathfrak k'=2\mathfrak k(\mathfrak k-1),\qquad
 \mathfrak k r\frac{\rho_{e,r}^{(0)}}{\rho_e^{(0)}}=\gamma(\mathfrak k-1),
\]
and collecting terms in divergence form gives
\begin{equation}\label{euler1e}
 -H_{\theta\theta}
 -(\rho_e^{(0)}r)
   \partial_r\left(\frac{\mathfrak k r}{\rho_e^{(0)}}H_r\right)
 +(\g+1)(\mathfrak k-1)(2\mathfrak k+1)H=0.
\end{equation}
For $f=\rho,u,v,\tau,p$, write $f_{e0}^{(j)}=(f_e^{(j)})_0$ and $f_{e\neq}^{(j)}=(f_e^{(j)})_{\neq}$.
\begin{proposition}\label{first-euler-solvability}
The nonzero angular modes of \eqref{euler1} with boundary condition \eqref{first-normal-matching} have a unique solution. For each integer $s\ge1$,
\begin{align}\label{first-euler-estimate}
 &\|H\|_{H^{{s}+1}(\Omega)}
 +\|( u_{e\neq}^{(1)},v_e^{(1)})\|_{H^{{s}}(\Omega)}\notag\\
 &\quad+\|\tau_{e\neq}^{(1)}\|_{H^{{s}}(\Omega)}
 +\| \rho_{e\neq}^{(1)}\|_{H^{{s}}(\Omega)}
 +\| p_{e\neq}^{(1)}\|_{H^{{s}}(\Omega)}
 \le C_{{s}}\|v_{p,\infty}^{(1)}\|_{H^{{s}+1}(\mathbb T)}.
\end{align}
\end{proposition}

\begin{proof}
Let $G,\phi$ be smooth functions vanishing at the wall. In \eqref{euler1e}, replace $H$ by $G$, multiply by $W\phi/r$, and integrate to define
\begin{align*}
 a(G,\phi)={}&\int_0^1\int_{\mathbb T}
 \biggl\{-G_{\theta\theta}
  -(\rho_e^{(0)}r)\partial_r\left(\frac{\mathfrak k r}{\rho_e^{(0)}}G_r\right)\\
 &\hspace{22mm}+(\gamma+1)(\mathfrak k-1)(2\mathfrak k+1)G\biggr\}
       \frac{W\phi}{r}\,d\theta\,dr .
\end{align*}
By \eqref{euler-BC},
\[
 \frac{\mathfrak k r}{\rho_e^{(0)}}(\rho_e^{(0)}W)'
 =(\gamma+1)W(\mathfrak k-1).
\]
Integration by parts gives
\begin{align}\label{first-euler-bilinear}
 a(G,\phi)=\int_0^1\int_{\mathbb T}W\bigg\{
 &\frac{G_\theta\phi_\theta}{r}
 +\mathfrak k rG_r\phi_r
 +(\gamma+1)(\mathfrak k-1)G_r\phi\notag\\
 &+\frac{(\gamma+1)(\mathfrak k-1)(2\mathfrak k+1)}
 {r}G\phi\bigg\}\,d\theta\,dr.
\end{align}
Take $\phi=G$ and write $\boldsymbol x=(x_1,x_2)$. Using $r\mathfrak k'=2\mathfrak k(\mathfrak k-1)$ and integrating by parts gives
\[
\begin{aligned}
 a(G,G)={\int_0^1\int_{\mathbb T}} W\bigg\{
 &|\nabla G|^2+
 \frac{m\tilde\alpha^2(\boldsymbol x\cdot\nabla G)^2}
 {\gamma R\tilde\beta-m\tilde\alpha^2r^2}\\
 &+\frac{m(\gamma+1)\tilde\alpha^2}
 {2(\gamma R\tilde\beta-m\tilde\alpha^2r^2)}
 \left(2\mathfrak k+1+\frac1{\mathfrak k}\right)|G|^2
 \bigg\}{\,r\,d\theta\,dr}.
\end{aligned}
\]
The boundary term at the center vanishes by smoothness. The strict subsonic condition, $W\ge1$, and the Poincar\'e inequality give
\begin{equation}\label{first-euler-coercive}
\begin{aligned}
 |a(G,\phi)|&\le C\|G\|_{H^1(\Omega)}\|\phi\|_{H^1(\Omega)},\\
 a(G,G)&\ge{\int_0^1\int_{\mathbb T}|\nabla G|^2r\,d\theta\,dr}
 \ge c\|G\|_{H^1(\Omega)}^2,
 \qquad G,\phi\in H_0^1(\Omega).
\end{aligned}
\end{equation}

After extending the wall data, we obtain a unique solution by \eqref{first-euler-coercive}. Since the coefficients are radial, the angular mean satisfies the homogeneous equation with zero wall data. Elliptic estimates give
\[
 (H)_0=0,\qquad
 \|H\|_{H^{s+1}(\Omega)}
 \le C_s\|v_{p,\infty}^{(1)}\|_{H^{s+1}(\mathbb T)}.
\]

Taking the zero-mean angular primitive in \eqref{euler1b} recovers the remaining nonzero modes. Denote this operator by $\partial_\theta^{-1}$ and set $\nabla^\perp=(-\partial_{x_2},\partial_{x_1})$. The continuity equation gives
\[
 \rho_e^{(0)}\{u_{e\neq}^{(1)}\boldsymbol e_\theta
                 +v_e^{(1)}\boldsymbol e_r\}
 =\nabla^\perp(-\partial_\theta^{-1}H)
  -u_e^{(0)}\rho_{e\neq}^{(1)}\boldsymbol e_\theta.
\]
This identity and \eqref{euler1b} give smoothness in Cartesian coordinates and the estimate \eqref{first-euler-estimate}. Equation \eqref{euler1e} gives the nonzero modes of the radial momentum equation.
\end{proof}

Averaging the second and fifth equations of \eqref{euler1} and using $\int_{\mathbb T}v_{e,\theta}^{(1)}\,d\theta=0$ gives the radial mean equations
{
\[
 \frac rm p_{e0,r}^{(1)}
 =2\rho_e^{(0)}u_e^{(0)}u_{e0}^{(1)}
       +(u_e^{(0)})^2\rho_{e0}^{(1)},\qquad
 p_{e0}^{(1)}=R\rho_e^{(0)}\tau_{e0}^{(1)}
                   +R\tilde\beta\rho_{e0}^{(1)}.
\]
}
Eliminating $\rho_{e0}^{(1)}$ and using $\rho_{e,r}^{(0)}/\rho_e^{(0)}
={m\tilde\alpha^2r/(R\tilde\beta)}$ gives
{
\begin{align}
 \left(\frac{p_{e0}^{(1)}}{\rho_e^{(0)}}\right)'
 &=2m\tilde\alpha u_{e0}^{(1)}
 -\frac{m\tilde\alpha^2r}{\tilde\beta}
        \tau_{e0}^{(1)},\label{first-euler-zero-pressure}\\
 \rho_{e0}^{(1)}
 &=\frac{p_{e0}^{(1)}
       -R\rho_e^{(0)}\tau_{e0}^{(1)}}
 {R\tilde\beta}.\nonumber
\end{align}
}
The condition
\begin{equation*}
 \int_0^1\rho_{e0}^{(1)}r\,dr
 =-\int_{-\infty}^0(\rho_p^{(0)})_0\,dY
\end{equation*}
determines the integration constant, since its coefficient is $\int_0^1\rho_e^{(0)}r\,dr/(R\tilde\beta)>0$. The first-order equations leave $u_{e0}^{(1)}$ and $\tau_{e0}^{(1)}$ free.

\subsection{Linear Prandtl corrections}

Write $(U,T)=(\bar u_p^{(0)},\bar\tau_p^{(0)})$. In \eqref{von-mises-prandtl}, hold the mass coordinates $(\theta,\psi)$ and the leading layer pressure fixed, and let $(u,\tau)$ denote variations of the velocity and temperature. The equation of state gives the density variation $-\bar\rho_p^{(0)}\tau/T$. For given sources $F_1,F_2$ and wall values $h_1,h_2$, the linearized equations read
{\begin{equation}\label{higher-linear-prandtl}
\left\{
\begin{aligned}
 {u_\theta}-\mu\partial_\psi\left\{
 \bar\rho_p^{(0)}U{u_\psi}
 +\bar\rho_p^{(0)}\left({u}-\frac UT{\tau}\right)U_\psi
 \right\}&=F_1,\\
 C_p{\tau_\theta}-\kappa\partial_\psi\left\{
 \bar\rho_p^{(0)}U{\tau_\psi}
 +\bar\rho_p^{(0)}\left({u}-\frac UT{\tau}\right)T_\psi
 \right\}
 &\\[-2mm]
 {}-{m}\mu\bar\rho_p^{(0)}
       \left({u}-\frac UT{\tau}\right)U_\psi^2
 -2{m}\mu\bar\rho_p^{(0)}UU_\psi{u_\psi}&=F_2,\\
 {u}(\theta,0)=h_1,\qquad {\tau}(\theta,0)&=h_2,
\end{aligned}\right.
\end{equation}}
Let $s\ge3$ be an integer. Assume $h_1,h_2\in H^s(\mathbb T)$ and that $F_1,F_2$ vanish at infinity with $[F_i]_{s-1,\sigma}<\infty$.
Using $\bar\rho_p^{(0)}U=\rho_e^{(0)}(1)\tilde\beta U/T$, multiply both equations by $\tilde\alpha T/(\tilde\beta U)$ and the second equation by the additional factor $1/C_p$ to obtain
\begin{equation}\label{linear-prandtl-normalized}
\left\{
\begin{aligned}
 {u_\theta}-\mu\rho_e^{(0)}(1)\tilde\alpha
                    {u_{\psi\psi}}
 ={}&\left(1-\frac{\tilde\alpha T}{\tilde\beta U}\right)
                  {u_\theta}
 +\mu\rho_e^{(0)}(1)\tilde\alpha
     \left(\frac{U_\psi}{U}-\frac{T_\psi}{T}\right){u_\psi}\\
 &+\frac{\mu\tilde\alpha T}{\tilde\beta U}
       \partial_\psi\left\{\bar\rho_p^{(0)}
         \left({u}-\frac UT{\tau}\right)U_\psi\right\}
 +\frac{\tilde\alpha T}{\tilde\beta U}F_1,\\
 {\tau_\theta}
 -\frac{\kappa\rho_e^{(0)}(1)\tilde\alpha}{C_p}
                    {\tau_{\psi\psi}}
 ={}&\left(1-\frac{\tilde\alpha T}{\tilde\beta U}\right)
                  {\tau_\theta}
 +\frac{\kappa\rho_e^{(0)}(1)\tilde\alpha}{C_p}
     \left(\frac{U_\psi}{U}-\frac{T_\psi}{T}\right){\tau_\psi}\\
 &+\frac{\kappa\tilde\alpha T}{C_p\tilde\beta U}
       \partial_\psi\left\{\bar\rho_p^{(0)}
         \left({u}-\frac UT{\tau}\right)T_\psi\right\}\\
 &+\frac{{m}\mu\rho_e^{(0)}(1)\tilde\alpha}{C_p}
       \left\{\left(\frac{{u}}{U}
                        -\frac{{\tau}}{T}\right)U_\psi^2
                          +2U_\psi{u_\psi}\right\}
 +\frac{\tilde\alpha T}{C_p\tilde\beta U}F_2 .
\end{aligned}\right.
\end{equation}
The diffusion coefficients on the left are bounded above and away from zero uniformly. Apart from the sources, all coefficients on the right are $O(\delta)$, using only $0\le m\le1$. Extend the means of the wall data as constants and their zero-mean parts using Lemma~\ref{periodic-parabolic-inverse} and estimate \eqref{periodic-parabolic-boundary}. Subtracting this extension and applying the inverse estimate in the lemma together with \eqref{prandtl-product-estimate} gives
\[
 [{u}]_{s,\sigma}+[{\tau}]_{s,\sigma}
 \le C\left\{[F_1]_{s-1,\sigma}+[F_2]_{s-1,\sigma}
       +\|(h_1,h_2)\|_{H^s}\right\}
       +C\delta\{[{u}]_{s,\sigma}
                         +[{\tau}]_{s,\sigma}\}.
\]
For $\delta$ sufficiently small, we absorb the last term and iterate to obtain a solution with constant far-field values and the uniform estimate
\begin{equation}\label{linearized-prandtl-estimate}
 [{u}]_{s,\sigma}+[{\tau}]_{s,\sigma}
 \le C\left\{[F_1]_{s-1,\sigma}+[F_2]_{s-1,\sigma}
        +\|(h_1,h_2)\|_{H^s(\mathbb T)}\right\}.
\end{equation}
Applying the same estimate to the difference of two solutions gives uniqueness.

For each $j\ge1$, regard the provisional Euler profiles at the current order and all lower-order Euler and Prandtl profiles as given. These data determine the two wall values and the sources at this order. The left-hand side is always that of \eqref{higher-linear-prandtl}. Fix an integer $\ell\ge1$ and a sufficiently small $\sigma>0$. In the $Y$ coordinate, let $[z]_{s,\sigma;Y}$ denote the norm in \eqref{prandtl-weighted-norm}.
The preceding normal momentum equation determines the pressure layer $p_p^{(j)}$. For $j=1$,
\[
 {\begin{aligned}
 \frac{p_p^{(1)}(\theta,Y)}m
 &=\int_{-\infty}^{Y}
 \left\{\bar\rho_p^{(0)}(\bar u_p^{(0)})^2
          -\rho_e^{(0)}(1)\tilde\alpha^2\right\}(\theta,z)\,dz,\\
 [p_p^{(1)}/m]_{\ell,\sigma;Y}
 +[\partial_Y(p_p^{(1)}/m)]_{\ell,\sigma;Y}
 &\le C_\ell\delta.
 \end{aligned}}
\]
This formula holds initially for $m>0$. At $m=0$, we evaluate the integral on the right at the zero Mach number profiles and use the result to define the endpoint value of $p_p^{(1)}/m$. The corresponding normal integrals likewise define $p_p^{(j)}/m$ at higher orders. The physical layer pressure $p_p^{(j)}$ vanishes at $m=0$. The integrals, however, are generally nonzero and give the layer pressure corrections in the zero Mach number momentum equations.

Expanding the outer profiles at $r=1+\epsilon Y$ gives the inner coefficients
\[
 {[f_{\rm in}^\epsilon]_j=f_p^{(j)}(\theta,Y)
   +\sum_{a+k=j}\frac{Y^k}{k!}\partial_r^k f_e^{(a)}(\theta,1),
 \qquad f=\rho,u,\tau,p,v.}
\]
The normal velocity series starts at first order. Set $W_{\rm in}^\epsilon=(1+\epsilon Y)v_{\rm in}^\epsilon/\epsilon$. The full continuity equation and $W_{\rm in}^\epsilon(\theta,0)=0$ give
\[
 {\begin{gathered}
 \partial_\theta[\rho_{\rm in}^\epsilon u_{\rm in}^\epsilon]_j
 +\partial_Y[\rho_{\rm in}^\epsilon W_{\rm in}^\epsilon]_j=0,\\
 \psi^\epsilon(\theta,Y)=\int_0^Y \rho_{\rm in}^\epsilon u_{\rm in}^\epsilon(\theta,z)\,dz,
 \qquad \psi_\theta^\epsilon=-\rho_{\rm in}^\epsilon W_{\rm in}^\epsilon .
 \end{gathered}}
\]

Let $Y^\epsilon=Y_0+\sum_{j\ge1}\epsilon^jY_j$ be the formal inverse of $\psi^\epsilon$. For $\rho,u,\tau,p,W$, drop the subscript $\mathrm{in}$ after the change of variables. For $f=\rho,u,\tau$, the current inner correction also contains $Y_j$ times the derivative of the leading profile,
\[
 {\begin{gathered}
 f^\epsilon(\theta,\psi)=f_{\rm in}^\epsilon(\theta,Y^\epsilon(\theta,\psi)),
 \qquad f^{[j]}=[f^\epsilon]_j,\\
 f_p^{[j]}=f_p^{(j)}(\theta,Y_0)+Y_j\partial_Y f_p^{(0)}(\theta,Y_0).
 \end{gathered}}
\]
The Euler data and lower-order coefficients determine the remaining Taylor terms. By the definition of the mass coordinate,
\[
 {\partial_Y=\rho^\epsilon u^\epsilon\partial_\psi,\qquad
 u^\epsilon\left.\partial_\theta\right|_Y+W^\epsilon\partial_Y
       =u^\epsilon\left.\partial_\theta\right|_\psi.}
\]

The leading pressure $p^{[0]}=p_e^{(0)}(1)$ is constant, so the coordinate corrections in $p^{[j]}$ involve only $Y_1,\ldots,Y_{j-1}$. The pressure at the current order is therefore known. The equation of state gives
\begin{equation}\label{higher-inner-state-coefficient}
 {R\tau^{[0]}\rho^{[j]}
 =p^{[j]}-R\rho^{[0]}\tau^{[j]}
       -R\sum_{a=1}^{j-1}\rho^{[a]}\tau^{[j-a]}.}
\end{equation}
The Prandtl problem of order $j$ is \eqref{higher-linear-prandtl} with $(u,\tau)=(u_p^{[j]},\tau_p^{[j]})$, $F_i=F_i^{(j)}$ and wall values $h_1=-u_e^{(j)}(\theta,1)$, $h_2=-\tau_e^{(j)}(\theta,1)$.
Substitute the inner series into the left-hand side of the tangential momentum equation in \eqref{cnspolar} and into $r$ times the enthalpy residual \eqref{lm-enthalpy}. Subtract the corresponding pure Euler residuals, pass to mass coordinates, and divide by $\rho^\epsilon u^\epsilon$. Setting $u_p^{[j]}=\tau_p^{[j]}=0$, take the negatives of the resulting coefficients of order $j$ to obtain $F_1^{(j)},F_2^{(j)}$, respectively.
When taking these coefficients, retain the current Euler data and the known pressure. Determine the density and normal velocity from the equation of state and the continuity equation.

Take the area mean of the given Euler pressure at each order as in \eqref{lm-pressure-normalization}. For now assume $m>0$ and write
\begin{equation}\label{lm-prof:class}
 p_e^{(j)}=P_j+m\Pi_j,\qquad P_j=|\Omega|^{-1}{\int_0^1\int_{\mathbb T}} p_e^{(j)}{\,r\,d\theta\,dr},
 \qquad {\int_0^1\int_{\mathbb T}}\Pi_j{\,r\,d\theta\,dr}=0 .
\end{equation}
The wall value for the Euler equations at the next order is the trace of the radial mass flux, where
\begin{equation}\label{higher-euler-mass-flux}
 H_e^{(k)}=r[\rho_e^\epsilon v_e^\epsilon]_k
 =r\sum_{a+b=k}\rho_e^{(a)}v_e^{(b)}.
\end{equation}
Let $E_{j,\ell}$ be the sum of the following quantities, with vector quantities estimated componentwise.
\begin{align*}
 &[\bar u_p^{(0)}-\tilde\alpha]_{\ell+j+4,2\sigma;Y}
   +[\bar\tau_p^{(0)}-\tilde\beta]_{\ell+j+4,2\sigma;Y},\\
 &\sum_{1\le a\le j}\left(
   \|u_e^{(a)}\bl e_\theta+v_e^{(a)}\bl e_r\|_{H^{\ell+j+4}}
   +{\|(\rho_e^{(a)},\tau_e^{(a)})\|_{H^{\ell+j+4}}+|P_a|+\|\Pi_a\|_{H^{\ell+j+4}}}\right),\\
 &\sum_{0\le a<j}
   [(\rho_p^{(a)},u_p^{(a)},\tau_p^{(a)})]_{\ell+j+4,2\sigma;Y}
   +\sum_{1\le a\le j}[v_p^{(a)}]_{\ell+j+4,2\sigma;Y}
   +\sum_{0\le a\le j}[{p_p^{(a)}/m}]_{\ell+j+4,2\sigma;Y}.
\end{align*}
Write $a_j=u_{e0}^{(j)}(1)$ and $b_j=\tau_{e0}^{(j)}(1)$. Below, we evaluate $E_{j,\ell}$ on the smooth data obtained by provisionally setting both means to zero, and assume $E_{j,\ell}\le1$. For the leading Prandtl profile we take the small solution of Proposition~\ref{leading-prandtl-solvability}.

\begin{proposition}\label{linearized-prandtl-profile}
At each order one can choose $a_j,b_j$ so that \eqref{higher-linear-prandtl} gives an exponentially decaying Prandtl correction of order $j$. The matching normal Euler mass flux at the next order has zero angular mean, and
\[
 {|a_j|+|b_j|
 +\|e^{-\sigma Y}(u_p^{(j)},\tau_p^{(j)},\rho_p^{(j)},v_p^{(j+1)})\|_{H^{\ell+1}}
 +\|H_e^{(j+1)}(\cdot,1)\|_{H^{\ell+1}(\mathbb T)}
 {\le C_{j,\ell}E_{j,\ell}.}}
\]
The constant is independent of $m$. If the differences between two sets of data in the norms listed above are bounded by $C_{j,\ell}|m-n|$, then, for a sufficiently small common exponential weight, the differences of the quantities above are bounded by $C_{j,\ell}|m-n|$. The next layer pressure $p_p^{(j+1)}/m$ and its $Y$ derivative satisfy the same difference estimate in $[\,\cdot\,]_{\ell,\sigma;Y}$.
\end{proposition}

\begin{proof}
After subtracting the pure Euler residual and isolating the current unknowns, each product in the sources contains a decaying lower-order layer factor or one of its derivatives. The Taylor terms at the wall use at most $j$ derivatives, and the equations and recovery formulas use four more. A smaller exponential weight absorbs polynomial factors. The positive lower bounds for the leading temperature and mass flux control the reciprocals in the equation of state and the change of variables. The momentum terms use $\nabla\Pi_j$ and the normal integral formula for $p_p^{(j)}/m$. The enthalpy equation uses the physical pressure.
First set $a_j=b_j=0$. Since $E_{j,\ell}\le1$, finite products of lower-order data are also bounded by $C_{j,\ell}E_{j,\ell}$. Hence
\begin{equation}\label{higher-prandtl-source-bound}
 \sum_{i=1}^2[F_i^{(j)}]_{\ell+1,\sigma/(\rho_e^{(0)}(1)\tilde\alpha)}
 \le C_{j,\ell}E_{j,\ell}.
\end{equation}

Fix the lower-order profiles and vary $a_j,b_j$. The full inner velocity and temperature retain their wall values, and the current inner pressure increases by the constant $\Delta p_e^{(j)}(1)$. Geometric terms carrying an extra factor $\epsilon$ involve only lower-order coefficients. The difference of the full inner coefficients therefore satisfies the leading Prandtl equations linearized with this constant pressure increment. Under the scaling of Proposition~\ref{leading-prandtl-solvability}, the change $p_e^{(0)}(1)\mapsto c^2p_e^{(0)}(1)$ transforms the mass coordinate into $c\psi(\theta,cY)$ and the profiles at fixed mass coordinate into $(U,T)(\theta,\psi/c)$. The variation under this scaling satisfies the same equations and wall conditions. Uniqueness in \eqref{linearized-prandtl-estimate} therefore identifies it with the difference of the full inner coefficients. Subtracting the Euler wall increments gives
\begin{equation}\label{higher-far-field-linear-system}
 {(\Delta u_p^{[j]},\Delta\tau_p^{[j]})
 =-(\Delta a_j,\Delta b_j)
 -\frac{\Delta p_e^{(j)}(1)}{2p_e^{(0)}(1)}\,
       \psi(U_\psi,T_\psi).}
\end{equation}
Choose $a_j,b_j$ to be the two far-field constants obtained with zero provisional wall means. By \eqref{higher-far-field-linear-system}, the pressure increment term vanishes in the far field and the remaining constants cancel. The traces of the Euler profiles give the wall data, so \eqref{linearized-prandtl-estimate} and \eqref{higher-prandtl-source-bound} yield $|a_j|+|b_j|\le C_{j,\ell}E_{j,\ell}$.

With $a_j,b_j$ fixed, recover the density from \eqref{higher-inner-state-coefficient} and then recover $Y_j$ and the normal velocity from the inverse coordinate relation,
\begin{equation}\label{higher-inner-continuity-coefficient}
 (Y_j)_\psi=\left[\frac1{\rho^\epsilon u^\epsilon}\right]_j,\qquad
 W^{[j]}=[u^\epsilon(Y^\epsilon)_\theta]_j,\qquad Y_j(\theta,0)=0.
\end{equation}
On returning to $Y$, the factor $Y_j$ multiplies a decaying derivative of the leading profile. Thus the velocity and temperature corrections still vanish in the far field, and the equation of state gives decay of the density correction. We use $\psi=\rho_e^{(0)}(1)\tilde\alpha Y+O(1)$ to return to the weight in $Y$.

Finally, the continuity equation determines the next normal Euler trace. Subtract the pure Euler Taylor expansion of the continuity equation from the inner continuity equation of order $j$. The normal flux difference equals $-H_e^{(j+1)}(\theta,1)$ at the wall, and its $Y$ derivative is the negative angular derivative of the tangential flux difference. Integrating and requiring the normal flux difference to vanish in the far field gives
\begin{equation}\label{higher-normal-trace-identity}
 {H_e^{(j+1)}(\theta,1)
 =\partial_\theta\int_{-\infty}^{0}
  \left\{[\rho_{\rm in}^\epsilon u_{\rm in}^\epsilon]_j(\theta,Y)
    -[(\rho_e^\epsilon u_e^\epsilon)(\theta,1+\epsilon Y)]_j\right\}\,dY.}
\end{equation}
The right-hand side is an angular derivative, so the trace has zero angular mean. By the definition of the full Euler flux,
{
\[
 \rho_e^{(0)}(1)v_e^{(j+1)}(\theta,1)
 =H_e^{(j+1)}(\theta,1)-\sum_{a=1}^j
           \rho_e^{(a)}(\theta,1)v_e^{(j+1-a)}(\theta,1).
\]}
For this choice of trace, the normal flux difference is the integral from $-\infty$ to $Y$ of the negative angular derivative of the tangential flux difference. In the normal flux difference, the coefficient of $v_p^{(j+1)}$ is $\bar\rho_p^{(0)}$ and all other terms decay exponentially. Thus $v_p^{(j+1)}$ decays exponentially, at the cost of one angular derivative in the estimate. Together with \eqref{linearized-prandtl-estimate} and the recovery formulas, this gives
\begin{equation}\label{higher-prandtl-recovery-bound}
 [u_p^{(j)}]_{\ell+2,\sigma;Y}+[\tau_p^{(j)}]_{\ell+2,\sigma;Y}
 +[\rho_p^{(j)}]_{\ell+2,\sigma;Y}
 +[v_p^{(j+1)}]_{\ell+1,\sigma;Y}
 \le C_{j,\ell}E_{j,\ell}.
\end{equation}
Substitute the inner series into the left-hand side of the radial momentum equation in \eqref{cnspolar} and subtract the pure Euler residual. Let $S_p^{(j)}$ be the negative of the coefficient obtained by setting $p_p^{(j+1)}/m$ to zero and collecting terms of order $j$. The zero far-field condition gives
\begin{equation*}
 \partial_Y\left(\frac{p_p^{(j+1)}}m\right)=S_p^{(j)},\qquad
 \frac{p_p^{(j+1)}(\theta,Y)}m
       =\int_{-\infty}^Y S_p^{(j)}(\theta,z)\,dz .
\end{equation*}
The exponentially weighted estimate for integration from $-\infty$ and the product estimate for the source give
\begin{equation}\label{higher-prandtl-pressure-bound}
 [\partial_Y(p_p^{(j+1)}/m)]_{\ell,\sigma;Y}
 +[p_p^{(j+1)}/m]_{\ell,\sigma;Y}
 \le C_{j,\ell}E_{j,\ell}.
\end{equation}
After correcting the current radial zero modes, we insert the updated profiles into this formula to determine the pressure for the next order.

By \eqref{higher-normal-trace-identity}, the $H^{\ell+1}(\mathbb T)$ norm of the normal flux trace is also bounded by $C_{j,\ell}E_{j,\ell}$.

Now suppose that two sets of Euler data and lower-order Prandtl data satisfy the difference estimates in the proposition. First express the difference estimates for the leading and lower-order layers in a common mass coordinate. The positive lower bound in \eqref{mass-von-mises} and the difference estimate for the leading mass flux imply that the two inverse maps satisfy
\[
 |Y_{0,m}(\theta,\psi)-Y_{0,n}(\theta,\psi)|
 \le C|m-n|(1+|\psi|).
\]
For example, suppressing their common argument $\theta$, we have
\begin{align*}
 &\bar u_{p,m}^{(0)}(Y_{0,m})-\bar u_{p,n}^{(0)}(Y_{0,n})\\
 &\quad=(\bar u_{p,m}^{(0)}-\bar u_{p,n}^{(0)})(Y_{0,m})
       +\int_{Y_{0,n}}^{Y_{0,m}}\bar u_{p,n,Y}^{(0)}(z)\,dz.
\end{align*}
For the first term we use the difference estimate at fixed $Y$. The second term is bounded by
$C|m-n|\delta(1+|\psi|)e^{-c|\psi|}$.
Differentiating the inverse coordinate relation gives bounds for derivatives of any fixed order. A smaller exponential weight absorbs the additional polynomial factors. The same argument applies to temperature, density, and the lower-order layers. We may therefore estimate differences of the operator and source coefficients below at the same $\psi$.

First set $a_j=b_j=0$ and compare the two profiles at fixed $\psi$. Let $\mathcal P_m$ denote the linear operator on the left of \eqref{higher-linear-prandtl}, including the heating term. Subtracting the two systems and their wall conditions gives
\[
\begin{aligned}
 \mathcal P_m
 \binom{u_{p,m}^{[j]}-u_{p,n}^{[j]}}
       {\tau_{p,m}^{[j]}-\tau_{p,n}^{[j]}}
 &=
 \binom{F_{1,m}^{(j)}-F_{1,n}^{(j)}}
       {F_{2,m}^{(j)}-F_{2,n}^{(j)}}
 +(\mathcal P_n-\mathcal P_m)
   \binom{u_{p,n}^{[j]}}{\tau_{p,n}^{[j]}},\\
 \binom{u_{p,m}^{[j]}-u_{p,n}^{[j]}}
       {\tau_{p,m}^{[j]}-\tau_{p,n}^{[j]}}(\theta,0)
 &=-\binom{u_{e,m}^{(j)}-u_{e,n}^{(j)}}
          {\tau_{e,m}^{(j)}-\tau_{e,n}^{(j)}}(\theta,1).
\end{aligned}
\]
The source difference involves the Euler data and lower-order layers already estimated. The operator difference involves only differences of the leading coefficients and the explicit parameter difference $m-n$. For a column vector, the bracket norm is the sum of the component norms. The difference estimates for the leading profiles and the given data, together with the product estimate, give
\[
\begin{aligned}
 &[F_{1,m}^{(j)}-F_{1,n}^{(j)}]_{\ell+1,\sigma}
  +[F_{2,m}^{(j)}-F_{2,n}^{(j)}]_{\ell+1,\sigma}\\
 &\quad+\left[(\mathcal P_n-\mathcal P_m)
       \binom{u_{p,n}^{[j]}}{\tau_{p,n}^{[j]}}\right]_{\ell+1,\sigma}\\
 &\quad+\|u_{e,m}^{(j)}(\cdot,1)-u_{e,n}^{(j)}(\cdot,1)\|_{H^{\ell+2}(\mathbb T)}\\
 &\quad+\|\tau_{e,m}^{(j)}(\cdot,1)-\tau_{e,n}^{(j)}(\cdot,1)\|_{H^{\ell+2}(\mathbb T)}
 \le C_{j,\ell}|m-n|.
\end{aligned}
\]
Writing the difference equation in the form \eqref{linear-prandtl-normalized} and applying \eqref{linearized-prandtl-estimate} gives
\[
 [u_{p,m}^{[j]}-u_{p,n}^{[j]}]_{\ell+2,\sigma}
 +[\tau_{p,m}^{[j]}-\tau_{p,n}^{[j]}]_{\ell+2,\sigma}
 \le C_{j,\ell}|m-n|.
\]
The bracket norm includes the far-field constants, so
\[
 |a_{j,m}-a_{j,n}|+|b_{j,m}-b_{j,n}|\le C_{j,\ell}|m-n|.
\]
When using \eqref{higher-inner-continuity-coefficient} to return to $Y$, we apply the preceding decomposition and coordinate difference estimate to the differences of compositions. After inserting the chosen means, \eqref{higher-far-field-linear-system} and the recovery formulas give difference estimates for the matched layer and for the flux trace and mass data at the next order.

The normal momentum equation and the vanishing of the pressure layer at infinity give
\[
 \frac{p_{p,m}^{(j+1)}(\theta,Y)}m-\frac{p_{p,n}^{(j+1)}(\theta,Y)}n
 =\int_{-\infty}^Y (S_{p,m}^{(j)}-S_{p,n}^{(j)})(\theta,z)\,dz .
\]
We apply the exponentially weighted estimate to the integral. Its $Y$ derivative equals the integrand, so
\[
\begin{aligned}
 &\left[\frac{p_{p,m}^{(j+1)}}m-\frac{p_{p,n}^{(j+1)}}n\right]_{\ell,\sigma;Y}
 +\left[\partial_Y\left(\frac{p_{p,m}^{(j+1)}}m-\frac{p_{p,n}^{(j+1)}}n\right)\right]_{\ell,\sigma;Y}\\
 &\qquad\le C_\sigma [S_{p,m}^{(j)}-S_{p,n}^{(j)}]_{\ell,\sigma;Y}
 \le C_{j,\ell}|m-n|.
\end{aligned}
\]
\end{proof}

\subsection{Higher-order Euler corrections}

Let $j\ge2$ and $0<m\le1$. Suppose the Euler profiles below order $j$ are given and satisfy their equations. The profiles are periodic in $\theta$ and smooth in Cartesian coordinates at the center. Denote the prescribed smooth wall flux by $H_b(\theta)$. Collecting the terms in \eqref{cnspolar} of order $j$ and including the wall condition gives
{
\begin{equation}\label{higher-euler-five-equations}
\left\{
\begin{aligned}
 \rho_e^{(0)}u_e^{(0)}u_{e,\theta}^{(j)}
 +2\rho_e^{(0)}u_e^{(0)}v_e^{(j)}+\frac1m p_{e,\theta}^{(j)}&=f_e^{(j)},\\
 \rho_e^{(0)}u_e^{(0)}v_{e,\theta}^{(j)}
 -2\rho_e^{(0)}u_e^{(0)}u_e^{(j)}
 -(u_e^{(0)})^2\rho_e^{(j)}+\frac rm p_{e,r}^{(j)}&=g_e^{(j)},\\
 C_v\rho_e^{(0)}u_e^{(0)}\tau_{e,\theta}^{(j)}
 +p_e^{(0)}\{u_{e,\theta}^{(j)}+(rv_e^{(j)})_r\}&=h_e^{(j)},\\
 (\rho_e^{(0)}u_e^{(j)}+u_e^{(0)}\rho_e^{(j)})_\theta
 +(r\rho_e^{(0)}v_e^{(j)})_r&=s_e^{(j)},\\
 p_e^{(j)}-R\{\rho_e^{(0)}\tau_e^{(j)}
              +\tilde\beta\rho_e^{(j)}\}&=t_e^{(j)},\\
 \left.[\rho_e^\epsilon v_e^\epsilon]_j\right|_{r=1}&=H_b(\theta),\qquad (H_b)_0=0.
\end{aligned}\right.
\end{equation}
}
The lower-order terms on the right are defined by
{
\[
\begin{aligned}
 f_e^{(j)}\boldsymbol e_\theta+g_e^{(j)}\boldsymbol e_r
 & ={r\{\mu\Delta\boldsymbol u_e^{(j-2)}
       +(\lambda+\mu)\nabla\operatorname{div}\boldsymbol u_e^{(j-2)}\}}
 -r\!\!\sum_{\substack{a+b+c=j\\0\le a,b,c<j}}
      \rho_e^{(a)}(\boldsymbol u_e^{(b)}\cdot\nabla)
                         \boldsymbol u_e^{(c)},\\
 h_e^{(j)}
 & =r\kappa\Delta\tau_e^{(j-2)}
   +{mr\!\!\sum_{\substack{a+b=j-2\\a,b\ge0}}
       \bigl\{2\mu\bS(\boldsymbol u_e^{(a)}):\bS(\boldsymbol u_e^{(b)})
       +\lambda(\operatorname{div}\boldsymbol u_e^{(a)})
                (\operatorname{div}\boldsymbol u_e^{(b)})\bigr\}}\\
 &\quad-rC_v\!\!\sum_{\substack{a+b+c=j\\0\le a,b,c<j}}
        \rho_e^{(a)}\boldsymbol u_e^{(b)}\cdot\nabla\tau_e^{(c)}
       -r\!\!\sum_{\substack{a+b=j\\1\le a,b<j}}
                  p_e^{(a)}\operatorname{div}\boldsymbol u_e^{(b)},\\
 s_e^{(j)}
 &=-\partial_\theta
   \sum_{\substack{a+b=j\\a,b\ge1}}\rho_e^{(a)}u_e^{(b)}
   -\partial_r\left(
   r\sum_{\substack{a+b=j\\a,b\ge1}}\rho_e^{(a)}v_e^{(b)}\right),\\
 t_e^{(j)}
 &=R\sum_{\substack{a+b=j\\a,b\ge1}}
       \rho_e^{(a)}\tau_e^{(b)} .
\end{aligned}
\]
}
Terms with negative indices are taken to be zero.

Fix a nonnegative integer $s$. In the estimates below, assume that the positive-order profiles below order $j$ in $H^{s+5}(\Omega)$, the flux $H_b$ in $H^{s+2}(\mathbb T)$, and the prescribed mean velocity vector and mean temperature in $H^{s+1}(\Omega)$ are all $O(\delta)$. Assume also that the prescribed density integral is $O(\delta)$.

\begin{proposition}\label{prop:higher-euler-solvability}
At each step of the construction, system \eqref{higher-euler-five-equations} has a smooth solution satisfying
\[
 \|H_e^{(j)}\|_{H^{s+2}(\Omega)}
 +\|(\boldsymbol u_e^{(j)},\rho_e^{(j)},\tau_e^{(j)},p_e^{(j)})\|_{H^{s+1}(\Omega)}
 +\left\|m^{-1}\nabla p_e^{(j)}\right\|_{H^s(\Omega)}
 \le C_{j,s}\delta,
\]
with a constant independent of $m$.
\end{proposition}

By the definition of the normal mass flux, $H_e^{(0)}=0$ and $H_e^{(1)}=H$. Taking the coefficient of order $j$ in the continuity equation gives
\[
 \partial_\theta[\rho_e^\epsilon u_e^\epsilon]_j
       +\partial_rH_e^{(j)}=0.
\]
Angular averaging and regularity at the center give $(H_e^{(j)})_0=0$. Applying the elimination used for the first-order Euler system and differentiating the radial momentum equation in the angular variable gives
\begin{equation}\label{higher-euler-forced-H}
 -H_{e,\theta\theta}^{(j)}-(\rho_e^{(0)}r)
 \partial_r\left(\frac{\mathfrak k r}{\rho_e^{(0)}}H_{e,r}^{(j)}\right)
 +(\gamma+1)(\mathfrak k-1)(2\mathfrak k+1)H_e^{(j)}
 =(F_e^{(j)})_{\neq},\qquad 0<r<1.
\end{equation}
Denote the operator on the left of \eqref{higher-euler-forced-H} by $L_m$. To solve for $H_e^{(j)}$, we must check that $F_e^{(j)}/r^2$ is smooth at the center. The lower-order momentum sources form a smooth vector field $\boldsymbol F=F_\theta\boldsymbol e_\theta+F_r\boldsymbol e_r$ with $f_e^{(j)}=rF_\theta$ and $g_e^{(j)}=rF_r$. Hence
\[
 r\partial_r f_e^{(j)}-\partial_\theta g_e^{(j)}
 =r^2\operatorname{curl}\boldsymbol F.
\]
After elimination, the full source is
\begin{equation}\label{euler-flux-source-formula}
\begin{aligned}
 \frac{F_e^{(j)}}{r^2}
 ={}&\frac{\operatorname{curl}\boldsymbol F}{\tilde\alpha}
       -\frac{s_e^{(j)}}r\\
 &-({\boldsymbol x}\cdot\nabla+3)\left\{
 \frac{R\tilde\beta\,s_e^{(j)}/r+(R/C_v)h_e^{(j)}/r
       -\tilde\alpha(mf_e^{(j)}-\partial_\theta t_e^{(j)})}
      {\gamma R\tilde\beta-m\tilde\alpha^2r^2}\right\}\\
 &+\frac1{r^2}L_m\left(
 {\boldsymbol x}\cdot\sum_{\substack{a+b=j\\a,b\ge1}}
            \rho_e^{(a)}\boldsymbol u_e^{(b)}\right).
\end{aligned}
\end{equation}
Here $h_e^{(j)}/r$, $s_e^{(j)}/r$, $t_e^{(j)}$, and $f_e^{(j)}=(-x_2,x_1)\cdot\boldsymbol F$ are smooth scalar functions in Cartesian coordinates. For any smooth scalar function $G$,
\[
\begin{aligned}
 \frac{L_mG}{\rho_e^{(0)}r^2}
 ={}&-\operatorname{div}\left\{
 \frac{\nabla G}{\rho_e^{(0)}}
 +\frac{m\tilde\alpha^2({\boldsymbol x}\cdot\nabla G){\boldsymbol x}}
 {\rho_e^{(0)}(\gamma R\tilde\beta-m\tilde\alpha^2r^2)}\right\}\\
 &+\frac{m(\gamma+1)\tilde\alpha^2(2\mathfrak k+1)}
 {\rho_e^{(0)}(\gamma R\tilde\beta-m\tilde\alpha^2r^2)}G.
\end{aligned}
\]
By the subsonic condition, the denominators in the Cartesian representation of $L_m/(\rho_e^{(0)}r^2)$ are bounded away from zero, and its coefficients are smooth at the center.
Thus in the last term of \eqref{euler-flux-source-formula} this operator maps the bracketed product of lower-order profiles to a smooth function.
Hence $F_e^{(j)}/r^2$ is smooth, and elliptic estimates apply to $H_e^{(j)}$. The estimate uses first derivatives of the momentum, temperature, and mass sources and second derivatives of the source in the equation of state,
\begin{equation}\label{higher-euler-source-derivative-count}
 \|r^{-2}F_e^{(j)}\|_{H^{{s}}(\Omega)}\le C_{j,{s}}\delta
\quad\text{when the lower-order profiles are bounded in }H^{{s}+5}(\Omega).
\end{equation}

Estimate \eqref{first-euler-coercive} now gives $H_e^{(j)}$ with the prescribed boundary value. This determines the nonzero angular modes before we choose the radial means at the current order. To recover periodic profiles from their angular derivatives, we must also verify the mean conditions below.

We first cancel the common factor $m$ in the pressure terms for $m>0$. At $m=0$ we use the continuous extension of the resulting identities.
The following recovery formulas hold for all $j\ge1$. When $j=1$, we take
$f_e^{(1)}=g_e^{(1)}=h_e^{(1)}=s_e^{(1)}=t_e^{(1)}=0$, and the sums of lower-order products are empty.
The definition of $H_e^{(j)}$ gives the normal velocity
\begin{equation}\label{higher-euler-normal-recovery}
 r\rho_e^{(0)}v_e^{(j)}=H_e^{(j)}
 -r\sum_{\substack{1\le a,b<j\\a+b=j}}
       \rho_e^{(a)}v_e^{(b)}.
\end{equation}
In particular, since $(H_e^{(j)})_0=0$,
\[
 \rho_e^{(0)}(v_e^{(j)})_0
 =-\left(\sum_{\substack{1\le a,b<j\\a+b=j}}
              \rho_e^{(a)}v_e^{(b)}\right)_0 .
\]

Substituting the equation of state into the tangential momentum equation and solving together with the temperature and continuity equations gives
\begin{equation}\label{higher-euler-angular-primitive-system}
\begin{aligned}
 u_{e,\theta}^{(j)}
 ={}&\frac{R\tilde\beta s_e^{(j)}+(R/C_v)h_e^{(j)}
       -u_e^{(0)}(mf_e^{(j)}-t_{e,\theta}^{(j)})}
 {\rho_e^{(0)}\{\gamma R\tilde\beta-m(u_e^{(0)})^2\}}\\
 &-\frac{\gamma R\tilde\beta(r\rho_e^{(0)}v_e^{(j)})_r
       -m(\gamma+1)\rho_e^{(0)}(u_e^{(0)})^2v_e^{(j)}}
 {\rho_e^{(0)}\{\gamma R\tilde\beta-m(u_e^{(0)})^2\}}.
\end{aligned}
\end{equation}

From these three equations and the identity
$(\rho_e^{(0)})'/\rho_e^{(0)}=m(u_e^{(0)})^2/(R\tilde\beta r)$, the angular derivative of the density takes the form
\begin{equation}\label{higher-euler-density-recovery}
\begin{aligned}
 \gamma R\tilde\beta\rho_{e,\theta}^{(j)}
 ={}&-m\rho_e^{(0)}u_e^{(0)}u_{e,\theta}^{(j)}
       -m(\gamma+1)\rho_e^{(0)}u_e^{(0)}v_e^{(j)}\\
 &+mf_e^{(j)}-t_{e,\theta}^{(j)}
       -\frac{Rh_e^{(j)}}{C_vu_e^{(0)}}
       +\frac{R^2\tilde\beta s_e^{(j)}}{C_vu_e^{(0)}}.
\end{aligned}
\end{equation}

The equation of state then gives the temperature recovery formula
\begin{equation}\label{higher-euler-temperature-recovery}
\begin{aligned}
 \partial_\theta(C_p\tau_e^{(j)}+mu_e^{(0)}u_e^{(j)})
 ={}&-mu_e^{(0)}v_e^{(j)}
       +\frac{h_e^{(j)}-R\tilde\beta s_e^{(j)}}
             {\rho_e^{(0)}u_e^{(0)}}\\
 &+\frac{mf_e^{(j)}-t_{e,\theta}^{(j)}}{\rho_e^{(0)}}.
\end{aligned}
\end{equation}

The tangential momentum equation gives the angular derivative of the pressure,
\begin{equation}\label{higher-euler-pressure-recovery}
 p_{e,\theta}^{(j)}
 =m\{f_e^{(j)}-\rho_e^{(0)}u_e^{(0)}u_{e,\theta}^{(j)}
                    -2\rho_e^{(0)}u_e^{(0)}v_e^{(j)}\}.
\end{equation}

Differentiating this identity in $r$ and using
\eqref{higher-euler-forced-H} for $H_e^{(j)}$ gives the angular derivative of the radial momentum equation in the form
\begin{equation}\label{higher-euler-radial-pressure-recovery}
\begin{aligned}
 p_{e,r\theta}^{(j)}
 =\frac mr\Bigl\{&g_{e,\theta}^{(j)}
       -\rho_e^{(0)}u_e^{(0)}v_{e,\theta\theta}^{(j)}\\
 &+2\rho_e^{(0)}u_e^{(0)}u_{e,\theta}^{(j)}
       +(u_e^{(0)})^2\rho_{e,\theta}^{(j)}\Bigr\}.
\end{aligned}
\end{equation}

Finally, taking the zero-mean angular primitive in the continuity equation gives the tangential mass flux,
\begin{equation}\label{higher-euler-tangential-flux-recovery}
 \bigl(\rho_e^{(0)}u_e^{(j)}+u_e^{(0)}\rho_e^{(j)}\bigr)_{\neq}
 =-\partial_\theta^{-1}H_{e,r}^{(j)}
  -\left(\sum_{\substack{a+b=j\\a,b\ge1}}
                  \rho_e^{(a)}u_e^{(b)}\right)_{\neq}.
\end{equation}

In the scalar recovery formulas, we use $r\partial_r={\boldsymbol x}\cdot\nabla$. In Cartesian coordinates the mass flux satisfies
\[
 \big([\rho_e^\epsilon u_e^\epsilon]_j\big)_{\neq}\boldsymbol e_\theta
 +[\rho_e^\epsilon v_e^\epsilon]_j\boldsymbol e_r
 =\nabla^\perp(-\partial_\theta^{-1}H_e^{(j)}).
\]
Subtract the known lower-order products and the recovered density times the leading velocity, then divide by $\rho_e^{(0)}$. This proves smoothness of the nonzero velocity modes.

Given the velocity and temperature zero modes, the mean radial momentum equation and the equation of state give the pressure and density zero modes,
{
\begin{align}\label{higher-euler-scalar-zero-mode-recovery}
 \left(\frac{p_{e0}^{(j)}}{\rho_e^{(0)}}\right)'
 &=\frac{m\big\{(g_e^{(j)})_0
       +2\rho_e^{(0)}u_e^{(0)}u_{e0}^{(j)}
       -\rho_e^{(0)}(u_e^{(0)})^2\tau_{e0}^{(j)}/\tilde\beta
       -(u_e^{(0)})^2(t_e^{(j)})_0/(R\tilde\beta)\big\}}
       {r\rho_e^{(0)}},\notag\\*
 \rho_{e0}^{(j)}
 &=\frac{p_{e0}^{(j)}-R\rho_e^{(0)}\tau_{e0}^{(j)}-(t_e^{(j)})_0}
        {R\tilde\beta}.
\end{align}
}

For data smooth in $r^2$, namely $u_{e0}^{(j)}/r$ and $\tau_{e0}^{(j)}$, these formulas give smooth pressure and density zero modes. Matching at each order gives the radial density integral
\begin{equation}\label{profile-mass-normalization}
 \int_0^1\rho_{e0}^{(j)}r\,dr
 =-\int_{-\infty}^0\rho_{p0}^{(j-1)}\,dY
  -\int_{-\infty}^0Y\rho_{p0}^{(j-2)}\,dY ,
\end{equation}
where terms with negative indices are zero. The integration constant for $p_{e0}^{(j)}/\rho_e^{(0)}$ has coefficient $M/(2\pi R\tilde\beta)>0$ in the mass condition, which therefore determines it uniquely.

The coefficients of the three angular equations depend only on $r$. By invertibility, the resulting angular derivatives have zero mean if and only if the following three right-hand sides all have zero mean,
\[
\begin{gathered}
 mf_e^{(j)}-t_{e,\theta}^{(j)}
       -2m\rho_e^{(0)}u_e^{(0)}v_e^{(j)},\\
 h_e^{(j)}-R\rho_e^{(0)}\tilde\beta(rv_e^{(j)})_r,
 \qquad s_e^{(j)}-(r\rho_e^{(0)}v_e^{(j)})_r.
\end{gathered}
\]
This is precisely the condition for the existence of periodic primitives.

For the third term, substitution of $s_e^{(j)}$ and \eqref{higher-euler-mass-flux} gives
\[
\begin{aligned}
 s_e^{(j)}-(r\rho_e^{(0)}v_e^{(j)})_r
 &=-\partial_\theta
   \sum_{\substack{a+b=j\\a,b\ge1}}\rho_e^{(a)}u_e^{(b)}
   -H_{e,r}^{(j)},\\
 \int_0^{2\pi}
 \{s_e^{(j)}-(r\rho_e^{(0)}v_e^{(j)})_r\}\,d\theta
 &=-2\pi\partial_r(H_e^{(j)})_0=0.
\end{aligned}
\]
The other two angular mean identities are
\begin{equation}\label{higher-euler-periodic-integrals}
 (f_e^{(j)})_0=2\rho_e^{(0)}u_e^{(0)}v_{e0}^{(j)},\qquad
 (h_e^{(j)})_0=p_e^{(0)}(r v_{e0}^{(j)})_r .
\end{equation}
Substituting the definitions of the sources into the two integrals and using the lower-order Euler equations gives
{
\begin{align}
 &\int_0^{2\pi}\left(f_e^{(j)}
       -2\rho_e^{(0)}u_e^{(0)}v_e^{(j)}\right)\,d\theta
 =2\pi\left[
 \mu\left(ru_{e0,rr}^{(j-2)}+u_{e0,r}^{(j-2)}
                  -\frac{u_{e0}^{(j-2)}}r\right)-F_j\right],
 \label{higher-euler-pressure-compatibility}\\
 &\int_0^{2\pi}\left(h_e^{(j)}
       -p_e^{(0)}(rv_e^{(j)})_r\right)\,d\theta
 =2\pi\left[
 \kappa(r\tau_{e0,r}^{(j-2)})_r-G_j\right].
 \label{higher-euler-energy-compatibility}
\end{align}
}
where
{
\begin{align*}
 F_j={}&\frac1r\partial_r\left[
 r\sum_{a=1}^{j-1}(u_e^{(a)}H_e^{(j-a)})_0\right],\\
 G_j={}&C_p\partial_r\sum_{a=1}^{j-1}
                      (\tau_e^{(a)}H_e^{(j-a)})_0\\
 &-\bigl([u_e^\epsilon p_{e,\theta}^\epsilon
                +rv_e^\epsilon p_{e,r}^\epsilon]_j\bigr)_0\\
 &-{mr\!\!\sum_{\substack{a+b=j-2\\a,b\ge0}}
       \Bigl\{2\mu\bigl(\bS(\boldsymbol u_e^{(a)}):\bS(\boldsymbol u_e^{(b)})\bigr)_0
       +\lambda\bigl((\operatorname{div}\boldsymbol u_e^{(a)})
                     (\operatorname{div}\boldsymbol u_e^{(b)})\bigr)_0\Bigr\}}.
\end{align*}
}

Empty sums are zero. These two identities show that compatibility at order $j$ is equivalent to the following equations for the velocity and temperature zero modes of order $j-2$,
\begin{equation}\label{zero-mode-selection}
\begin{aligned}
 \mu\left(ru_{e0,rr}^{(j-2)}+u_{e0,r}^{(j-2)}
          -\frac{u_{e0}^{(j-2)}}r\right)&=F_j,\\
 \kappa(r\tau_{e0,r}^{(j-2)})_r&=G_j.
\end{aligned}
\end{equation}
Apply \eqref{zero-mode-selection} at order $j+2$. Integrating with the wall values $a_j,b_j$ supplied by the current Prandtl solution gives
\begin{align}\label{zero-mode-radial-inverse}
 u_{e0}^{(j)}(r)&=a_jr-\frac r\mu
       \int_r^1 t^{-3}\int_0^t sF_{j+2}(s)\,ds\,dt,\notag\\
 \tau_{e0}^{(j)}(r)&=b_j-\frac1\kappa
       \int_r^1 t^{-1}\int_0^tG_{j+2}(s)\,ds\,dt.
\end{align}
Regularity at the center and the wall values determine the integration constants. Rotational averaging of the Cartesian residuals shows that the tangential source $(F_{j+2}/r)\boldsymbol e_\theta$ and the radial scalar source $G_{j+2}/r$ are smooth. Thus $F_{j+2}/r^2$ and $G_{j+2}/r$ are smooth functions of $r^2$, as are $u_{e0}^{(j)}/r$ and $\tau_{e0}^{(j)}$ given above.

At second order the leading profiles are already fixed, so we verify the two conditions directly. The leading strain vanishes, hence the zeroth-order coefficient of viscous heating vanishes. The first-order momentum equations and the formula for the normal velocity zero mode give
\[
\begin{aligned}
 &\bigl([u_e^\epsilon p_{e,\theta}^\epsilon
           +rv_e^\epsilon p_{e,r}^\epsilon]_2\bigr)_0\\
 &\qquad=-m\rho_e^{(0)}u_e^{(0)}
     (u_e^{(1)}u_{e,\theta}^{(1)}
       +v_e^{(1)}v_{e,\theta}^{(1)})_0=0.
\end{aligned}
\]
Consequently,

\[
\begin{aligned}
 &\int_0^{2\pi}\left(f_e^{(2)}
       -2\rho_e^{(0)}u_e^{(0)}v_e^{(2)}\right)\,d\theta
 =-\frac1r\partial_r\left\{r\int_0^{2\pi}u_e^{(1)}H\,d\theta\right\},\\
 &\int_0^{2\pi}\left(h_e^{(2)}
       -p_e^{(0)}(rv_e^{(2)})_r\right)\,d\theta
 =-C_p\partial_r\int_0^{2\pi}\tau_e^{(1)}H\,d\theta.
\end{aligned}
\]
For smooth $H,h$ with zero angular mean, multiply $L_mH,L_mh$ by $\partial_\theta^{-1}h,\partial_\theta^{-1}H$, respectively, add the two expressions, and take the angular mean. The sum of the second-order angular terms is $(H_\theta h+h_\theta H)_0=0$. Since
$((\partial_\theta^{-1}h)H)_0=-((\partial_\theta^{-1}H)h)_0$, the potential terms and the cross terms from radial differentiation also cancel. Hence
\begin{equation}\label{euler-paired-flux-identity}
{\begin{aligned}
 &\rho_e^{(0)}r\,\partial_r\left[
  \frac{\mathfrak k r}{\rho_e^{(0)}}
  \bigl((\partial_\theta^{-1}H_r)h+(\partial_\theta^{-1}h_r)H\bigr)_0
 \right]\\
 &\qquad=\bigl((\partial_\theta^{-1}h)L_mH+
                  (\partial_\theta^{-1}H)L_mh\bigr)_0 .
\end{aligned}}
\end{equation}
Taking $h=H$ to be the first-order flux and using \eqref{euler1e}, we obtain
\[
 {\partial_r\left[
 \frac{\mathfrak k r}{\rho_e^{(0)}}\bigl((\partial_\theta^{-1}H_r)H\bigr)_0
 \right]=0.}
\]
Since $H=O(r)$ and $\partial_\theta^{-1}H_r=O(1)$ at the center, the integration constant is zero. The velocity and temperature recovery formulas in \eqref{euler1b}, together with $(H)_0=0$ and $\int_0^{2\pi}H\partial_\theta^{-1}H\,d\theta=0$, give
\[
\begin{aligned}
 \int_0^{2\pi}u_e^{(1)}H\,d\theta
 &=-\frac{\gamma R\tilde\beta}
 {\rho_e^{(0)}\{\gamma R\tilde\beta-m(u_e^{(0)})^2\}}
 \int_0^{2\pi}(\partial_\theta^{-1}H_r)H\,d\theta=0,\\
 \int_0^{2\pi}\tau_e^{(1)}H\,d\theta
 &=\frac{m u_e^{(0)}R\tilde\beta}
 {C_v\rho_e^{(0)}\{\gamma R\tilde\beta-m(u_e^{(0)})^2\}}
 \int_0^{2\pi}(\partial_\theta^{-1}H_r)H\,d\theta=0.
\end{aligned}
\]
Thus $F_2=G_2=0$, and both second-order compatibility conditions hold.

After correcting the zero modes of order $j-2$ by \eqref{zero-mode-selection}, we must show that recomputing the profiles of order $j-1$ leaves $F_j,G_j$ unchanged.

\begin{lemma}\label{lem:profile-two-order-triangularity}
Let $j\ge1$ and suppose the Euler equations hold through order $j+1$. Fix all profiles below order $j$. Change the velocity and temperature zero modes at order $j$ and update the pressure and density at that order using the radial momentum equation and the mass condition. Then the equations at order $j+1$ remain solvable and the recomputed $F_{j+2},G_{j+2}$ are unchanged. They are also independent of the zero modes at order $j+1$ and of the zero-mean boundary value of $H_e^{(j+1)}$.
\end{lemma}
\begin{proof}
Let $\Delta$ denote the difference between the two constructions. In this proof, we suppress $e$ and write the order as a subscript. By the normal velocity recovery formula \eqref{higher-euler-normal-recovery}, setting $h=\Delta H_{j+1}$ gives
\[
 \Delta v_{j+1}=\frac{h}{r\rho_0}
                     -\frac{\Delta\rho_j}{\rho_0}v_1.
\]
The increments $\Delta u_j,\Delta\tau_j,\Delta\rho_j$ are radial, and $\Delta v_j=0$. Subtracting the zero-mode recovery formulas at order $j$ in \eqref{higher-euler-scalar-zero-mode-recovery} leaves the lower-order sources $g_j,t_j$ unchanged. Hence

{
\begin{equation}\label{radial-change-balance}
\begin{aligned}
 r\{R\tilde\beta\Delta\rho_j+R\rho_0\Delta\tau_j\}'
 &=m\{2\rho_0u_0\Delta u_j+u_0^2\Delta\rho_j\},\\
 \left(\frac{\Delta\rho_j}{\rho_0}\right)'
 &=\frac{2m u_0\Delta u_j}{R\tilde\beta r}
   -\frac{\rho_0'}{\rho_0}\frac{\Delta\tau_j}{\tilde\beta}
   -\frac{(\Delta\tau_j)_r}{\tilde\beta}.
\end{aligned}
\end{equation}
}
Since the lower-order layers are unchanged, $\int_0^1\Delta\rho_j\,r\,dr=0$ determines the density constant. The equations through order $j$ still hold.

First we check that periodic profiles can still be recovered at order $j+1$. The change in the continuity source is
\[
 \Delta s_{j+1}
 =-\partial_\theta(\Delta\rho_j u_1+\Delta u_j\rho_1)
   -\partial_r(r\Delta\rho_j v_1).
\]
The tangential momentum source gives
\[
\begin{aligned}
 \Delta f_{j+1}
 ={}&-(\rho_0\Delta u_j+u_0\Delta\rho_j)u_{1,\theta}\\
 &-\{r\rho_0(\Delta u_j)_r+\rho_0\Delta u_j
                              +2u_0\Delta\rho_j\}v_1.
\end{aligned}
\]
The temperature source gives
\[
\begin{aligned}
 \Delta h_{j+1}
 ={}&-C_v(\rho_0\Delta u_j+u_0\Delta\rho_j)\tau_{1,\theta}
        -C_vr\rho_0(\Delta\tau_j)_rv_1\\
 &-R(\tilde\beta\Delta\rho_j+\rho_0\Delta\tau_j)
                          \{u_{1,\theta}+(rv_1)_r\}.
\end{aligned}
\]

Solving \eqref{higher-euler-forced-H} again with zero-mean boundary data gives $(h)_0=0$. The normal velocity recovery formula and $(v_1)_0=0$ give $(\Delta v_{j+1})_0=0$. In {$\Delta s_{j+1}$, $\Delta f_{j+1}$, and $\Delta h_{j+1}$}, each increment depending only on $r$ multiplies an angular derivative, $v_1$, or its radial derivative.
Since $(v_1)_0=0$, all three sources have zero angular mean. Thus both compatibility conditions at order $j+1$ still hold. Below we use the fact that the first-order flux satisfies $(H)_0=0$.

\begin{enumerate}
\item We first prove $\Delta F_{j+2}=0$. In the products defining $F_{j+2}$, the increments of order $j$ multiply the second-order flux, and those of order $j+1$ multiply first-order terms. We first eliminate the former and then treat the latter, distinguishing two cases.
\begin{itemize}
\item For $j\ge2$,
\[
 \Delta F_{j+2}=\frac1r\partial_r
 \{r(u_1h+\Delta u_jH_2+\Delta u_{j+1}H)_0\}.
\]
Since $\Delta u_j$ is radial,
$(\Delta u_jH_2)_0=\Delta u_j(H_2)_0=0$.
\item When $j=1$, both $u_1$ and $H_2$ change. The full expansion is
\[
 \Delta F_3=\frac1r\partial_r
 \{r(u_1h+\Delta u_1H_2+\Delta u_1h+\Delta u_2H)_0\}.
\]
Since $\Delta u_1$ is radial and $(H_2)_0=(h)_0=0$,
\[
 (\Delta u_1H_2)_0=(\Delta u_1h)_0=0.
\]
\end{itemize}
Thus, for every $j\ge1$,
\begin{equation}\label{mean-source-differences}
 \Delta F_{j+2}
 =\frac1r\partial_r\{r(u_1h+\Delta u_{j+1}H)_0\}.
\end{equation}
The remaining mixed mean contains both $u_1h$ and $\Delta u_{j+1}H$. We use the recovery formulas to express these terms as products involving $H,h$. We then treat the terms involving only $H$ and the mixed terms involving $H,h$ separately.

All first-order sources vanish, so
\eqref{higher-euler-angular-primitive-system} gives
\[
 u_1=(u_1)_0-\frac{\mathfrak k}{\rho_0}
                    \partial_\theta^{-1}H_r
       +\frac{(\gamma+1)(\mathfrak k-1)}{r\rho_0}
                    \partial_\theta^{-1}H.
\]

At order $j+1$, the difference between the angular derivatives of the sources in the equation of state is
\[
 \Delta t_{j+1,\theta}
 =R(\Delta\rho_j\tau_{1,\theta}
                  +\Delta\tau_j\rho_{1,\theta}).
\]
When $j=1$, the additional term $R\Delta\rho_1\Delta\tau_1$ is radial and its angular derivative vanishes.
Substitute this identity and the three preceding source differences into the velocity recovery formula. By the first-order recovery formulas and
\eqref{radial-change-balance}, the combination of source terms reduces to
\[
\begin{aligned}
 &R\tilde\beta\Delta s_{j+1}
    +\frac R{C_v}\Delta h_{j+1}
    -u_0(m\Delta f_{j+1}-\Delta t_{j+1,\theta})\\
 &\quad=mu_0^2\Bigg[
   -\mathfrak k\left(\frac{2\Delta u_j}{u_0}
                        -\frac{\Delta\tau_j}{\tilde\beta}\right)H_r\\
 &\qquad\quad+\left\{
      \left(\frac{\Delta u_j}{u_0}\right)_r
      +\frac{(\gamma+1)\mathfrak k-\gamma}{r}
        \left(\frac{2\Delta u_j}{u_0}
                        -\frac{\Delta\tau_j}{\tilde\beta}\right)
                  \right\}H\Bigg].
\end{aligned}
\]

Using the normal velocity recovery formula
$r\rho_0\Delta v_{j+1}=h-(\Delta\rho_j/\rho_0)H$, we see that
the terms in $\Delta u_{j+1,\theta}$ involving $h,h_r$ have the same form as in the first-order recovery formula. The remaining terms are radial functions times $H$ or $H_r$.
After taking the angular primitive, the radial integration constant has zero mean when multiplied by $H$. The remaining terms also have zero mean when multiplied by $H$, since the second-order compatibility calculation gave
$((\partial_\theta^{-1}H_r)H)_0=0$ and
$((\partial_\theta^{-1}H)H)_0=0$.
Multiplying the difference of the recovery formulas by $H$ and averaging therefore gives
\[
 (\Delta u_{j+1}H)_0
 =-\frac{\mathfrak k}{\rho_0}
       ((\partial_\theta^{-1}h_r)H)_0
  +\frac{(\gamma+1)(\mathfrak k-1)}{r\rho_0}
       ((\partial_\theta^{-1}h)H)_0.
\]

Multiply the first-order recovery formula by $h$, take the mean, and add the result to the preceding identity.
Since $(h)_0=0$, integration by parts gives
$((\partial_\theta^{-1}H)h+(\partial_\theta^{-1}h)H)_0=0$, and hence
\begin{equation}\label{euler-velocity-mixed-mean}
 (u_1h+\Delta u_{j+1}H)_0
 =-\frac{\mathfrak k}{\rho_0}
   \bigl((\partial_\theta^{-1}H_r)h
          +(\partial_\theta^{-1}h_r)H\bigr)_0.
\end{equation}

We evaluate this mixed mean using the equations for $H$ and $h$. Subtracting the two equations in \eqref{higher-euler-forced-H} gives an equation for $h$ with the same operator $L_m$ on the left. For the right-hand side, the preceding source differences and first-order recovery formulas show that
$\Delta f_{j+1},\Delta h_{j+1},\Delta s_{j+1},
\partial_\theta\Delta t_{j+1}$ are linear combinations of $H,H_r$ with coefficients depending only on $r$.
The radial momentum source gives
\[
\begin{aligned}
 \Delta g_{j+1,\theta}
 ={}&-(\rho_0\Delta u_j+u_0\Delta\rho_j)v_{1,\theta\theta}\\
 &+2(\rho_0\Delta u_j+u_0\Delta\rho_j)u_{1,\theta}
       +2u_0\Delta u_j\rho_{1,\theta}.
\end{aligned}
\]
When $j=1$, the additional quadratic increment in $\Delta g_2$ is radial and its angular derivative vanishes.
Since $v_1=H/(r\rho_0)$, this is a linear combination of $H,H_r,H_{\theta\theta}$ with radial coefficients.
Substitute these source differences into \eqref{euler-flux-source-formula}. Radial differentiation introduces at most the additional derivative $H_{rr}$.
The difference of the lower-order flux products in the last term is $(\Delta\rho_j/\rho_0)H$, and since $L_mH=0$,
\[
\begin{aligned}
 L_m\!\left(\frac{\Delta\rho_j}{\rho_0}H\right)
 =-\rho_0r\Bigg\{&
 \left[\frac{\mathfrak k r}{\rho_0}
            \left(\frac{\Delta\rho_j}{\rho_0}\right)'\right]'H\\
 &+2\frac{\mathfrak k r}{\rho_0}
            \left(\frac{\Delta\rho_j}{\rho_0}\right)'H_r\Bigg\}.
\end{aligned}
\]
Thus $L_mh$ is a linear combination of $H,H_r,H_{rr},H_{\theta\theta}$ with radial coefficients.

Using $((\partial_\theta^{-1}H)H_r)_0=0$ from the second-order calculation and integrating by parts gives
\[
\begin{aligned}
 ((\partial_\theta^{-1}H)H)_0
 &=((\partial_\theta^{-1}H)H_r)_0=0,\\
 ((\partial_\theta^{-1}H)H_{rr})_0
 &=((\partial_\theta^{-1}H)H_{\theta\theta})_0=0.
\end{aligned}
\]
The identity involving $H_{rr}$ follows by differentiating the second mean with respect to $r$, since
$((\partial_\theta^{-1}H_r)H_r)_0=0$.
Applying these identities term by term gives
\[
 ((\partial_\theta^{-1}H)L_mh)_0=0.
\]

By $L_mH=0$ and the preceding identity, the right-hand side of \eqref{euler-paired-flux-identity} vanishes.
By \eqref{euler-velocity-mixed-mean}, since $H,h=O(r)$ and the velocity is bounded at the center,
\[
 \partial_r\{r(u_1h+\Delta u_{j+1}H)_0\}=0,\qquad
 \lim_{r\to0}r(u_1h+\Delta u_{j+1}H)_0=0.
\]
Thus $(u_1h+\Delta u_{j+1}H)_0=0$, and \eqref{mean-source-differences} gives $\Delta F_{j+2}=0$.

\item To prove $\Delta G_{j+2}=0$, we first show that
\[
 \Delta G_{j+2}=-m\tilde\alpha r\,\Delta F_{j+2}.
\]
In the pressure term of $G_{j+2}$, namely $u_e^\epsilon p_{e,\theta}^\epsilon+rv_e^\epsilon p_{e,r}^\epsilon$, substituting $u_e^\epsilon-\tilde\alpha r$ for $u_e^\epsilon$ preserves the angular mean.
Multiply the tangential and radial momentum equations by $m(u_e^\epsilon-\tilde\alpha r)$ and $mv_e^\epsilon$, respectively, and use them to replace the two products containing pressure derivatives. Combining the inertial, viscous, and heating terms by the product rule and using $(H_{j+2})_0=0$ gives
\[
\begin{aligned}
 G_{j+2}={}&\partial_r\Bigg\{
 C_p\sum_{a=1}^{j+1}(\tau_aH_{j+2-a})_0\\
 &+\frac m2\sum_{\substack{a+b+c=j+2\\a,b,c\ge1}}
       \big((u_au_b+v_av_b)H_c\big)_0\\
 &-mr\sum_{\substack{a+b=j\\a,b\ge1}}
 \left[\mu u_a\left(u_{b,r}-\frac{u_b}r+\frac{v_{b,\theta}}r\right)
 +v_a\left(2\mu v_{b,r}
       +\lambda\frac{(rv_b)_r+u_{b,\theta}}r\right)\right]_0
 \Bigg\}.
\end{aligned}
\]
Both velocity factors start at first order, so this calculation uses only the equations already established through order $j+1$.
We compute the changes in the temperature flux, cubic products, and viscous work in $G_{j+2}$ separately, then collect the terms involving $h$.
\begin{itemize}
\item For $j\ge2$, the temperature contribution changes by
\[
 C_p(\tau_1h+\Delta\tau_jH_2+\Delta\tau_{j+1}H)_0,
 \qquad (\Delta\tau_jH_2)_0=0.
\]
In the cubic products, the velocity changes only at the indices $(j,1,1)$ and $(1,j,1)$, giving a total of
$m\Delta u_j(u_1H)_0$. A product of two increments has order at least $2j+1>j+2$ and does not enter the current coefficient. The viscous terms involve orders at most $j-1$ and are unchanged.
\item For $j=1$, the sum of viscous terms is empty. Direct expansion gives
\[
\begin{aligned}
 \Delta G_3=\partial_r\Bigl\{
 &C_p(\tau_1h+\Delta\tau_2H)
       +m\Delta u_1u_1H\\
 &+C_p\Delta\tau_1(H_2+h)
       +\frac m2(\Delta u_1)^2H\Bigr\}_0.
\end{aligned}
\]
The last two terms have zero mean, since $\Delta u_1,\Delta\tau_1$ are radial and
$(H_2)_0=(h)_0=(H)_0=0$.
\end{itemize}
After these cancellations, both cases reduce to
\[
 \Delta G_{j+2}
 =\partial_r\{C_p(\tau_1h+\Delta\tau_{j+1}H)_0
                     +m\Delta u_j(u_1H)_0\}.
\]
It remains to evaluate the mixed temperature mean. In the temperature recovery formula \eqref{higher-euler-temperature-recovery}, take the first-order identity and the difference at order $j+1$. Substituting the source increments computed above gives
\begin{align*}
 \partial_\theta(C_p\tau_1+m u_0u_1)
 &=-\frac{m u_0}{\rho_0r}H,\\
 \partial_\theta(C_p\Delta\tau_{j+1}
                  +m u_0\Delta u_{j+1}+m\Delta u_j\,u_1)
 &=-\frac{m u_0}{\rho_0r}h
  -\left(\frac{C_p(\Delta\tau_j)_r}{\rho_0u_0}
                +\frac{m(\Delta u_j)_r}{\rho_0}
                -\frac{m u_0\Delta\rho_j}{\rho_0^2r}\right)H.
\end{align*}

Take the zero-mean angular primitive of each identity, multiply by $h,H$, respectively, and average. Integration by parts gives

\[
 C_p(\tau_1h+\Delta\tau_{j+1}H)_0+m\Delta u_j(u_1H)_0
 =-m u_0(u_1h+\Delta u_{j+1}H)_0.
\]

Substituting into the expression for $\Delta G_{j+2}$ and using $u_0=\tilde\alpha r$ and \eqref{mean-source-differences} gives
\[
 \Delta G_{j+2}
 =-m\tilde\alpha\partial_r\{r(u_1h+\Delta u_{j+1}H)_0\}
 =-m\tilde\alpha r\,\Delta F_{j+2}=0.
\]
\end{enumerate}

\end{proof}

\begin{proof}[Proof of Proposition~\ref{prop:higher-euler-solvability}]
The identity $F_2=G_2=0$ verifies the two second-order compatibility conditions. For $j\ge3$, compute $F_j,G_j$ from the provisional profiles already constructed and use \eqref{zero-mode-selection} to correct the zero modes of order $j-2$. By Lemma~\ref{lem:profile-two-order-triangularity} the equations at order $j-1$ remain solvable, and recomputing the profiles leaves $F_j,G_j$ unchanged. Hence \eqref{higher-euler-periodic-integrals} holds. Take zero-mean angular primitives, add the prescribed velocity and temperature means, and use the mass integral to determine the radial integration constant. The positive lower bound for the leading density and the gap $\gamma R\tilde\beta_m-m\tilde\alpha_m^2r^2\ge\sigma_*$ give uniform elliptic estimates. By \eqref{first-euler-coercive} and \eqref{higher-euler-source-derivative-count},
\[
 \|H_e^{(j)}\|_{H^{s+2}(\Omega)}
 \le C_s\bigl(\|r^{-2}F_e^{(j)}\|_{H^s(\Omega)}
              +\|H_b\|_{H^{s+2}(\mathbb T)}\bigr).
\]
The recovery formulas give $H^{s+1}$ bounds for the physical profiles. Radial Poisson estimates control the means selected by \eqref{zero-mode-radial-inverse}.

By \eqref{lm-prof:class} and the Cartesian momentum equation in \eqref{higher-euler-five-equations}, the recovered velocity, temperature, and density give
\begin{equation}\label{higher-euler-dynamic-gradient}
\begin{aligned}
 \nabla\Pi_j={}&\boldsymbol F
 -\rho_e^{(0)}\bigl\{(\boldsymbol u_e^{(0)}\cdot\nabla)\boldsymbol u_e^{(j)}
                   +(\boldsymbol u_e^{(j)}\cdot\nabla)\boldsymbol u_e^{(0)}\bigr\}\\
 &-\rho_e^{(j)}(\boldsymbol u_e^{(0)}\cdot\nabla)\boldsymbol u_e^{(0)} ,
\end{aligned}
\end{equation}
where $\boldsymbol F$ is the lower-order momentum source in \eqref{euler-flux-source-formula}. For $j=1$ we take $\boldsymbol F=0$. This identity and the zero-mean condition on $\Pi_j$ give $\|\nabla\Pi_j\|_{H^s}+\|\Pi_j\|_{H^{s+1}}\le C_{j,s}\delta$, which proves the proposition.
\end{proof}

Combining these two steps gives a recursive construction of the Euler and Prandtl profiles and estimates for their dependence on the parameter.
\begin{proposition}\label{higher-profile-recursion}
For fixed nonnegative integers $N,s$, the construction gives smooth profiles. Uniformly in $\epsilon,m,n$, there are constants $\eta>0$ and $C_{N,s}>0$ such that, for $m,n\in[0,1]$,

\begin{align*}
 &\sum_{j=1}^{N+1}\Bigl\{
   \|(\boldsymbol u_{e,m}^{(j)},\rho_{e,m}^{(j)},
        {\tau_{e,m}^{(j)},\Pi_{j,m}})\|_{H^s(\Omega)}
       +|P_{j,m}|\Bigr\}\\
 &\quad+{\sum_{j=0}^{N}
    \left\|e^{-\eta Y}\left(\rho_{p,m}^{(j)},u_{p,m}^{(j)},
         v_{p,m}^{(j+1)},\tau_{p,m}^{(j)},\frac{p_{p,m}^{(j+1)}}m\right)
             \right\|_{H^s(\mathbb T\times\mathbb R_-)}}\\
 &\quad+\sum_{j=1}^{N}(|a_{j,m}|+|b_{j,m}|)
 \le C_{N,s}\delta.
\end{align*}
{
\begin{align*}
 &\sum_{j=1}^{N+1}\Bigl\{
   \|\boldsymbol u_{e,m}^{(j)}-\boldsymbol u_{e,n}^{(j)}\|_{H^s(\Omega)}
   +\|\rho_{e,m}^{(j)}-\rho_{e,n}^{(j)}\|_{H^s(\Omega)}\\
 &\hspace{28mm}
   +\|\tau_{e,m}^{(j)}-\tau_{e,n}^{(j)}\|_{H^s(\Omega)}
   {+\|\Pi_{j,m}-\Pi_{j,n}\|_{H^s(\Omega)}
   +|P_{j,m}-P_{j,n}|}\Bigr\}\\
 &\quad+\sum_{j=0}^{N}\Bigl\{
   \|e^{-\eta Y}(u_{p,m}^{(j)}-u_{p,n}^{(j)})\|_{H^s(\mathbb T\times\mathbb R_-)}\\
 &\hspace{28mm}
   +\|e^{-\eta Y}(\rho_{p,m}^{(j)}-\rho_{p,n}^{(j)})\|_{H^s(\mathbb T\times\mathbb R_-)}\\
 &\hspace{28mm}
   +\|e^{-\eta Y}(\tau_{p,m}^{(j)}-\tau_{p,n}^{(j)})\|_{H^s(\mathbb T\times\mathbb R_-)}\\
 &\hspace{28mm}
   +\|e^{-\eta Y}(v_{p,m}^{(j+1)}-v_{p,n}^{(j+1)})\|_{H^s(\mathbb T\times\mathbb R_-)}\\
 &\hspace{28mm}
   {+\left\|e^{-\eta Y}
       \left(\frac{p_{p,m}^{(j+1)}}m-\frac{p_{p,n}^{(j+1)}}n\right)
                              \right\|_{H^s(\mathbb T\times\mathbb R_-)}}
       \Bigr\}\\
 &\quad+\sum_{j=1}^{N}
       (|a_{j,m}-a_{j,n}|+|b_{j,m}-b_{j,n}|)
 \le C_{N,s}|m-n|.
\end{align*}
}

\end{proposition}

\begin{proof}
At each step, use the normal trace and mass data from the current layer to solve the auxiliary Euler equations of order $j+1$. Then \eqref{zero-mode-radial-inverse} determines the radial zero modes of order $j$. For $j=1$ we verified compatibility of the auxiliary equations directly. For $j\ge2$ it follows from the zero modes already selected at order $j-1$. Let $\Delta$ denote the change due to this radial correction. The wall values $a_j,b_j$ remain fixed, and $\Delta p_e^{(j)}(1)=R\tilde\beta\,\Delta\rho_e^{(j)}(1)$. The pressure scaling in \eqref{higher-far-field-linear-system} gives, in the $Y$ coordinate,
\begin{equation}\label{higher-pressure-dilation}
\begin{aligned}
 \Delta u_p^{(j)}
 &=\frac{\Delta p_e^{(j)}(1)}{2p_e^{(0)}(1)}
                         Y\bar u_{p,Y}^{(0)},&
 \Delta\tau_p^{(j)}
 &=\frac{\Delta p_e^{(j)}(1)}{2p_e^{(0)}(1)}
                         Y\bar\tau_{p,Y}^{(0)},\\
 \Delta\rho_p^{(j)}
 &=\frac{\Delta p_e^{(j)}(1)}{2p_e^{(0)}(1)}
                    \{2\rho_p^{(0)}+Y\rho_{p,Y}^{(0)}\},&
 {\Delta v_p^{(j+1)}+\Delta v_e^{(j+1)}(\theta,1)}
 &=\frac{\Delta p_e^{(j)}(1)}{2p_e^{(0)}(1)}
                    \{Y\bar v_{p,Y}^{(1)}-\bar v_p^{(1)}\}.
\end{aligned}
\end{equation}
The tangential velocity and temperature increments vanish both at the wall and at infinity. Taking the far-field value of the normal velocity and using $\int_{-\infty}^0Y\rho_{p,Y}^{(0)}\,dY=-\int_{-\infty}^0\rho_p^{(0)}\,dY$ gives the flux and mass increments at the next order,
\begin{equation}\label{higher-pressure-mass-change}
\begin{aligned}
 \Delta H_e^{(j+1)}(\theta,1)
 &=\rho_e^{(0)}(1)\Delta v_e^{(j+1)}(\theta,1)
                     +\Delta\rho_e^{(j)}(1)v_e^{(1)}(\theta,1)\\
 &=\frac{\Delta p_e^{(j)}(1)}{2p_e^{(0)}(1)}
                              H_e^{(1)}(\theta,1),\\
 \int_0^1\Delta\rho_{e0}^{(j+1)}r\,dr
 &=-\frac{\Delta p_e^{(j)}(1)}{2p_e^{(0)}(1)}
                              \int_{-\infty}^0\rho_{p0}^{(0)}\,dY .
\end{aligned}
\end{equation}
The updated flux trace still has zero angular mean. After we solve the Euler equations of order $j+1$ again, Lemma~\ref{lem:profile-two-order-triangularity} gives $\Delta F_{j+2}=\Delta G_{j+2}=0$. Thus the zero modes selected at order $j$ still satisfy the compatibility conditions at order $j+2$. The layer increments above are bounded by $C|\Delta p_e^{(j)}(1)|\delta$ after the corresponding far-field value is subtracted from the normal velocity.

We first prove bounds uniform in $m$ by induction on the profile order, starting with the leading profiles. For a fixed order $N$, to estimate the $H^s$ norm, we retain at lower orders the extra derivatives required by each inverse estimate. We control the polynomial factors in the wall Taylor expansions and changes of variables by
\[
 \|e^{-\sigma Y}Y^k z\|_{H^s}
 \le C_{k,s,\sigma}\|e^{-2\sigma Y}z\|_{H^s},
 \qquad k\in\mathbb Z_{\ge0},\quad Y\le0,
\]
and each step requires only finitely many derivatives and weight reductions. Let $\eta$ be the smallest of the resulting exponents. For the normal velocity we first subtract the matching far-field value. The induction bounds on the lower-order profiles and the estimate of Proposition~\ref{prop:higher-euler-solvability} for the provisional Euler solution give $E_{j,\ell}\le C_{j,\ell}\delta$. Substituting into Proposition~\ref{linearized-prandtl-profile} and \eqref{higher-prandtl-pressure-bound} and estimating the corrected means by \eqref{zero-mode-radial-inverse} gives the uniform bound at this order.

We next prove the difference estimate of order $|m-n|$. Fix $m,n>0$. Proposition~\ref{prop:leading-mach-convergence} gives the leading profile differences, and the lower-order sources in the first-order Euler equations vanish. Suppose the differences of all lower-order profiles are bounded by $C|m-n|$. Subtracting gives
\[
 L_m(H_{e,m}^{(j)}-H_{e,n}^{(j)})
 =(F_{e,m}^{(j)}-F_{e,n}^{(j)})_{\neq}
   +(L_n-L_m)H_{e,n}^{(j)} .
\]
In Cartesian coordinates, the differences of products in \eqref{euler-flux-source-formula}, the leading coefficient differences, and the flux trace difference from the preceding layer give
\begin{align*}
 &\|r^{-2}(F_{e,m}^{(j)}-F_{e,n}^{(j)})_{\neq}\|_{H^s(\Omega)}
 +\|r^{-2}(L_n-L_m)H_{e,n}^{(j)}\|_{H^s(\Omega)}\\
 &\qquad+\|(H_{e,m}^{(j)}-H_{e,n}^{(j)})(\cdot,1)\|_{H^{s+2}(\mathbb T)}
 \le C_{j,s}|m-n|.
\end{align*}
The uniform subsonic gap gives an $H^{s+2}$ bound for the flux difference. Subtracting \eqref{higher-euler-normal-recovery}--\eqref{higher-euler-scalar-zero-mode-recovery} and \eqref{profile-mass-normalization} for the two parameters gives the differences of the provisional Euler profiles. Subtracting \eqref{higher-euler-dynamic-gradient} and using the zero-mean condition gives the difference estimate for $\Pi_j$.
Thus the differences of the current provisional Euler data and of the lower-order profiles are all $O(|m-n|)$. Proposition~\ref{linearized-prandtl-profile} then gives difference estimates for the current Prandtl profiles, the two far-field constants, and the normal flux trace at the next order.

With the provisional zero modes at order $j$ and the normal trace and mass data supplied by the current Prandtl layer, apply the preceding flux difference equation at order $j+1$. By the recovery formulas, the $H^s$ difference of the two provisional Euler profiles is bounded by $C_{j,s}|m-n|$. Taking differences in \eqref{zero-mode-selection} gives
\[
\begin{aligned}
 \mu\left(r\partial_r^2+\partial_r-\frac1r\right)
       (u_{e0,m}^{(j)}-u_{e0,n}^{(j)})
 &=F_{j+2,m}-F_{j+2,n},\\
 \kappa\partial_r\left[r\partial_r
       (\tau_{e0,m}^{(j)}-\tau_{e0,n}^{(j)})\right]
 &=G_{j+2,m}-G_{j+2,n}.
\end{aligned}
\]
The wall values are $a_{j,m}-a_{j,n}$ and $b_{j,m}-b_{j,n}$, respectively; the solution is smooth at the center. Substituting the provisional profiles at these two orders into $F_{j+2},G_{j+2}$ and taking differences term by term gives
\[
 \left\|\frac{F_{j+2,m}-F_{j+2,n}}r\boldsymbol e_\theta\right\|_{H^s(\Omega)}
 +\left\|\frac{G_{j+2,m}-G_{j+2,n}}r\right\|_{H^s(\Omega)}
 \le C_{j,s}|m-n|.
\]
By \eqref{zero-mode-radial-inverse} and the difference estimates for the wall values,
\[
\begin{aligned}
 &\|(u_{e0,m}^{(j)}-u_{e0,n}^{(j)})\boldsymbol e_\theta\|_{H^{s+2}(\Omega)}
 +\|\tau_{e0,m}^{(j)}-\tau_{e0,n}^{(j)}\|_{H^{s+2}(\Omega)}\\
 &\qquad\le C_{j,s}|m-n|.
\end{aligned}
\]
Equations \eqref{higher-euler-scalar-zero-mode-recovery} and \eqref{profile-mass-normalization} control the differences of the pressure and density zero modes.
Use \eqref{higher-pressure-dilation}--\eqref{higher-pressure-mass-change} to update the normal flux trace and the mass condition.
With the updated normal traces as boundary values, subtract the two Euler flux equations of order $j+1$ once more. Applying Proposition~\ref{linearized-prandtl-profile} to the updated data gives the parameter difference bounds for the current matched layer and for $p_p^{(j+1)}/m$.

Equation \eqref{lm-prof:class} gives the physical Euler pressure. Multiplying the integral formula from the normal momentum equation by $m$ gives the physical layer pressure.
The difference estimates give a limit for every profile as $m\to0$. Letting $n\to0$ gives both estimates in the proposition at the endpoint. Passing to the limit in the profile equations, the matching conditions, and the mass condition gives the corresponding zero Mach number profiles.

\end{proof}

\subsection{Composite approximation and residuals}

{\red For the higher-order correction to the continuity equation, we follow \cite[Appendix~B]{FGLT2023} and apply the correction to the mass flux.}{\blue For the higher-order correction to the continuity equation, we follow \cite[Appendix~B]{FGLT2023} and apply the correction to the mass flux rather than to the velocity. The reason is simple: changing the velocity pointwise would disturb the boundary data, whereas the mass flux can be adjusted through a divergence-free right inverse that leaves the wall trace untouched.} With the cutoff $\chi$ fixed above, write
\begin{equation}\label{finite-composite-coefficient}
\begin{aligned}
 (\rho_\chi^{(n)},u_\chi^{(n)},\tau_\chi^{(n)},p_\chi^{(n)})
 &=(\rho_e^{(n)},u_e^{(n)},\tau_e^{(n)},p_e^{(n)})
   +\chi(\rho_p^{(n)},u_p^{(n)},\tau_p^{(n)},p_p^{(n)}),\\
 v_\chi^{(n+1)}&=v_e^{(n+1)}+\chi v_p^{(n+1)}.
\end{aligned}
\end{equation}
The inner profiles are evaluated at $(\theta,Y)$ with $Y=(r-1)/\epsilon$, and $(\cdot)_P$ denotes their Prandtl part. By Proposition~\ref{higher-profile-recursion}, for any fixed finite set of orders,
\begin{equation}\label{lem:composite-coefficient-bounds}
 \left|\partial_\theta^a\partial_r^b
 (u_\chi^{(n)},\rho_\chi^{(n)},\tau_\chi^{(n)},p_\chi^{(n)},v_\chi^{(n+1)})_P\right|
 \le C_{n,a,b}\delta\epsilon^{-b}e^{-c(1-r)/\epsilon}.
\end{equation}
For each Prandtl correction $z$, Proposition~\ref{higher-profile-recursion} bounds its derivatives through order $s$ in an exponentially weighted $L^2$ norm. A change of variables gives
{
\begin{equation}\label{profile-layer-scaling}
 \|\epsilon^n\chi z(\theta,(r-1)/\epsilon)\|_{H^s(\Omega)}
 \le C_s\epsilon^{n+1/2-s}
       \|z\|_{H^s(\mathbb T\times\mathbb R_-)},
 \qquad s\in\mathbb Z_{\ge0}.
\end{equation}
}

First define the temperature and the uncorrected density and velocity by
\[
\begin{aligned}
 \tau^a&=\sum_{n=0}^K\epsilon^n\tau_\chi^{(n)},\qquad
 \rho_K=\sum_{n=0}^K\epsilon^n\rho_\chi^{(n)},\\
 \boldsymbol u_K
 &=\sum_{n=0}^K\epsilon^n u_\chi^{(n)}\boldsymbol e_\theta
  +\sum_{n=1}^{K+1}\epsilon^n v_\chi^{(n)}\boldsymbol e_r\\
 &\quad+\epsilon^{K+1}(1-\chi)u_e^{(K+1)}\boldsymbol e_\theta.
\end{aligned}
\]
The last term completes the Euler velocity of order $K+1$ near the center and vanishes near the wall. Normal matching at the final order gives
\[
 v_e^{(K+1)}(\theta,1)+v_p^{(K+1)}(\theta,0)=0,\qquad
 \boldsymbol u_K|_{\partial\Omega}
 =\{\alpha+\delta f(\theta)\}\boldsymbol e_\theta .
\]

Set
\[
 p_K(\theta,r)=\sum_{j=0}^K\epsilon^j p_e^{(j)}(\theta,r)
       +\chi(r)\sum_{j=1}^{K+1}\epsilon^j p_p^{(j)}(\theta,Y).
\]
Define
\begin{equation}\label{state-law-endpoint}
{\begin{aligned}
 C_M&=\frac{M-\int_0^1\int_{\mathbb T}p_K/(R\tau^a)\,r\,d\theta\,dr}
 {\epsilon^{K+1}\int_0^1\int_{\mathbb T}(R\tau^a)^{-1}\,r\,d\theta\,dr},\\
 p^a&=p_K+\epsilon^{K+1}C_M,\qquad
 \rho^a=\frac{p^a}{R\tau^a}.
\end{aligned}}
\end{equation}
The profile bounds and positivity of the leading profiles give $|C_M|\le C_K\delta$ and
\begin{equation}\label{finite-thermodynamic-positivity}
 \rho^a\ge c_*,\qquad \tau^a\ge c_*,\qquad p^a\ge c_*.
\end{equation}
{\red The pressure correction is constant in space, so}{\blue The pressure correction is constant in space, so adding it changes neither the momentum nor the temperature equation; it only adjusts the density through the state law, which is exactly what is needed to meet the mass constraint. Moreover,}
\begin{equation}\label{lm-prof:pressure-gradient}
{\begin{aligned}
 P^a&=\frac1{|\Omega|}\int_0^1\int_{\mathbb T}p^a r\,d\theta\,dr,\\
 \Pi^a&=\frac{p_K-|\Omega|^{-1}\int_0^1\int_{\mathbb T}p_K r\,d\theta\,dr}{m},\\
 \nabla p^a&=m\nabla\Pi^a,\qquad
 \int_0^1\int_{\mathbb T}\Pi^a r\,d\theta\,dr=0.
\end{aligned}}
\end{equation}
Here we use $p_e^{(j)}=P_j+m\Pi_j$ and the integral formula for $p_p^{(j)}/m$ to eliminate the spatial constants and cancel $m$. At $m=0$ the resulting finite sum defines $\Pi^a$.

Let $\mathfrak B_\Omega$ be the Bogovskii operator constructed in \cite[Chapter III, Section 3]{Galdi2011NS}. By \cite[Theorem~3.1, Eq.~(23)]{DanchinMucha2013Divergence}, this single operator satisfies the following estimates for mean-zero $h\in H^s(\Omega)$ at all the nonnegative integer orders $s$ used below.
\[
\begin{gathered}
 \operatorname{div}\mathfrak B_\Omega h=h,\qquad
 \mathfrak B_\Omega h|_{\partial\Omega}=0,\\
 \|\mathfrak B_\Omega h\|_{H^{s+1}}\le C_s\|h\|_{H^s},
 \qquad {\int_0^1\int_{\mathbb T}} h{\,r\,d\theta\,dr}=0.
\end{gathered}
\]
Set $g_K=\operatorname{div}(\rho^a\boldsymbol u_K)$. The wall condition gives ${\int_0^1\int_{\mathbb T}} g_K{\,r\,d\theta\,dr}=0$. Define the approximate velocity and its tangential and normal components by
\begin{equation}\label{exact-composite-mass-flux}
\begin{aligned}
 \boldsymbol u^a&:=\boldsymbol u_K-\frac{\mathfrak B_\Omega g_K}{\rho^a},\\
 \boldsymbol u^a&=u^a\boldsymbol e_\theta+v^a\boldsymbol e_r.
\end{aligned}
\end{equation}

These definitions give
\begin{equation}\label{approximate-exact-mass}
 \operatorname{div}(\rho^a\boldsymbol u^a)=0,\qquad
 p^a=R\rho^a\tau^a,\qquad {\int_0^1\int_{\mathbb T}}\rho^a{\,r\,d\theta\,dr}=M,
\end{equation}
and preserve the velocity and temperature at the wall. Define the momentum and internal energy residuals by
\begin{align}
 \boldsymbol R_u^a=R_{u^a}\boldsymbol e_\theta+R_{v^a}\boldsymbol e_r
 :={}&\rho^a\boldsymbol u^a\cdot\nabla\boldsymbol u^a+\nabla\Pi^a
 -\epsilon^2\{\mu\Delta\boldsymbol u^a
       +(\lambda+\mu)\nabla\operatorname{div}\boldsymbol u^a\},
 \label{eq:approximate-momentum-residual}\\
 R_{\tau^a}:={}&C_v\rho^a\boldsymbol u^a\cdot\nabla\tau^a
 +p^a\operatorname{div}\boldsymbol u^a-\kappa\epsilon^2\Delta\tau^a
 -2m\mu\epsilon^2|\bS(\boldsymbol u^a)|^2
 -m\lambda\epsilon^2|\operatorname{div}\boldsymbol u^a|^2 .
 \label{eq:approximate-temperature-residual}
\end{align}
We use the same $\chi,K,\mathfrak B_\Omega$ for all parameter values.

\begin{proposition}\label{lm-prof:exact}
For each integer $L\ge1$, choose $K\ge L+12$. The approximate solution constructed above then satisfies
\begin{equation}\label{profile-exactification-bound}
 \|\boldsymbol u^a-\boldsymbol u_K\|_{H^3}
 +\|\rho^a-\rho_K\|_{H^2}+\|p^a-p_K\|_{H^2}
 \le C_K\delta\epsilon^{K-5}.
\end{equation}
{
\begin{equation}\label{profile-exactification-C4}
 \|\boldsymbol u^a-\boldsymbol u_K\|_{W^{4,\infty}}
 +\|\rho^a-\rho_K\|_{W^{4,\infty}}
 \le C_K\delta\epsilon^{K-11}.
\end{equation}
}
For $m,n\in[0,1]$,
\begin{align}
 &\|({{\rho_{m}^a}}-{{\rho_{n}^a}},{{\boldsymbol u_{m}^a}}-{{\boldsymbol u_{n}^a}},
 {{\tau_{m}^a}}-{{\tau_{n}^a}},\Pi_m^a-\Pi_n^a)\|_{L^\infty}\notag\\
 &\qquad+|P_m^a-P_n^a|\le C_K|m-n|,\label{lm-composite-parameter-Linfty}\\
 &\|({{\rho_{m}^a}}-{{\rho_{n}^a}},{{\boldsymbol u_{m}^a}}-{{\boldsymbol u_{n}^a}},
 {{\tau_{m}^a}}-{{\tau_{n}^a}},\Pi_m^a-\Pi_n^a)\|_{H^s}\notag\\
 &\qquad+|P_m^a-P_n^a|\le C_{K,s}|m-n|{\epsilon^{-2s-4}},\label{lm-composite-parameter-Hs}\\
 &\|(\boldsymbol R_{u,m}^a,R_{\tau^a,m})\|_{H^2}
 \le {C_K}\epsilon^L,\notag\\
 &\|(\boldsymbol R_{u,m}^a-\boldsymbol R_{u,n}^a,
 R_{\tau^a,m}-R_{\tau^a,n})\|_{H^2}
 \le {C_K}|m-n|\epsilon^L.\label{lm-parameter-residual-H2}
\end{align}
Here $s$ is a fixed nonnegative integer. The corresponding absolute $H^s$ bound is $C_{K,s}\epsilon^{-2s-4}$. The reciprocals $({{\rho_{m}^a}})^{-1},({{\tau_{m}^a}})^{-1}$ satisfy the same absolute and difference bounds, with constants independent of $m,n,\epsilon$. Moreover,
\begin{equation}\label{exact-composite-positivity}
 (C_v+R)\rho^e-R\rho^a\ge c_*,
 \qquad \gamma R\tau^a-m|\boldsymbol u^a|^2\ge \sigma_*/2.
\end{equation}
\end{proposition}

\begin{proof}
Proposition~\ref{higher-profile-recursion} and \eqref{profile-layer-scaling} give the bounds and parameter difference estimates for the uncorrected finite sums. It remains to estimate the corrections and residuals.

Subtracting the mass identities in \eqref{state-law-endpoint} gives
\[
\begin{aligned}
 &\epsilon^{K+1}|C_M(m)-C_M(n)|
                 {\int_0^1\int_{\mathbb T}}(R{{\tau_{m}^a}})^{-1}{\,r\,d\theta\,dr}\\
 &\quad\le
 \left|{\int_0^1\int_{\mathbb T}}\left(\frac{p_{K,m}}{R{{\tau_{m}^a}}}
                      -\frac{p_{K,n}}{R{{\tau_{n}^a}}}\right){\,r\,d\theta\,dr}\right|\\
 &\qquad\quad+\epsilon^{K+1}|C_M(n)|
       {\int_0^1\int_{\mathbb T}}\left|(R{{\tau_{m}^a}})^{-1}
                       -(R{{\tau_{n}^a}})^{-1}\right|{\,r\,d\theta\,dr}\\
 &\quad\le C_K|m-n|\epsilon^{K+1}.
\end{aligned}
\]
In the wall region, expand the Euler coefficients in each of the two quotients of the form $p_K/(R\tau^a)$ about the wall. The equation of state at each order gives the coefficients of $\rho_K$. The layers are exponentially small in the cutoff transition region. Mass matching cancels all terms in the integral through order $K$, so only differences of order $K+1$ and higher remain in the first integral. Since ${\int_0^1\int_{\mathbb T}}(R{{\tau_{m}^a}})^{-1}{\,r\,d\theta\,dr}\ge c>0$,
\[
 |C_M(m)-C_M(n)|\le C_K|m-n|.
\]

By the identity
\[
 {{\rho_{m}^a}}-\rho_{K,m}
 =\frac{p_{K,m}-R\rho_{K,m}{{\tau_{m}^a}}+\epsilon^{K+1}C_M(m)}
        {R{{\tau_{m}^a}}},
\]
we may expand the Euler coefficients about the wall where $\chi=1$ and use the equation of state to cancel the terms through order $K$. On $r\le1/2$, the pure Euler remainder starts at $\epsilon^{K+1}$, and we take its derivatives in Cartesian coordinates. In the cutoff transition region, the layer products arising from $\chi(1-\chi)$ and their derivatives of any fixed order are exponentially small. Thus
\[
 \left\|\partial_\theta^\ell\partial_r^b
       (p_{K,m}-R\rho_{K,m}\tau_m^a)\right\|_\infty
 \le C_K\delta\epsilon^{K+1-b},
 \qquad 0\le\ell+b\le{6}.
\]
By Proposition~\ref{higher-profile-recursion}, taking differences of the remaining products term by term gives
\[
 \left\|\partial_\theta^\ell\partial_r^b
 \bigl[(p_{K,m}-R\rho_{K,m}\tau_m^a)
      -(p_{K,n}-R\rho_{K,n}\tau_n^a)\bigr]\right\|_\infty
 \le C_K|m-n|\epsilon^{K+1-b},\qquad 0\le\ell+b\le{6} .
\]
Apply the Leibniz rule to the density correction formula. The temperature is bounded away from zero. Derivatives of its reciprocal of order $i$ are $O(\epsilon^{-i})$, and the corresponding parameter differences are $O(|m-n|\epsilon^{-i})$. The preceding two estimates give, for $0\le q\le6$,
{\begin{align*}
 &\|\rho_m^a-\rho_{K,m}\|_{W^{q,\infty}(\Omega)}
       \le C_K\delta\epsilon^{K+1-q},\\
 &\|(\rho_m^a-\rho_{K,m})-(\rho_n^a-\rho_{K,n})\|_{W^{q,\infty}(\Omega)}
       \le C_K|m-n|\epsilon^{K+1-q}.
\end{align*}}
The pressure correction is bounded by $C_K\delta\epsilon^{K+1}$ and its parameter difference by $C_K|m-n|\epsilon^{K+1}$. It leaves $\nabla\Pi^a$ unchanged.

By the definition of the mass flux,
\[
 g_K=\operatorname{div}(\rho_K\boldsymbol u_K)
       +\operatorname{div}\bigl((\rho^a-\rho_K)\boldsymbol u_K\bigr).
\]
In the first term, we use the continuity equation at each order to cancel terms. In the wall layer, the final normal velocity term carries a factor $\epsilon^{K+1}$ and, after at most $s+1$ normal derivatives, remains $O(\delta\epsilon^{K-s})$. Near the center the tangential and normal coefficients combine to give the full smooth Euler velocity. In the second term, if $q$ derivatives fall on the density difference, at most $s+1-q$ fall on the velocity, so the power in the product is $\epsilon^{K+1-q}\epsilon^{-(s+1-q)}=\epsilon^{K-s}$. Distributing the derivatives in the same way in the difference of the two mass fluxes gives
\[
 \|g_{K,m}\|_{H^s}\le C_K\delta\epsilon^{K-s},\qquad
 \|g_{K,m}-g_{K,n}\|_{H^s}\le C_K|m-n|\epsilon^{K-s},
 \qquad {2\le s\le5}.
\]
The difference of the corrections is
\[
\begin{aligned}
 &({{\boldsymbol u_{m}^a}}-\boldsymbol u_{K,m})
  -({{\boldsymbol u_{n}^a}}-\boldsymbol u_{K,n})\\
 &=-\frac1{{{\rho_{m}^a}}}\mathfrak B_\Omega(g_{K,m}-g_{K,n})
   -\left(\frac1{{{\rho_{m}^a}}}-\frac1{{{\rho_{n}^a}}}\right)
       \mathfrak B_\Omega g_{K,n}.
\end{aligned}
\]
By $({{\rho_{m}^a}})^{-1}=R{{\tau_{m}^a}}/p_m^a$ and the derivative bounds for the finite sums,
\begin{align*}
 &\|({{\rho_{m}^a}})^{-1}\|_{H^{s+1}}\le C_K\epsilon^{-s-1},\\
 &\|({{\rho_{m}^a}})^{-1}-({{\rho_{n}^a}})^{-1}\|_{H^{s+1}}
 \le C_K|m-n|\epsilon^{-s-1}.
\end{align*}
Combining this with the bound for $\mathfrak B_\Omega$ gives
\begin{align*}
 &\|{{\boldsymbol u_{m}^a}}-\boldsymbol u_{K,m}\|_{H^{s+1}}
       \le C_K\delta\epsilon^{K-2s-1},\\
 &\|({{\boldsymbol u_{m}^a}}-\boldsymbol u_{K,m})
       -({{\boldsymbol u_{n}^a}}-\boldsymbol u_{K,n})\|_{H^{s+1}}
       \le C_K|m-n|\epsilon^{K-2s-1},\qquad {2\le s\le5}.
\end{align*}
Taking $s=2$ gives \eqref{profile-exactification-bound}, and Sobolev embedding gives the $L^\infty$ difference estimate for the composite velocity. The finite sums and the equation of state give the other components directly. For $\Pi^a$, use the finite sum in \eqref{lm-prof:pressure-gradient} after canceling $m$. This proves \eqref{lm-composite-parameter-Linfty}.

Taking $s=5$ and using $H^6(\Omega)\hookrightarrow W^{4,\infty}(\Omega)$ together with the density correction bounds gives \eqref{profile-exactification-C4}. Since $K\ge13$, the velocity correction $\boldsymbol u^a-\boldsymbol u_K$, the density correction $\rho^a-\rho_K$, and their derivatives through order four are $O(\epsilon\delta)$ and can be included in the Euler parts of the composite coefficients.

For general $s\ge1$, the $W^{s,\infty}$ norms of the uncorrected fields and of the reciprocal density are bounded by $C_{K,s}\epsilon^{-s}$. The bounds for their differences have an additional factor $|m-n|$.
Combining $\mathfrak B_\Omega:H^{s-1}\to H^s$ with
$g_{K,m}=\operatorname{div}({{\rho_{m}^a}}\boldsymbol u_{K,m})$ gives \eqref{lm-composite-parameter-Hs}. The same argument applies to the reciprocal temperature.

Finally, we estimate the residuals. The profile equations cancel the lower-order coefficients in the uncorrected finite sums. In the inner region we subtract the Taylor terms of the pure Euler profiles at the wall. The equations are at most second order, and the $H^2$ norm requires two more derivatives. Thus the uncorrected residuals and their parameter differences are bounded by
\[
 C_K\epsilon^{K-4},\qquad C_K|m-n|\epsilon^{K-4}
\]
respectively. The common exponential decay absorbs the Taylor polynomials, and the cutoff tails are bounded by arbitrarily high powers of the small parameter. Subtracting the residuals before and after correction and applying the product estimates gives
\[
 C_K\epsilon^{-5}\left(
 \|{{\boldsymbol u_{m}^a}}-\boldsymbol u_{K,m}\|_{H^4}
 +\|{{\rho_{m}^a}}-\rho_{K,m}\|_{H^2}
 +\epsilon^{K+1}|C_M(m)|\right)
 \le C_K\epsilon^{K-12}.
\]
Take parameter differences in the products involving the corrections. For differences of the corrections use the preceding estimates, and for coefficient differences use the $W^{s,\infty}$ bounds on the finite sums and the corresponding difference estimates. Including the uncorrected residuals gives
\[
 \begin{aligned}
 &\|(\boldsymbol R_{u,m}^a-\boldsymbol R_{u,n}^a,
             R_{\tau^a,m}-R_{\tau^a,n})\|_{H^2}\\
 &\quad\le C_K|m-n|\epsilon^{K-4}
       +C_K\epsilon^{-5}|m-n|
                    (\epsilon^{K-7}+\epsilon^{K-1}+\epsilon^{K+1})
       +C_K|m-n|\epsilon^{K-12}\\
 &\quad\le C_K|m-n|\epsilon^{K-12}.
 \end{aligned}
\]
The three terms in parentheses correspond to differences in the velocity, density, and constant pressure corrections, respectively. The last term comes from coefficient differences multiplied by corrections, including the explicit parameter difference in the viscous heating term. Taking $K\ge L+12$ gives \eqref{lm-parameter-residual-H2}.

By the profile bounds and \eqref{profile-exactification-bound},
\[
 \|\rho^a-\rho^e\|_\infty+\|\tau^a-\tilde\beta\|_\infty
 +\|\boldsymbol u^a-u^e\boldsymbol e_\theta\|_\infty
 \le C(\delta+\epsilon).
\]
Combining this with positivity of the leading profiles and the uniform subsonic gap gives, for sufficiently small $\delta,\epsilon_0$,
\eqref{exact-composite-positivity}.
\end{proof}

\section{The remainder equations}\label{sec:remainder}

{\blue This section implements step (L2). Two features deserve attention. First, the mass equation is written in divergence form with a source $\boldsymbol F_\rho$: the composite approximation satisfies $\operatorname{div}(\rho^a\boldsymbol u^a)=0$ exactly, so $\boldsymbol F_\rho$ vanishes here, but it is kept because in the fixed-point argument of Section~\ref{sec:nonlinear-closure} it absorbs the frozen quadratic term $-\operatorname{div}(\rho\bar{\boldsymbol u})$. Second, the pressure increment is split as $p=\zeta+m\pi$ with mean-zero $\pi$, so that the momentum equation contains $\nabla\pi$ and remains meaningful at $m=0$.}

{\blue Throughout this section the approximate solution $(\rho^a,\boldsymbol u^a,\tau^a)$, the residuals $(\boldsymbol R_u,R_\tau,\boldsymbol F_\rho)$, and the remainder $(\rho,\boldsymbol u,\tau)$ all depend on the Mach parameter $m$; to simplify the notation we suppress the subscript $m$ together with the superscript $\epsilon$, and we restore them only where two parameters are compared, as in Section~\ref{sec:nonlinear-closure}.}

Fix $0<m\le1$, set $\bl u=u\bl e_\theta+v\bl e_r$, and write
\[
 (\rho^\e,\bl u^\e,\tau^\e)
   =(\rho^a,\bl u^a,\tau^a)+(\rho,\bl u,\tau).
\]
The equation of state gives
\begin{equation}\label{linear-pressure-increment}
 p^\e=p^a+p+R\rho\tau,\qquad p=R(\rho^a\tau+\tau^a\rho).
\end{equation}
Since $\nabla\cdot(\rho^a\bl u^a)=0$, the mass equation gives
\begin{equation}\label{cnspolarerror1}
 \nabla\cdot(\rho^a\bl u+\rho\bl u^a)=-\nabla\cdot(\rho\bl u).
\end{equation}
Subtracting the equations for the approximate solution from the momentum and internal energy equations and moving the residuals and nonlinear terms to the right-hand side gives the source terms
$\bl R_u=R_u\bl e_\theta+R_v\bl e_r$ and $R_\tau$, where
\begin{align}
 \bl R_u={}&-(R_{u^a}\bl e_\theta+R_{v^a}\bl e_r)
 -(\rho^a\bl u+\rho\bl u^a+\rho\bl u)\cdot\nabla\bl u
 -\rho\bl u\cdot\nabla\bl u^a-m^{-1}R\nabla(\rho\tau),
 \label{general-momentum-source}\\
 R_\tau={}&-R_{\tau^a}
 -C_v(\rho^a\bl u+\rho\bl u^a+\rho\bl u)\cdot\nabla\tau
 -C_v\rho\bl u\cdot\nabla\tau^a\nn\\
 &-p\nabla\cdot\bl u
 -R\rho\tau\nabla\cdot(\bl u^a+\bl u)
 +m\e^2\{2\mu|\bS(\bl u)|^2
       +\lambda|\nabla\cdot\bl u|^2\}.
 \label{general-temperature-source}
\end{align}

We now regard $\bl R_u,R_\tau$ and the mass flux source
$\boldsymbol F_\rho=F_\rho^\theta\boldsymbol e_\theta+F_\rho^r\boldsymbol e_r
\in H^3(\Omega)^2\cap H_0^1(\Omega)^2$ as given and consider the linear system
{\begin{align}
 &\nabla\cdot(\rho^a\bl u+\rho\bl u^a)=\nabla\cdot\boldsymbol F_\rho,
       \label{eq:dehg-mass}\\
 &\rho^a\bl u^a\cdot\nabla\bl u
    +(\rho^a\bl u+\rho\bl u^a)\cdot\nabla\bl u^a+m^{-1}\nabla p\notag\\[-2pt]
 &\qquad-\epsilon^2\{\mu\Delta\bl u+(\lambda+\mu)\nabla(\nabla\cdot\bl u)\}
       =\bl R_u, \label{eq:dehg-momentum}\\
 &C_v\{\rho^a\bl u^a\cdot\nabla\tau+(\rho^a\bl u+\rho\bl u^a)\cdot\nabla\tau^a\}
       +p^a\nabla\cdot\bl u+p\nabla\cdot\bl u^a\notag\\[-2pt]
 &\qquad-\epsilon^2\{\kappa\Delta\tau+4m\mu\bS(\bl u^a):\bS(\bl u)
       +2m\lambda(\nabla\cdot\bl u^a)(\nabla\cdot\bl u)\}=R_\tau.
       \label{eq:dehg-temperature}
\end{align}}

{\red In the iteration, for fixed $\bar{\boldsymbol u}\in H^3(\Omega)^2\cap H_0^1(\Omega)^2$,
the right-hand side of \eqref{eq:dehg-mass} has $\boldsymbol F_\rho$ replaced by $\boldsymbol F_\rho-\rho\bar{\boldsymbol u}$.}{\blue The following frozen version of the mass equation is the one used in the fixed point of Section~\ref{sec:nonlinear-closure}: for a fixed velocity field $\bar{\boldsymbol u}\in H^3(\Omega)^2\cap H_0^1(\Omega)^2$,
the mass-flux source $\boldsymbol F_\rho$ is simply replaced by $\boldsymbol F_\rho-\rho\bar{\boldsymbol u}$, so that at the fixed point, where $\bar{\boldsymbol u}=\boldsymbol u$, the exact nonlinear mass flux is restored.}
The remainders satisfy
\begin{equation}\label{eq:dehg-boundary-mass}
 (\bl u,\tau)|_{\partial\O}=0,\q {\int_{0}^1\int_{\mathbb T}}\rho{r\,d\theta\,dr}=0.
\end{equation}
{\blue Structurally, the linearized operator is a transport operator along the approximate flow $\rho^a\boldsymbol u^a$, with viscous and heat-conduction parts and a pressure coupling through the constraint \eqref{eq:dehg-mass}; the density carries no diffusive term and no boundary condition, and this absence is the main structural difficulty of all the estimates to follow.}

Let $0<\epsilon\le\epsilon_0\le1$ and $\delta\le\delta_*$.
Denote the viscous energy, the quantity controlled by the positivity estimate, and the higher-order energy by $\mathbb E_m,\mathbb P_m,\mathbb H_m$, respectively.

{
\begin{align}
 \mathbb E_m:={}&\epsilon^2\int_0^1\int_{\mathbb T}
    \bigl(|\nabla\boldsymbol u|^2+|\nabla\tau|^2\bigr)r\,d\theta\,dr\notag\\
 ={}&{\epsilon^2\int_0^1\int_{\mathbb T}
 \left\{r(u_r^2+v_r^2+\tau_r^2)
 +\frac{(u_\theta+v)^2+(v_\theta-u)^2+\tau_\theta^2}{r}\right\}\,d\theta\,dr,}
 \label{eq:dpp-first-energy}\\
 \mathbb P_m:={}&\int_0^1\int_{\mathbb T}
    \bigl\{|u_\theta|^2+|v_\theta|^2+|\tau_\theta|^2+|\rho_\theta|^2
          +|(\rho_m^e rv)_r|^2\notag\\
 &\hspace{35mm}+m^{-2}|\nabla p_\neq|^2
                +\epsilon^2|\nabla\rho|^2\bigr\}r\,d\theta\,dr.
 \label{eq:dehg-Pscript}
\end{align}
\begin{equation}\label{eq:dehg-high}
\begin{aligned}
 \mathbb H_m:={}&{\epsilon^4\int_0^1\int_{\mathbb T}|\nabla\partial_\theta(\boldsymbol u,\tau)|^2r\,d\theta\,dr}\\
 &+\epsilon^4\int_0^1\int_{\mathbb T}
       \bigl(|u_{rr}|^2+|(v_\neq)_{rr}|^2+|\tau_{rr}|^2\bigr)r^3\,d\theta\,dr\\
 &+\epsilon^6\int_0^1\int_{\mathbb T}
       \bigl(|\nabla^2(\boldsymbol u,\tau,\rho)|^2
                  +m^{-2}|\nabla^2p|^2\bigr)r\,d\theta\,dr.
\end{aligned}
\end{equation}
}

We also introduce the temperature mean
\begin{equation}\label{eq:temperature-mean-size}
 \mathbb M_m:=\epsilon\left|\int_0^1r\tau_0(r)\,dr\right|^2.
\end{equation}

In \eqref{eq:dehg-temperature}, we use the following identity in the term $p^a\operatorname{div}\boldsymbol u$.
\[
 \rho^a\operatorname{div}\boldsymbol u
 =\operatorname{div}\boldsymbol F_\rho-\boldsymbol u\cdot\nabla\rho^a
                         -\operatorname{div}(\rho\boldsymbol u^a).
\]
Using $p^a=R\rho^a\tau^a$ and $p=R(\rho^a\tau+\tau^a\rho)$, we obtain
{
\begin{equation}\label{lm-linear-enthalpy}
\begin{aligned}
 &C_p{\rho^a} {\boldsymbol u^a}\cdot\nabla \tau+C_p({\rho^a}\boldsymbol u+\rho {\boldsymbol u^a})\cdot\nabla {\tau^a}\\
 &\quad-{\boldsymbol u^a}\cdot\nabla p-\boldsymbol u\cdot\nabla p^a-\kappa\epsilon^2\Delta \tau\\
 &\quad-m\epsilon^2\bigl\{4\mu\bS(\boldsymbol u^a):\bS(\boldsymbol u)+2\lambda(\nabla\cdot\boldsymbol u^a)(\nabla\cdot\boldsymbol u)\bigr\}={R_\tau-R\tau^a\nabla\cdot\boldsymbol F_\rho},
\end{aligned}
\end{equation}
}
We measure the source terms by
\begin{equation}\label{eq:dehg-joint-data}
 {D_\epsilon^2=(\epsilon^{-4}+\delta_*^{-1})
 \left\{\|(\boldsymbol R_u,R_\tau)\|_{H^1}^2
              +\epsilon^{-4}\|\boldsymbol F_\rho\|_{H^3}^2\right\}.}
\end{equation}

We decompose the tangential velocity, density, and temperature as follows.
\[
 u^a=u_m^e+u_E^a+u_P^a,\qquad
 \rho^a=\rho_m^e+\rho_E^a+\rho_P^a,\qquad
 \tau^a=\tilde\beta_m+\tau_E^a+\tau_P^a .
\]
The subscript $E$ denotes the higher-order Euler terms and the corrections to the composite profiles, and $P$ denotes the truncated Prandtl terms.
When expanding products of coefficients, we assign every term containing a Prandtl factor to the component with subscript $P$.
By \eqref{lem:composite-coefficient-bounds} and \eqref{profile-exactification-C4}, for $j+k\le4$ and $N\ge2$ the following estimates hold uniformly for $0<m\le1$.
\begin{align}
 \|\partial_\theta^j\partial_r^k(u_E^a,\rho_E^a,\tau_E^a)\|_\infty
   &\le C\epsilon\delta, \label{eq:dehg-Euler-coefficient-class}\\
 |\partial_\theta^j\partial_r^k(u_P^a,\rho_P^a,\tau_P^a)|
   &\le C_{j,k,N}\delta\epsilon^{-k}
        \left(1+\frac{1-r}{\epsilon}\right)^{-N}.
       \label{eq:dehg-coefficient-class}
\end{align}
For the normal Prandtl velocity $v_P^a$, the second bound gains a factor of $\epsilon$. In particular,
\begin{equation}\label{eq:dpp-actual-profile-scaling}
 \|u_P^a\|_\infty+\epsilon\|(u_P^a)_r\|_\infty\le C\delta,\qquad
 \|v^a\|_\infty+\epsilon\|v^a_r\|_\infty\le C\epsilon\delta.
\end{equation}

On the support $r\ge1/2$ of the Prandtl coefficients, the boundary condition $v(\theta,1)=0$ and Hardy's inequality give
\begin{equation}\label{eq:dpp-decaying-layer-Hardy}
\begin{aligned}
 \epsilon^k\|(\partial_\theta^j\partial_r^k\rho_P^a)v\|_2
 &\le C\epsilon^k\|(1-r)\partial_\theta^j\partial_r^k\rho_P^a\|_\infty
   \left(\int_{1/2}^1\int_{\mathbb T}\left|\frac{v}{1-r}\right|^2r\,d\theta\,dr\right)^{1/2}\\
 &\le C\epsilon\delta\left(\int_0^1\int_{\mathbb T}|v_r|^2r\,d\theta\,dr\right)^{1/2}.
\end{aligned}
\end{equation}
The same estimate holds for $u,\tau$ and for the tangential derivatives of $u,v,\tau$.

Neither the density nor the pressure remainder has a prescribed wall value. For $h=\rho$ or $h=p$, write
\[
 h=h_\neq+\bigl(h_0-h_0(1)\bigr)+h_0(1).
\]
Applying the Poincar\'e and Hardy inequalities to the first two terms, respectively, and integrating the decay bound for the layer coefficient in the constant term, we obtain
\begin{equation}\label{lm-audit-layer-ledger}
\begin{aligned}
 \|(\partial_\theta^j\partial_r^k\rho_P^a)h\|_2
 &\le C\delta\biggl\{
 \epsilon^{-k}\left(\int_0^1\int_{\mathbb T}|h_\theta|^2r\,d\theta\,dr\right)^{1/2}\\
 &\qquad+\epsilon^{1-k}\left(\int_0^1\int_{\mathbb T}|(h_0)_r|^2r\,d\theta\,dr\right)^{1/2}
       +\epsilon^{1/2-k}|h_0(1)|\biggr\},\qquad j+k\le3.
\end{aligned}
\end{equation}
Both estimates also hold for any other Prandtl coefficient satisfying \eqref{eq:dehg-coefficient-class}. Taking $h=\rho$ and $j=k=0$ and using \eqref{eq:dehg-Pscript} gives
\begin{equation}\label{eq:dpp-density-three-piece-source}
 \|\rho_P^a\rho\|_2\le C\delta\bigl(\mathbb P_m^{1/2}+\sqrt\epsilon\,|\rho_0(1)|\bigr).
\end{equation}

Since the pressure has no prescribed wall value, integration by parts leaves a boundary term. The following lemma estimates the boundary product using only first derivatives of the pressure and thus avoids a loss of derivatives.

\begin{lemma}\label{lem:product-wall-trace}
Let $p,h\in H^2(A_w)$, where $A_w=\mathbb T\times(1/4,1)$.
For $0<\xi,\epsilon\le1$, we have
\begin{align}
 \epsilon^2\left|\int_{\mathbb T}
        p_\theta(\theta,1)h_r(\theta,1)\,d\theta\right|
 \leq{}&C\xi\int_{1/4}^1\int_{\mathbb T}
       \bigl(|p_\theta|^2+|(p_\neq)_r|^2\bigr)\,d\theta\,dr\notag\\
 &+C\xi\epsilon^4\int_{1/4}^1\int_{\mathbb T}|h_{rr}|^2\,d\theta\,dr\notag\\
 &+C\xi^{-3}\epsilon^4\int_{1/4}^1\int_{\mathbb T}|h_{\theta r}|^2\,d\theta\,dr,
 \label{eq:dpp-trace-tau}
\end{align}
where $C$ is independent of $\xi,\epsilon$.
\end{lemma}

\begin{proof}
Denote by $p_n,h_n$ the angular Fourier coefficients of $p,h$ at frequency $n$. By the Cauchy inequality,
\begin{align*}
 \left|\int_{\mathbb T}p_\theta(\theta,1)h_r(\theta,1)\,d\theta\right|
 &=2\pi\left|\sum_{n\ne0}in\,p_n(1)h_{-n}'(1)\right|\\
 &\le 2\pi\left(\sum_{n\ne0}|n|\,|p_n(1)|^2\right)^{1/2}
          \left(\sum_{n\ne0}|n|\,|h_n'(1)|^2\right)^{1/2}.
\end{align*}
For $q\in H^1(1/4,1)$, the one-dimensional trace estimate gives
\[
 |q(1)|^2\le C\int_{1/4}^1|q|^2\,dr
                +2\int_{1/4}^1|q q'|\,dr.
\]
Take $q=p_n,h_n'$ in turn, multiply by $|n|$, and sum over $n\ne0$.
The Cauchy inequality and Parseval's identity give
\begin{align*}
 \sum_{n\ne0}|n|\,|p_n(1)|^2
 &\le C\int_{1/4}^1\int_{\mathbb T}
       \bigl(|p_\theta|^2+|(p_\neq)_r|^2\bigr)\,d\theta\,dr,\\
 \sum_{n\ne0}|n|\,|h_n'(1)|^2
 &\le C\int_{1/4}^1\int_{\mathbb T}|h_{\theta r}|^2\,d\theta\,dr\\
 &\quad+C\left(\int_{1/4}^1\int_{\mathbb T}|h_{\theta r}|^2\,d\theta\,dr\right)^{1/2}
          \left(\int_{1/4}^1\int_{\mathbb T}|h_{rr}|^2\,d\theta\,dr\right)^{1/2}.
\end{align*}
Substitute the two estimates into the bound for the wall integral and multiply by $\epsilon^2$. The product containing $h_{rr}$ satisfies
\begin{align*}
 &\epsilon^2
 \left(\int_{A_w}(|p_\theta|^2+|(p_\neq)_r|^2)\,d\theta\,dr\right)^{1/2}
 \left(\int_{A_w}|h_{\theta r}|^2\,d\theta\,dr\right)^{1/4}
 \left(\int_{A_w}|h_{rr}|^2\,d\theta\,dr\right)^{1/4}\\
 &\quad\le \xi\int_{A_w}(|p_\theta|^2+|(p_\neq)_r|^2)\,d\theta\,dr
 +C\xi^{-1}\epsilon^4
 \left(\int_{A_w}|h_{\theta r}|^2\,d\theta\,dr\right)^{1/2}
 \left(\int_{A_w}|h_{rr}|^2\,d\theta\,dr\right)^{1/2}\\
 &\quad\le \xi\int_{A_w}(|p_\theta|^2+|(p_\neq)_r|^2)\,d\theta\,dr
 +\xi\epsilon^4\int_{A_w}|h_{rr}|^2\,d\theta\,dr
 +C\xi^{-3}\epsilon^4\int_{A_w}|h_{\theta r}|^2\,d\theta\,dr.
\end{align*}
Applying the Cauchy inequality once to the other term and using $\xi^{-1}\le\xi^{-3}$ gives \eqref{eq:dpp-trace-tau}.
\end{proof}

\begin{lemma}\label{lem:three-energy-H1-recovery}
Solutions of the above linear system satisfy
\begin{equation}\label{lm-H1-bridge}
\begin{aligned}
 &\epsilon^2\|\rho\|_{H^1}^2+
   \epsilon^2\int_0^1\int_{\mathbb T}
          (|p|^2+m^{-2}|\nabla p|^2)r\,d\theta\,dr\\
 &\quad\le C\left(\mathbb E_m+\int_0^1\int_{\mathbb T}
       (|\rho_\theta|^2+m^{-2}|\nabla p_\neq|^2)r\,d\theta\,dr
       +\epsilon|\rho_0(1)|^2+D_\epsilon^2\right)+C\delta_*^2\mathbb H_m ,
\end{aligned}
\end{equation}
\begin{equation}\label{eq:dehg-v0rr-bound}
 \epsilon^4\int_0^1\int_{\mathbb T}|v_{0,rr}|^2r^3\,d\theta\,dr
 \le C\delta_*^2(\mathbb E_m+\mathbb P_m+\mathbb H_m)+CD_\epsilon^2 .
\end{equation}
The constant is independent of $m,\epsilon$.
\end{lemma}

\begin{proof}

\textup{(i)} Since $p=p_0+p_\neq$,
\[
 \int_{\mathbb T}|\nabla p|^2\,d\theta
 =2\pi|(p_0)_r|^2+\int_{\mathbb T}|\nabla p_\neq|^2\,d\theta .
\]
The nonzero modes already appear on the right-hand side of \eqref{lm-H1-bridge}. To estimate the first term, multiply the momentum equation \eqref{eq:dehg-momentum} by
$\epsilon^2\nabla(p/m)$, separate the centrifugal term of the leading Euler flow, and integrate to obtain
\begin{equation}\label{eq:recovery-pressure-test}
\begin{aligned}
 &\epsilon^2\iint|\nabla(p/m)|^2r\,d\theta\,dr\\
 &=\underbrace{-\epsilon^2\iint
  \begin{aligned}[t]
   &\bigl\{\rho^a\boldsymbol u^a\cdot\nabla\boldsymbol u+
       (\rho^a\boldsymbol u+\rho\boldsymbol u^a)\cdot\nabla\boldsymbol u^a\\
   &\qquad+\tilde\alpha_m^2\rho\boldsymbol x\bigr\}
                    \cdot\nabla(p/m)\,r\,d\theta\,dr
  \end{aligned}}_{I_1}\\
 &\quad+\underbrace{\epsilon^2\tilde\alpha_m^2\iint
        \rho\boldsymbol x\cdot\nabla(p/m)\,r\,d\theta\,dr}_{I_2}\\
 &\quad+\underbrace{\epsilon^4\iint
        \{\mu\Delta\boldsymbol u+(\lambda+\mu)\nabla\operatorname{div}\boldsymbol u\}
                          \cdot\nabla(p/m)\,r\,d\theta\,dr}_{I_3}\\
 &\quad+\underbrace{\epsilon^2\iint\boldsymbol R_u\cdot\nabla(p/m)
                                 \,r\,d\theta\,dr}_{I_4}.
\end{aligned}
\end{equation}
To estimate the centrifugal term in $I_2$, we first bound the pressure trace.

Since $\tau|_{r=1}=0$, we have $\rho=p/[R(\beta+\delta g)]$ at the wall. Taking the angular mean and using $(p_\neq)_0=0$ gives
\begin{equation}\label{eq:detmean-wall-state}
 {R\rho_0(1)=\left(\frac1{\beta+\delta g}\right)_0p_0(1)
 -\frac{\delta}{\beta}\left(\frac{g\,p_\neq(\cdot,1)}{\beta+\delta g}\right)_0.}
\end{equation}
$\beta+\delta g$ is bounded above and away from zero. The trace and Poincar\'e inequalities give
$\|p_\neq(\cdot,1)\|_{L^2(\mathbb T)}\le C\|\sqrt r\,\nabla p_\neq\|_2$. Solving the preceding identity for $p_0(1)$ therefore gives

\begin{equation}\label{eq:recovery-wall-pressure}
 {\int_{\mathbb T}\left|\left.p\right|_{r=1}\right|^2\,d\theta}
 \le C\bigl(|\rho_0(1)|^2+{\int_0^1\int_{\mathbb T}\left|\nabla p_\neq\right|^2r\,d\theta\,dr}\bigr).
\end{equation}

In $I_3$, integration by parts using $\boldsymbol u|_{\partial\Omega}=0$ gives

\begin{equation}\label{eq:recovery-Lame-gradient}
\begin{aligned}
 &{\int_{0}^1\int_{\mathbb T}}
 [\mu\Delta\boldsymbol u+(\lambda+\mu)\nabla\operatorname{div}\boldsymbol u]
                       \cdot\nabla p{r\,d\theta\,dr}\\
 &\quad=\mu\int_{\mathbb T}u_rp_\theta\big|_{r=1}\,d\theta
 +(\lambda+2\mu){\int_{0}^1\int_{\mathbb T}}
             \nabla\operatorname{div}\boldsymbol u\cdot\nabla p{r\,d\theta\,dr} .
\end{aligned}
\end{equation}
In the volume integral on the right-hand side of \eqref{eq:recovery-Lame-gradient}, we use the mass equation
\eqref{eq:dehg-mass} and the identity $\rho/\rho^a=p/p^a-\tau/\tau^a$ to rewrite $\operatorname{div}\boldsymbol u$ as
\begin{equation}\label{eq:dpp-continuity-full}
\begin{aligned}
 \operatorname{div}\boldsymbol u={}&-\nabla\log\rho^a\cdot\boldsymbol u
 -\frac{\boldsymbol u^a}{p^a}\cdot\nabla p
 +\frac{\boldsymbol u^a}{\tau^a}\cdot\nabla\tau\\
 &-p\boldsymbol u^a\cdot\nabla\frac1{p^a}
 +\tau\boldsymbol u^a\cdot\nabla\frac1{\tau^a}
 +\frac{\operatorname{div}\boldsymbol F_\rho}{\rho^a}.
\end{aligned}
\end{equation}
After substitution into the volume integral, the terms containing $\nabla^2p$ arise from $-(\boldsymbol u^a/p^a)\cdot\nabla p$.
Since $\boldsymbol u^a\cdot n=0$, integration by parts gives
\[
 \frac{\epsilon^4}{m}\left|
 {\int_{0}^1\int_{\mathbb T}}\nabla\!\left(\frac{\boldsymbol u^a}{p^a}\cdot\nabla p\right)
                       \cdot\nabla p{r\,d\theta\,dr}\right|
 \le C(\epsilon^2+\epsilon\delta)
                  \frac{\epsilon^2}{m^2}{\int_0^1\int_{\mathbb T}\left|\nabla p\right|^2r\,d\theta\,dr} .
\]
For the temperature term, we use
\[
 \nabla\!\left(\frac{\boldsymbol u^a}{\tau^a}\cdot\nabla\tau\right)
 =\frac{\tilde\alpha_m}{\tilde\beta_m}\nabla\tau_\theta
 +\nabla\!\left[
 \left(\frac{\boldsymbol u^a}{\tau^a}
       -\frac{\tilde\alpha_m r}{\tilde\beta_m}\boldsymbol e_\theta\right)
                         \cdot\nabla\tau\right].
\]
The coefficient in brackets and its first derivatives are $O(\delta)$ and $O(\delta/\epsilon)$, respectively.
Hence, for each fixed $\eta>0$,
\[
 \frac{\epsilon^4}{m}\left|
 {\int_{0}^1\int_{\mathbb T}}\nabla\!\left(\frac{\boldsymbol u^a}{\tau^a}\cdot\nabla\tau\right)
                         \cdot\nabla p{r\,d\theta\,dr}\right|
 \le\eta\frac{\epsilon^2}{m^2}{\int_0^1\int_{\mathbb T}\left|\nabla p\right|^2r\,d\theta\,dr}
 +C_\eta(\delta_*^2+\epsilon^2)\mathbb H_m+C_\eta\mathbb E_m .
\]
In \eqref{eq:dpp-continuity-full}, when the gradient falls on $\nabla\log\rho^a$ or $\boldsymbol u^a\cdot\nabla(1/\tau^a)$,
the wall Hardy inequality controls the factors $\boldsymbol u$ and $\tau$, respectively. For the zeroth-order term containing $p$, we use
$\|\boldsymbol u^a\cdot\nabla(1/p^a)\|_\infty\le C\epsilon\delta$,
$\|\nabla\{\boldsymbol u^a\cdot\nabla(1/p^a)\}\|_\infty\le C\delta$.
For the wall term in \eqref{eq:recovery-Lame-gradient},
$\frac{\mu\epsilon^4}{m}\int_0^{2\pi}u_r(\theta,1)p_\theta(\theta,1)\,d\theta$,
we apply Lemma~\ref{lem:product-wall-trace} with $p/m$ and $h=u$ and multiply the result by $\mu\epsilon^2$.
Combining the bounds for the wall and volume terms gives
\begin{equation}\label{eq:recovery-viscous-gradient}
\begin{aligned}
 &{|I_3|}\le
 \{\eta+C(\epsilon^2+\epsilon\delta)\}
                \frac{\epsilon^2}{m^2}{\int_0^1\int_{\mathbb T}\left|\nabla p\right|^2r\,d\theta\,dr}\\
 &\qquad+C_\eta\bigl(\mathbb E_m+\delta_*^2\epsilon^2{\int_0^1\int_{\mathbb T}\left|p\right|^2r\,d\theta\,dr}
                         +D_\epsilon^2\bigr)
       +C_\eta(\delta_*^2+\epsilon^2)\mathbb H_m .
\end{aligned}
\end{equation}

By the Cauchy inequality, the given source satisfies
\[
 |I_4|\le\eta\epsilon^2\iint|\nabla(p/m)|^2r\,d\theta\,dr
       +C_\eta\epsilon^2\iint|\boldsymbol R_u|^2r\,d\theta\,dr .
\]
In $I_1$, the tangential component of $\rho^a\boldsymbol u\cdot\nabla\boldsymbol u^a$ contains $\rho^a v(u_P^a)_r$. By \eqref{eq:dehg-coefficient-class} and Hardy's inequality with the boundary condition $v(\theta,1)=0$, we have
\[
\begin{aligned}
 \epsilon\|\sqrt r\,v(u_P^a)_r\|_2
 &\le \epsilon\|(1-r)(u_P^a)_r\|_\infty
      \left(\int_{1/2}^1\int_{\mathbb T}\frac{|v|^2}{(1-r)^2}\,r\,d\theta\,dr\right)^{1/2}\\
 &\le C\delta\,\epsilon\|\sqrt r\,v_r\|_2
 \le C\delta\,\mathbb E_m^{1/2}.
\end{aligned}
\]
Estimating the remaining terms by the bounds on the coefficients of the approximate solution gives
\[
 |I_1|\le\eta\epsilon^2\iint|\nabla(p/m)|^2r\,d\theta\,dr
     +C_\eta\left(\mathbb E_m+
                   \delta_*^2\epsilon^2\iint|\rho|^2r\,d\theta\,dr\right).
\]
We first multiply \eqref{eq:recovery-pressure-test} by $m$ and use the quadratic pressure term in $mI_2$ to control $\epsilon\|(p,\rho)\|_{L^2(\Omega)}$. We then return to the original identity to estimate $\epsilon\nabla(p/m)$.
Since
$\rho=p/(R\tilde\beta_m)
-[\rho^a\tau+(\tau^a-\tilde\beta_m)\rho]/\tilde\beta_m$,
\begin{align*}
 {mI_2}
 ={}&\frac{\epsilon^2\tilde\alpha_m^2}{2R\tilde\beta_m}
                           {\int_{\mathbb T}|p(\theta,1)|^2\,d\theta}
 -\frac{\epsilon^2\tilde\alpha_m^2}{R\tilde\beta_m}{\int_0^1\int_{\mathbb T}\left|p\right|^2r\,d\theta\,dr}\\
 &-\frac{\epsilon^2\tilde\alpha_m^2}{\tilde\beta_m}
 {\int_{0}^1\int_{\mathbb T}}[\rho^a\tau+(\tau^a-\tilde\beta_m)\rho]\,
                                  {\boldsymbol x}\cdot\nabla p{r\,d\theta\,dr} .
\end{align*}
By the Cauchy inequality and the vanishing of $\tau$ at the wall,
\begin{align*}
 &\frac{\epsilon^2\tilde\alpha_m^2}{\tilde\beta_m}
 \left|\int_0^1\int_{\mathbb T}
 [\rho^a\tau+(\tau^a-\tilde\beta_m)\rho]\,
 \boldsymbol x\cdot\nabla p\,r\,d\theta\,dr\right|\\
 &\quad\le\eta\frac{\epsilon^2}{m}
 \int_0^1\int_{\mathbb T}|\nabla p|^2r\,d\theta\,dr
 +C_\eta\mathbb E_m
 +C_\eta\delta_*^2\epsilon^2
 \int_0^1\int_{\mathbb T}|\rho|^2r\,d\theta\,dr.
\end{align*}
The equation of state also gives
\[
 \epsilon^2{\int_0^1\int_{\mathbb T}\left|\rho\right|^2r\,d\theta\,dr}
 \le C\epsilon^2{\int_0^1\int_{\mathbb T}\left|p\right|^2r\,d\theta\,dr}+C\mathbb E_m .
\]
Move the negative square from the centrifugal term to the left. Use \eqref{eq:recovery-wall-pressure} to bound ${\int_{\mathbb T}|p(\theta,1)|^2\,d\theta}$, and multiply \eqref{eq:recovery-viscous-gradient} by $m$ to control $mI_3$.
Fixing $\eta$ small and then decreasing $\delta_*,\epsilon_0$, we absorb small multiples of $\epsilon^2m^{-1}{\int_0^1\int_{\mathbb T}\left|\nabla p\right|^2r\,d\theta\,dr}$ and $\epsilon^2{\int_0^1\int_{\mathbb T}\left|p\right|^2r\,d\theta\,dr}$ to obtain
\begin{equation}\label{eq:recovery-pressure-H1}
\begin{aligned}
 &\frac{\epsilon^2}{m}{\int_0^1\int_{\mathbb T}\left|\nabla p\right|^2r\,d\theta\,dr}
                    +\epsilon^2{\int_0^1\int_{\mathbb T}\left|(p,\rho)\right|^2r\,d\theta\,dr}\\
 &\quad\le C\bigl(\mathbb E_m+\epsilon^2{\int_0^1\int_{\mathbb T}\left|\nabla p_\neq\right|^2r\,d\theta\,dr}
                   +\epsilon|\rho_0(1)|^2+D_\epsilon^2\bigr)
       +C(\delta_*^2+\epsilon^2)\mathbb H_m .
\end{aligned}
\end{equation}

We return to \eqref{eq:recovery-pressure-test}. The Cauchy inequality gives

\[
{
 |I_2|\le\eta\epsilon^2\iint|\nabla(p/m)|^2r\,d\theta\,dr
               +C_\eta\epsilon^2\iint|\rho|^2r\,d\theta\,dr.}
\]
Using \eqref{eq:recovery-pressure-H1} to control the zeroth-order density and pressure terms in the estimates for $I_1,I_2$ and $I_3$,
and absorbing a small multiple of $\epsilon^2\iint|\nabla(p/m)|^2r\,d\theta\,dr$, we obtain the same upper bound for
\[\epsilon^2m^{-2}{\int_0^1\int_{\mathbb T}\left|\nabla p\right|^2r\,d\theta\,dr}.\]

This also controls the radial derivative of the zero pressure mode. Differentiating the equation of state gives
\[
 \nabla\rho=\frac{\nabla p}{R\tau^a}
 -\frac{\rho^a}{\tau^a}\nabla\tau
 -\frac{\rho\nabla\tau^a+\tau\nabla\rho^a}{\tau^a}.
\]
The energy $\mathbb E_m$ controls $\epsilon\nabla\tau$. For the boundary layer part of $\rho\nabla\tau^a$, we write
$\rho=\rho_\neq+(\rho_0-\rho_0(1))+\rho_0(1)$ and use the {Poincar\'e} inequality, Hardy's inequality for functions vanishing at the wall, and radial decay of the coefficient, respectively.
For the boundary layer part of $\tau\nabla\rho^a$, we use $\tau|_{r=1}=0$ and Hardy's inequality.
Using ${\int_{0}^1 r\,dr\int_{\mathbb T}d\theta\,}\rho=0$ to control ${\left(\int_0^1\int_{\mathbb T}\left|\rho\right|^2r\,d\theta\,dr\right)^{1/2}}$ then gives
\begin{equation}\label{eq:recovery-density-H1}
 \epsilon^2\|\rho\|_{H^1}^2
 \le C\mathbb E_m+C\epsilon^2{\int_0^1\int_{\mathbb T}\left|\nabla p\right|^2r\,d\theta\,dr}
 +C\delta_*^2\left({\int_0^1\int_{\mathbb T}\left|\rho_\theta\right|^2r\,d\theta\,dr}+\epsilon|\rho_0(1)|^2
                         +\epsilon^2\|\rho\|_{H^1}^2\right).
\end{equation}
Absorbing the last term, taking $\epsilon_0\le\delta_*^2$, and combining with the pressure estimate gives \eqref{lm-H1-bridge}.

\par\noindent\textup{(ii)} Take the angular mean of the mass equation \eqref{eq:dehg-mass}.
Regularity at the origin and $(\rho^av^a)_0=0$ give
\begin{equation}\label{eq:dehg-zero-normal-identity}
 v_0=\frac{(F_\rho^r)_0}{(\rho^a)_0}
 -\left[\frac{(\rho^a)_\neq}{(\rho^a)_0}v_\neq
                +\frac{\rho v^a}{(\rho^a)_0}\right]_0.
\end{equation}
Differentiate twice in the radial variable. By \eqref{lem:composite-coefficient-bounds}
and \eqref{profile-exactification-C4}, on $1/2<r<1$ we have
\[
 (1-r)\left|\partial_r^2\frac{(\rho^a)_\neq}{(\rho^a)_0}\right|
 \le C\delta\bigl(1+\epsilon^{-2}(1-r)e^{-c(1-r)/\epsilon}\bigr)
 \le C\delta/\epsilon .
\]
Since $v_\neq(\theta,1)=0$, Hardy's inequality in $r$ gives
\begin{align*}
 &\epsilon^2\left(\int_{1/2}^1\int_{\mathbb T}
 \left|\left(\partial_r^2\frac{(\rho^a)_\neq}{(\rho^a)_0}\right)v_\neq\right|^2
 r\,d\theta\,dr\right)^{1/2}\\
 &\quad\le C\epsilon\delta
 \left(\int_{1/2}^1\int_{\mathbb T}\left|\frac{v_\neq}{1-r}\right|^2r\,d\theta\,dr\right)^{1/2}\\
 &\quad\le C\epsilon\delta
 \left(\int_{1/2}^1\int_{\mathbb T}|(v_\neq)_r|^2r\,d\theta\,dr\right)^{1/2}.
\end{align*}
On $r\le1/2$, the second radial derivative of the above coefficient is $O(\delta)$.
For the remaining velocity terms, we use
\[
 \left|\partial_r^k\frac{(\rho^a)_\neq}{(\rho^a)_0}\right|
 \le C\delta\epsilon^{-k},\qquad k=0,1.
\]
The coefficient of the density term satisfies
\[
 \left|\partial_r^k\frac{v^a}{(\rho^a)_0}\right|
 \le C\delta\epsilon^{1-k},\qquad 0\le k\le2.
\]
After multiplication by $\epsilon^2$, the coefficients of $\rho_{rr},\rho_r,\rho$ are, respectively,
$O(\delta\epsilon^3),O(\delta\epsilon^2),O(\delta\epsilon)$.
Collecting the terms and taking the angular mean gives
\[
\begin{aligned}
 \epsilon^2{\left(\int_0^1\int_{\mathbb T}\left|rv_{0,rr}\right|^2r\,d\theta\,dr\right)^{1/2}}
 &\le C\delta_*\left\{
 \epsilon\|(\boldsymbol u,\rho)\|_{H^1}
 +\epsilon^2{\left(\int_0^1\int_{\mathbb T}\left|r(v_\neq)_{rr}\right|^2r\,d\theta\,dr\right)^{1/2}}
 +\epsilon^3\|\rho\|_{H^2}\right\}+C\|\boldsymbol F_\rho\|_{H^2}\\
 &{\le C\delta_*(\mathbb E_m+\mathbb P_m+\mathbb H_m)^{1/2}
       +CD_\epsilon.}
\end{aligned}
\]
Squaring gives \eqref{eq:dehg-v0rr-bound}.

\end{proof}

Differentiate $p=R(\rho^a\tau+\tau^a\rho)$ once.
We estimate $\rho\nabla\tau^a$ by the density decomposition preceding \eqref{eq:recovery-density-H1},
and $\tau\nabla\rho^a$ using the zero wall value of $\tau$. The zero-mass condition and the Poincar\'e inequality then give
{
\begin{equation}\label{eq:physical-H1-three-energies}
 \epsilon^2\|(\boldsymbol u,\tau,\rho,p)\|_{H^1}^2
 \le C(\mathbb E_m+\mathbb P_m+\delta_*^2{\epsilon|\rho_0(1)|^2}).
\end{equation}
}

\section{Positivity estimates}
\label{sec:detailed-positive-pressure-general}
{\red The multipliers for the linearized Euler equations first control the velocity-density combination $\rho_m^eu_\theta+u_m^e\rho_\theta$. We then estimate the pressure gradient in the nonzero modes and use the equation of state to recover separate estimates for $u_\theta$ and $\rho_\theta$.

\emph{Position in the proof.} This section starts step (L3). The linearized operator around the composite profile is not self-adjoint, so the required positivity cannot come from a single energy: it comes from a pair of carefully chosen multipliers, applied to the momentum and the temperature equations simultaneously. The density terms then cancel exactly, the Coriolis terms produce a nonnegative radial weight, and every remaining signed term carries a small coefficient thanks to the strict subsonic gap $\gamma R\tilde\beta-m(u^e)^2\ge\sigma_*$. The output $\mathbb P_m$ is used by all later sections.}{\blue This section starts step (L3): it controls the positivity quantity $\mathbb P_m$. Since the linearized operator around the composite profile is not self-adjoint, the required positivity cannot come from a single energy; instead, the momentum and temperature equations are tested simultaneously with a pair of multipliers. The density terms cancel exactly and the Coriolis terms produce a nonnegative radial weight, so the multipliers first control the velocity-density combination $\rho_m^eu_\theta+u_m^e\rho_\theta$. The pressure gradient in the nonzero modes is then estimated, and the equation of state recovers separate bounds for $u_\theta$ and $\rho_\theta$; thanks to the strict subsonic gap \eqref{eq:dpp-acoustic-data}, every remaining signed term carries a small coefficient. The resulting bound \eqref{eq:dpp-all-positivex} is the input used by all later sections.}

\begin{proposition}\label{prop:positivefinal}
Fix $\xi>0$ sufficiently small, and then take $\delta_*,\epsilon_0>0$ sufficiently small. For $0<m\le1$, we have
\begin{equation}\label{eq:dpp-all-positivex}
{\begin{aligned}
 \mathbb P_m
 &\le C_\xi\bigl(\mathbb E_m+\epsilon|\rho_0(1)|^2+D_\epsilon^2\bigr)
       +C\xi\mathbb H_m\\
 &\quad+C_\xi\epsilon^4\|\sqrt r\,\nabla\partial_\theta(\boldsymbol u,\tau)\|_2^2 .
\end{aligned}}
\end{equation}
The constant is independent of $m,\epsilon$.
\end{proposition}
Throughout this section we omit the subscript $m$ from the profiles, the weights, and the three energy quantities. In polar coordinates, the mass equation \eqref{eq:dehg-mass} reads
\begin{equation}\label{eq:dpp-linear-flux}
 (\rho^au+\rho u^a-F_\rho^\theta)_\theta
 +\{r(\rho^av+\rho v^a-F_\rho^r)\}_r=0.
\end{equation}
The strict subsonicity assumption gives
\begin{equation}\label{eq:dpp-acoustic-data}
 \gamma R\tilde\beta-{m}(u^e)^2\geq\sigma_*>0.
\end{equation}

\subsection{Positivity estimates for velocity and temperature}

To isolate the Euler coefficients, set
\begin{align}
 Q_u&=(\rho^a-\rho^e)u+\rho(u^a-u^e)-F_\rho^\theta,
 &Q_v&=(\rho^a-\rho^e)v+\rho v^a-F_\rho^r,\notag\\
 Q_p&=R\{(\rho^a-\rho^e)\tau+(\tau^a-\tilde\beta)\rho\}.
 \label{eq:dpp-temperature-defects}
\end{align}
Then
\[
 (\rho^eu+u^e\rho)_\theta+(r\rho^ev)_r
 =-(Q_u)_\theta-(rQ_v)_r,\qquad Q_v|_{r=1}=0.
\]

With the notation of \eqref{euler-BC} for $\mathfrak k,W$, we have
\begin{equation}\label{eq:dpp-B}
 \frac{\gamma+1}{2}\tilde\alpha\bigl(W(1+\mathfrak k)\bigr)'
 \geq\frac{2m\tilde\alpha^3}{\gamma R\tilde\beta}r.
\end{equation}

The difference between the convective terms and their Euler counterparts is
\begin{align}
 \boldsymbol G={}&(\rho^a\boldsymbol u^a-\rho^e\boldsymbol u^e)\cdot\nabla\boldsymbol u
 +(\rho^a-\rho^e)\boldsymbol u\cdot\nabla\boldsymbol u^e\notag\\
 &+\rho^a\boldsymbol u\cdot\nabla(\boldsymbol u^a-\boldsymbol u^e)
 +\rho\{\boldsymbol u^a\cdot\nabla\boldsymbol u^a
                 -\boldsymbol u^e\cdot\nabla\boldsymbol u^e\}.
 \label{eq:dpp-A-cartesian}
\end{align}

Write $\boldsymbol G=G_\theta\boldsymbol e_\theta+G_r\boldsymbol e_r$.
The coefficient differences in the temperature transport terms give
\[
\begin{aligned}
 G_\tau={}&C_vr(\rho^a\boldsymbol u^a-\rho^e\boldsymbol u^e)\cdot\nabla\tau
 +C_vr(\rho^a\boldsymbol u+\rho\boldsymbol u^a)\cdot\nabla\tau^a\\
 &+r(p^a-p^e)\operatorname{div}\boldsymbol u
          +rp\operatorname{div}\boldsymbol u^a.
\end{aligned}
\]

Decomposing the coefficients as in \eqref{eq:dehg-Euler-coefficient-class}--\eqref{eq:dehg-coefficient-class}, we have
\[
 \boldsymbol G=\boldsymbol G_E+\boldsymbol G_P,\qquad
 G_\tau=G_{\tau,E}+G_{\tau,P}.
\]

{\red Let $L>0$. We test the momentum equation \eqref{eq:dehg-momentum} with $\boldsymbol\varphi$ and the temperature equation \eqref{eq:dehg-temperature} with $\vartheta$, where}{\blue The multipliers are chosen so that, when the two tested equations are added, the density terms cancel exactly and the Coriolis terms produce a nonnegative radial weight; the constant $L$ is then taken large enough to absorb the remaining cross terms. Let $L>0$. We test the momentum equation \eqref{eq:dehg-momentum} with $\boldsymbol\varphi$ and the temperature equation \eqref{eq:dehg-temperature} with $\vartheta$, where}
\begin{align*}
 \boldsymbol\varphi&=W\{\mathfrak k(\rho^eu_\theta+u^e\rho_\theta)\boldsymbol e_\theta+
                         \rho^e v_\theta\boldsymbol e_r\},\\
 \vartheta&=\frac{LR^2}{C_v^2}W\{(C_p\rho^e\tau-p)_\theta-m\tilde\alpha r\rho^ev\}
\end{align*}
Adding the two equations and integrating gives
\begin{equation}\label{eq:dpp-multiplier-integrals}
\begin{aligned}
 &\underbrace{\begin{aligned}
 &\iint\Bigl[\rho^e\boldsymbol u^e\cdot\nabla\boldsymbol u+
     (\rho^e\boldsymbol u+\rho\boldsymbol u^e)\cdot\nabla\boldsymbol u^e
                  +\frac{\nabla p}{m}\Bigr]\cdot\boldsymbol\varphi\,r\,d\theta\,dr\\
 &\qquad+\iint\bigl(C_v\rho^e\boldsymbol u^e\cdot\nabla\tau
     +p^e\operatorname{div}\boldsymbol u\bigr)\vartheta\,r\,d\theta\,dr
 \end{aligned}}_{{I_0}}\\
 &+\underbrace{\iint (r\boldsymbol G_E\cdot\boldsymbol\varphi
                            +G_{\tau,E}\vartheta)\,d\theta\,dr}_{I_2}
  +\underbrace{\iint (r\boldsymbol G_P\cdot\boldsymbol\varphi
                            +G_{\tau,P}\vartheta)\,d\theta\,dr}_{I_3}\\
 &+\underbrace{\left(-\epsilon^2\iint
       \bigl[\mu\Delta\boldsymbol u+
       (\lambda+\mu)\nabla\operatorname{div}\boldsymbol u\bigr]
          \cdot\boldsymbol\varphi\,r\,d\theta\,dr\right)}_{I_{5,1}}
  -\underbrace{\kappa\epsilon^2\iint\Delta\tau\,\vartheta\,r\,d\theta\,dr}_{I_{5,2}}\\
 &-\underbrace{m\epsilon^2\iint
       \bigl[4\mu\bS(\boldsymbol u^a):\bS(\boldsymbol u)
         +2\lambda\operatorname{div}\boldsymbol u^a\operatorname{div}\boldsymbol u\bigr]
                        \vartheta\,r\,d\theta\,dr}_{I_{5,3}}\\
 &=\underbrace{\iint(\boldsymbol R_u\cdot\boldsymbol\varphi+
                                      R_\tau\vartheta)\,r\,d\theta\,dr}_{I_6}.
\end{aligned}
\end{equation}

In the radial pressure term of $I_0$, integration by parts using $v(1)=0$ and \eqref{eq:dpp-linear-flux} gives
\begin{align*}
 \frac1m\iint Wr\rho^e p_r v_\theta\,d\theta\,dr
 &=\frac1m\iint p_\theta(Wr\rho^e v)_r\,d\theta\,dr\\
 &=\frac1m\iint p_\theta
 \bigl[W'r\rho^e v-W\{(\rho^eu+u^e\rho)_\theta+(Q_u)_\theta+(rQ_v)_r\}\bigr]\,d\theta\,dr .
\end{align*}
In the temperature integral of $I_0$, we eliminate $(r\rho^e v)_r$ using the mass equation and then substitute the equation of state to obtain
\begin{align*}
 &r\bigl(C_v\rho^e\boldsymbol u^e\cdot\nabla\tau
                      +p^e\operatorname{div}\boldsymbol u\bigr)\\
 &\quad=C_v\rho^e u^e\tau_\theta
   +R\tilde\beta\bigl[\rho^e u_\theta+(r\rho^e v)_r-r(\rho^e)'v\bigr]\\
 &\quad=u^e\bigl[(C_p\rho^e\tau-p)_\theta
                 -m\tilde\alpha r\rho^ev\bigr]
      +u^e(Q_p)_\theta-R\tilde\beta\bigl[(Q_u)_\theta+(rQ_v)_r\bigr].
\end{align*}
As in the linearized Euler calculation, the pressure and density derivatives in the momentum integral combine to give
\[
 p_\theta-\gamma R\tilde\beta\rho_\theta
    =\frac R{C_v}(C_p\rho^e\tau-p)_\theta+\gamma(Q_p)_\theta.
\]
Writing $(C_p\rho^e\tau-p)_\theta$ as the combination in the temperature multiplier plus $m\tilde\alpha r\rho^ev$,
we collect the terms in the momentum integral that contain $(r\rho^ev)(\rho^eu+u^e\rho)_\theta$ on the left-hand side below.
By \eqref{eq:dpp-linear-flux}, integration by parts gives
\begin{align*}
 &\tilde\alpha\iint W[4+(\gamma+1)(\mathfrak k-1)]
          (r\rho^ev)(\rho^eu+u^e\rho)_\theta\,d\theta\,dr\\
 &=\frac{\tilde\alpha}{2}\iint
          \bigl(W[4+(\gamma+1)(\mathfrak k-1)]\bigr)'|r\rho^ev|^2\,d\theta\,dr\\
 &\quad-\tilde\alpha\iint W[4+(\gamma+1)(\mathfrak k-1)]r\rho^ev
                 \bigl[(Q_u)_\theta+(rQ_v)_r\bigr]\,d\theta\,dr .
\end{align*}
After adding $(\gamma-1)\tilde\alpha\iint W'|r\rho^ev|^2\,d\theta\,dr$,
the coefficient of $|r\rho^ev|^2$ is $\frac{\gamma+1}{2}\tilde\alpha\{W(1+\mathfrak k)\}'$.
Write $I_0$ as $I_1+I_4$, where

\begin{align*}
 I_1:={}&{\int_0^1dr\int_{\mathbb T}d\theta\,} u^eW\{\mathfrak k|\rho^eu_\theta+u^e\rho_\theta|^2
                         +|\rho^ev_\theta|^2\}
  \\
 &+{\frac{\gamma+1}{2}\tilde\alpha
   \int_0^1\int_{\mathbb T}\bigl(W(1+\mathfrak k)\bigr)'
                   |r\rho^ev|^2\,d\theta\,dr}\\
 &+\frac{LR^2}{C_v^2}{\int_0^1dr\int_{\mathbb T}d\theta\,} u^eW
       |(C_p\rho^e\tau-p)_\theta-{m}\tilde\alpha r\rho^ev|^2\\
 &+{\frac R{mC_v}}{\int_0^1dr\int_{\mathbb T}d\theta\,} W(\mathfrak k-1)
       \{(C_p\rho^e\tau-p)_\theta-{m}\tilde\alpha r\rho^ev\}
                (\rho^eu_\theta+u^e\rho_\theta)\\
 &+{\frac R{mC_v}}{\int_0^1dr\int_{\mathbb T}d\theta\,} rW'
       \{(C_p\rho^e\tau-p)_\theta-{m}\tilde\alpha r\rho^ev\}\rho^ev.
\end{align*}

The remaining integrals, which contain $(Q_p)_\theta$ and $(Q_u)_\theta+(rQ_v)_r$, are

\begin{align}
 I_4&=I_{4,1}-I_{4,2}-I_{4,3},\notag\\
 I_{4,1}&={\frac\gamma m}{\int_0^1dr\int_{\mathbb T}d\theta\,}
 \{W(\mathfrak k-1)(\rho^eu_\theta+u^e\rho_\theta)+rW'\rho^ev\}(Q_p)_\theta,
 \label{eq:dpp-acoustic-gradient-cancellation}\\
 I_{4,2}&=\frac{LR^2}{C_v^2}{\int_0^1dr\int_{\mathbb T}d\theta\,} W
 \{(C_p\rho^e\tau-p)_\theta-{m}\tilde\alpha r\rho^ev\}
 \{R\tilde\beta[(Q_u)_\theta+(rQ_v)_r]-u^e(Q_p)_\theta\},\notag\\
 I_{4,3}&={\int_0^1dr\int_{\mathbb T}d\theta\,} W\{(Q_u)_\theta+(rQ_v)_r\}
 \bigl[{\frac{p_\theta}m}+\tilde\alpha
       \{4+(\gamma+1)(\mathfrak k-1)\}r\rho^ev\bigr].\notag
\end{align}

Substitution into \eqref{eq:dpp-multiplier-integrals} gives
\begin{equation}\label{eq:dpp-positive-identity}
 I_1=I_6-I_2-I_3-I_4-I_{5,1}+I_{5,2}+I_{5,3}.
\end{equation}

To estimate $I_1$, observe that the weights in the last two cross terms satisfy
\[
 \frac{\mathfrak k-1}{m}
 =\frac{\tilde\alpha^2r^2}{\gamma R\tilde\beta-m\tilde\alpha^2r^2}=O(r^2),
 \qquad
 \frac{W'}m=\frac{\tilde\alpha^2rW}{\gamma R\tilde\beta}=O(r).
\]
The angular mean of the mass equation and the zero wall values give
\[
 (\rho^ev)_0=-(Q_v)_0,\qquad
 \|\sqrt r\,r\rho^ev\|_2
 \le C\|\sqrt r\,\rho^ev_\theta\|_2+C\|\sqrt r(Q_v)_0\|_2.
\]
Using this identity to control $r\rho^ev$ in the cross terms, applying the Cauchy inequality,
and fixing $L$ sufficiently large, we obtain
\begin{equation}\label{eq:dpp-positive-coercive}
\begin{aligned}
 &\|\sqrt r(\rho^eu_\theta+u^e\rho_\theta,\rho^ev_\theta,r\rho^ev)\|_2^2\\
 &\quad+\frac{R^2}{C_v^2}
 \|\sqrt r\{(C_p\rho^e\tau-p)_\theta-m\tilde\alpha r\rho^ev\}\|_2^2\\
 &\qquad\le C I_1+C\|\sqrt r(Q_v)_0\|_2^2 .
\end{aligned}
\end{equation}
The constant is independent of $m$. We retain the mass flux term on the right
and estimate it below using the coefficient differences in $Q_v$.

We first estimate $I_2$. The $O(\epsilon\delta)$ bound on the higher-order Euler coefficients gives
\begin{align*}
 {\left(\int_0^1\int_{\mathbb T}\left|\boldsymbol G_E\right|^2r\,d\theta\,dr\right)^{1/2}}
 +\left\|\frac{G_{\tau,E}}{\sqrt r}\right\|_2
 &\le C\epsilon\delta\|(\boldsymbol u,\rho,\tau,p)\|_{H^1},\\
 |I_2|&\le C\epsilon\delta\|(\boldsymbol u,\rho,\tau,p)\|_{H^1}
 {\bigl(I_1+C\|\sqrt r(Q_v)_0\|_2^2\bigr)^{1/2}}\\
 &\le\eta I_1+{C\eta\|\sqrt r(Q_v)_0\|_2^2}
 +C_\eta\epsilon^2\delta^2\|(\boldsymbol u,\rho,\tau,p)\|_{H^1}^2.
\end{align*}

We next estimate $I_3$.
The density need not vanish at the wall. For the following two Prandtl coefficients multiplying $\rho$, we use \eqref{eq:dpp-density-three-piece-source} to obtain
\[
 (\boldsymbol u^a\cdot\nabla\boldsymbol u^a
             -\boldsymbol u^e\cdot\nabla\boldsymbol u^e)_P,
 \qquad (\boldsymbol u^a\cdot\nabla\tau^a)_P.
\]
Here the factor $\epsilon^{-1}$ from normal differentiation is offset by $v^a=O(\epsilon\delta)$.

\begin{enumerate}
\item The shear term in the tangential momentum equation satisfies
\begin{align}
 {\left(\int_0^1\int_{\mathbb T}\left|({u_P^a})_rv\right|^2r\,d\theta\,dr\right)^{1/2}}
 &\le\|(1-r)({u_P^a})_r\|_\infty
       {\left(\int_{1/2}^1\int_{\mathbb T}\left|\frac v{1-r}\right|^2r\,d\theta\,dr\right)^{1/2}}\notag\\
 &\le C\delta{\left(\int_{1/2}^1\int_{\mathbb T}\left|v_r\right|^2r\,d\theta\,dr\right)^{1/2}}
 \le C\delta\|\sqrt r(\rho^erv)_r\|_2.
 \label{eq:dpp-leading-shear-Hardy}
\end{align}
By ${v_P^a}=O(\epsilon\delta)$ and \eqref{eq:dpp-decaying-layer-Hardy},
\[
 \|\sqrt r\,{v_P^a}u_r\|_2+\|\sqrt r\,({u_P^a})_\theta u\|_2
 \le C\epsilon\delta\|\sqrt r\,u_r\|_2 .
\]

\item In the radial momentum equation, $\|(1-r)({v_P^a})_r\|_\infty\le C\epsilon\delta$, so that
\[
 \|\sqrt r\,{v_P^a}v_r\|_2+\|\sqrt r\,({v_P^a})_r v\|_2
 \le C\epsilon\delta\|\sqrt r\,v_r\|_2 .
\]
The terms with coefficients multiplying $u_\theta,v_\theta$ are bounded by $C\delta\|\sqrt r(u_\theta,v_\theta)\|_2$.
For the curvature terms involving $u,v$ we use \eqref{eq:dpp-decaying-layer-Hardy}, and for the density terms we use \eqref{eq:dpp-density-three-piece-source}.

\item The temperature shear term is estimated as in \eqref{eq:dpp-leading-shear-Hardy}. By \eqref{eq:dpp-decaying-layer-Hardy},
\[
\begin{aligned}
 \|\sqrt r\,({\tau_P^a})_rv\|_2
 &\le C\delta\|\sqrt r\,(\rho^erv)_r\|_2,\\
 \|\sqrt r\,{v_P^a}\tau_r\|_2+\|\sqrt r\,({\tau_P^a})_\theta u\|_2
 &\le C\epsilon\delta\|\sqrt r\,(\tau_r,u_r)\|_2 .
\end{aligned}
\]
Since $(p^a-p^e)_P=O(\epsilon\delta)$,
\[
 {\left(\int_0^1\int_{\mathbb T}\left|(p^a-p^e)_P\operatorname{div}\boldsymbol u\right|^2r\,d\theta\,dr\right)^{1/2}}
 \le C\epsilon\delta{\left(\int_0^1\int_{\mathbb T}\left|\nabla\boldsymbol u\right|^2r\,d\theta\,dr\right)^{1/2}}.
\]
To estimate $p(\operatorname{div}\boldsymbol u^a)_P$, write
$p=R(\rho^a\tau+\tau^a\rho)$ and apply Hardy's inequality to $\tau$ and the three-term decomposition to $\rho$. This gives
\[
\begin{aligned}
 &{\left(\int_0^1\int_{\mathbb T}|p(\operatorname{div}\boldsymbol u^a)_P|^2r\,d\theta\,dr\right)^{1/2}}\\
 &\quad\le C\delta\Bigl\{\epsilon{\left(\int_0^1\int_{\mathbb T}|\nabla\tau|^2r\,d\theta\,dr\right)^{1/2}}
 +{\left(\int_0^1\int_{\mathbb T}|\rho_\theta|^2r\,d\theta\,dr\right)^{1/2}}\\
 &\hspace{36mm}+\epsilon{\left(\int_0^1\int_{\mathbb T}|\rho_r|^2r\,d\theta\,dr\right)^{1/2}}
 +\sqrt\epsilon|\rho_0(1)|\Bigr\}.
\end{aligned}
\]
\end{enumerate}
Together these bounds give
\begin{align*}
 &{\left(\int_0^1\int_{\mathbb T}\left|\boldsymbol G_P\right|^2r\,d\theta\,dr\right)^{1/2}}
 +\left\|\frac{G_{\tau,P}}{\sqrt r}\right\|_2\notag\\
 &\quad\le C\delta\bigl\{\mathbb P^{1/2}
       +\epsilon\|(\boldsymbol u,\rho,\tau,p)\|_{H^1}
       +\sqrt\epsilon|\rho_0(1)|\bigr\}.
\end{align*}
Substitution into $I_2,I_3$ yields
\begin{align}
 |I_2|+|I_3|\le{}&\eta I_1+{C\eta\|\sqrt r(Q_v)_0\|_2^2}\notag\\
 & +C_\eta\delta^2\bigl\{\mathbb P
       +\epsilon^2\|(\boldsymbol u,\rho,\tau,p)\|_{H^1}^2
       +\epsilon|\rho_0(1)|^2\bigr\}.
 \label{eq:dpp-J-u-bound}
\end{align}

We next estimate $I_4$. By the definitions of $Q_u,Q_v$,

\begin{align}
 (Q_u)_\theta={}&(\rho^a-\rho^e)u_\theta
 +(\rho^a-\rho^e)_\theta u
 +(u^a-u^e)\rho_\theta+(u^a-u^e)_\theta\rho-(F_\rho^\theta)_\theta,\notag\\
 (Q_v)_\theta={}&(\rho^a-\rho^e)v_\theta
 +(\rho^a-\rho^e)_\theta v
 +v^a\rho_\theta+v^a_\theta\rho-(F_\rho^r)_\theta,
 \label{eq:dpp-Qu-Qv-angular-expansion}
\end{align}
and
\begin{align*}
 \operatorname{div}(Q_u\boldsymbol e_\theta+Q_v\boldsymbol e_r)
 ={}&(\rho^a-\rho^e)\operatorname{div}\boldsymbol u
       +\nabla(\rho^a-\rho^e)\cdot\boldsymbol u\\
 &+(\boldsymbol u^a-\boldsymbol u^e)\cdot\nabla\rho
       +\rho\operatorname{div}(\boldsymbol u^a-\boldsymbol u^e)
       -\operatorname{div}\boldsymbol F_\rho.
\end{align*}
Here we estimate $((\rho^a-\rho^e)_r)_Pv$ using \eqref{eq:dpp-leading-shear-Hardy},
and $v^a\rho_r$ using $\|v^a\|_\infty\le C\epsilon\delta$. Differentiating the mass flux in the radial variable also gives
\[
\begin{aligned}
 &{\left(\int_0^1\int_{\mathbb T}|{\rho_P^a}\operatorname{div}\boldsymbol u|^2r\,d\theta\,dr\right)^{1/2}}\\
 &\quad\le C\delta\Bigl\{
 {\left(\int_0^1\int_{\mathbb T}|u_\theta|^2r\,d\theta\,dr\right)^{1/2}}
 +\|\sqrt r(\rho^erv)_r\|_2\Bigr\}
 \le C\delta\mathbb P^{1/2}.
\end{aligned}
\]
Estimating the remaining products by the preceding angular bounds, the Hardy estimates, and the density decomposition gives
\begin{align}
 &\left\|\frac{(Q_u)_\theta+(rQ_v)_r}{\sqrt r}\right\|_2
       +\|\sqrt r(Q_u,Q_v,(Q_u)_\theta,(Q_v)_\theta)\|_2\notag\\
 &\qquad\le C\delta\bigl\{\mathbb P^{1/2}
       +\epsilon\|(\boldsymbol u,\rho)\|_{H^1}
       +\sqrt\epsilon|\rho_0(1)|\bigr\}
       +C\|\boldsymbol F_\rho\|_{H^1}.
 \label{eq:dpp-mass-defect-bound}
\end{align}
Together with the bounds for $\boldsymbol G_E,\boldsymbol G_P$, this gives
\begin{align}
 &{\int_0^1\int_{\mathbb T}|\boldsymbol G|^2r\,d\theta\,dr}
 +\|\sqrt r(Q_u,Q_v)\|_2^2\notag\\
 &\quad\le C\delta^2\bigl\{\mathbb P
 +\epsilon^2\|(\boldsymbol u,p,\rho,\tau)\|_{H^1}^2
 +\epsilon|\rho_0(1)|^2\bigr\}+C\|\boldsymbol F_\rho\|_{H^1}^2.
 \label{eq:dpp-composite-rigid-source-bound}
\end{align}

Direct differentiation of $Q_p$ gives
\[
 (Q_p)_\theta=R\bigl\{(\rho^a-\rho^e)\tau_\theta
       +\rho^a_\theta\tau+(\tau^a-\tilde\beta)\rho_\theta
       +\tau^a_\theta\rho\bigr\}.
\]
Differentiating $p=R(\rho^a\tau+\tau^a\rho)$ in the angular variable gives
\[
\begin{aligned}
 (C_p\rho^e-R\rho^a)\tau_\theta
 ={}&\bigl\{(C_p\rho^e\tau-p)_\theta-m\tilde\alpha r\rho^ev\bigr\}
        +m\tilde\alpha r\rho^ev\\
 &+R\tau^a\rho_\theta+R(\rho^a)_\theta\tau+R(\tau^a)_\theta\rho .
\end{aligned}
\]
For sufficiently small profile perturbations, $C_p\rho^e-R\rho^a=C_v\rho^e-R(\rho^a-\rho^e)\ge c>0$ with a lower bound independent of $m$. Substituting $\tau_\theta$ into the expression for $(Q_p)_\theta$ gives
\begin{align}
 \|\sqrt r(Q_p)_\theta\|_2
 \le C\delta\bigl\{&
 \|\sqrt r\{(C_p\rho^e\tau-p)_\theta
                           -m\tilde\alpha r\rho^ev\}\|_2
       +\|\sqrt r(r\rho^ev,\rho_\theta)\|_2\notag\\
 &+\epsilon\|(\boldsymbol u,\tau,\rho,p)\|_{H^1}
       +\sqrt\epsilon|\rho_0(1)|\bigr\}.
 \label{eq:dpp-acoustic-angular-final}
\end{align}
Since $(\mathfrak k-1)/m=O(r^2)$ and $W'/m=O(r)$,
\begin{align*}
 |I_{4,1}|&\le C\|\sqrt r(Q_p)_\theta\|_2
       \|\sqrt r(\rho^eu_\theta+u^e\rho_\theta,r\rho^ev)\|_2.
\end{align*}
Thus
\begin{align}
 |I_{4,1}|\le{}&C\delta\bigl(I_1+\|\sqrt r\rho_\theta\|_2^2+{C\|\sqrt r(Q_v)_0\|_2^2}\bigr)
       +C\epsilon^2\delta\|(\boldsymbol u,\tau,\rho,p)\|_{H^1}^2
       +C\epsilon\delta|\rho_0(1)|^2.
 \label{eq:dpp-J-acoustic-bound}
\end{align}
By \eqref{eq:dpp-mass-defect-bound}, the third term satisfies
\begin{align*}
 |I_{4,3}|&\le C\left(\left\|\frac{p_\theta}{m\sqrt r}\right\|_2
       +\|\sqrt r\,r\rho^ev\|_2\right)
       \left\|\frac{(Q_u)_\theta+(rQ_v)_r}{\sqrt r}\right\|_2\\
 &\le C\delta_*\bigl(\mathbb E+\mathbb P
       +\epsilon|\rho_0(1)|^2+\delta_*^2\mathbb H\bigr)+CD_\epsilon^2.
\end{align*}
For the second term, \eqref{eq:dpp-acoustic-angular-final} and the Cauchy inequality give
\begin{align}
 |I_{4,2}|\le{}&\eta I_1+{C\eta\|\sqrt r(Q_v)_0\|_2^2}\notag\\
 &       +C_\eta\delta_*\bigl(\mathbb E+\mathbb P
       +\epsilon|\rho_0(1)|^2+\delta_*^2\mathbb H\bigr)+C_\eta D_\epsilon^2.
 \label{eq:dpp-I-tau12-estimate}
\end{align}
Here {\eqref{eq:physical-H1-three-energies}} controls $\epsilon\|(\boldsymbol u,\rho,\tau,p)\|_{H^1}$,
and the terms containing $\boldsymbol F_\rho$ are estimated using the small parameter $\delta_*$. The constants are uniform in $m$.
Adding the three estimates bounds $I_4$. For the given sources, we have directly
\begin{align}
 |I_6|\le\eta I_1+{C\eta\|\sqrt r(Q_v)_0\|_2^2}
 +C_\eta\|\sqrt r(R_u,R_v,R_\tau)\|_2^2.
 \label{eq:dpp-I-tau-estimate}
\end{align}

(1) We write the viscous term $I_{5,1}$ in tangential and radial components as
\begin{equation}\label{eq:dpp-viscous-component-pair}
\begin{aligned}
 I_{5,1}={}&-\epsilon^2\iint W\mathfrak k(\rho^eu_\theta+\tilde\alpha r\rho_\theta)
 \left[(\lambda+2\mu)\partial_\theta\operatorname{div}\boldsymbol u
       +\mu r\,\partial_r\!\left(\frac{(ru)_r-v_\theta}{r}\right)\right]\,d\theta\,dr\\
 &-\epsilon^2\iint W\rho^ev_\theta
 \left[(\lambda+2\mu)r\,\partial_r\operatorname{div}\boldsymbol u
       -\mu\,\partial_\theta\!\left(\frac{(ru)_r-v_\theta}{r}\right)\right]\,d\theta\,dr .
\end{aligned}
\end{equation}
Substituting $\mathfrak k=1+(\mathfrak k-1)$ and integrating by parts using \eqref{eq:dpp-linear-flux} gives

\begin{align}
 I_{5,1}={}&{-\mu\epsilon^2
 \int_0^1\int_{\mathbb T}Wr{\partial_r\!\left(\frac{(ru)_r-v_\theta}{r}\right)}
 \{\mathfrak k\tilde\alpha r\rho_\theta
       +(\mathfrak k-1)\rho^eu_\theta\}\,d\theta\,dr}\notag\\
 &+(\lambda+2\mu)\epsilon^2
       \int_0^1dr\int_{\mathbb T}d\theta\, W'r\rho^e(\nabla\!\cdot\boldsymbol u)v_\theta\notag\\
 &-(\lambda+2\mu)\epsilon^2\int_0^1dr\int_{\mathbb T}d\theta\, W(\mathfrak k-1)
       (\nabla\!\cdot\boldsymbol u)_\theta
       (\rho^eu_\theta+\tilde\alpha r\rho_\theta)\notag\\
 &+\mu\epsilon^2\int_0^1dr\int_{\mathbb T}d\theta\, r(\rho^eW)'
       {\frac{(ru)_r-v_\theta}{r}}u_\theta\notag\\
 &+(\lambda+2\mu)\epsilon^2\int_0^1dr\int_{\mathbb T}d\theta\, W
       (\nabla\!\cdot\boldsymbol u)_\theta
       \{(Q_u)_\theta+(rQ_v)_r\}.
 \label{eq:dpp-full-Lame-reduced}
\end{align}

At $r=1$ we have $u_\theta=v_\theta=0$, and the boundary term at the origin vanishes by smoothness.
To estimate the radial derivative in the first term, set $\omega=((ru)_r-v_\theta)/r$.
Multiply the tangential momentum equation by $r$ and differentiate in $r$. Subtract the angular derivative of the radial momentum equation and divide by $r$.
Substituting \eqref{eq:dpp-A-cartesian} and using the mass equation to eliminate $\tilde\alpha\rho_\theta$ gives
\begin{equation}\label{eq:dpp-rigid-physical-source}
\begin{aligned}
 & \rho^e\tilde\alpha\omega_\theta
 +\tilde\alpha\rho^e\nabla\!\cdot\bl u
 +\tilde\alpha(\rho^e)'(u_\theta+v)
 -\mu\epsilon^2\Delta\omega
 \\
 &\quad={\frac{\partial_r[r(R_u-G_\theta)]-\partial_\theta(R_v-G_r)}r}
       +\tilde\alpha\nabla\!\cdot(Q_u\boldsymbol e_\theta+Q_v\boldsymbol e_r).
\end{aligned}
\end{equation}

Multiplying \eqref{eq:dpp-rigid-physical-source} by $\epsilon^2\omega$ and integrating gives
\begin{align*}
 &\tilde\alpha\epsilon^2\iint \rho^e\omega_\theta\omega\,r\,d\theta\,dr\\
 &\quad+\tilde\alpha\epsilon^2\iint
        \bigl[\rho^e\operatorname{div}\boldsymbol u
                  +(\rho^e)'(u_\theta+v)\bigr]\omega\,r\,d\theta\,dr
       -\mu\epsilon^4\iint\Delta\omega\,\omega\,r\,d\theta\,dr\\
 &=\epsilon^2\iint
   \bigl\{\partial_r[r(R_u-G_\theta)]-\partial_\theta(R_v-G_r)\bigr\}
                 \omega\,d\theta\,dr\\
 &\quad+\tilde\alpha\epsilon^2\iint
        \operatorname{div}(Q_u\boldsymbol e_\theta+Q_v\boldsymbol e_r)
                          \omega\,r\,d\theta\,dr.
\end{align*}
The first term on the left vanishes. Integration by parts gives
\[
 -\iint\Delta\omega\,\omega\,r\,d\theta\,dr
   =\iint|\nabla\omega|^2r\,d\theta\,dr
    -\int_{\mathbb T}\omega_r\omega\big|_{r=1}\,d\theta .
\]
Since the velocity remainder vanishes at the wall, $\omega|_{r=1}=u_r|_{r=1}$.
At the wall, the tangential momentum equation gives
\begin{equation}\label{eq:dpp-curl-wall-equation}
 \mu\epsilon^2\omega_r
 =\frac{p_\theta}{m}-(R_u-G_\theta)
 -(\lambda+2\mu)\epsilon^2v_{r\theta}.
\end{equation}
On the other hand,
\begin{equation}\label{eq:dpp-curl-source-integration}
\begin{aligned}
 &{\iint\{\partial_r[r(R_u-G_\theta)]-\partial_\theta(R_v-G_r)\}
                      \omega\,d\theta\,dr}\\
 &=\int_{\mathbb T}(R_u-G_\theta)u_r\big|_{r=1}\,d\theta
   +\iint\{(R_v-G_r)\omega_\theta-r(R_u-G_\theta)\omega_r\}\,d\theta\,dr .
\end{aligned}
\end{equation}

The source trace in \eqref{eq:dpp-curl-source-integration} cancels the one in the viscous boundary term. Substitution into \eqref{eq:dpp-curl-wall-equation} gives
\begin{equation}\label{eq:dpp-curl-energy-exact}
 \mu\epsilon^4\iint|\nabla\omega|^2 r\,d\theta\,dr=J_1+J_2+J_3+J_4+J_5,
\end{equation}
\begin{align*}
 J_1&=\epsilon^2\int_{\mathbb T}\frac{p_\theta}{m}u_r\big|_{r=1}\,d\theta,\\
 J_2&=-(\lambda+2\mu)\epsilon^4\int_{\mathbb T}u_r v_{r\theta}\big|_{r=1}\,d\theta,\\
 J_3&=\epsilon^2\iint\{(R_v-G_r)\omega_\theta-r(R_u-G_\theta)\omega_r\}\,d\theta\,dr,\\
 J_4&=-\tilde\alpha\epsilon^2\iint\{\rho^e\operatorname{div}\boldsymbol u+
               (\rho^e)'(u_\theta+v)\}\omega r\,d\theta\,dr,\\
 J_5&=\tilde\alpha\epsilon^2\iint\operatorname{div}(Q_u\boldsymbol e_\theta+
                          Q_v\boldsymbol e_r)\omega r\,d\theta\,dr .
\end{align*}

Apply Lemma~\ref{lem:product-wall-trace} to $J_1$ with $(p/m,u)$ and to $J_2$ with $(\epsilon^2v_r,u)$.
Since $((v_r)_\neq)_r=(v_\neq)_{rr}$ and $1/4<r<1$, for every $0<a_{\rm c}<1$ we obtain
\[
{\begin{aligned}
 |J_1|+|J_2|
 &\le Ca_{\rm c}\left\{\mathbb P+\epsilon^4\int_0^1\int_{\mathbb T}
       \bigl(|u_{rr}|^2+|(v_\neq)_{rr}|^2\bigr)r^3\,d\theta\,dr\right\}\\
 &\quad+Ca_{\rm c}^{-3}\epsilon^4\int_0^1\int_{\mathbb T}
       |\nabla\partial_\theta\boldsymbol u|^2r\,d\theta\,dr .
\end{aligned}}
\]

For $J_5$, the boundary condition $Q_v|_{r=1}=0$ gives

\[
 \tilde\alpha\epsilon^2\int_{0}^1\int_{\mathbb T}
       \operatorname{div}(Q_u\boldsymbol e_\theta+Q_v\boldsymbol e_r)\omega r\,d\theta\,dr
 =-\tilde\alpha\epsilon^2\int_{0}^1\int_{\mathbb T}
       (Q_u\boldsymbol e_\theta+Q_v\boldsymbol e_r)\cdot\nabla\omega r\,d\theta\,dr.
\]

Thus $|J_3|+|J_5|$ is bounded by

\begin{align*}
 &C\epsilon^2\bigl(\left(\int_0^1\int_{\mathbb T}\left|\boldsymbol R_u-\boldsymbol G\right|^2r\,d\theta\,dr\right)^{1/2}
              +\left(\int_0^1\int_{\mathbb T}\left|(Q_u,Q_v)\right|^2r\,d\theta\,dr\right)^{1/2}\bigr)\left(\int_0^1\int_{\mathbb T}\left|\nabla\omega\right|^2r\,d\theta\,dr\right)^{1/2}\\
 &\quad\le\frac\mu4\epsilon^4\int_0^1\int_{\mathbb T}\left|\nabla\omega\right|^2r\,d\theta\,dr
       +C\bigl(\int_0^1\int_{\mathbb T}\left|\boldsymbol R_u-\boldsymbol G\right|^2r\,d\theta\,dr
              +\int_0^1\int_{\mathbb T}\left|(Q_u,Q_v)\right|^2r\,d\theta\,dr\bigr).
\end{align*}
For $J_4$, we have
\begin{align*}
 &\tilde\alpha\epsilon^2\left|\int_0^1\int_{\mathbb T}
 \{\rho^e\operatorname{div}\boldsymbol u
       +(\rho^e)'(u_\theta+v)\}\omega\,r\,d\theta\,dr\right|\\
 &\quad\le C\epsilon^2\int_0^1\int_{\mathbb T}
       (|\nabla\boldsymbol u|^2+|\boldsymbol u|^2)r\,d\theta\,dr
 \le C\mathbb E.
\end{align*}
We insert the coefficient and mass flux bounds and choose $\delta_*$ so that $C\delta^2\mathbb P\le a_{\rm c}\mathbb P$.

For the first term of \eqref{eq:dpp-full-Lame-reduced}, we use
the boundedness of $W,\mathfrak k,\rho^e$ and the relation $\mathfrak k-1=O(mr^2)$.
We first apply the Cauchy inequality and then substitute the preceding boundary and source estimates into
\eqref{eq:dpp-curl-energy-exact}.
Choosing $a_{\rm c}=a_{\rm c}(\xi)$ so that $C_\xi Ca_{\rm c}\le\xi/2$ gives
\begin{equation}\label{eq:dpp-curl-viscous-return}
\begin{aligned}
 &\mu\epsilon^2\left|\int_0^1\int_{\mathbb T}Wr\omega_r
 \{\mathfrak k\tilde\alpha r\rho_\theta
       +(\mathfrak k-1)\rho^eu_\theta\}\,d\theta\,dr\right|\\
 &\quad\le \frac{\xi}{2}\|\sqrt r(u_\theta,\rho_\theta)\|_2^2
       +C\xi^{-1}\epsilon^4\int_0^1\int_{\mathbb T}
             r|\omega_r|^2\,d\theta\,dr\\
 &\quad\le \xi\left(\mathbb P+\epsilon^4\int_0^1\int_{\mathbb T}
             {r^2\bigl(|u_{rr}|^2+|(v_\neq)_{rr}|^2\bigr)}r\,d\theta\,dr\right)\\
 &\qquad+C_\xi\epsilon^4\int_0^1\int_{\mathbb T}
             |\nabla\partial_\theta(\boldsymbol u,\tau)|^2r\,d\theta\,dr
             +C_\xi\mathbb E\\
 &\qquad+C_\xi\epsilon^2\delta^2
             \|(\boldsymbol u,p,\rho,\tau)\|_{H^1}^2
             +C_\xi\epsilon\delta^2|\rho_0(1)|^2+C_\xi D_\epsilon^2.
\end{aligned}
\end{equation}

For the three rigid rotation terms in \eqref{eq:dpp-full-Lame-reduced}, the bounds \(W'=O(mr)\) and \((\rho^eW)'=O(mr)\) and smoothness at the origin give
\begin{align}
 &\epsilon^2\left|\int_0^1dr\int_{\mathbb T}d\theta\, W'r\rho^e
       (\nabla\!\cdot\bl u)v_\theta\right|
 +\epsilon^2\left|\int_0^1dr\int_{\mathbb T}d\theta\, r(\rho^eW)'{\omega}u_\theta\right|
 \notag\\
 &\qquad\leq C\epsilon^2
 \|\sqrt r(\nabla\!\cdot\bl u,{\omega})\|_2
 \|\sqrt r(u_\theta,v_\theta)\|_2
 \leq C\mathbb E .
 \label{eq:dpp-rigid-Lame-first-order}
\end{align}
Moreover,

\begin{align}
 &\epsilon^2\left|\int_0^1dr\int_{\mathbb T}d\theta\, W(\mathfrak k-1)
       (\nabla\!\cdot\bl u)_\theta
       (\rho^eu_\theta+\tilde\alpha r\rho_\theta)\right|\notag\\
 &\qquad\leq \xi\|\sqrt r(\rho^eu_\theta
                  +\tilde\alpha r\rho_\theta)\|_2^2
 + C\xi^{-1}\epsilon^4\left\|
    \frac{(u_\theta+v)_\theta}{\sqrt r}
        +\sqrt r\,v_{\theta r}\right\|_2^2
 \leq \xi\mathbb P
       + C\xi^{-1}\epsilon^4\int_0^1\int_{\mathbb T}\left|\nabla\partial_\theta(\bl u,\tau)\right|^2r\,d\theta\,dr .
 \label{eq:dpp-rigid-Lame-tangential}
\end{align}

By \eqref{eq:dpp-mass-defect-bound}, the last term of \eqref{eq:dpp-full-Lame-reduced} satisfies
\begin{align}
 &\epsilon^2\left|\int_0^1dr\int_{\mathbb T}d\theta\, W(\nabla\!\cdot\boldsymbol u)_\theta
           \{(Q_u)_\theta+(rQ_v)_r\}\right|\notag\\
 &\qquad\le C\epsilon^2\left(\int_0^1\int_{\mathbb T}\left|\nabla\partial_\theta\boldsymbol u\right|^2r\,d\theta\,dr\right)^{1/2}
       \left\|\frac{(Q_u)_\theta+(rQ_v)_r}{\sqrt r}\right\|_2\notag\\
 &\qquad\le C\delta
   \{\mathbb E+\mathbb P+\epsilon|\rho_0(1)|^2\}
      +C\epsilon^4\int_0^1\int_{\mathbb T}\left|\nabla\partial_\theta\boldsymbol u\right|^2r\,d\theta\,dr
      +CD_\epsilon^2.
 \label{eq:dpp-Lame-Q-return}
\end{align}

We further decrease $\delta_*$ so that the term in \eqref{eq:dpp-Lame-Q-return} satisfies $C\delta\mathbb P\le\xi\mathbb P$.
Combining \eqref{eq:dpp-full-Lame-reduced}, \eqref{eq:dpp-curl-viscous-return}, and \eqref{eq:dpp-rigid-Lame-first-order}--\eqref{eq:dpp-Lame-Q-return} gives

\begin{align}
 |I_{5,1}|
 \leq{}&C\xi\left\{\mathbb P+\epsilon^4\int_0^1\int_{\mathbb T}\left|r(u_{rr},v_{rr},\tau_{rr})\right|^2r\,d\theta\,dr\right\}
 +C_\xi \epsilon^2\|(\bl u,\tau)\|_{H^1}^2+C_\xi\epsilon^2\delta
       \|(\rho,p)\|_{H^1}^2\notag\\
  &+C_\xi\epsilon^4\int_0^1\int_{\mathbb T}\left|\nabla\partial_\theta(\bl u,\tau)\right|^2r\,d\theta\,dr +C_\xi D_\epsilon^2+C_\xi\epsilon\delta|\rho_0(1)|^2 .
 \label{eq:dpp-J-viscous-bound}
\end{align}

(2) Integrating $I_{5,2}$ by parts and using \eqref{eq:dpp-linear-flux} to eliminate $(r\rho^e v)_r$ gives

\begin{align}
 I_{5,2}=\frac{L\kappa R^2}{C_v^2}\epsilon^2\bigg\{&
 -\int_0^1\int_{\mathbb T}\frac Wr\tau_{\theta\theta}p_\theta\,d\theta\,dr\notag\\
 &+m\tilde\alpha\int_0^1\int_{\mathbb T}W\tau_\theta\rho^ev_\theta\,d\theta\,dr
 -C_p\int_0^1\int_{\mathbb T}r(W\rho^e)'\tau_r\tau_\theta\,d\theta\,dr\notag\\
 &+\int_0^1\int_{\mathbb T}rW'\tau_rp_\theta\,d\theta\,dr
 +m\tilde\alpha\int_0^1\int_{\mathbb T}r^2W'\tau_r\rho^ev\,d\theta\,dr\notag\\
 &-\int_0^1\int_{\mathbb T}rW\tau_{\theta r}(p_\neq)_r\,d\theta\,dr
 -W(1)\int_{\mathbb T}p_\theta\tau_r\big|_{r=1}\,d\theta\notag\\
 &-m\tilde\alpha\int_0^1\int_{\mathbb T}
    rW\tau_r(\rho^eu_\theta+u^e\rho_\theta)\,d\theta\,dr\notag\\
 &-m\tilde\alpha\int_0^1\int_{\mathbb T}
    rW\tau_r\{(Q_u)_\theta+(rQ_v)_r\}\,d\theta\,dr
 \bigg\}.
 \label{eq:dpp-I-tau3-exact}
\end{align}

Since
\[
 W'=\frac{m\tilde\alpha^2r}{\gamma R\tilde\beta}W,
 \qquad
 (W\rho^e)'=\frac{m\tilde\alpha^2r}{R\tilde\beta}
           \left(1+\frac1\gamma\right)W\rho^e,
\]
the temperature terms involving derivatives of the weights also carry a factor of $m$. The integral pairing second derivatives with pressure derivatives satisfies
\begin{align*}
 &\epsilon^2\left|\int_0^1\int_{\mathbb T}
     \left\{\frac Wr\tau_{\theta\theta}p_\theta
                 +rW\tau_{\theta r}(p_\neq)_r\right\}\,d\theta\,dr\right|\\
 &\quad\le Cm\epsilon^2
     \left(\int_0^1\int_{\mathbb T}|\nabla\tau_\theta|^2r\,d\theta\,dr\right)^{1/2}
     \left(\left\|\frac{p_\theta}{m\sqrt r}\right\|_2
                  +\left\|\frac{\sqrt r(p_\neq)_r}{m}\right\|_2\right)\\
 &\quad\le m\xi\mathbb P
       +Cm\xi^{-1}\epsilon^4
                \int_0^1\int_{\mathbb T}|\nabla\tau_\theta|^2r\,d\theta\,dr.
\end{align*}
For the wall term, we use $p/m$ and $h=\tau$ in Lemma~\ref{lem:product-wall-trace} to obtain
\begin{align*}
 &\epsilon^2\left|\int_{\mathbb T}p_\theta\tau_r\big|_{r=1}\,d\theta\right|
 =m\epsilon^2\left|\int_{\mathbb T}\frac{p_\theta}{m}\tau_r\big|_{r=1}\,d\theta\right|\\
 &\quad\le Cm\xi\left\{\mathbb P+
        \epsilon^4\int_0^1\int_{\mathbb T}|\tau_{rr}|^2r^3\,d\theta\,dr\right\}\\
 &\qquad+Cm\xi^{-3}\epsilon^4
        \int_0^1\int_{\mathbb T}|\nabla\tau_\theta|^2r\,d\theta\,dr.
\end{align*}
For the remaining volume integrals that do not involve $Q_u,Q_v$, we obtain the bound
\[
 Cm\epsilon^2
  \left(\int_0^1\int_{\mathbb T}|\nabla\tau|^2r\,d\theta\,dr\right)^{1/2}
  \left(\mathbb P^{1/2}+\|\sqrt r(Q_v)_0\|_2\right)
\]
For the last term, \eqref{eq:dpp-mass-defect-bound} gives
\begin{align*}
 &m\epsilon^2\left|\int_0^1\int_{\mathbb T}
    rW\tau_r\{(Q_u)_\theta+(rQ_v)_r\}\,d\theta\,dr\right|\\
 &\quad\le Cm\epsilon^2
  \left(\int_0^1\int_{\mathbb T}|\tau_r|^2r\,d\theta\,dr\right)^{1/2}
  \left\|\frac{(Q_u)_\theta+(rQ_v)_r}{\sqrt r}\right\|_2\\
 &\quad\le Cm\delta_*\bigl(\mathbb E+\mathbb P+
        \epsilon|\rho_0(1)|^2+\delta_*^2\mathbb H\bigr)+CmD_\epsilon^2.
\end{align*}
The Cauchy inequality and the same bound on the coefficient differences in the mass equation give
\begin{align*}
 |I_{5,2}|\le{}&Cm\xi\left\{\mathbb P+
   \epsilon^4\int_0^1\int_{\mathbb T}|\tau_{rr}|^2r^3\,d\theta\,dr\right\}\\
 &+C_\xi m\epsilon^4\int_0^1\int_{\mathbb T}
           |\nabla\partial_\theta(\boldsymbol u,\tau)|^2r\,d\theta\,dr
       +C_\xi m\mathbb E\\
 &+Cm\delta_*\bigl(\mathbb E+\mathbb P+
          \epsilon|\rho_0(1)|^2+\delta_*^2\mathbb H\bigr)+C_\xi mD_\epsilon^2.
\end{align*}

(3) We now estimate $I_{5,3}$. The bounds on the coefficients of the approximate solution give

\[
 \|\bS(\boldsymbol u^a)\|_\infty
 +\|\nabla\cdot\boldsymbol u^a\|_\infty\le C\delta/\epsilon.
\]
By \eqref{eq:dpp-positive-coercive} and the Cauchy inequality,
\begin{align}
 |I_{5,3}|&\le Cm\epsilon\delta\|\boldsymbol u\|_{H^1}
       \|\sqrt r\{(C_p\rho^e\tau-p)_\theta-m\tilde\alpha r\rho^ev\}\|_2\notag\\
 &\le\eta I_1+C\eta\|\sqrt r(Q_v)_0\|_2^2
              +C_\eta m^2\delta^2\mathbb E.
 \label{eq:dpp-I-tau45-estimate}
\end{align}

Add the bounds for the three viscous terms. In \eqref{eq:dpp-positive-coercive}, fix $L$.

First choose the parameters in front of the squared multipliers small enough to absorb these terms into the positive principal part.
We take the remaining small parameters to be fixed multiples of $\xi$.
In \eqref{eq:dpp-positive-coercive}, we use
$\|\sqrt r(Q_v)_0\|_2\le\|\sqrt r Q_v\|_2$ and \eqref{eq:dpp-mass-defect-bound}.
Substituting these bounds into \eqref{eq:dpp-positive-identity} gives
\begin{align}
 &\|\sqrt r(\rho^eu_\theta+u^e\rho_\theta,\rho^ev_\theta,r\rho^ev)\|_2^2\notag\\
 &\quad+\frac{R^2}{C_v^2}
       \|\sqrt r\{(C_p\rho^e\tau-p)_\theta-m\tilde\alpha r\rho^ev\}\|_2^2\notag\\
 &\le C\xi\left\{\mathbb P+
        \epsilon^4\int_0^1\int_{\mathbb T}\left|r(u_{rr},v_{rr},\tau_{rr})\right|^2r\,d\theta\,dr\right\}
       +C\delta_*(\mathbb P+\delta_*^2\mathbb H)\notag\\
 &\quad+C_\xi\epsilon^2\|(\boldsymbol u,\tau)\|_{H^1}^2
       +C_\xi\epsilon^2\delta\|(\rho,p)\|_{H^1}^2\notag\\
 &\quad+C_\xi\epsilon^4\int_0^1\int_{\mathbb T}\left|\nabla\partial_\theta(\boldsymbol u,\tau)\right|^2r\,d\theta\,dr
       +C_\xi\epsilon\delta_*|\rho_0(1)|^2+C_\xi D_\epsilon^2.
 \label{eq:dpp-positive-prepressure}
\end{align}

\subsection{Gradient estimate for the nonzero pressure modes}

The positive temperature term from the preceding subsection gives
\begin{equation}\label{eq:dpp-combination-control}
\begin{aligned}
 \|\sqrt r(C_p\rho^e\tau-p)_\theta\|_2
 &\le\|\sqrt r\{(C_p\rho^e\tau-p)_\theta-m\tilde\alpha r\rho^ev\}\|_2
       +m|\tilde\alpha|\,\|\sqrt r\,r\rho^ev\|_2 .
\end{aligned}
\end{equation}
For $(\rho^eu+u^e\rho)_\neq$, $(C_p\rho^e\tau-p)_\neq$, and $\rho^ev_\neq$, we apply the Poincar\'e inequality. Their angular derivatives are controlled by the left-hand side of \eqref{eq:dpp-positive-prepressure}. The equation of state gives
\begin{equation}\label{eq:dpp-pressure-state-recovery}
 \rho_\neq=\frac{p_\neq}{\gamma R\tilde\beta}
       -\frac{(C_p\rho^e\tau-p)_\neq}{C_p\tilde\beta}
       -\frac{(Q_p)_\neq}{R\tilde\beta}.
\end{equation}
In the nonzero modes of the two momentum equations, we write $\rho^eu$ as $(\rho^eu+u^e\rho)-u^e\rho$ and use the preceding identity to obtain
{\begin{align}
 \left(1-\frac{m(u^e)^2}{\gamma R\tilde\beta}\right)\frac{p_\theta}{mr}
 ={}&-\tilde\alpha(\rho^eu+u^e\rho)_\theta-2\tilde\alpha\rho^ev_\neq
       -\frac{\tilde\alpha^2r}{C_p\tilde\beta}(C_p\rho^e\tau-p)_\theta\notag\\
 &+(R_u-G_\theta)_\neq-\frac{\tilde\alpha^2r}{R\tilde\beta}(Q_p)_\theta\notag\\
 &+\epsilon^2\bigl[\mu\Delta\boldsymbol u
       +(\lambda+\mu)\nabla\operatorname{div}\boldsymbol u\bigr]_{\theta,\neq},\notag\\
 \frac1m\left((p_\neq)_r+\frac{W'}W p_\neq\right)
 ={}&-\tilde\alpha\rho^ev_\theta+2\tilde\alpha(\rho^eu+u^e\rho)_\neq
       +\frac{\tilde\alpha^2r}{C_p\tilde\beta}(C_p\rho^e\tau-p)_\neq\notag\\
 &+(R_v-G_r)_\neq+\frac{\tilde\alpha^2r}{R\tilde\beta}(Q_p)_\neq\notag\\
 &+\epsilon^2\bigl[\mu\Delta\boldsymbol u
       +(\lambda+\mu)\nabla\operatorname{div}\boldsymbol u\bigr]_{r,\neq}.
 \label{eq:dpp-pressure-principal-system}
\end{align}}
The subscript on the brackets denotes the nonzero modes of the corresponding component. Since $W'/W=m\tilde\alpha^2r/(\gamma R\tilde\beta)$,
the left-hand side of the radial equation is $(Wp_\neq)_r/(mW)$.

Multiplying the two equations by $Wp_\theta/(mr)$ and $(Wp_\neq)_r/m$, respectively, adding, and integrating gives
\begin{equation}\label{eq:dpp-weighted-pressure-coercive}
\begin{aligned}
 &{\frac1{m^2}\iint W\left[\left(1-\frac{m(u^e)^2}{\gamma R\tilde\beta}\right)
       \frac{|p_\theta|^2}{r}+r\left|(p_\neq)_r+\frac{W'}W p_\neq\right|^2\right]}\,d\theta\,dr\\
 &=\underbrace{{\begin{aligned}
 &-\iint\biggl[\tilde\alpha\{(\rho^eu+u^e\rho)_\theta+2\rho^ev_\neq\}
       +\frac{\tilde\alpha^2r}{C_p\tilde\beta}(C_p\rho^e\tau-p)_\theta\biggr]
       \frac{Wp_\theta}{m}\,d\theta\,dr\\
 &+\iint\biggl[2\tilde\alpha(\rho^eu+u^e\rho)
       +\frac{\tilde\alpha^2r}{C_p\tilde\beta}(C_p\rho^e\tau-p)
       -\tilde\alpha\rho^ev_\theta\biggr]_\neq
       \frac{(Wp_\neq)_r}{m}\,r\,d\theta\,dr
 \end{aligned}}}_{I_1}\\
 &\quad+\underbrace{\iint\left[-\boldsymbol G
       +\frac{\tilde\alpha^2r}{R\tilde\beta}
           \bigl\{(Q_p)_\neq\boldsymbol e_r-(Q_p)_\theta\boldsymbol e_\theta\bigr\}\right]
                               \cdot{\nabla(Wp_\neq/m)}\,r\,d\theta\,dr}_{I_2}\\
 &\quad+\underbrace{\iint\boldsymbol R_u\cdot{\nabla(Wp_\neq/m)}\,r\,d\theta\,dr}_{I_3}\\
 &\quad+\underbrace{\epsilon^2\iint\bigl[\mu\Delta\boldsymbol u+
         (\lambda+\mu)\nabla\operatorname{div}\boldsymbol u\bigr]
                                \cdot{\nabla(Wp_\neq/m)}\,r\,d\theta\,dr}_{I_4}.
\end{aligned}
\end{equation}

By the subsonic condition \eqref{eq:dpp-acoustic-data}, the tangential term on the left-hand side of \eqref{eq:dpp-weighted-pressure-coercive} controls $c\|p_\theta/(m\sqrt r)\|_2^2$.
By the Poincar\'e inequality and the uniform bound on $W'/W$,
\[
\begin{aligned}
 \left\|\sqrt r\,\frac{p_\neq}{m}\right\|_2
 &\le\left\|\frac{p_\theta}{m\sqrt r}\right\|_2,\\
 \left\|\sqrt r\,\frac{(p_\neq)_r}{m}\right\|_2
 &\le\left\|\sqrt r\,\frac{(Wp_\neq)_r}{mW}\right\|_2
       +C\left\|\frac{p_\theta}{m\sqrt r}\right\|_2 .
\end{aligned}
\]
Thus the left-hand side controls $c\iint|\nabla(p_\neq/m)|^2r\,d\theta\,dr$.
Similarly, the product rule gives $\|\sqrt r\,\nabla(Wp_\neq)\|_2\le C\|\sqrt r\,\nabla p_\neq\|_2$.

By \eqref{eq:dpp-combination-control} and the Cauchy inequality,
\[
 |I_1|\le\eta\iint|{\nabla(p_\neq/m)}|^2r\,d\theta\,dr+
              C_\eta\|\sqrt r({(\rho^eu+u^e\rho)_\theta,(C_p\rho^e\tau-p)_\theta},\rho^ev_\theta)\|_2^2 .
\]

By \eqref{eq:dpp-composite-rigid-source-bound},
\eqref{eq:dpp-acoustic-angular-final}, and, for $(Q_p)_\neq$, the {Poincar\'e} inequality,
\begin{align*}
 {|I_2|+|I_3|}&\le\eta\int_0^1\int_{\mathbb T}|{\nabla(p_\neq/m)}|^2r\,d\theta\,dr
       +C_\eta D_\epsilon^2\\
 &\qquad+C_\eta\delta_*^2\left\{\mathbb P
       +\epsilon^2\|(\boldsymbol u,\tau,\rho,p)\|_{H^1}^2
       +\epsilon|\rho_0(1)|^2\right\}.
\end{align*}

Applying \eqref{eq:recovery-Lame-gradient} to $I_4$ gives

\begin{align}
 {I_4}&=\mu\epsilon^2W(1)\int_{\mathbb T}u_r{\frac{p_\theta}{m}}\big|_{r=1}\,d\theta
 +(\lambda+2\mu)\epsilon^2\int_0^1\int_{\mathbb T}
           \nabla\operatorname{div}\boldsymbol u\cdot{\nabla(Wp_\neq/m)}\,r\,d\theta\,dr.
 \label{eq:dpp-K34-radial}
\end{align}
In the volume integral in $I_4$, we use \eqref{eq:dpp-continuity-full} to replace $\operatorname{div}\boldsymbol u$.
Integrating the term containing $-(\boldsymbol u^a/p^a)\cdot\nabla p$ by parts gives
\begin{align}
 &m\epsilon^2\left|\int_0^1\int_{\mathbb T}
 \nabla\left(\frac{\boldsymbol u^a}{p^a}\cdot{\nabla(p_\neq/m)}\right)
                             \cdot{\nabla(Wp_\neq/m)}\,r\,d\theta\,dr\right|\notag\\
 &\quad\le Cm(\epsilon^2+\epsilon\delta)
             \int_0^1\int_{\mathbb T}|{\nabla(p_\neq/m)}|^2r\,d\theta\,dr.
 \label{eq:dpp-pressure-transport-cartesian}
\end{align}
Here $\boldsymbol u^a\cdot n=0$. For the wall integral arising from $(p_\neq/m)\nabla W$, the Poincar\'e inequality and the trace estimate give
\[
 \frac{m\epsilon^2|W'(1)|}2
 \left|\int_{\mathbb T}\partial_\theta\!\left(\frac{u^a}{p^a}\right)
                     {(p_\neq/m)^2}\big|_{r=1}\,d\theta\right|
 \le Cm\epsilon^2\delta\int_0^1\int_{\mathbb T}|{\nabla(p_\neq/m)}|^2r\,d\theta\,dr.
\]
The zero pressure mode occurs only in $\boldsymbol u^a\cdot\nabla p_0=v^ap_{0,r}$, and
\begin{equation}\label{eq:dpp-pressure-zero-transport}
 \epsilon^2\left\|\sqrt r\nabla\left(\frac{v^a}{p^a}p_{0,r}\right)\right\|_2
 \le C\delta\left\{\epsilon^3\|\sqrt r D^2p_0\|_2
                         +\epsilon^2\|\sqrt r p_{0,r}\|_2\right\}.
\end{equation}

In the same volume integral, we integrate the term containing $(\boldsymbol u^a/\tau^a)\cdot\nabla\tau$ by parts using $\tau|_{r=1}=0$ to obtain
\begin{align}
 &\int_0^1\int_{\mathbb T}
 \nabla\left(\frac{\boldsymbol u^a}{\tau^a}\cdot\nabla\tau\right)
                         \cdot{\nabla(Wp_\neq/m)}\,r\,d\theta\,dr\notag\\
 &\quad=\int_0^1\int_{\mathbb T}
       \left(\frac{\boldsymbol u^a}{\tau^a}\cdot{\nabla(Wp_\neq/m)}\right)
                                   \Delta\tau\,r\,d\theta\,dr
       -W(1)\int_{\mathbb T}\frac{u^a}{\tau^a}{\frac{p_\theta}{m}}\tau_r\big|_{r=1}\,d\theta\notag\\
 &\qquad+\int_0^1\int_{\mathbb T}
 \left\{2\bS\left(\frac{\boldsymbol u^a}{\tau^a}\right)
       -\operatorname{div}\left(\frac{\boldsymbol u^a}{\tau^a}\right){\rm Id}\right\}
                  \nabla\tau\cdot{\nabla(Wp_\neq/m)}\,r\,d\theta\,dr.
 \label{eq:dpp-temperature-cartesian}
\end{align}
For the coefficient $(\tilde\alpha r/\tilde\beta)\boldsymbol e_\theta$, the matrix in the last term vanishes.
Hence, after multiplication by $\epsilon^2$, the absolute value of this term is bounded by
\[
 C\delta\mathbb E^{1/2}\|\sqrt r{\nabla(p_\neq/m)}\|_2
 \le\eta\|\sqrt r{\nabla(p_\neq/m)}\|_2^2+C_\eta\delta_*^2\mathbb E.
\]
For $\Delta\tau$ in the first term, we use the enthalpy equation \eqref{lm-linear-enthalpy}.
Since $(p^e)'=m\tilde\alpha^2r\rho^e$, its leading Euler part is
\[
 C_p\rho^e\tilde\alpha\tau_\theta-\tilde\alpha p_\theta-v(p^e)'
       =\tilde\alpha\{{(C_p\rho^e\tau-p)_\theta}-m\tilde\alpha r\rho^ev\}.
\]
The remaining terms satisfy
\begin{align}
 &\left\|\sqrt r\left[\kappa\epsilon^2\Delta\tau
       -\tilde\alpha\{{(C_p\rho^e\tau-p)_\theta}-m\tilde\alpha r\rho^ev\}\right]\right\|_2\notag\\
 &\quad\le C\delta\left\{\mathbb P^{1/2}
       +\epsilon\|(\boldsymbol u,\tau,\rho,p)\|_{H^1}
       +\sqrt\epsilon|\rho_0(1)|\right\}+CD_\epsilon.
 \label{eq:dpp-enthalpy-products}
\end{align}
In particular, the coefficient difference multiplying the pressure gradient gives
\[
 (\boldsymbol u^a-\boldsymbol u^e)\cdot\nabla p
       {=(\boldsymbol u^a-\boldsymbol u^e)\cdot\nabla p_\neq}+v^ap_{0,r},
\]
where the two terms on the right are bounded by ${C\delta\|\sqrt r\,\nabla p_\neq\|_2}$ and
$C\epsilon\delta\|\sqrt r p_{0,r}\|_2$, respectively.
For the remaining products of coefficients, the preceding Prandtl estimates give
\begin{align*}
 &\epsilon^2\left|\int_0^1\int_{\mathbb T}
       \left(\frac{\boldsymbol u^a}{\tau^a}\cdot{\nabla(Wp_\neq/m)}\right)
                              \Delta\tau\,r\,d\theta\,dr\right|\\
 &\quad\le\eta\|\sqrt r{\nabla(p_\neq/m)}\|_2^2
       +C_\eta\|\sqrt r\{{(C_p\rho^e\tau-p)_\theta}-m\tilde\alpha r\rho^ev\}\|_2^2
       +C_\eta D_\epsilon^2\\
 &\qquad+C_\eta\delta_*^2\left\{\mathbb P
       +\epsilon^2\|(\boldsymbol u,\tau,\rho,p)\|_{H^1}^2
       +\epsilon|\rho_0(1)|^2\right\}.
\end{align*}
For the wall terms in \eqref{eq:dpp-K34-radial} and \eqref{eq:dpp-temperature-cartesian},
apply Lemma~\ref{lem:product-wall-trace} with $h=u$ and
$h=\{u^a(\theta,1)/\tau^a(\theta,1)\}\tau$, respectively, to obtain
\begin{align}
 &\epsilon^2\left|\int_{\mathbb T}u_r{\frac{p_\theta}{m}}\big|_{r=1}\,d\theta\right|
 +\epsilon^2\left|\int_{\mathbb T}\frac{u^a}{\tau^a}{\frac{p_\theta}{m}}\tau_r\big|_{r=1}\,d\theta\right|\notag\\
 &\quad\le C\eta\|\sqrt r{\nabla(p_\neq/m)}\|_2^2
       +C\eta\epsilon^4\int_0^1\int_{\mathbb T}
                             (|u_{rr}|^2+|\tau_{rr}|^2)r^3\,d\theta\,dr\notag\\
 &\qquad+C_\eta\epsilon^4\int_0^1\int_{\mathbb T}
                 |\nabla\partial_\theta(\boldsymbol u,\tau)|^2r\,d\theta\,dr
       +C_\eta\delta_*^2\mathbb E.
 \label{eq:dpp-temperature-wall-trace}
\end{align}

The gradients of the remaining terms in the mass equation \eqref{eq:dpp-continuity-full} satisfy
\begin{align}
 &\epsilon^2\|\sqrt r\nabla(\nabla\log\rho^a\cdot\boldsymbol u)\|_2
 \le C\epsilon^2\|\sqrt r(v_\theta,(\rho^erv)_r)\|_2
                         +C\delta\mathbb E^{1/2},\notag\\
 &\epsilon^2\left\|\sqrt r\nabla\left(p\boldsymbol u^a\cdot\nabla\frac1{p^a}\right)\right\|_2
 \le C\delta\epsilon^2
              (\|\sqrt r p\|_2+\epsilon\|\sqrt r\nabla p\|_2),\notag\\
 &\epsilon^2\left\|\sqrt r\nabla\left(\tau\boldsymbol u^a\cdot\nabla\frac1{\tau^a}\right)\right\|_2
 \le C\epsilon\delta\mathbb E^{1/2},\notag\\
 &\epsilon^2\left\|\sqrt r\nabla\left(\frac{\operatorname{div}\boldsymbol F_\rho}{\rho^a}\right)\right\|_2
 \le C\epsilon\|\boldsymbol F_\rho\|_{H^2}.
 \label{eq:dpp-mass-coefficient-gradients}
\end{align}
The Euler term in the first estimate is $\nabla\log\rho^e\cdot\boldsymbol u
=m\tilde\alpha^2rv/(R\tilde\beta)$. The mass equation gives
\[
 (\rho^erv)_r=-{(\rho^eu+u^e\rho)_\theta}-(Q_u)_\theta-(rQ_v)_r.
\]
When a second derivative of a Prandtl coefficient in the difference multiplies $v$, we use Hardy's inequality with $v|_{r=1}=0$.
For the second estimate, we use
\[
 \boldsymbol u^a\cdot\nabla\frac1{p^a}
       =-\frac{(u^a/r)p^a_\theta+v^ap^a_r}{(p^a)^2}:
\]
This coefficient and its gradient are $O(\epsilon\delta)$ and $O(\delta)$, respectively.
We substitute these estimates into \eqref{eq:dpp-K34-radial} and combine them with the bounds for the Euler terms and the sources.
Absorbing a small multiple of the squared pressure gradient and using {\eqref{lm-H1-bridge}} gives
\begin{align}
 \int_0^1\int_{\mathbb T}|{\nabla(p_\neq/m)}|^2r\,d\theta\,dr
 \le{}&C_\eta\|\sqrt r({(\rho^eu+u^e\rho)_\theta,(C_p\rho^e\tau-p)_\theta},\rho^ev_\theta,r\rho^ev)\|_2^2\notag\\
 &+C_\eta(\mathbb E+\epsilon|\rho_0(1)|^2+D_\epsilon^2)\notag\\
 &+C\eta\epsilon^4\int_0^1\int_{\mathbb T}
                   (|u_{rr}|^2+|\tau_{rr}|^2)r^3\,d\theta\,dr\notag\\
 &+C_\eta\epsilon^4\int_0^1\int_{\mathbb T}
                 |\nabla\partial_\theta(\boldsymbol u,\tau)|^2r\,d\theta\,dr
       +C_\eta\delta_*\mathbb P+C_\eta\delta_*^2\mathbb H.
 \label{eq:dpp-pressure-final}
\end{align}

\subsection{Combining the positivity estimates}

Differentiating \eqref{eq:dpp-pressure-state-recovery} in the angular variable and using the positive lower bound for $\rho^e$ gives
\[
 |u_\theta|+|\tau_\theta|+|\rho_\theta|
 \le C\bigl(|(\rho^eu+u^e\rho)_\theta|+|(C_p\rho^e\tau-p)_\theta|
                  +|p_\theta|+|(Q_p)_\theta|\bigr).
\]
We use the mass equation \eqref{eq:dpp-linear-flux} to estimate $(\rho^erv)_r$
and apply \eqref{eq:dpp-acoustic-angular-final} and \eqref{eq:dpp-mass-defect-bound}
to the coefficient differences. Absorbing small multiples of the angular terms and using {\eqref{lm-H1-bridge}} to bound $\epsilon^2\|\nabla\rho\|_{L^2(\Omega)}^2$ gives
\begin{align}\label{eq:dpp-positive-physical}
 \mathbb P\le{}&C\left\{\|\sqrt r({(\rho^eu+u^e\rho)_\theta,(C_p\rho^e\tau-p)_\theta},\rho^ev_\theta)\|_2^2
       +\|\sqrt r{\nabla(p_\neq/m)}\|_2^2
       +\mathbb E+\epsilon|\rho_0(1)|^2+D_\epsilon^2\right\}
       +C\delta_*^2\mathbb H.
\end{align}
In \eqref{eq:dpp-pressure-final}, first choose $\eta$ so that the coefficient of the second radial derivatives is sufficiently small.
Denote the parameter in \eqref{eq:dpp-positive-prepressure} by $\xi_1$.
Use \eqref{eq:dpp-combination-control} in the preceding two inequalities and take $C_\eta\xi_1$ sufficiently small.
We estimate $v_{0,rr}$ by \eqref{eq:dehg-v0rr-bound}
and decrease $\delta_*,\epsilon_0$ to absorb a small multiple of $\mathbb P$.
By \eqref{eq:dpp-temperature-wall-trace}, the second radial derivatives arising from the wall product are controlled by $C\xi\mathbb H$, while the term involving a second derivative with at least one angular derivative,
\[
 C_\xi\epsilon^4\|\sqrt r\,\nabla\partial_\theta(\boldsymbol u,\tau)\|_2^2
\]
remains on the right-hand side. Taking $C_\xi\delta_*^2\le\xi$ gives \eqref{eq:dpp-all-positivex}.

All these parameters are independent of $m$. This proves Proposition~\ref{prop:positivefinal}.

\section{Estimates for the means}
\label{sec:detmean-general}

{\red This section closes the loop left open by the positivity estimate: the quantity $\epsilon|\rho_0(1)|^2$ on the right of \eqref{eq:dpp-all-positivex} is not controlled by $\mathbb P_m$. The logic is a chain of three reductions: (i) the state law at the wall expresses $\rho_0(1)$ through $p_0(1)$; (ii) the radial momentum equation expresses $p_0(1)$ through the temperature mean, the $m$-weighted velocity mean, and controllable residuals; (iii) the two means are estimated with the test functions of Lemma~\ref{lem:mean-integral-identities}, which avoid the factor $\epsilon^{-1}$ that a naive use of the Poincar\'e inequality would lose.

The right-hand side of the positivity estimate still contains $\epsilon|\rho_0(1)|^2$. The equation of state at the wall \eqref{eq:detmean-wall-state} and the estimate for the nonzero pressure modes give}{\blue This section closes the loop left open by the positivity estimate: the quantity $\epsilon|\rho_0(1)|^2$ on the right of \eqref{eq:dpp-all-positivex} is not controlled by $\mathbb P_m$. The argument is a chain of three reductions. First, the equation of state at the wall \eqref{eq:detmean-wall-state} together with the estimate for the nonzero pressure modes reduces $\rho_0(1)$ to the pressure mean $p_0(1)$:}
\[
 |\rho_0(1)|\le C|p_0(1)|+C\delta\,m\mathbb P_m^{1/2}.
\]
To determine $p_0(1)$, set $J(r)=\int_0^r s\rho^e(s)\,ds$. Here and below we omit the subscript $m$ from the leading Euler profiles. Integration by parts gives
\[
 \frac{J(1)p_0(1)}{\rho^e(1)}
 =\int_0^1 rp_0\,dr+\int_0^1 J\left(\frac{p_0}{\rho^e}\right)'dr .
\]
For the first term, we use the equation of state and the zero-mass condition $\int_0^1r\rho_0\,dr=0$. For the second, we write the radial momentum equation as
$rp_r/m=2\rho^e\tilde\alpha ru+\tilde\alpha^2r^2\rho+\mathcal R_r$.
Taking the angular mean and adding the two terms gives
{\begin{equation}\label{eq:detmean-rho-boundary-identity}
\begin{aligned}
 \frac{J(1)p_0(1)}{R\tilde\beta\rho^e(1)}
 ={}&\underbrace{\frac{\rho^e(0)}{\tilde\beta}\int_0^1r\tau_0\,dr}_{I_{r,1}}
 +\underbrace{\frac{2m\tilde\alpha}{R\tilde\beta}\int_0^1J u_0\,dr}_{I_{r,2}}\\
 &+\underbrace{m\int_0^1\frac{J(\mathcal R_r)_0}{R\tilde\beta\rho^e r}\,dr}_{I_{r,3}}
 +\underbrace{\int_0^1\frac{\rho^e(0)r}{\tilde\beta\rho^e}
       [(\rho^a-\rho^e)\tau+(\tau^a-\tilde\beta)\rho]_0\,dr}_{I_{r,4}}.
\end{aligned}
\end{equation}}

The given sources, the energy and positivity estimates, and the higher-order energy control $I_{r,3}$ and $I_{r,4}$. We still need to estimate the temperature mean in $I_{r,1}$ and the velocity mean in $I_{r,2}$. Using only the zero wall value of the temperature and the Poincar\'e inequality gives
\[
 \mathbb M_m=\epsilon\left|\int_0^1r\tau_0\,dr\right|^2
 \le C\epsilon\int_0^1\int_{\mathbb T}|\nabla\tau|^2r\,d\theta\,dr
 \le C\epsilon^{-1}\mathbb E_m .
\]
To avoid this loss, we estimate the temperature mean directly from the heat conduction term. For the velocity mean we also need the internal energy equation. Indeed, in the full system, after testing the momentum equation with $m$ times the velocity, the pressure terms in the two equations satisfy
\[
 \boldsymbol u\cdot\nabla p+p\operatorname{div}\boldsymbol u
 =\operatorname{div}(R\rho\tau\boldsymbol u)=R\rho\boldsymbol u\cdot\nabla\tau .
\]
{\blue Let us explain the idea in one sentence before the computations. Since $\rho\boldsymbol u=\nabla^\perp\Phi$, any weight $F(\Phi)$ is transported by the flow: $\operatorname{div}(F(\Phi)\rho\boldsymbol u)=0$. Testing the internal energy equation with $F(\Phi)/\tau$ therefore cancels the convective and pressure-work terms exactly, and only the heat conduction term survives; its radial average is precisely a weighted mean of $\tau_0$. The second identity does the same for the momentum equation tested with $mF(\Phi)\boldsymbol u$, which produces the $m$-weighted velocity mean needed in step (ii) above. This is the mechanism that replaces the Poincar\'e inequality and removes the loss of $\epsilon^{-1}$.}
With a weight depending on the stream function of the mass flux, the integral of this expression cancels with the remaining convective terms. After linearization about the approximate solution, we choose the weight so that the tangential viscous term gives $\mu I_{r,2}$. The heat conduction term then yields a temperature mean with weight $rG(r^2)$. We therefore first estimate, for general $G$, the integral $\int_0^1rG(r^2)\tau_0\,dr$.

\begin{proposition}\label{prop:averagefinal}
Take $\delta_*,\epsilon_0$ sufficiently small. For $0<m\le1$, solutions of the above linear system satisfy
\begin{align}
 \epsilon|\rho_0(1)|^2
 &\le C\mathbb M_m
       +C(\delta_*^2+\epsilon_0)(\mathbb E_m+\mathbb P_m+\mathbb H_m)
       +CD_\epsilon^2,
 \label{eq:detmean-rho-boundary-final}\\
 \mathbb M_m
 &\le CD_\epsilon^2+C\delta_*^2(\mathbb E_m+\mathbb P_m)
       +C\delta_*^2(\delta_*^2+\epsilon_0)\mathbb H_m.
 \label{lm-mean-row}
\end{align}
with constants independent of $m,\epsilon$.
\end{proposition}

In what follows we also omit the subscript $m$ from the energy quantities.

\subsection{Integral identities}

We use the following two identities for the temperature and velocity means, respectively.
\begin{lemma}\label{lem:mean-integral-identities}
Let $(\rho,\boldsymbol u,\tau)$ be smooth fields such that $\rho,\tau>0$, $p=R\rho\tau$, and
\[
 \operatorname{div}(\rho\boldsymbol u)=0,\qquad
 \boldsymbol u\cdot n=0,\qquad
 \rho\boldsymbol u=\nabla^\perp\Phi.
\]
On the range of $\Phi$, let $F\in C^2$ be arbitrary. Then
\begin{align}
 &\int_0^1\int_{\mathbb T}
 (C_v\rho\boldsymbol u\cdot\nabla\tau+p\operatorname{div}\boldsymbol u)
                 \frac{F(\Phi)}{\tau}\,r\,d\theta\,dr=0,
 \label{eq:detmean-full-entropy-integral}\\
 &\int_0^1\int_{\mathbb T}
 (m\rho\boldsymbol u\cdot\nabla\boldsymbol u+\nabla p)
                 \cdot F(\Phi)\boldsymbol u\,r\,d\theta\,dr\notag\\
 &\quad+\int_0^1\int_{\mathbb T}
 (C_v\rho\boldsymbol u\cdot\nabla\tau+p\operatorname{div}\boldsymbol u)
                              F(\Phi)\,r\,d\theta\,dr=0.
 \label{eq:detmean-nonlinear-cancellation}
\end{align}
\end{lemma}

\begin{proof}
The mass equation and the equation of state give
\begin{align*}
 \frac{C_v\rho\boldsymbol u\cdot\nabla\tau+p\operatorname{div}\boldsymbol u}{\tau}
 &=\rho\boldsymbol u\cdot\nabla(C_v\log\tau-R\log\rho),\\
 \boldsymbol u\cdot\nabla p+p\operatorname{div}\boldsymbol u
 &=R\rho\boldsymbol u\cdot\nabla\tau.
\end{align*}
Since $\rho\boldsymbol u=\nabla^\perp\Phi$,
\[
 \operatorname{div}\bigl(F(\Phi)\rho\boldsymbol u\bigr)=0,\qquad
 \iint F(\Phi)\rho\boldsymbol u\cdot\nabla f\,r\,d\theta\,dr=0 .
\]
The second identity uses $\boldsymbol u\cdot n=0$. Taking $f=C_v\log\tau-R\log\rho$ and $f=m|\boldsymbol u|^2/2+C_p\tau$ in turn gives the two asserted identities.
\end{proof}

\subsection{Weighted temperature means}

\begin{lemma}\label{lem:detmean-scalar-bridge}
For every $G\in C^1([0,1])$, we have
\begin{equation}\label{eq:detmean-temperature-moment-final}
\begin{aligned}
 \sqrt\epsilon\left|\int_0^1rG(r^2)\tau_0\,dr\right|
 \le{}&C\epsilon^{-3/2}
       \bigl(\|\sqrt r R_\tau\|_2+\|\boldsymbol F_\rho\|_{H^3}\bigr)\\
 &+C\delta\bigl(\mathbb E+\mathbb P+\epsilon|\rho_0(1)|^2\bigr)^{1/2}.
\end{aligned}
\end{equation}
with a constant depending on $\|G\|_{C^1}$ and independent of $m,\epsilon$.
\end{lemma}

\begin{proof}
To extract from $\Delta\tau$ the weighted mean $\int_0^1rG(r^2)\tau_0\,dr$, we first solve the radial equation
\begin{equation}\label{eq:detmean-temperature-adjoint}
 (r\phi')'=rG(r^2),\qquad \phi(1)=0,\quad\phi'(0)=0,
 \qquad
 \phi(r)=-\int_r^1\frac1t\int_0^t sG(s^2)\,ds\,dt.
\end{equation}
The stream function of the leading Euler flow satisfies
\begin{equation}\label{eq:detmean-euler-stream}
 \Phi_e^{(0)}(r)=\tilde\alpha\int_1^r s\rho^e(s)\,ds,
 \qquad \frac{d\Phi_e^{(0)}}{d(r^2)}
                   =\frac{\tilde\alpha\rho^e(r)}2\ge c>0.
\end{equation}
We may therefore set $F(\Phi_e^{(0)}(r))=\phi(r)$ and extend the weight to $F\in C_c^2(\mathbb R)$ with $F(0)=0$ and $\|F\|_{C^2}\le C\|G\|_{C^1}$.

The right-hand side of the mass equation is $\operatorname{div}\boldsymbol F_\rho$. To derive the counterpart of \eqref{eq:detmean-full-entropy-integral} in the presence of this source, set
\begin{equation}\label{eq:dpp-stream}
\begin{aligned}
 \nabla^\perp\Phi^a&=\rho^a\boldsymbol u^a,
                         &\Phi^a|_{r=1}&=0,\\
 \Phi(r,\theta)&=-\int_r^1
       (\rho^au+\rho u^a-F_\rho^\theta)(s,\theta)\,ds,
                         &\Phi|_{r=1}&=0.
\end{aligned}
\end{equation}
By the mass equation, $\nabla^\perp\Phi=\rho^a\boldsymbol u+\rho\boldsymbol u^a-\boldsymbol F_\rho$.
Set
\begin{equation}\label{eq:detmean-variation-path}
\begin{aligned}
 \rho_s&=\rho^a+s\rho,\qquad \tau_s=\tau^a+s\tau,
                         \qquad p_s=R\rho_s\tau_s,\\
 \Phi_s&=\Phi^a+s\Phi,\\
 \rho_s\boldsymbol u_s&=\nabla^\perp\Phi_s+s\boldsymbol F_\rho
       =\rho^a\boldsymbol u^a+s(\rho^a\boldsymbol u+\rho\boldsymbol u^a).
\end{aligned}
\end{equation}
Then $\operatorname{div}(\rho_s\boldsymbol u_s)=s\operatorname{div}\boldsymbol F_\rho$, and at $s=0$ the derivatives of the velocity and pressure are $\boldsymbol u,p$, respectively.
{\blue The point of introducing the path $(\rho_s,\boldsymbol u_s,\tau_s,\Phi_s)$ is to recycle the exact identity \eqref{eq:detmean-full-entropy-integral}, which is valid only for a genuine divergence-free flux: along the path the flux satisfies $\rho_s\boldsymbol u_s=\nabla^\perp\Phi_s+s\boldsymbol F_\rho$, so the divergence of the extra term is tracked explicitly by $s\operatorname{div}\boldsymbol F_\rho$, and differentiating the identity in $s$ at $s=0$ produces the linearized version that includes the mass-flux source.}
Since $\operatorname{div}(F(\Phi_s)\nabla^\perp\Phi_s)=0$ and $\Phi_s|_{r=1}=0$, for any smooth $f_s$ we have
\begin{equation}\label{eq:detmean-transport-variation}
 {\iint F(\Phi_s)\rho_s\boldsymbol u_s\cdot\nabla f_s\,r\,d\theta\,dr
 =s\iint F(\Phi_s)\boldsymbol F_\rho\cdot\nabla f_s\,r\,d\theta\,dr.}
\end{equation}

Write
\begin{align*}
 w&=\frac{F(\Phi^a)}{\tau^a},\qquad w_0=\frac{\phi(r)}{\tilde\beta},\\
 \dot w&=\left.\frac d{ds}\right|_{s=0}\frac{F(\Phi_s)}{\tau_s}
       =\frac{F'(\Phi^a)\Phi}{\tau^a}
                    -\frac{F(\Phi^a)\tau}{(\tau^a)^2},\\
 \mathcal T_a&=C_v\rho^a\boldsymbol u^a\cdot\nabla\tau^a
                         +p^a\operatorname{div}\boldsymbol u^a.
\end{align*}
Multiplying the temperature equation \eqref{eq:dehg-temperature} by $w=F(\Phi^a)/\tau^a$ and integrating gives
\begin{align*}
 &\iint w\bigl\{C_v\rho^a\boldsymbol u^a\cdot\nabla\tau
 +C_v(\rho^a\boldsymbol u+\rho\boldsymbol u^a)\cdot\nabla\tau^a\\
 &\hspace{18mm}+p^a\operatorname{div}\boldsymbol u
       +p\operatorname{div}\boldsymbol u^a-\kappa\epsilon^2\Delta\tau\bigr\}
                                      r\,d\theta\,dr\\
 &\quad-m\epsilon^2\iint w\{4\mu\bS(\boldsymbol u^a):\bS(\boldsymbol u)
      +2\lambda\operatorname{div}\boldsymbol u^a\operatorname{div}\boldsymbol u\}
                       \,r\,d\theta\,dr
 =\iint wR_\tau\,r\,d\theta\,dr .
\end{align*}
In \eqref{eq:detmean-transport-variation} take $f_s=C_v\log\tau_s-R\log\rho_s$. Since $p_s=R\rho_s\tau_s$ and $\operatorname{div}(\rho_s\boldsymbol u_s)=s\operatorname{div}\boldsymbol F_\rho$,
\begin{align*}
 &\iint \frac{F(\Phi_s)}{\tau_s}
   (C_v\rho_s\boldsymbol u_s\cdot\nabla\tau_s+p_s\operatorname{div}\boldsymbol u_s)\,r\,d\theta\,dr\\
 &\qquad=s\iint F(\Phi_s)\bigl\{\boldsymbol F_\rho\cdot\nabla f_s
                     +R\operatorname{div}\boldsymbol F_\rho\bigr\}\,r\,d\theta\,dr .
\end{align*}
Differentiate at $s=0$. The integrals of the four first-order terms in the temperature equation tested with $w$ sum to the derivative of the right-hand side minus $\iint\mathcal T_a\dot w\,r\,d\theta\,dr$.
In the heat conduction term, both $w_0=\phi/\tilde\beta$ and $\tau$ vanish at the wall. Hence
\[
 \iint w_0\Delta\tau\,r\,d\theta\,dr
 =\iint\tau\Delta w_0\,r\,d\theta\,dr
 =\frac{2\pi}{\tilde\beta}\int_0^1rG(r^2)\tau_0\,dr .
\]
Moving the integral involving $w-w_0$ to the right-hand side gives
\begin{equation}\label{eq:detmean-full-thermal-test}
 \frac{2\pi\kappa\epsilon^2}{\tilde\beta}
       \int_0^1rG(r^2)\tau_0\,dr=I_1+I_2+I_3+I_4,
\end{equation}
where
\begin{align*}
 I_1&=\kappa\epsilon^2\int_0^1\int_{\mathbb T}
              \nabla\tau\cdot\nabla(w-w_0)\,r\,d\theta\,dr,\\
 I_2&=-\int_0^1\int_{\mathbb T}\mathcal T_a\dot w\,r\,d\theta\,dr,\\
 I_3&=-m\epsilon^2\int_0^1\int_{\mathbb T}
 \{4\mu\bS(\boldsymbol u^a):\bS(\boldsymbol u)
       +2\lambda\operatorname{div}\boldsymbol u^a\operatorname{div}\boldsymbol u\}
                                         w\,r\,d\theta\,dr,\\
 I_4&=-\int_0^1\int_{\mathbb T}R_\tau w\,r\,d\theta\,dr\\
 &\quad+\int_0^1\int_{\mathbb T}\boldsymbol F_\rho\cdot
 \{F(\Phi^a)\nabla(C_v\log\tau^a-R\log\rho^a)
       -RF'(\Phi^a)\nabla\Phi^a\}\,r\,d\theta\,dr.
\end{align*}

In $I_1$ we estimate $\nabla(w-w_0)$, and in $I_3$ we estimate $w\bS(\boldsymbol u^a)$ and $w\operatorname{div}\boldsymbol u^a$. The profile bounds give
\[
 |F(\Phi^a)|\le C(1-r),\qquad
 \|\Phi^a-\Phi_e^{(0)}\|_\infty\le C\epsilon\delta,
 \qquad \|\sqrt r\,w\|_2\le C.
\]
In the identity
\[
 \nabla(w-w_0)=\frac{F'(\Phi^a)}{\tau^a}\nabla(\Phi^a-\Phi_e^{(0)})
 +\left(\frac{F'(\Phi^a)}{\tau^a}
       -\frac{F'(\Phi_e^{(0)})}{\tilde\beta}\right)\nabla\Phi_e^{(0)}
 -\frac{F(\Phi^a)}{(\tau^a)^2}\nabla\tau^a
\]
the outer correction is $O(\epsilon\delta)$. In the last term, $F(\Phi^a)=O(1-r)$ offsets the factor $\epsilon^{-1}$ from normal differentiation of the layer profile in $\nabla\tau^a$. Using
\[
 \left\|\sqrt r\left(1+\frac{1-r}{\epsilon}\right)^{1-N}\right\|_2
 \le C\sqrt\epsilon,\qquad N\ge3,
\]
and the vanishing of the strain for rigid rotation, we obtain
\begin{align}
 \|\sqrt r\,\nabla(w-w_0)\|_2&\le C\delta\sqrt\epsilon,
 \label{eq:detmean-full-weight-bound}\\
 \|\sqrt r\,w\bS(\boldsymbol u^a)\|_2
 +\|\sqrt r\,w\operatorname{div}\boldsymbol u^a\|_2
 &\le C\delta\sqrt\epsilon.
 \label{eq:detmean-heating-bounds}
\end{align}
Thus the Cauchy inequality and $m\le1$ give
\[
 |I_1|+|I_3|
 \le C\delta\epsilon^{5/2}\|\sqrt r\nabla(\boldsymbol u,\tau)\|_2
 \le C\delta\epsilon^{3/2}\mathbb E^{1/2}.
\]

We now estimate $I_2$. In the outer momentum and internal energy equations, viscosity, heat conduction, and viscous heating all carry a factor of $\epsilon^2$.
The leading flow is an isothermal rigid rotation, with zero strain, Lam\'e term, and temperature gradient. Derivatives of the higher-order Euler corrections are $O(\epsilon\delta)$.
By \eqref{profile-exactification-bound}, the corrections to the composite velocity and density contribute $O(\delta\epsilon^{K-5})$ to the left-hand side below, and the pressure correction is constant. Thus
\begin{equation}\label{eq:detmean-full-thermal-defect}
 {\bigl\|(\rho^a\boldsymbol u^a\cdot\nabla\boldsymbol u^a+\nabla\Pi^a)_E\bigr\|_\infty
       +\|(\mathcal T_a)_E\|_\infty\le C\delta\epsilon^3 .}
\end{equation}
In $(\mathcal T_a)_P$, we have $v^a=O(\epsilon\delta)$, and the normal Prandtl velocity also starts at first order.
By \eqref{lem:composite-coefficient-bounds}, we have $|(\mathcal T_a)_P|\le C\delta e^{-c(1-r)/\epsilon}$.
To estimate the part of $(\mathcal T_a)_P\dot w$ containing $\Phi$, decompose the density in \eqref{eq:dpp-stream} into $\rho_\neq$, $\rho_0-\rho_0(1)$, and $\rho_0(1)$ and interchange the order of integration. This gives
\begin{align*}
 &\int_{1/2}^1\int_{\mathbb T}e^{-c(1-r)/\epsilon}|\Phi|\,r\,d\theta\,dr\\
 &\quad\le C\epsilon^{5/2}\|\sqrt r(u_r,\rho_{0,r})\|_2
 +C\epsilon^{3/2}\|\sqrt r\rho_\theta\|_2
 +C\epsilon^2|\rho_0(1)|+C\epsilon^2\|\boldsymbol F_\rho\|_{H^3}.
\end{align*}
For the first term, use the zero wall values of $u$ and $\rho_0-\rho_0(1)$. In the second, estimate $\rho_\neq$ by the Poincar\'e inequality. On $r\le 1/2$ use \eqref{eq:physical-H1-three-energies}. Then $F(\Phi^a)=O(1-r)$ and $\tau(1)=0$ give
\begin{align}
 &\int_0^1\int_{\mathbb T}e^{-c(1-r)/\epsilon}|\Phi|\,r\,d\theta\,dr\notag\\
 &\quad\le C\epsilon^{3/2}
       (\mathbb E+\mathbb P+\epsilon|\rho_0(1)|^2)^{1/2}
       +C\epsilon^2\|\boldsymbol F_\rho\|_{H^3},\notag\\
 &\int_0^1\int_{\mathbb T}e^{-c(1-r)/\epsilon}|F(\Phi^a)\tau|\,r\,d\theta\,dr\notag\\
 &\quad\le C\|\sqrt r(1-r)^2e^{-c(1-r)/\epsilon}\|_2
                 \left\|\frac{\sqrt r\tau}{1-r}\right\|_2
       \le C\epsilon^{5/2}\|\sqrt r\nabla\tau\|_2,\notag\\
 &\|\sqrt r(\Phi,\tau)\|_2
       \le C\epsilon^{-1}(\mathbb E+\mathbb P+\epsilon|\rho_0(1)|^2)^{1/2}
            +C\|\boldsymbol F_\rho\|_{H^3}.
 \label{eq:detmean-full-stream-bounds}
\end{align}
The last estimate follows from \eqref{eq:dpp-stream} and \eqref{eq:physical-H1-three-energies}.
Substitution into $I_2$ gives
\begin{align*}
 |I_2|&\le C\delta\epsilon^3\|\sqrt r(\Phi,\tau)\|_2
 +C\delta\int_0^1\int_{\mathbb T}e^{-c(1-r)/\epsilon}
                      (|\Phi|+|F(\Phi^a)\tau|)\,r\,d\theta\,dr\\
 &\le C\delta\epsilon^{3/2}
       (\mathbb E+\mathbb P+\epsilon|\rho_0(1)|^2)^{1/2}
       +C\delta\epsilon^2\|\boldsymbol F_\rho\|_{H^3}.
\end{align*}

The coefficients in $I_4$ satisfy
\[
 \|F(\Phi^a)\nabla(C_v\log\tau^a-R\log\rho^a)
          -RF'(\Phi^a)\nabla\Phi^a\|_\infty\le C,
\]
Hence
\[
 |I_4|\le C\bigl(\|\sqrt rR_\tau\|_2+\|\boldsymbol F_\rho\|_{H^3}\bigr).
\]
Substitution into \eqref{eq:detmean-full-thermal-test} and division by $\epsilon^{3/2}$ give the assertion.
\end{proof}

\subsection{Remainder terms in the radial momentum equation}

{\blue This short subsection identifies the source term $(\mathcal R_r)_0$ that appears in the boundary density identity \eqref{eq:detmean-rho-boundary-identity}; the point is that every contribution to it is already controlled by the energy and positivity estimates, so that only the two means in $I_{r,1}$ and $I_{r,2}$ require genuinely new arguments.}
In \eqref{eq:detmean-rho-boundary-identity}, we first identify the terms making up $(\mathcal R_r)_0$. The leading Euler density satisfies
\begin{equation}\label{eq:detmean-rigid-balance}
 R\tilde\beta(\rho^e)'=m\tilde\alpha^2r\rho^e.
\end{equation}
The averaged mass equation, the zero-mass condition, and the equation of state give
\begin{align}
 [\rho^av+\rho v^a]_0&=(F_\rho^r)_0,
 \qquad F_\rho^r|_{r=1}=0,\qquad \int_0^1r\rho_0\,dr=0,\notag\\
 \int_0^1rp_0\,dr
 &=R\int_0^1r\Bigl\{\rho^e\tau_0+
 [ (\rho^a-\rho^e)\tau+(\tau^a-\tilde\beta)\rho ]_0\Bigr\}\,dr.
 \label{eq:detmean-mass-normalization}
\end{align}
Averaging the radial momentum equation and eliminating $\rho_0$ by the equation of state gives
\begin{align}
 \left(\frac{p_0}{\rho^e}\right)'
 ={}&2m\tilde\alpha u_0-\frac{m\tilde\alpha^2r}{\tilde\beta}\tau_0
       +\frac{m{(\mathcal R_r)_0}}{\rho^e r}\notag\\
 &-\frac{m\tilde\alpha^2r}{\tilde\beta\rho^e}
    [(\rho^a-\rho^e)\tau+(\tau^a-\tilde\beta)\rho]_0,
 \label{eq:detmean-rho-zero-ode}\\
 {(\mathcal R_r)_0}={}&(rR_v)_0
 +(\lambda+2\mu)\epsilon^2
       \left(rv_{0,rr}+v_{0,r}-\frac{v_0}{r}\right)\notag\\
 &-\Big[\rho^a u^a v_\theta
 +(\rho^a u+\rho u^a)v^a_\theta
 +r\rho^a v^a v_r+r(\rho^a v+\rho v^a)v^a_r\Big]_0\notag\\
 &+2[(\rho^a u^a-\rho^e\tilde\alpha r)u]_0
 +[((u^a)^2-\tilde\alpha^2r^2)\rho]_0.
 \label{eq:detmean-R0-all-terms}
\end{align}
Substitute \eqref{eq:detmean-mass-normalization} and \eqref{eq:detmean-rho-zero-ode} into the integration-by-parts identity at the beginning of this section. By \eqref{eq:detmean-rigid-balance}, we have $m\tilde\alpha^2J/(R\tilde\beta)=\rho^e-\rho^e(0)$. Collecting the coefficients of $\tau_0$ gives \eqref{eq:detmean-rho-boundary-identity}.

We first estimate $I_{r,3}$. In the viscous term of \eqref{eq:detmean-R0-all-terms}, write
$a=J/\rho^e$. By $J'=\rho^e r$ and \eqref{eq:detmean-rigid-balance},
\[
 a'=r-\frac{m\tilde\alpha^2}{R\tilde\beta}ra,\qquad
 a''-\frac{a'}r=-\frac{m\tilde\alpha^2}{R\tilde\beta}ra'=O(r^2).
\]
By $v_0(1)=0$, $a=O(r^2)$, and smoothness at the origin, integration by parts gives
\[
 \int_0^1a\left(v_0''+\frac{v_0'}r-\frac{v_0}{r^2}\right)dr
 =a(1)v_0'(1)+\int_0^1\left(a''-\frac{a'}r\right)v_0\,dr.
\]
On $1/2<r<1$, the one-dimensional trace estimate for $v_0'$ gives
\[
 \epsilon^2|v_0'(1)|
 \le C\bigl(\epsilon\|\sqrt r\,v_0'\|_2+
             \epsilon^3\|\sqrt r\,v_0''\|_2\bigr)
 \le C(\mathbb E+\mathbb H)^{1/2}.
\]
Here $v_0''=(\boldsymbol e_r\cdot\partial_{rr}\boldsymbol u)_0$, whose squared $L^2$ norm is bounded by the sum of the squared $L^2$ norms of the second derivatives of the velocity. Thus
\begin{equation}\label{eq:detmean-v0-diffusion-return}
 \epsilon^{5/2}\left|\int_0^1\frac{J}{\rho^e}
       \left(v_0''+\frac{v_0'}r-\frac{v_0}{r^2}\right)dr\right|
 \le C\sqrt{\epsilon_0}(\mathbb E+\mathbb H)^{1/2}.
\end{equation}

For the convective terms in ${(\mathcal R_r)_0}$, we first use $[\rho^e u^e v_\theta]_0=0$. By the profile estimates,
\[
 \begin{aligned}
 &\|\sqrt r\,(\rho^a u^a-\rho^e u^e,(u^a)^2-(u^e)^2,v^a_r)\|_2
      \le C\delta\sqrt\epsilon,\\
 &\|v^a\|_\infty+\|v^a_\theta\|_\infty\le C\delta\epsilon .
 \end{aligned}
\]
Since $J/(\rho^e r)=O(r)$, the Cauchy inequality gives
\begin{align*}
 &\sqrt\epsilon\left|\int_0^1\frac{J}{\rho^e r}
      \big[2(\rho^a u^a-\rho^e u^e)u+
        ((u^a)^2-(u^e)^2)\rho\big]_0\,dr\right|
 \le C\delta\epsilon\|\sqrt r\,(u,\rho)\|_2,\\
 &\sqrt\epsilon\left|\int_0^1\frac{J}{\rho^e r}
      \big[\rho^a u^a v_\theta+(\rho^a u+\rho u^a)v^a_\theta
           +r\rho^a v^a v_r+r(\rho^a v+\rho v^a)v^a_r\big]_0\,dr\right|\\
 &\hspace{12mm}\le C\delta\epsilon\|\sqrt r\,(u,v,\rho,v_r,v_\theta)\|_2 .
\end{align*}
The velocity and temperature vanish at the wall, and the density has zero spatial mean. The Poincar\'e inequality and the definitions of $\mathbb E,\mathbb P$, together with the bounds for the given sources, give
\begin{equation}\label{eq:detmean-radial-third}
 \sqrt\epsilon\,|I_{r,3}|
 \le Cm\left\{\sqrt\epsilon\|\sqrt r R_v\|_2
 +\delta(\mathbb E+\mathbb P)^{1/2}
 +\sqrt{\epsilon_0}(\mathbb E+\mathbb H)^{1/2}\right\}.
\end{equation}
For $I_{r,4}$, the weight $\rho^e(0)/(\tilde\beta\rho^e)$ is uniformly bounded, and the same argument gives
\begin{equation}\label{eq:detmean-radial-fourth}
 \begin{aligned}
 \sqrt\epsilon\,|I_{r,4}|
 &\le C\sqrt\epsilon\|\sqrt r\,(\rho^a-\rho^e,\tau^a-\tilde\beta)\|_2
                     \|\sqrt r\,(\tau,\rho)\|_2\\
 &\le C\delta\epsilon\|\sqrt r\,(\tau,\rho)\|_2
 \le C\delta(\mathbb E+\mathbb P)^{1/2}.
 \end{aligned}
\end{equation}
Thus, in the representation of $\rho_0(1)$, only the velocity integral in $I_{r,2}$ remains to be estimated.

\subsection{Weighted velocity means}

{\blue The velocity mean is recovered in the same spirit as the temperature mean, but the multiplier is now a velocity field: testing the tangential momentum equation with $\phi_u\boldsymbol e_\theta$, with the radial amplitude $\phi_u$ solving the adjoint problem \eqref{eq:detmean-velocity-adjoint}, turns the tangential viscous term into exactly the weighted integral $\int_0^1Ju_0\,dr$ needed in $I_{r,2}$.}
To recover the velocity integral in $I_{r,2}$, namely $\int_0^1 Ju_0\,dr$, from the tangential viscous term, take the multiplier $\phi_u\boldsymbol e_\theta$ with radial amplitude satisfying
\begin{equation}\label{eq:detmean-velocity-adjoint}
 (r\phi_u')'-\frac{\phi_u}{r}
 =\frac{2\tilde\alpha}{R\tilde\beta}J,
 {\qquad \phi_u(1)=0,\quad \phi_u(r)=O(r)\quad(r\to0).}
\end{equation}
The solution is
\begin{equation}\label{eq:detmean-velocity-adjoint-formula}
 \phi_u(r)=-\frac{2\tilde\alpha}{R\tilde\beta}\,
 r\int_r^1t^{-3}\int_0^t sJ(s)\,ds\,dt,
\end{equation}
and satisfies
\[
 \left[r\left(\frac{\phi_u}{u^e}\right)'\right]'
 =\frac{2}{R\tilde\beta r^3}\int_0^r\rho^e(s)s^3\,ds.
\]
As before, we use \eqref{eq:detmean-euler-stream} to define and extend $F$ so that
\[
 F(\Phi_e^{(0)}(r))=\frac{\phi_u(r)}{u^e(r)},\qquad F(0)=0.
\]
Use $mF(\Phi^a)\boldsymbol u^a$ and $F(\Phi^a)$ to test the momentum equation \eqref{eq:dehg-momentum} and the internal energy equation \eqref{eq:dehg-temperature}, respectively, then add and integrate.
In \eqref{eq:detmean-transport-variation} take $f_s=m|\boldsymbol u_s|^2/2+C_p\tau_s$. Since
$\boldsymbol u_s\cdot\nabla p_s+p_s\operatorname{div}\boldsymbol u_s
=R\rho_s\boldsymbol u_s\cdot\nabla\tau_s+Rs\tau_s\operatorname{div}\boldsymbol F_\rho$, we obtain
\begin{align*}
 &\iint F(\Phi_s)\bigl\{\boldsymbol u_s\cdot
   (m\rho_s\boldsymbol u_s\cdot\nabla\boldsymbol u_s+\nabla p_s)
   +C_v\rho_s\boldsymbol u_s\cdot\nabla\tau_s+p_s\operatorname{div}\boldsymbol u_s\bigr\}\,r\,d\theta\,dr\\
 &\qquad=s\iint F(\Phi_s)\bigl\{\boldsymbol F_\rho\cdot\nabla f_s
                  +R\tau_s\operatorname{div}\boldsymbol F_\rho\bigr\}\,r\,d\theta\,dr .
\end{align*}
Differentiate at $s=0$. To recover the first-order terms of the two linear equations, subtract the two terms arising from differentiation of the multipliers. Together they form $I_2$ below. With the factor $m$ from the momentum equation included in the brackets, the derivatives of the two weights are
\[
 \left.\frac d{ds}\{F(\Phi_s)\boldsymbol u_s\}\right|_{s=0}
 =F'(\Phi^a)\Phi\boldsymbol u^a+F(\Phi^a)\boldsymbol u,\qquad
 \left.\frac d{ds}F(\Phi_s)\right|_{s=0}=F'(\Phi^a)\Phi .
\]
In the viscous and heat conduction terms, separate $\phi_u\boldsymbol e_\theta$ and $\phi_u/u^e$, respectively. Integration by parts using \eqref{eq:detmean-velocity-adjoint} gives
\begin{equation}\label{eq:detmean-variation-four}
\begin{aligned}
 &2\pi\epsilon^2\left\{
 \frac{2m\mu\tilde\alpha}{R\tilde\beta}\int_0^1Ju_0\,dr
 +\frac{2\kappa}{R\tilde\beta}
       \int_0^1\frac{\tau_0(r)}{r^3}
                       \int_0^r\rho^e(s)s^3\,ds\,dr\right\}\\
 &\qquad=I_1+I_2+I_3+I_4,
\end{aligned}
\end{equation}
where
\begin{align*}
 I_1={}&m\epsilon^2\int_0^1\int_{\mathbb T}
 \Bigl[\mu\nabla\boldsymbol u:\nabla\{F(\Phi^a)\boldsymbol u^a-\phi_u\boldsymbol e_\theta\}\\
 &\hspace{25mm}+(\lambda+\mu)\operatorname{div}\boldsymbol u\,
          \operatorname{div}\{F(\Phi^a)\boldsymbol u^a-\phi_u\boldsymbol e_\theta\}\Bigr]
                                                       r\,d\theta\,dr\\
 &+\kappa\epsilon^2\int_0^1\int_{\mathbb T}
 \nabla\tau\cdot\nabla\{F(\Phi^a)-\phi_u/u^e\}\,r\,d\theta\,dr,\\
 I_2={}&-\int_0^1\int_{\mathbb T}
 (m\rho^a\boldsymbol u^a\cdot\nabla\boldsymbol u^a+\nabla p^a)
 \cdot\{F'(\Phi^a)\Phi\boldsymbol u^a+F(\Phi^a)\boldsymbol u\}
                                                       r\,d\theta\,dr\\
 &-\int_0^1\int_{\mathbb T}\mathcal T_a F'(\Phi^a)\Phi\,r\,d\theta\,dr,\\
 I_3={}&-m\epsilon^2\int_0^1\int_{\mathbb T}
 \{4\mu\bS(\boldsymbol u^a):\bS(\boldsymbol u)
       +2\lambda\operatorname{div}\boldsymbol u^a\operatorname{div}\boldsymbol u\}
                       F(\Phi^a)\,r\,d\theta\,dr,\\
 I_4={}&\int_0^1\int_{\mathbb T}\boldsymbol F_\rho\cdot
 \left\{F(\Phi^a)\nabla\left(\frac{m|\boldsymbol u^a|^2}{2}+C_v\tau^a\right)
                       -R\tau^a\nabla F(\Phi^a)\right\}r\,d\theta\,dr\\
 &-\int_0^1\int_{\mathbb T}
 F(\Phi^a)(m\boldsymbol R_u\cdot\boldsymbol u^a+R_\tau)\,r\,d\theta\,dr.
\end{align*}
As in \eqref{eq:detmean-full-weight-bound}, the factor $F(\Phi^a)=O(1-r)$ offsets the normal layer derivative in $\nabla\boldsymbol u^a$, so that
\[
 \|\sqrt r\,\nabla(F(\Phi^a)\boldsymbol u^a-\phi_u\boldsymbol e_\theta)\|_2
 +\|\sqrt r\,\nabla(F(\Phi^a)-\phi_u/u^e)\|_2\le C\delta\sqrt\epsilon .
\]
By \eqref{eq:detmean-heating-bounds} and $m\le1$, we have $|I_1|+|I_3|\le C\delta\epsilon^{3/2}\mathbb E^{1/2}$.

In $I_2$ we have $\nabla p^a=m\nabla\Pi^a$, so the outer momentum term is controlled by the bound in
\eqref{eq:detmean-full-thermal-defect} multiplied by $m$. The layer pressure starts at $\epsilon p_p^{(1)}$. By \eqref{higher-prandtl-pressure-bound} and the velocity profile bounds,
\[
 {\left|(m\rho^a\boldsymbol u^a\cdot\nabla\boldsymbol u^a+\nabla p^a)_P\right|
       \le Cm\delta e^{-c(1-r)/\epsilon}.}
\]
Combining this with the bound for $(\mathcal T_a)_P$ gives
\begin{align*}
 |I_2|\le{}&C\delta\epsilon^3
                 \bigl(\|\sqrt r\Phi\|_2+\|\sqrt r\boldsymbol u\|_2\bigr)\\
 &+C\delta\int_0^1\int_{\mathbb T}e^{-c(1-r)/\epsilon}
                 \{|\Phi|+(1-r)|\boldsymbol u|\}\,r\,d\theta\,dr.
\end{align*}
For the terms containing $\Phi$, we use \eqref{eq:detmean-full-stream-bounds}. Since the velocity vanishes at the wall, the Hardy estimate for the temperature in the same formula gives
\[
 \iint e^{-c(1-r)/\epsilon}(1-r)|\boldsymbol u|\,r\,d\theta\,dr
 \le C\epsilon^{5/2}\|\sqrt r\nabla\boldsymbol u\|_2 .
\]
Consequently,
\[
 |I_2|\le C\delta\epsilon^{3/2}
       (\mathbb E+\mathbb P+\epsilon|\rho_0(1)|^2)^{1/2}
       +C\delta\epsilon^2\|\boldsymbol F_\rho\|_{H^3}.
\]
The coefficients in $I_4$ satisfy
\[
 \left\|F(\Phi^a)\nabla\left(\frac{m|\boldsymbol u^a|^2}{2}+C_v\tau^a\right)
                 -R\tau^a\nabla F(\Phi^a)\right\|_\infty\le C,
\]
whence
\[
 |I_4|\le C\bigl(\|\sqrt r(\boldsymbol R_u,R_\tau)\|_2
                         +\|\sqrt r\boldsymbol F_\rho\|_2\bigr).
\]
Substituting these estimates into \eqref{eq:detmean-variation-four} and dividing by $2\pi\epsilon^{3/2}$ gives
\begin{equation}\label{eq:detmean-coupled-moment-bound}
\begin{aligned}
 &\sqrt\epsilon\left|
 \frac{2m\mu\tilde\alpha}{R\tilde\beta}\int_0^1Ju_0\,dr
 +\frac{2\kappa}{R\tilde\beta}
       \int_0^1\frac{\tau_0(r)}{r^3}
                  \int_0^r\rho^e(s)s^3\,ds\,dr\right|\\
 &\quad\le C\epsilon^{-3/2}
       \bigl(\|\sqrt r(\boldsymbol R_u,R_\tau)\|_2
                           +\|\boldsymbol F_\rho\|_{H^3}\bigr)\\
 &\qquad+C\delta
       (\mathbb E+\mathbb P+\epsilon|\rho_0(1)|^2)^{1/2}.
\end{aligned}
\end{equation}

\subsection{Combining the estimates}

{\blue Here the two mean estimates are assembled to close the boundary density: dividing the coupled moment bound by $\mu$ isolates exactly the velocity term $I_{r,2}$, and the remaining temperature weight turns out to have the form $rG(r^2)$ required by Lemma~\ref{lem:detmean-scalar-bridge}.}
To estimate $I_{r,2}$, divide \eqref{eq:detmean-coupled-moment-bound} by $\mu$. The resulting velocity term is precisely $I_{r,2}$.
The remaining temperature weight is
\[
 \frac{2\kappa}{\mu R\tilde\beta r^3}
       \int_0^r\rho^e(s)s^3\,ds
 =\frac{2\kappa}{\mu R\tilde\beta}\,r\int_0^1\rho^e(rt)t^3\,dt
 =rG(r^2),\qquad \|G\|_{C^1([0,1])}\le C.
\]
Applying Lemma~\ref{lem:detmean-scalar-bridge} with this choice of $G$, we deduce from \eqref{eq:detmean-coupled-moment-bound} that
\[
 \sqrt\epsilon\,|I_{r,2}|
 \le C\epsilon^{-3/2}
       \bigl(\|\sqrt r(\boldsymbol R_u,R_\tau)\|_2+\|\boldsymbol F_\rho\|_{H^3}\bigr)
    +C\delta_*\bigl(\mathbb E+\mathbb P+\epsilon|\rho_0(1)|^2\bigr)^{1/2}.
\]
In \eqref{eq:detmean-rho-boundary-identity}, we have $\sqrt\epsilon\,|I_{r,1}|=(\rho^e(0)/\tilde\beta)\mathbb M^{1/2}$. Substituting the bound for $I_{r,2}$ along with \eqref{eq:detmean-radial-third} and \eqref{eq:detmean-radial-fourth}, and then using the equation of state at the wall \eqref{eq:detmean-wall-state}, gives
\[
\begin{aligned}
 \sqrt\epsilon|\rho_0(1)|
 \le{}&C\mathbb M^{1/2}
 +{C\epsilon^{-3/2}}
       \bigl(\|\sqrt r(\boldsymbol R_u,R_\tau)\|_2
                           +\|\boldsymbol F_\rho\|_{H^3}\bigr)\\
 &+C(\delta_*+\sqrt{\epsilon_0})
       \bigl(\mathbb E+\mathbb P+\epsilon|\rho_0(1)|^2+\mathbb H\bigr)^{1/2}.
\end{aligned}
\]
Squaring and taking $C(\delta_*^2+\epsilon_0)\le1/2$ allows us to absorb the term
$\epsilon|\rho_0(1)|^2$ on the right-hand side, yielding \eqref{eq:detmean-rho-boundary-final}.
Finally, in Lemma~\ref{lem:detmean-scalar-bridge} take $G\equiv1$ to obtain
\[
 \mathbb M\le CD_\epsilon^2
       +C\delta_*^2\bigl(\mathbb E+\mathbb P+\epsilon|\rho_0(1)|^2\bigr).
\]
Substituting this into \eqref{eq:detmean-rho-boundary-final} and absorbing $C\delta_*^2\mathbb M$
gives \eqref{lm-mean-row} and proves Proposition~\ref{prop:averagefinal}.

\section{Energy and higher-order energy estimates}
\label{sec:dehg-energy-high-general-RCv}
{\red We derive the energy estimates in this section. The first-order energy estimate requires a bound on $m^{-1}\int_\Omega p_\neq\tau_\theta\,dx$. Fix $0<m_0<1$.
For $m_0\le m\le1$, we cancel this term using the temperature equation. For $0<m\le m_0$, we estimate $\tau_\theta$ from the enthalpy equation.
We derive the higher-order estimates for the full range $0<m\le1$. \emph{Position in the proof.} This section finishes step (L3) and supplies the a priori estimate used in step (L4). It is organized as a bootstrap: first-order energy, second-order tangential and radial derivatives, the pressure Laplacian and the wall pressure, recovery of all second derivatives, third derivatives, and finally the closure. The only genuinely new difficulty compared with the case $m=1$ is the term $m^{-1}\int p_\neq\tau_\theta$: for $m$ away from $0$ it is cancelled exactly through the temperature equation, while for small $m$ the factor $m$ in the enthalpy equation makes it directly controllable; the two regimes are spliced by the fixed auxiliary parameter $m_0$. The auxiliary parameter $m_0$ is fixed once and for all in the closing argument, after the Young parameters $\xi,\eta$ have been chosen. The constant $C$ in Proposition~\ref{prop:enrgyall} is then the larger of the constants obtained in the two regimes; it does not degenerate as $m\to0$, so the estimates are genuinely uniform in $m$ on the whole interval $0<m\le1$.}{\blue This section finishes step (L3): it derives the energy estimates and supplies the a priori bound of Proposition~\ref{prop:enrgyall} used in step (L4). The estimates are organized as a bootstrap: first-order energy, second-order tangential and radial derivatives, the pressure Laplacian and the wall pressure, recovery of all second derivatives, third derivatives, and finally the closure. The only genuinely new difficulty compared with the case $m=1$ is the term $m^{-1}\int_\Omega p_\neq\tau_\theta\,dx$: for $m_0\le m\le1$ it is cancelled exactly through the temperature equation, while for $0<m\le m_0$ the temperature derivative $\tau_\theta$ is estimated directly from the enthalpy equation; the two regimes are spliced by the auxiliary parameter $m_0$, which is fixed once and for all in the closing argument, after the Young parameters $\xi,\eta$ have been chosen. The constant in Proposition~\ref{prop:enrgyall} is the larger of the constants obtained in the two regimes, so it does not degenerate as $m\to0$ and the estimates hold uniformly for all $0<m\le1$.}

\begin{proposition}\label{prop:enrgyall}
For $0<m\le1$, smooth solutions of the above linear system satisfy
\[
 \mathbb E_m+\mathbb P_m+\mathbb H_m+\mathbb M_m\le CD_\epsilon^2.
\]
The constant is independent of $m,\epsilon$.
\end{proposition}

\subsection{First derivatives of velocity and temperature} \label{subsec:velocity}

\begin{lemma}
For $m_0\le m\le1$, smooth solutions of the linear system satisfy
\begin{equation}\label{eq:dehg-first-energy-sharp}
 {\mathbb E_m\le C_{m_0}\delta_*(\mathbb P_m+\epsilon|\rho_0(1)|^2)+C_{m_0,\delta_*}D_\epsilon^2.}
\end{equation}
For $0<m\le m_0$,
\begin{equation}\label{lm-first-energy}
\mathbb E_m\le C(m+\delta_*)
 (\mathbb E_m+\mathbb P_m+\epsilon|\rho_0(1)|^2+\delta_*^2\mathbb H_m)
 +CD_\epsilon^2.
\end{equation}

\end{lemma}

\begin{proof}

{\red We first estimate $\tau_\theta$ for all $0<m\le1$.}{\blue We first estimate $\tau_\theta$ for all $0<m\le1$. The reason is that $\tau_\theta$ appears in the dangerous term $m^{-1}\int p_\neq\tau_\theta$ that the pressure produces when the momentum equation is tested by the velocity; bounding $\tau_\theta$ through the enthalpy equation, as opposed to the momentum equation, is the device that works uniformly in $m$.} Multiplying the enthalpy equation \eqref{lm-linear-enthalpy} by a test function $h$ that vanishes at the wall and integrating, we obtain
{\begin{equation}\label{eq:first-enthalpy-tests}
\begin{aligned}
 &\iint(-\kappa\epsilon^2\Delta\tau+
                 C_p\tilde\alpha_m\rho_m^e\tau_\theta)h\,r\,d\theta\,dr\\
 &=\underbrace{-C_p\iint\begin{aligned}[t]
   \bigl\{&(\rho^a\boldsymbol u^a-\rho_m^e\tilde\alpha_m r\boldsymbol e_\theta)\cdot\nabla\tau\\
          &+(\rho^a\boldsymbol u+\rho\boldsymbol u^a)\cdot\nabla\tau^a\bigr\}h\,r\,d\theta\,dr
             \end{aligned}}_{I_1(h)}\\
 &\quad+\underbrace{\iint(\boldsymbol u^a\cdot\nabla p+\boldsymbol u\cdot\nabla p^a)
                                        h\,r\,d\theta\,dr}_{I_2(h)}\\
 &\quad+\underbrace{m\epsilon^2\iint
      \{4\mu\bS(\boldsymbol u^a):\bS(\boldsymbol u)
         +2\lambda\operatorname{div}\boldsymbol u^a\operatorname{div}\boldsymbol u\}
                                    h\,r\,d\theta\,dr}_{I_3(h)}\\
 &\quad+\underbrace{\iint(R_\tau-R\tau^a\operatorname{div}\boldsymbol F_\rho)
                                  h\,r\,d\theta\,dr}_{I_4(h)}.
\end{aligned}
\end{equation}}
Integration by parts gives
\[
 -\kappa\epsilon^2\iint h\Delta\tau\,r\,d\theta\,dr
 =\kappa\epsilon^2\iint\nabla\tau\cdot\nabla h\,r\,d\theta\,dr .
\]
For $h=\tau_\theta$ this integral vanishes. The left-hand side of \eqref{eq:first-enthalpy-tests} is then $C_p\tilde\alpha_m \int_0^1\int_{\mathbb T}\rho_m^e|\tau_\theta|^2\,r\,d\theta\,dr$.
By the profile estimates,
{\begin{align*}
 |I_1(\tau_\theta)|+|I_2(\tau_\theta)|+|I_3(\tau_\theta)|
 &\le C(\delta_*+m+m\delta_*)\|\sqrt r\,\tau_\theta\|_2\\[-2pt]
 &\quad{}\times\bigl(\mathbb E_m+\mathbb P_m+\epsilon|\rho_0(1)|^2
                         +\delta_*^2\mathbb H_m+D_\epsilon^2\bigr)^{1/2},\\
 |I_4(\tau_\theta)|
 &\le C\bigl(\|\sqrt r\,R_\tau\|_2+\|\boldsymbol F_\rho\|_{H^1}\bigr)\|\sqrt r\,\tau_\theta\|_2 .
\end{align*}}
The factors $\delta_*,m,m\delta_*$ in the first estimate correspond to ${I_1},{I_2},{I_3}$, respectively.
We use the estimates for the coefficient differences from \eqref{eq:dpp-enthalpy-products} and retain the original weights on the prescribed sources in $I_4$.
For the normal Prandtl terms in $I_1$, we use \eqref{eq:dpp-leading-shear-Hardy} to control $v(\tau_P^a)_r$, and $v^a=O(\epsilon\delta)$ together with \eqref{eq:dpp-density-three-piece-source} to control $\rho v^a(\tau_P^a)_r$.

In $I_2(\tau_\theta)$, the leading Euler velocity and pressure give, respectively,
\[
 \tilde\alpha_m\int_\Omega p_\theta\tau_\theta\,dx
 +m\tilde\alpha_m^2\int_\Omega r\rho_m^e v_\neq\tau_\theta\,dx ,
 \qquad (p_m^e)_r=m\tilde\alpha_m^2r\rho_m^e .
\]
The positivity estimate controls $p_\theta/m$ and $v_\theta$, so these two terms are bounded by
$Cm\mathbb P_m^{1/2}\|\tau_\theta\|_{L^2(\Omega)}$.
For the remaining pairings involving the pressure zero mode, we use $v^a=O(\epsilon\delta_*)$ and the bound in \eqref{lm-H1-bridge} for
$\epsilon\|(p_0)_r/m\|_{L^2(\Omega)}$. Thus
{\begin{equation}\label{lm-audit-At}
\begin{aligned}
 \|\sqrt r\,\tau_\theta\|_2
 &\le C\bigl\{(m+\delta_*)\bigl(\mathbb E_m+\mathbb P_m+\epsilon|\rho_0(1)|^2
                               +\delta_*^2\mathbb H_m+D_\epsilon^2\bigr)^{1/2}\\
 &\hspace{30mm}+\|\sqrt r\,R_\tau\|_2+\|\boldsymbol F_\rho\|_{H^1}\bigr\}.
\end{aligned}
\end{equation}}

We now take $m_0\le m\le1$. In this part of the proof we suppress the subscript $m$ on the profiles and energies.
We multiply the momentum equation \eqref{eq:dehg-momentum} by $\boldsymbol u$
and the temperature equation \eqref{eq:dehg-temperature} by $\tau$, and integrate each equation.
By $\operatorname{div}(\rho^a\boldsymbol u^a)=0$ and $\boldsymbol u^a\cdot n=0$, the transport integrals vanish. Integration by parts gives
\begin{align*}
 &\epsilon^2\iint\{\mu|\nabla\boldsymbol u|^2+
     (\lambda+\mu)|\operatorname{div}\boldsymbol u|^2\}r\,d\theta\,dr\\
 &\quad+\underbrace{\iint\{(\rho^a\boldsymbol u+\rho\boldsymbol u^a)
     \cdot\nabla\boldsymbol u^a\}\cdot\boldsymbol u\,r\,d\theta\,dr}_{I_{0,1}}
   -\underbrace{\iint {\frac p m}\operatorname{div}\boldsymbol u\,r\,d\theta\,dr}_{I_{0,2}}
 =\iint\boldsymbol R_u\cdot\boldsymbol u\,r\,d\theta\,dr,\\[2mm]
 &\kappa\epsilon^2\iint|\nabla\tau|^2r\,d\theta\,dr\\
 &\quad+\underbrace{\iint\{C_v(\rho^a\boldsymbol u+\rho\boldsymbol u^a)\cdot\nabla\tau^a
       +p\operatorname{div}\boldsymbol u^a\}\tau\,r\,d\theta\,dr}_{I_{0,3}}
   +\underbrace{\iint p^a\tau\operatorname{div}\boldsymbol u\,r\,d\theta\,dr}_{I_{0,4}}\\
 &=\iint R_\tau\tau\,r\,d\theta\,dr+
   {m}\underbrace{\epsilon^2\iint
         \{4\mu\bS(\boldsymbol u^a):\bS(\boldsymbol u)+
            2\lambda\operatorname{div}\boldsymbol u^a\operatorname{div}\boldsymbol u\}
                                  \tau\,r\,d\theta\,dr}_{I_4}.
\end{align*}
We multiply the temperature identity by $1/(m\tilde\beta)$ and add it to the momentum identity. The temperature source satisfies
\begin{equation}\label{eq:dehg-first-temperature-source}
 \frac{1}{m\tilde\beta}\left|\int_\Omega R_\tau\tau\,dx\right|
 \le\frac{\kappa\epsilon^2}{2m\tilde\beta}\int_\Omega|\nabla\tau|^2\,dx
    +\frac{C}{m\epsilon^2}\int_\Omega|R_\tau|^2\,dx .
\end{equation}
By $m^{-1}\le m_0^{-1}$, the last term is controlled by $C_{m_0}D_\epsilon^2$.
By $p^a=R\rho^a\tau^a$ and $p=R(\rho^a\tau+\tau^a\rho)$, the combined pressure terms are
\begin{align*}
 {\frac{I_{0,4}}{m\tilde\beta}}-I_{0,2}
 &={\frac1m}\iint\left(\frac{p^a\tau}{\tilde\beta}-p\right)
                    \operatorname{div}\boldsymbol u\,r\,d\theta\,dr\\
 &={\frac1m}\iint\left\{-R\tilde\beta\rho+
       R(\tau^a-\tilde\beta)\left(\frac{\rho^a\tau}{\tilde\beta}-\rho\right)\right\}
                   \operatorname{div}\boldsymbol u\,r\,d\theta\,dr .
\end{align*}
In ${-(R\tilde\beta/m)}\rho\operatorname{div}\boldsymbol u$ we substitute
\begin{equation}\label{eq:dehg-rigid-mass-with-error}
\begin{aligned}
 \rho^e\operatorname{div}\boldsymbol u
 &=- (\rho^e)'v-\tilde\alpha\rho_\theta\\
 &\quad-\operatorname{div}\bigl\{(\rho^a-\rho^e)\boldsymbol u+
       \rho(\boldsymbol u^a-\tilde\alpha r\boldsymbol e_\theta)-\boldsymbol F_\rho\bigr\}.
\end{aligned}
\end{equation}
With only the leading Euler coefficients, $R\tilde\beta\rho_\theta=p_\theta-R\rho^e\tau_\theta$.
Thus the angular cross terms in $-I_{0,2}$ and $I_{0,4}/(m\tilde\beta)$ sum to
\[
 -\frac{\tilde\alpha}{m\tilde\beta}\int_\Omega
             (p\tau_\theta+\tau p_\theta)\,dx=0 .
\]
By ${R\tilde\beta(\rho^e)'=m\tilde\alpha^2r\rho^e}$ and $\int_{\mathbb T}\rho\rho_\theta\,d\theta=0$,
\begin{align}
 &\iint\left(-{\frac{R\tilde\beta}{m}}\rho\operatorname{div}\boldsymbol u-\tilde\alpha^2r\rho v\right)r\,d\theta\,dr\notag\\
 &=-{\frac{R\tilde\beta}{m}}\iint\nabla(\rho/\rho^e)\cdot
       \bigl\{(\rho^a-\rho^e)\boldsymbol u+
             \rho(\boldsymbol u^a-\tilde\alpha r\boldsymbol e_\theta)-\boldsymbol F_\rho\bigr\}
                                                       r\,d\theta\,dr.
\label{eq:dehg-first-pressure-cancellation}
\end{align}
The term $-\tilde\alpha^2r\rho v$ on the left comes from the leading Euler centrifugal term in $I_{0,1}$.
Integration by parts gives
\begin{equation}\label{eq:dehg-first-identity}
\begin{aligned}
 &\epsilon^2\iint\left\{\mu|\nabla\boldsymbol u|^2+
          (\lambda+\mu)|\operatorname{div}\boldsymbol u|^2+
          {\frac{\kappa}{m\tilde\beta}}|\nabla\tau|^2\right\}r\,d\theta\,dr
   =I_1+I_2+I_3+{\tilde\beta^{-1}I_4},
\end{aligned}
\end{equation}
where
{
\begin{align}
 I_1={}&-\iint\left[\begin{aligned}
 &\rho^a\{\boldsymbol u\cdot\nabla(\boldsymbol u^a-\boldsymbol u^e)\}\cdot\boldsymbol u
    +\rho\{(\boldsymbol u^a-\boldsymbol u^e)\cdot\nabla\boldsymbol u^a\}\cdot\boldsymbol u\\
 &+\rho\{\boldsymbol u^e\cdot\nabla(\boldsymbol u^a-\boldsymbol u^e)\}\cdot\boldsymbol u
    +{\frac{p\tau}{m\tilde\beta}}\operatorname{div}\boldsymbol u^a\\
 &+{\frac R m}(\tau^a-\tilde\beta)\left(\frac{\rho^a\tau}{\tilde\beta}-\rho\right)
               \operatorname{div}\boldsymbol u
    +{\frac{C_v\tau}{m\tilde\beta}}(\rho^a\boldsymbol u+\rho\boldsymbol u^a)\cdot\nabla\tau^a\\
 &-{\frac{R\tilde\beta}{m}}(\rho^a-\rho^e)\boldsymbol u\cdot\nabla(\rho/\rho^e)
    +{\frac{R\tilde\beta}{2m}}\left(\frac{\rho}{\rho^e}\right)^2
          \operatorname{div}\{\rho^e(\boldsymbol u^a-\boldsymbol u^e)\}
 \end{aligned}\right]_E\,r\,d\theta\,dr,\notag\\
 I_2={}&-\iint\left[\begin{aligned}
 &\rho^a\{\boldsymbol u\cdot\nabla(\boldsymbol u^a-\boldsymbol u^e)\}\cdot\boldsymbol u
    +\rho\{(\boldsymbol u^a-\boldsymbol u^e)\cdot\nabla\boldsymbol u^a\}\cdot\boldsymbol u\\
 &+\rho\{\boldsymbol u^e\cdot\nabla(\boldsymbol u^a-\boldsymbol u^e)\}\cdot\boldsymbol u
    +{\frac{p\tau}{m\tilde\beta}}\operatorname{div}\boldsymbol u^a\\
 &+{\frac R m}(\tau^a-\tilde\beta)\left(\frac{\rho^a\tau}{\tilde\beta}-\rho\right)
               \operatorname{div}\boldsymbol u
    +{\frac{C_v\tau}{m\tilde\beta}}(\rho^a\boldsymbol u+\rho\boldsymbol u^a)\cdot\nabla\tau^a\\
 &-{\frac{R\tilde\beta}{m}}(\rho^a-\rho^e)\boldsymbol u\cdot\nabla(\rho/\rho^e)
    +{\frac{R\tilde\beta}{2m}}\left(\frac{\rho}{\rho^e}\right)^2
          \operatorname{div}\{\rho^e(\boldsymbol u^a-\boldsymbol u^e)\}
 \end{aligned}\right]_P\,r\,d\theta\,dr,\label{eq:dehg-M25-exact-errors}\\
 I_3={}&{\iint\left(\boldsymbol R_u\cdot\boldsymbol u+{\frac{R_\tau\tau}{m\tilde\beta}}\right)
       r\,d\theta\,dr
       -{\frac{R\tilde\beta}{m}}\iint\nabla(\rho/\rho^e)\cdot\boldsymbol F_\rho\,r\,d\theta\,dr} .\notag
\end{align}
}

Since $m\le1$ and $\tilde\beta$ is uniformly bounded, the left-hand side of \eqref{eq:dehg-first-identity} controls $c\mathbb E$.
By the definitions of the norms and \eqref{eq:physical-H1-three-energies},
\begin{align}
 &{\epsilon\|(\boldsymbol u,\tau)\|_{H^1}\le C\mathbb E^{1/2},}\notag\\
 \label{eq:dehg-first-energy-low-controls}
 &\|\sqrt r(u_\theta,v_\theta,\rho_\theta,\tau_\theta,(\rho^erv)_r)\|_2
 +\left\|\frac{p_\theta}{\sqrt r}\right\|_2
 +\epsilon\|\sqrt r(\rho_r,p_r)\|_2
 +\sqrt\epsilon|\rho_0(1)|
 \notag\\
 &\le C(\mathbb E+\mathbb P+\epsilon|\rho_0(1)|^2)^{1/2}.
\end{align}
By $v(\theta,1)=0$, on the support of the Prandtl coefficients we have
\begin{equation}
\begin{aligned}
 &\label{eq:dehg-first-energy-wall-vr-div}
 {\left(\int_{1/2}^1\int_{\mathbb T}\left|v\right|^2r\,d\theta\,dr\right)^{1/2}}+{\left(\int_{1/2}^1\int_{\mathbb T}\left|v_r\right|^2r\,d\theta\,dr\right)^{1/2}}
       +{\left(\int_{1/2}^1\int_{\mathbb T}\left|\operatorname{div}\boldsymbol u\right|^2r\,d\theta\,dr\right)^{1/2}}
 \\
 &{\le C\bigl(\|\sqrt r(\rho^erv)_r\|_2+\|\sqrt r u_\theta\|_2\bigr)
             \le C\mathbb P^{1/2}.}
\end{aligned}
\end{equation}
Using \eqref{eq:dehg-rigid-mass-with-error} and
\eqref{lm-audit-layer-ledger} and absorbing the small terms from the coefficient differences, we obtain
{
\[
 \left(\int_0^1\int_{\mathbb T}|\operatorname{div}\boldsymbol u|^2r\,d\theta\,dr\right)^{1/2}
 \le C(\mathbb E+\mathbb P+\epsilon|\rho_0(1)|^2)^{1/2}+C\|\boldsymbol F_\rho\|_{H^1}.
\]}

Using \eqref{eq:dehg-zero-normal-identity},
\eqref{eq:dpp-actual-profile-scaling} and the zero-mass condition, and then applying the Poincar\'e inequality to $v_\neq$, we obtain
\[
 \|\sqrt r\,v\|_2\le C\mathbb P^{1/2}+C\|\sqrt r\,\boldsymbol F_\rho\|_2.
\]

We first estimate \(I_1\). We estimate the Euler coefficients and the velocity products near the origin in Cartesian components. By the profile construction,
\begin{align}\label{eq:dehg-first-energy-Euler-expansion}
 &\| (\rho^a-\rho^e)_E-\epsilon\rho_e^{(1)}\|_{W^{1,\infty}}
 +\| (\boldsymbol u^a-\tilde\alpha r\boldsymbol e_\theta)_E
      -\epsilon(u_e^{(1)}\boldsymbol e_\theta+v_e^{(1)}\boldsymbol e_r)\|_{W^{1,\infty}}
 \notag\\
 &\qquad+\|(\tau^a-\tilde\beta)_E-\epsilon\tau_e^{(1)}\|_{W^{1,\infty}}
 \le C\epsilon^2\delta.
\end{align}
The zero modes of the first-order Euler profiles satisfy
\begin{align}\label{eq:dehg-first-energy-Euler-means}
 &(v_e^{(1)})_0=0,\qquad (u_e^{(1)})_0=a_1r+\check u_1(r),\qquad
       (\tau_e^{(1)})_0=b_1+\check\tau_1(r),\notag\\
 &|a_1|+|b_1|\le C\delta,\qquad
 \|\check u_1\|_{W^{1,\infty}}+\|\check u_1/r\|_\infty
       +\|\check\tau_1\|_{W^{1,\infty}}\le C\delta^2.
\end{align}
The latter identity follows from \eqref{zero-mode-radial-inverse}. Each term on its right-hand side contains at least two profiles of positive order.
Hence
\begin{align}\label{eq:dehg-first-energy-Euler-cancellations}
 &(u_{e,\theta}^{(1)}+v_e^{(1)})_0=0,\qquad
   (v_{e,\theta}^{(1)}-u_e^{(1)})_0=-a_1r-\check u_1,\notag\\
 &(\tau_{e,\theta}^{(1)})_0=0,\qquad
   (\tau_{e,r}^{(1)})_0=\check\tau_1',
\end{align}
and
\begin{equation}\label{eq:dehg-EM6-Euler-mean-zero}
 \bigl\{\operatorname{div}
 (u_e^{(1)}\boldsymbol e_\theta+v_e^{(1)}\boldsymbol e_r)\bigr\}_0
 =\frac1r\{r(v_e^{(1)})_0\}_r=0.
\end{equation}
In the velocity term of \(I_1\), the gradient of \(a_1r\boldsymbol e_\theta\) is skew-symmetric.
In the square brackets in $I_1$, the zero-mode pairings of the two density convection terms each give $-\epsilon\tilde\alpha\rho_0(a_1r+\check u_1)v_0$, so
\begin{align}
 &\label{eq:dehg-EM3-mean-est}
 \epsilon\left|{\int_0^1\int_{\mathbb T}}\rho^e
       \left(\check u_1'-\frac{\check u_1}{r}\right)u_0v_0{\,r\,d\theta\,dr}\right|
 +{2}\epsilon|\tilde\alpha|
       \left|{\int_0^1\int_{\mathbb T}}\rho_0v_0(a_1r+\check u_1){\,r\,d\theta\,dr}\right|\notag\\
 &\qquad\le C\delta(\mathbb E+\mathbb P+\epsilon|\rho_0(1)|^2).
\end{align}
By radial smoothness, both $\check u_1'-\check u_1/r$ and $\check\tau_1'$ vanish at the origin.
We use ${\left(\int_0^1\int_{\mathbb T}r^3|v_0|^2\,d\theta\,dr\right)^{1/2}}\le C\mathbb P^{1/2}$ to estimate these zero-mode pairings.
The zero-mode pairing in the temperature term likewise satisfies
{
\[
 \epsilon\left|\int_0^1\int_{\mathbb T}\rho^e v_0\check\tau_1'\tau_0\,r\,d\theta\,dr\right|
 \le C\delta^2(\mathbb E+\mathbb P+\epsilon|\rho_0(1)|^2).
\]}
By \eqref{eq:dehg-EM6-Euler-mean-zero},
the pairing of \(p_0\tau_0\) with the divergence of the first-order Euler velocity vanishes.
The pairing of \(\rho_0\tau_0\) with \(\tilde\alpha\tau_{e,\theta}^{(1)}\) also vanishes.
Each remaining first-order term contains at least one nonzero mode, to which we apply the Poincar\'e inequality. Coefficients of order two or higher carry a factor $\epsilon^2$. In $I_1$ of \eqref{eq:dehg-M25-exact-errors}, the integrals of the velocity convection term, $p\tau\operatorname{div}\boldsymbol u^a$, and the temperature convection term satisfy
\[
{\begin{aligned}
 &\left|\iint\left[\begin{aligned}
    &\rho^a\boldsymbol u\cdot\nabla(\boldsymbol u^a-\boldsymbol u^e)\\[-2pt]
    &+\rho\{(\boldsymbol u^a\cdot\nabla)\boldsymbol u^a
                  -(\boldsymbol u^e\cdot\nabla)\boldsymbol u^e\}
   \end{aligned}\right]_E\!\cdot\boldsymbol u\,r\,d\theta\,dr\right|\\
 &\quad+\left|\iint[p\tau\operatorname{div}\boldsymbol u^a]_E\,r\,d\theta\,dr\right|
   +\left|\iint[(\rho^a\boldsymbol u+\rho\boldsymbol u^a)
           \cdot\nabla\tau^a\,\tau]_E\,r\,d\theta\,dr\right|\\
 &\qquad\le C\delta(\mathbb E+\mathbb P+\epsilon|\rho_0(1)|^2).
\end{aligned}}
\]
For the divergence terms, \((\tau^a-\tilde\beta)_E=O(\epsilon\delta)\) and the global divergence bound give
\begin{align}\label{eq:dehg-EM5-est}
 &\left|{\int_0^1\int_{\mathbb T}}
 \left[(\tau^a-\tilde\beta)
       \left(\frac{\rho^a\tau}{\tilde\beta}-\rho\right)
       \operatorname{div}\boldsymbol u\right]_E{\,r\,d\theta\,dr}\right|\notag\\
 &\qquad\le C\delta(\mathbb E+\mathbb P+\epsilon|\rho_0(1)|^2)
       +CD_\epsilon^2.
\end{align}
In the density gradient term, $\rho_E^a$ is smooth in Cartesian coordinates, so
${\|\rho_E^a\|_\infty+\|(\rho_E^a)_\neq/r\|_\infty}\le C\epsilon\delta$.
The integral of ${(\rho_E^a)_0\rho_\theta u_0}$ in the angular part vanishes, hence
{\begin{align*}
 \left|\int_0^1\int_{\mathbb T}\frac{\rho_E^a\rho_\theta u}{r\rho^e}\,r\,d\theta\,dr\right|
 &\le C\epsilon\delta\bigl(\|\rho_\theta/\sqrt r\|_2\|\sqrt r\,u_\neq\|_2
                        +\|\sqrt r\,\rho_\theta\|_2\|\sqrt r\,u_0\|_2\bigr)\\
 &\le C\delta(\mathbb P+\mathbb P^{1/2}\mathbb E^{1/2}).
\end{align*}}
For the radial part, we use the above estimate for $v$ on the whole disk and $(\rho^e)'=O(r)$ to obtain
{\begin{align*}
 &\left|\int_0^1\int_{\mathbb T}\rho_E^a
       \left(\frac{\rho_r}{\rho^e}-\frac{(\rho^e)'\rho}{(\rho^e)^2}\right)v\,r\,d\theta\,dr\right|\\
 &\qquad\le C\epsilon\delta\bigl(\|\sqrt r\,\rho_r\|_2\|\sqrt r\,v\|_2
                          +\|\sqrt r\,\rho\|_2\|r^{3/2}v\|_2\bigr)
 \le C\delta\mathbb P+CD_\epsilon^2.
\end{align*}}
In the density-squared term, the first-order Euler coefficient has zero angular mean.
For the remaining terms, the {Poincar\'e} inequality and the factor $\epsilon^2$ in the second-order coefficient give
\[
\begin{aligned}
 &\left|{\int_0^1\int_{\mathbb T}}\left(\frac\rho{\rho^e}\right)^2
       \bigl[\operatorname{div}\{\rho^e(\boldsymbol u^a-\tilde\alpha r\boldsymbol e_\theta)\}\bigr]_E{\,r\,d\theta\,dr}\right|
 \\
 &\le C\delta(\mathbb E+\mathbb P+\epsilon|\rho_0(1)|^2).
\end{aligned}
\]
Using $m^{-1}\le m_0^{-1}$ in \eqref{eq:dehg-M25-exact-errors}, we deduce from the preceding estimates that
\begin{equation}\label{eq:dehg-M25}
 {|I_1|\le C_{m_0}\delta(\mathbb E+\mathbb P+\epsilon|\rho_0(1)|^2)+C_{m_0}D_\epsilon^2.}
\end{equation}

We next estimate $I_2$. The velocity and temperature remainders vanish at $r=1$.
By \eqref{eq:dehg-coefficient-class}, $\|(1-r)^2(u_P^a)_r\|_\infty\le C\epsilon\delta$.
Applying Hardy's inequality to $u,v$ and then using \eqref{eq:dehg-first-energy-wall-vr-div}, we obtain
\begin{equation}\label{eq:dehg-EM2-Prandtl-est}
 \left|\iint \rho^a(u_P^a)_r uv\,r\,d\theta\,dr\right|
 \le C\delta\,\epsilon\|\sqrt r\,u_r\|_2
       \left(\int_{1/2}^1\int_{\mathbb T}|v_r|^2r\,d\theta\,dr\right)^{1/2}
 \le C\delta\mathbb E^{1/2}\mathbb P^{1/2}.
\end{equation}
The same argument applies to the temperature term $\rho^a v(\tau_P^a)_r\tau$. When the layer coefficient contains only angular derivatives or $(v_P^a)_r$,
multiplication by $(1-r)^2$ bounds it by $C\epsilon^2\delta$. Hardy's inequality applied to both factors with zero wall values then gives a bound in terms of $\mathbb E$.
By \eqref{eq:detmean-wall-state} and the trace bound for $p_\neq$,
$\sqrt\epsilon|p_0(1)|\le C\sqrt\epsilon|\rho_0(1)|+C\delta\sqrt\epsilon\,\mathbb P^{1/2}$.
For $h=\rho,p$, it follows from \eqref{lm-audit-layer-ledger} and the above wall estimate that, when $j+k\le3$,
\begin{equation}\label{eq:dehg-layer-table-L}
 \epsilon^k\left(\int_0^1\int_{\mathbb T}|\partial_\theta^j\partial_r^k{\rho_P^a}\,h|^2r\,d\theta\,dr\right)^{1/2}
 \le C\delta(\mathbb E+\mathbb P+\epsilon|\rho_0(1)|^2)^{1/2}.
\end{equation}
The other Prandtl coefficients satisfy analogous bounds. For the normal velocity $v_P^a$, the right-hand side gains a factor $\epsilon$.
For the three terms in $I_2$ containing $\rho$ but no $\nabla\rho$, we use \eqref{eq:dehg-layer-table-L}.
Here $v^a=O(\epsilon\delta)$ compensates for the factor $\epsilon^{-1}$ in $(u_P^a)_r,(\tau_P^a)_r$.
For the two divergence terms, \eqref{eq:dehg-first-energy-wall-vr-div} and \eqref{eq:dehg-layer-table-L} give
\[
 \left|\iint\left[(\tau^a-\tilde\beta)
 \left(\frac{\rho^a\tau}{\tilde\beta}-\rho\right)\operatorname{div}\boldsymbol u\right]_P r\,d\theta\,dr\right|
 +\left|\iint[p\tau\operatorname{div}\boldsymbol u^a]_P r\,d\theta\,dr\right|
 \le C\delta(\mathbb E+\mathbb P+\epsilon|\rho_0(1)|^2).
\]
We write the first density gradient integral as
\[
 \nabla(\rho/\rho^e)\cdot(\rho^a-\rho^e)_P\boldsymbol u
 =(\rho^a-\rho^e)_P\left\{
       \frac{\rho_\theta u}{r\rho^e}
       +\left(\frac{\rho_r}{\rho^e}
             -\frac{(\rho^e)'\rho}{(\rho^e)^2}\right)v\right\}.
\]
By \eqref{eq:dpp-decaying-layer-Hardy} and \eqref{eq:dehg-first-energy-wall-vr-div},
$\|\sqrt r(\rho^a-\rho^e)_P v\|_2\le C\epsilon\delta\mathbb P^{1/2}$.
Hence
{
\begin{equation}\label{eq:dehg-mass-return-first}
 \left|\int_0^1\int_{\mathbb T}\nabla(\rho/\rho^e)\cdot
        (\rho^a-\rho^e)_P\boldsymbol u\,r\,d\theta\,dr\right|
 \le C\delta(\mathbb E+\mathbb P+\epsilon|\rho_0(1)|^2).
\end{equation}}
Applying \eqref{lm-audit-layer-ledger} to the density-squared term gives
{\begin{equation}\label{eq:dehg-mass-return-second-est}
\begin{aligned}
 &\left|\int_0^1\int_{\mathbb T}\left(\frac\rho{\rho^e}\right)^2
    \bigl[\operatorname{div}\{\rho^e(\boldsymbol u^a-\tilde\alpha r\boldsymbol e_\theta)\}\bigr]_P
                       \,r\,d\theta\,dr\right|\\
 &\quad\le C\delta\bigl(\|\sqrt r\,\rho_\theta\|_2^2
          +\epsilon^2\|\sqrt r\,(\rho_0)_r\|_2^2+\epsilon|\rho_0(1)|^2\bigr)
 \le C\delta(\mathbb E+\mathbb P+\epsilon|\rho_0(1)|^2).
\end{aligned}
\end{equation}}
Thus
\[
 {|I_2|\le C_{m_0}\delta(\mathbb E+\mathbb P+\epsilon|\rho_0(1)|^2).}
\]

For \(I_3\), the zero-mass condition and the density gradient term in \(\mathbb P\) give
{\begin{equation}\label{eq:dehg-mass-source-energy}
 {\frac{R\tilde\beta}{m}\left|\int_0^1\int_{\mathbb T}\nabla(\rho/\rho^e)\cdot\boldsymbol F_\rho\,r\,d\theta\,dr\right|
 \le C_{m_0}\epsilon^{-1}\mathbb P^{1/2}\|\sqrt r\,\boldsymbol F_\rho\|_2
 \le C_{m_0}\delta_*\mathbb P+C_{m_0}D_\epsilon^2.}
\end{equation}}
Applying the Poincar\'e and Cauchy inequalities to the velocity and temperature sources in $I_3$ gives
\[
 {|I_3|\le\eta\mathbb E+C_{m_0}\delta_*\mathbb P+C_{m_0,\eta}D_\epsilon^2.}
\]

In estimating $I_4$, we use the fact that the leading rigid rotation has zero strain and divergence, and that the derivatives of the Euler coefficients are $O(\epsilon\delta)$.
For the shear coefficient we use $\|(1-r)(u_P^a)_r\|_\infty\le C\delta$,
and for $\tau$ we use \eqref{eq:dpp-decaying-layer-Hardy}. The remaining layer coefficients incur no loss of $\epsilon^{-1}$, so the same argument gives
\begin{align}
 \epsilon^2\left|\iint (u_P^a)_r\left(u_r-\frac ur+\frac{v_\theta}r\right)\tau\,r\,d\theta\,dr\right|
 &\le C\delta\mathbb E,\label{eq:dehg-EH1-est}\\
 \epsilon^2\left|\iint(\operatorname{div}\boldsymbol u^a)_P
                  \operatorname{div}\boldsymbol u\,\tau\,r\,d\theta\,dr\right|
 &\le C\delta(\mathbb E+\mathbb P+\epsilon|\rho_0(1)|^2).\label{eq:dehg-EH2-est}
\end{align}
Therefore
\begin{equation}\label{eq:dehg-M46}
 |I_4|\le C\delta(\mathbb E+\mathbb P+\epsilon|\rho_0(1)|^2)+CD_\epsilon^2.
\end{equation}
Substituting the estimates for \(I_1\)--\(I_4\) into \eqref{eq:dehg-first-identity}
and choosing first $\eta\le c/4$ and then $C_{m_0}\delta_*\le c/4$, we obtain
\eqref{eq:dehg-first-energy-sharp}.

\begingroup

We now take $0<m\le m_0$. We keep the original coefficient of the temperature source $R_\tau$ and use $m+\delta_*$ in \eqref{lm-audit-At} to control the cross term in the momentum energy estimate. Multiplying \eqref{eq:dehg-momentum} by $\boldsymbol u$ and integrating gives
{
\begin{align*}
 &\underbrace{-\epsilon^2\iint\{\mu\Delta\boldsymbol u+
           (\lambda+\mu)\nabla\operatorname{div}\boldsymbol u\}
                              \cdot\boldsymbol u\,r\,d\theta\,dr}_{I_{0,1}}\\
 &\qquad+\underbrace{\frac12\iint\rho^a\boldsymbol u^a\cdot
                          \nabla|\boldsymbol u|^2\,r\,d\theta\,dr}_{I_{0,2}}\\
 &=\underbrace{\iint\left(\tilde\alpha_m^2r\rho v-
                  m^{-1}\nabla p\cdot\boldsymbol u\right)r\,d\theta\,dr}_{I_1}\\
 &\quad+\underbrace{-\iint\begin{aligned}[t]
  \Bigl\{&\rho^a\boldsymbol u\cdot\nabla(\boldsymbol u^a-\tilde\alpha_m r\boldsymbol e_\theta)\\
   &+\rho(\boldsymbol u^a\cdot\nabla\boldsymbol u^a+
                  \tilde\alpha_m^2r\boldsymbol e_r)\Bigr\}
                          \cdot\boldsymbol u\,r\,d\theta\,dr
  \end{aligned}}_{I_2}
  +\underbrace{\iint\boldsymbol R_u\cdot\boldsymbol u\,r\,d\theta\,dr}_{I_3}.
\end{align*}
}
Integration by parts in $I_{0,1}$ gives
\[
\epsilon^2\iint\{\mu|\nabla\boldsymbol u|^2+(\lambda+\mu)|\operatorname{div}\boldsymbol u|^2\}r\,d\theta\,dr .
\]
By $\operatorname{div}(\rho^a\boldsymbol u^a)=0$ and $\boldsymbol u^a\cdot n=0$, we have $I_{0,2}=0$.
We integrate by parts in $I_1$ and substitute
\begin{align*}
 \rho_m^e\operatorname{div}\boldsymbol u
 &=-(\rho_m^e)'v-\tilde\alpha_m\rho_\theta
       -\nabla\cdot(Q_u\boldsymbol e_\theta+Q_v\boldsymbol e_r),\\
 p&=R\rho_m^e\tau+R\tilde\beta_m\rho+Q_p .
\end{align*}

Since $(\rho_m^e)'/\rho_m^e
=m\tilde\alpha_m^2r/(R\tilde\beta_m)$, $-I_1$ has the following integrand

\begin{align*}
 -\tilde\alpha_m^2r\rho v-\frac p m\nabla\cdot\boldsymbol u
 ={}&\frac{\tilde\alpha_m^2r\rho_m^e}{\tilde\beta_m}\tau v
      +\frac{\tilde\alpha_m^2r}{R\tilde\beta_m}Q_pv
      -\frac{\tilde\alpha_m}{m\tilde\beta_m}p\tau_\theta\\
 &-\frac{\tilde\alpha_m}{mR\tilde\beta_m\rho_m^e}p(Q_p)_\theta
      +\frac p{m\rho_m^e}\nabla\cdot(Q_u\boldsymbol e_\theta+Q_v\boldsymbol e_r)
      +\frac{\tilde\alpha_m}{mR\tilde\beta_m\rho_m^e}pp_\theta .
\end{align*}

The last term integrates to zero by periodicity. Since $Q_v|_{r=1}=0$, the other two integrals containing derivatives of the defects satisfy

\begin{align*}
 -{\int_0^1\int_{\mathbb T}}\frac{\tilde\alpha_m}{mR\tilde\beta_m\rho_m^e}
                  p(Q_p)_\theta{\,r\,d\theta\,dr}
 &={\int_0^1\int_{\mathbb T}}\frac{\tilde\alpha_m}{mR\tilde\beta_m\rho_m^e}
                  p_\theta Q_p{\,r\,d\theta\,dr},\\
 {\int_0^1\int_{\mathbb T}}\frac p{m\rho_m^e}\nabla\cdot(Q_u\boldsymbol e_\theta+Q_v\boldsymbol e_r){\,r\,d\theta\,dr}
 &=-\frac1m{\int_0^1\int_{\mathbb T}}\frac{(Q_up_\theta/r+Q_vp_r)}{\rho_m^e}{\,r\,d\theta\,dr}
   +\frac{\tilde\alpha_m^2}{R\tilde\beta_m}
                  {\int_0^1\int_{\mathbb T}}\frac{rpQ_v}{\rho_m^e}{\,r\,d\theta\,dr} .
\end{align*}

In the second estimate, the radial derivative of the coefficient cancels $m$, so the last integral carries no $m^{-1}$.

The pressure work of the prescribed flux is exactly
\[
 -{\int_0^1\int_{\mathbb T}}\frac{p}{m\rho_m^e}\operatorname{div}\boldsymbol F_\rho{\,r\,d\theta\,dr}
 ={\int_0^1\int_{\mathbb T}}\frac{\boldsymbol F_\rho\cdot\nabla p}{m\rho_m^e}{\,r\,d\theta\,dr}
  -\frac{\tilde\alpha_m^2}{R\tilde\beta_m}
       {\int_0^1\int_{\mathbb T}}\frac{rpF_\rho^r}{\rho_m^e}{\,r\,d\theta\,dr}.
\]
By {\eqref{lm-H1-bridge}}, the absolute value of the sum of the two terms is bounded by
\[
 C\epsilon^{-1}\|\boldsymbol F_\rho\|_{H^1}
 (\mathbb E_m+\mathbb P_m+\epsilon|\rho_0(1)|^2+
             \delta_*^2\mathbb H_m+D_\epsilon^2)^{1/2}
 \le C\delta_*(\mathbb E_m+\mathbb P_m+\epsilon|\rho_0(1)|^2+
             \delta_*^2\mathbb H_m)+CD_\epsilon^2.
\]

To estimate $(Q_v)_0(p_0)_r/m$, we use \eqref{eq:dehg-zero-normal-identity} and $(\rho^av^a)_0=0$ to obtain
\begin{align*}
 (\rho^a)_0v_0
 &=(F_\rho^r)_0-[(\rho^a)_\neq v_\neq]_0
     -[\rho_\neq(v^a)_\neq]_0-\rho_0(v^a)_0,\\
 (\rho^a)_0(v^a)_0&=-[(\rho^a)_\neq(v^a)_\neq]_0,\qquad
 (Q_v)_0=-\rho_m^e v_0 .
\end{align*}
In the first product, the outer part of $(\rho^a)_\neq$ is $O(\epsilon\delta)$. For the inner part, we use $v_\neq(1)=0$.
For the second product we use \eqref{eq:dpp-actual-profile-scaling}. By \eqref{eq:dehg-first-energy-wall-vr-div},
\[
 \|\sqrt r[(\rho^a)_\neq v_\neq]_0\|_2+
 \|\sqrt r[\rho_\neq(v^a)_\neq]_0\|_2
 \le C\epsilon\delta\mathbb P_m^{1/2}.
\]
The identity on the second line gives
\[
 |(v^a)_0|\le C\epsilon\delta^2
 \left\{\epsilon+\mathbf 1_{\{r\ge1/2\}}
             \left(1+(1-r)/\epsilon\right)^{-2}\right\}.
\]
By the zero-mass condition and \eqref{lm-audit-layer-ledger},
\[
 \epsilon^{-1}\|\sqrt r\,\rho_0(v^a)_0\|_2
 \le C\delta^2\bigl(\epsilon\|\rho\|_{H^1}+\sqrt\epsilon|\rho_0(1)|\bigr).
\]
We substitute the three terms back into $v_0$. For the other components we use \eqref{eq:dpp-mass-defect-bound} and \eqref{lm-audit-layer-ledger} to obtain
{\[
\begin{aligned}
 &\|\sqrt r\,Q_p\|_2+\epsilon^{-1}\|\sqrt r\,(Q_v)_0\|_2
      +\|\sqrt r\,(Q_v)_\neq\|_2+\|\sqrt r\,Q_u\|_2\\
 &\quad\le C\delta_*\bigl(\mathbb E_m+\mathbb P_m+\epsilon|\rho_0(1)|^2
                    +\delta_*^2\mathbb H_m+D_\epsilon^2\bigr)^{1/2}
                    +C\epsilon^{-1}\|\boldsymbol F_\rho\|_{H^1}.
\end{aligned}
\]}

By {\eqref{lm-H1-bridge}} and the Poincar\'e inequality, we estimate
$Q_up_\theta/r$, $(Q_v)_0(p_0)_r$ and $(Q_v)_\neq(p_\neq)_r$ separately.
Using $[pQ_v]_0=p_0(Q_v)_0+[p_\neq(Q_v)_\neq]_0$ in $pQ_v$, we find that both right-hand sides above are bounded by

\[
 C\delta_*\bigl(\mathbb E_m+\mathbb P_m+\epsilon|\rho_0(1)|^2
                        +\delta_*^2\mathbb H_m+D_\epsilon^2\bigr)+CD_\epsilon^2.
\]

The $Q_pv$ term satisfies the same bound. For the pairing of the two means in $\tau v$, we use

\[
 {\left(\int_0^1\int_{\mathbb T}\left|\tau_0\right|^2r\,d\theta\,dr\right)^{1/2}}{\left(\int_0^1\int_{\mathbb T}\left|v_0\right|^2r\,d\theta\,dr\right)^{1/2}}
 \le C\delta_*\bigl(\mathbb E_m+\mathbb P_m+\epsilon|\rho_0(1)|^2
                        +\delta_*^2\mathbb H_m+D_\epsilon^2\bigr)+CD_\epsilon^2.
\]

Its nonzero angular part is estimated by \eqref{lm-audit-At}. In $m^{-1}p\tau_\theta$,
the angular integral of $p_0\tau_\theta$ vanishes, so $m^{-1}p_\neq\tau_\theta$
is the only term requiring the same estimate.

For $I_2$, we use the Euler and Prandtl coefficient bounds for the three velocity integrals in \eqref{eq:dehg-M25-exact-errors}. Applying Cauchy's inequality to $I_3$ gives
\begin{align*}
 |I_2|&\le \eta\mathbb E_m+C_\eta\delta_*
  \bigl(\mathbb E_m+\mathbb P_m+\epsilon|\rho_0(1)|^2+
        \delta_*^2\mathbb H_m+D_\epsilon^2\bigr),\\
 |I_3|&\le\eta\mathbb E_m+C_\eta\epsilon^{-2}
                       \int_0^1\int_{\mathbb T}|\boldsymbol R_u|^2\,r\,d\theta\,dr .
\end{align*}
Taking $h=\tau$ in \eqref{eq:first-enthalpy-tests}, we find that the left-hand side is
$\kappa\epsilon^2 \int_0^1\int_{\mathbb T}|\nabla\tau|^2\,r\,d\theta\,dr$.
We first estimate the mass source in ${I_4}(\tau)$. The zero wall value gives
\[
 R\left|{\int_0^1\int_{\mathbb T}}\tau^a\tau\operatorname{div}\boldsymbol F_\rho{\,r\,d\theta\,dr}\right|
 \le\eta\mathbb E_m+C_\eta\epsilon^{-2}\|\boldsymbol F_\rho\|_{H^1}^2
 \le\eta\mathbb E_m+C_\eta D_\epsilon^2
\]

In $I_1(\tau)$, both $\rho^av+\rho v^a$ and $\tau$ vanish at the wall. For the normal term we use
the same product estimate as in \eqref{eq:dehg-EM2-Prandtl-est} to obtain
\begin{align*}
 &\left|\iint \tau_{P,r}^a(\rho^av+\rho v^a)\tau\,r\,d\theta\,dr\right|\\
 &\quad\le C\delta_*\epsilon
       \left(\int_{1/2}^1\int_{\mathbb T}
                   |\partial_r\{r(\rho^av+\rho v^a)\}|^2r\,d\theta\,dr\right)^{1/2}
       \|\sqrt r\,\tau_r\|_2\\
 &\quad\le C\delta_*\bigl(\mathbb E_m+\mathbb P_m+\epsilon|\rho_0(1)|^2
                    +\delta_*^2\mathbb H_m+D_\epsilon^2\bigr)+CD_\epsilon^2.
\end{align*}
In the last step we use the mass equation to estimate the radial derivative of the flux. For $\rho u^a$ in the tangential term we use
{\eqref{lm-audit-layer-ledger}}, and for $\tau$, which vanishes at the wall, we use Hardy's inequality.
For the outer mean pairing we use $(\rho^av+\rho v^a)_0=(F_\rho^r)_0$. The additional flux source term is controlled by $D_\epsilon^2$.

In ${I_2}(\tau)$,
\[
 \int_0^1\int_{\mathbb T}(\boldsymbol u\cdot\nabla p^a)\tau \,r\,d\theta\,dr
  =m\tilde\alpha_m^2 \int_0^1\int_{\mathbb T} r\rho_m^e v\tau \,r\,d\theta\,dr
    + \int_0^1\int_{\mathbb T}\{\boldsymbol u\cdot\nabla(p^a-p_m^e)\}\tau \,r\,d\theta\,dr.
\]
For the first term we use the bound for $v\tau$ in $I_1$. The outer coefficient of the second term is $O(m\epsilon\delta)$,
where $u_0\tau_0(p^a-p_m^e)_\theta$ has zero angular mean and $v_0\tau_0$ is already controlled by the averaged mass equation.
After multiplication by $(1-r)^2$, the inner coefficient is $O(m\epsilon^2\delta)$. We apply Hardy's inequality to the velocity and temperature.
We next estimate the integral in ${I_2}(\tau)$ given by
${\int_0^1\int_{\mathbb T}}(\boldsymbol u^a\cdot\nabla p)\tau{\,r\,d\theta\,dr}$. The rigid rotation part satisfies

\begin{align*}
 {\int_0^1\int_{\mathbb T}}(\tilde\alpha_m r\boldsymbol e_\theta\cdot\nabla p)\tau{\,r\,d\theta\,dr}
 &=\tilde\alpha_m{\int_0^1\int_{\mathbb T}} p_\theta\tau{\,r\,d\theta\,dr},\\
 \left|\tilde\alpha_m{\int_0^1\int_{\mathbb T}} p_\theta\tau{\,r\,d\theta\,dr}\right|
 &\le Cm\bigl(\mathbb E_m+\mathbb P_m+\epsilon|\rho_0(1)|^2+\delta_*^2\mathbb H_m+D_\epsilon^2\bigr)^{1/2}{\left(\int_0^1\int_{\mathbb T}\left|\tau_\theta\right|^2r\,d\theta\,dr\right)^{1/2}}.
\end{align*}

In the normal layer term of $I_2(\tau)$, we have $|(1-r)v_P^a|\le C\epsilon^2\delta_*$. Thus, by
\eqref{eq:dpp-decaying-layer-Hardy},
\[
 \left|\iint v_P^a p_r\tau\,r\,d\theta\,dr\right|
 \le C\delta_*\,(\epsilon\|\sqrt r\,\tau_r\|_2)(\epsilon\|\sqrt r\,p_r\|_2).
\]
We then apply {\eqref{lm-H1-bridge}}. The remaining heat sources in ${I_3}(\tau)$ and ${I_4}(\tau)$ satisfy, respectively,
\[
\begin{aligned}
 &{m\epsilon^2\left|\int_0^1\int_{\mathbb T}\{4\mu\bS(\boldsymbol u^a):\bS(\boldsymbol u)+2\lambda\operatorname{div}\boldsymbol u^a\operatorname{div}\boldsymbol u\}\tau\,r\,d\theta\,dr\right|}\\
 &{\le Cm\delta_*\mathbb E_m,}\\
 &{\left|\int_0^1\int_{\mathbb T}R_\tau\tau\,r\,d\theta\,dr\right|\le\eta\mathbb E_m+C_\eta\epsilon^{-2}\int_0^1\int_{\mathbb T}|R_\tau|^2r\,d\theta\,dr.}
\end{aligned}
\]
Adding the estimates for ${I_1}(\tau)$--${I_4}(\tau)$ to the momentum estimate and taking $\eta$ sufficiently small gives \eqref{lm-first-energy}.

\endgroup
\end{proof}

\subsection{Second-order tangential estimates}\label{subsec:secondtangential}

\begin{lemma}
Given $\eta>0$, we can choose $\delta_*,\epsilon_0$ and the allowable size of the wall perturbation so that
for $0<m\le1$,
{\begin{equation}\label{eq:dehg-second-tangential-uniform}
 \epsilon^4\int_0^1\int_{\mathbb T}|\nabla\partial_\theta(\boldsymbol u,\tau)|^2r\,d\theta\,dr
 {\le\eta\bigl(\mathbb E_m+\mathbb P_m+\mathbb H_m+\epsilon|\rho_0(1)|^2\bigr)
       +C_{\eta,\delta_*}D_\epsilon^2.}
\end{equation}}
The constant is independent of $m,\epsilon$.
\end{lemma}

\begin{proof}

We multiply the momentum equation \eqref{eq:dehg-momentum} by $-\partial_\theta^2\boldsymbol u$ and the temperature equation
\eqref{eq:dehg-temperature} by $-\tau_{\theta\theta}$. Integration by parts gives
\begin{align*}
 &\epsilon^2\iint
  \bigl(\mu|\nabla\partial_\theta\boldsymbol u|^2+
       (\lambda+\mu)|\partial_\theta\operatorname{div}\boldsymbol u|^2\bigr)
                                                    r\,d\theta\,dr\\
 &=\underbrace{\iint\Bigl\{\rho^a\boldsymbol u^a\cdot\nabla\boldsymbol u+
    (\rho^a\boldsymbol u+\rho\boldsymbol u^a)\cdot\nabla\boldsymbol u^a\Bigr\}
                         \cdot\partial_\theta^2\boldsymbol u\,r\,d\theta\,dr}_{I_1}\\
 &\quad+\underbrace{\iint\frac{\nabla p}{m}\cdot\partial_\theta^2\boldsymbol u
                              \,r\,d\theta\,dr}_{I_2}
    +\underbrace{-\iint\boldsymbol R_u\cdot\partial_\theta^2\boldsymbol u\,r\,d\theta\,dr}_{I_3},\\[3pt]
 &\kappa\epsilon^2\iint|\nabla\tau_\theta|^2r\,d\theta\,dr\\
 &=\underbrace{C_v\iint\Bigl\{\rho^a\boldsymbol u^a\cdot\nabla\tau+
     (\rho^a\boldsymbol u+\rho\boldsymbol u^a)\cdot\nabla\tau^a\Bigr\}
                                      \tau_{\theta\theta}\,r\,d\theta\,dr}_{I_4}\\
 &\quad+\underbrace{\iint(p^a\operatorname{div}\boldsymbol u+
                    p\operatorname{div}\boldsymbol u^a)\tau_{\theta\theta}
                                                         \,r\,d\theta\,dr}_{I_5}\\
 &\quad+\underbrace{-m\epsilon^2\iint\Bigl\{4\mu\bS(\boldsymbol u^a):\bS(\boldsymbol u)
       +2\lambda(\operatorname{div}\boldsymbol u^a)(\operatorname{div}\boldsymbol u)\Bigr\}
                                   \tau_{\theta\theta}\,r\,d\theta\,dr}_{I_6}\\
 &\quad+\underbrace{-\iint R_\tau\tau_{\theta\theta}\,r\,d\theta\,dr}_{I_7}.
\end{align*}
Take $\epsilon_0\le\delta_*^2$. In \eqref{lm-audit-At}, the coefficient of the unknowns is $C(m+\delta_*)$.
To make the bound for $b\|\sqrt r\,\tau_\theta\|_2$ uniform in $m$, we take
\[
 b=\frac1{\tilde\beta_m(m+\delta_*)},\qquad
 1-mb\tilde\beta_m=\frac{\delta_*}{m+\delta_*}.
\]
By \eqref{eq:dehg-joint-data}, we have $\|\sqrt r\,R_\tau\|_2+\|\boldsymbol F_\rho\|_{H^1}\le C\epsilon^2D_\epsilon$, hence
\[
 b\|\sqrt r\,\tau_\theta\|_2
 \le C\bigl(\mathbb E_m+\mathbb P_m+\epsilon|\rho_0(1)|^2
              +\delta_*^2\mathbb H_m+D_\epsilon^2\bigr)^{1/2}.
\]
Multiplying the temperature identity by $b$, adding it to the momentum identity and multiplying the result by $\epsilon^2$ gives

\begin{equation}\label{eq:tangential-tests-both-m}
\begin{aligned}
 &\epsilon^4\iint
 \bigl\{\mu|\nabla\partial_\theta\boldsymbol u|^2+
 (\lambda+\mu)|\partial_\theta\operatorname{div}\boldsymbol u|^2
 +b\kappa|\nabla\tau_\theta|^2\bigr\}r\,d\theta\,dr\\
 &=\epsilon^2(I_1+bI_4+I_2+bI_5+bI_6+I_3+bI_7).
\end{aligned}
\end{equation}
Integration by parts in $I_2,I_5$ gives
\begin{align}
 I_2+bI_5
 ={}&\iint
    (p_\theta/m-bp^a\tau_\theta)\partial_\theta\operatorname{div}\boldsymbol u
                                       \,r\,d\theta\,dr\notag\\
 &-b\iint
    \{(p^a)_\theta\operatorname{div}\boldsymbol u
            +\partial_\theta(p\operatorname{div}\boldsymbol u^a)\}
                             \tau_\theta\,r\,d\theta\,dr .
 \label{eq:dehg-pressure-pairing-theta}
\end{align}
We integrate by parts in $I_1,I_3,I_4,I_6,I_7$. By
$\operatorname{div}(\rho^a\boldsymbol u^a)=0$ and the zero normal flux, the principal transport terms along the approximate mass flux cancel.
Convection by the leading Euler flow leaves only
\[
 \epsilon^2\tilde\alpha_m^2
   \left|\iint r\rho_\theta v_\theta\,r\,d\theta\,dr\right|\le C\epsilon^2\mathbb P_m.
\]
For the remaining convection terms, the heat production terms and the second integral in \eqref{eq:dehg-pressure-pairing-theta}, we use the estimates of the preceding subsection.
Here $\boldsymbol u,\tau$ and their angular derivatives vanish at the wall. For layer coefficients multiplied by the density we use
{\eqref{lm-audit-layer-ledger}}. For example,
{\[
 \epsilon^2\left|\iint\rho^a(u_P^a)_rv_\theta u_\theta\,r\,d\theta\,dr\right|
 \le C\epsilon\delta\mathbb P_m .
\]}
When the angular derivative falls on a coefficient, we use
\eqref{eq:dehg-Euler-coefficient-class}--\eqref{eq:dehg-coefficient-class}.
When it falls on an unknown, we use the angular derivatives in the positivity and higher-order energy estimates.
For the temperature pairing we use the bound for $b\|\sqrt r\,\tau_\theta\|_2$. The heat production coefficients satisfy $bm\le C$.
The prescribed sources occur only through $(\boldsymbol R_u)_\theta,(R_\tau)_\theta$
and $\partial_\theta\operatorname{div}\boldsymbol F_\rho$, $\operatorname{div}\boldsymbol F_\rho$.

In the first integral of \eqref{eq:dehg-pressure-pairing-theta}, we substitute
the angular derivative of \eqref{eq:dpp-continuity-full}.
Using $\operatorname{div}(\rho^a\boldsymbol u^a)=0$ and $\boldsymbol u^a\cdot n=0$ and integrating by parts, we obtain
\begin{align*}
 &\iint\left(\frac{p_\theta}{m}-bp^a\tau_\theta\right)
     \left(-\frac{\boldsymbol u^a}{p^a}\cdot\nabla p_\theta+
                  \frac{\boldsymbol u^a}{\tau^a}\cdot\nabla\tau_\theta\right)r\,d\theta\,dr\\
 &\quad=\frac m2\iint\operatorname{div}\left(\frac{\boldsymbol u^a}{p^a}\right)
                   \left|\frac{p_\theta}{m}\right|^2r\,d\theta\,dr
     -b\iint p_\theta\tau_\theta\operatorname{div}\boldsymbol u^a\,r\,d\theta\,dr\\
 &\qquad+\iint\frac{p_\theta}{m}
      \left(\frac1{\tau^a}-mb\right)\boldsymbol u^a\cdot\nabla\tau_\theta\,r\,d\theta\,dr .
\end{align*}
The coefficient in the last integral satisfies
\[
 \left(\frac1{\tau^a}-mb\right)\boldsymbol u^a
   =\frac{\delta_*}{\tilde\beta_m(m+\delta_*)}\boldsymbol u_m^e+O(\delta).
\]
The coefficient difference multiplies $\epsilon^2\nabla\tau_\theta$, which is controlled by $\mathbb H_m$.
When the angular derivative falls on the pressure transport coefficient we use {\eqref{lm-H1-bridge}},
and when it falls on $\nabla\log\rho^a\cdot\boldsymbol u$ we use Hardy's inequality with zero wall values.
For the pairings with the prescribed sources we use Cauchy's inequality. Apart from the leading Euler cross integral,
the absolute value of the sum of the terms on the right-hand side of \eqref{eq:tangential-tests-both-m} is at most
\[
 {{\bigl[\eta+C_{\eta,\delta_*}(\delta+\epsilon^2)\bigr]
      \bigl(\mathbb E_m+\mathbb P_m+\mathbb H_m+\epsilon|\rho_0(1)|^2\bigr)
        +C_{\eta,\delta_*}D_\epsilon^2.}}
\]

The leading Euler velocity satisfies $\boldsymbol u_m^e\cdot\nabla\tau_\theta=\tilde\alpha_m\tau_{\theta\theta}$.
By $\|\sqrt r\,p_\theta/m\|_2^2\le\mathbb P_m$ and $|\tau_{\theta\theta}|\le r|\nabla\tau_\theta|$, Cauchy's inequality gives
\begin{equation}\label{eq:dehg-tangential-cross-bound}
\begin{aligned}
 &\frac{|\tilde\alpha_m|\delta_*\epsilon^2}{\tilde\beta_m(m+\delta_*)}
   \left|\iint(p_\theta/m)\tau_{\theta\theta}\,r\,d\theta\,dr\right|\\
 &\quad\le \frac{b\kappa}{2}\epsilon^4\|\sqrt r\,\nabla\tau_\theta\|_2^2
       +\frac{C\delta_*^2}{b(m+\delta_*)^2}\mathbb P_m
 \le \frac{b\kappa}{2}\epsilon^4\|\sqrt r\,\nabla\tau_\theta\|_2^2+C\delta_*\mathbb P_m .
\end{aligned}
\end{equation}
Here we used $1/b=\tilde\beta_m(m+\delta_*)$. Moving the first term to the left-hand side of \eqref{eq:tangential-tests-both-m} leaves half of the temperature term.
Since $b$ has a uniform positive lower bound, we first take the small coefficient in the data pairings to be a sufficiently small multiple of the prescribed $\eta$. We then choose $\delta_*$, $\delta$ and $\epsilon_0$ sufficiently small in that order to obtain \eqref{eq:dehg-second-tangential-uniform}.
\end{proof}

\subsection{Second radial derivatives from the equations}\label{subsec:radialsecondderivative}

Throughout, take $0<m\le1$. We fix the absorption parameters in the local pressure estimates independently of
$\xi,\delta_*,m,\epsilon$. The constant $C_H$ depends only on these fixed parameters and the coefficient bounds.
\begin{proposition}\label{prop:dehg-high-control}
Smooth solutions of the linear system satisfy
{\begin{equation}\label{eq:dehg-mach-high-coarse}
\begin{aligned}
 \mathbb H_m\le C_H\Bigl[&
     \mathbb E_m+\mathbb P_m+\epsilon|\rho_0(1)|^2+\delta_*^2\mathbb H_m+D_\epsilon^2\\
   &+{\epsilon^4\iint|\nabla\partial_\theta(\boldsymbol u,\tau)|^2r\,d\theta\,dr}\Bigr].
\end{aligned}
\end{equation}}
\end{proposition}

\begin{lemma}
The second radial derivatives satisfy
{\begin{equation}\label{eq:dehg-Hrad-bound}
\begin{aligned}
\epsilon^4\iint r^3\bigl(|u_{rr}|^2+|(v_\neq)_{rr}|^2+|\tau_{rr}|^2\bigr)\,d\theta\,dr
 &\le C\bigl(\mathbb E_m+\mathbb P_m+\epsilon|\rho_0(1)|^2+D_\epsilon^2\bigr)\\
 &\quad+C{\epsilon^4\|\sqrt r\,\nabla\partial_\theta(\boldsymbol u,\tau)\|_2^2}.
\end{aligned}
\end{equation}}
\end{lemma}
\begin{proof}
We multiply the momentum and internal energy equations by $r$. The tangential momentum equation gives
\begin{align}
 \mu\epsilon^2ru_{rr}
 ={}&\rho^au^au_\theta+(\rho^au+\rho u^a)u^a_\theta
      +\rho^av^a(ru)_r+(\rho^av+\rho v^a)(ru^a)_r\notag\\
 &+\frac{p_\theta}{m}-rR_u
      -\mu\epsilon^2\left(u_r+\frac{u_{\theta\theta}+2v_\theta-u}{r}\right)\notag\\
 &-(\lambda+\mu)\epsilon^2
 \left(v_{\theta r}+\frac{u_{\theta\theta}+v_\theta}{r}\right).
 \label{eq:dehg-recover-urr}
\end{align}
Taking the nonzero modes of the radial momentum equation gives
\begin{align}
 ( \lambda+2\mu)\epsilon^2r(v_\neq)_{rr}
 ={}&\bigl[\rho^au^av_\theta+(\rho^au+\rho u^a)v^a_\theta
        +r\rho^av^av_r+r(\rho^av+\rho v^a)v^a_r\notag\\
 &\quad-2\rho^au^au-\rho(u^a)^2\bigr]_\neq+\frac{r(p_\neq)_r}{m}-r(R_v)_\neq\notag\\
 &-\mu\epsilon^2\left((v_\neq)_r+\frac{(v_{\theta\theta}-2u_\theta-v)_\neq}{r}\right)\notag\\
 &-(\lambda+\mu)\epsilon^2\left((v_\neq)_r+u_{\theta r}
                               -\frac{(v+u_\theta)_\neq}{r}\right).
 \label{eq:dehg-recover-vnerr}
\end{align}
The temperature equation gives
\begin{align}
 \kappa\epsilon^2r\tau_{rr}
 ={}&C_v\bigl[\rho^au^a\tau_\theta+(\rho^au+\rho u^a)\tau^a_\theta
             +r\rho^av^a\tau_r+r(\rho^av+\rho v^a)\tau^a_r\bigr]\notag\\
 &+p\{u^a_\theta+(rv^a)_r\}+p^a\{u_\theta+(rv)_r\}-rR_\tau
         -\kappa\epsilon^2\left(\frac{\tau_{\theta\theta}}r+\tau_r\right)\notag\\
 &-m\epsilon^2r\{4\mu\bS(\boldsymbol u^a):\bS(\boldsymbol u)
       +2\lambda\operatorname{div}\boldsymbol u^a\operatorname{div}\boldsymbol u\}.
 \label{eq:dehg-recover-taurr}
\end{align}

The leading Euler coefficients give the three terms
\[
 \rho_m^e\tilde\alpha_m r(u_\theta+2v),\qquad
 \rho_m^e\tilde\alpha_m r(v_\theta-2u)-\tilde\alpha_m^2r^2\rho,\qquad
 C_v\rho_m^e\tilde\alpha_m r\tau_\theta
 +R\tilde\beta_m\rho_m^e\{u_\theta+(rv)_r\}.
\]
In the second term we take only the nonzero modes. In the third we use
\begin{equation}\label{eq:dehg-dN-from-positive-flux}
 u_\theta+(rv)_r
 =u_\theta+\frac{(\rho_m^e rv)_r}{\rho_m^e}
 -\frac{(\rho_m^e)'}{\rho_m^e}rv.
\end{equation}
By the definition of the positivity functional, $v(1)=0$ and the one-dimensional Hardy inequality, the integrals of the squares of these terms are bounded by $C\mathbb P_m$. For the remaining coefficients we use
\eqref{eq:dehg-Euler-coefficient-class},\eqref{eq:dpp-decaying-layer-Hardy}
and \eqref{lm-audit-layer-ledger}. In particular, for
$(u_P^a)_rv,(\tau_P^a)_rv$ we use $v(1)=0$.
The sum of the integrals of the squares, with respect to area measure, of the convection terms in the three equations and the two products involving pressure in the temperature equation is bounded by
$C(\mathbb E_m+\mathbb P_m+\epsilon|\rho_0(1)|^2+D_\epsilon^2)$.
The same bound controls
\[
 \epsilon^4\left\|r^{3/2}
 \{4\mu\bS(\boldsymbol u^a):\bS(\boldsymbol u)
       +2\lambda\operatorname{div}\boldsymbol u^a\operatorname{div}\boldsymbol u\}\right\|_2^2 .
\]

We estimate the curvature terms in the viscous operator together. By the polar-coordinate formula for the vector gradient,
\begin{align*}
 &\iint
 \frac{|u_{\theta\theta}+2v_\theta-u|^2
       +|v_{\theta\theta}-2u_\theta-v|^2}{r}\,d\theta\,dr\\
 &\qquad\le C\iint
       (|\nabla\partial_\theta\boldsymbol u|^2+|\nabla\boldsymbol u|^2)
       r\,d\theta\,dr,\\
 &v_{\theta r}+\frac{u_{\theta\theta}+v_\theta}{r}
 =\operatorname{div}(\partial_\theta\boldsymbol u).
\end{align*}
In the radial equation, $(v+u_\theta)_\neq/r$ is the nonzero-mode part of a component of $\nabla\boldsymbol u$.
After multiplication by $\epsilon^2$, the integrals of the squares of the angular and mixed second derivatives in the viscous terms are bounded by $C\epsilon^4\|\sqrt r\,\nabla\partial_\theta\boldsymbol u\|_2^2+C\epsilon^2\mathbb E_m$.
We multiply \eqref{eq:dehg-recover-urr}--\eqref{eq:dehg-recover-taurr}
by $\sqrt r$, square and add. Using
$m^{-2}\iint \left|\nabla p_\neq\right|^2r\,d\theta\,dr\le\mathbb P_m$ and $m\le1$,
we obtain \eqref{eq:dehg-Hrad-bound}. For the zero mode of the normal velocity, we use directly
\eqref{eq:dehg-v0rr-bound}.
\end{proof}

\subsection[Estimate for the Laplacian of the pressure]{Estimate for the Laplacian of the pressure}\label{subsec:dehg-second-pressure}

To estimate $\epsilon^6\iint|\nabla^2(p/m)|^2r\,d\theta\,dr$ in $\mathbb H_m$, we first take the divergence of the momentum equation. Write the momentum and temperature equations as
\begin{equation}\label{eq:dehg-Lame-Fourier-system}
 {\begin{aligned}
 &-\epsilon^2\{\mu\Delta\boldsymbol u+(\lambda+\mu)\nabla\operatorname{div}\boldsymbol u\}
          +m^{-1}\nabla p=\boldsymbol K,\qquad -\kappa\epsilon^2\Delta\tau=K_\tau,\\
 &\boldsymbol K=\boldsymbol R_u-\rho^a\boldsymbol u^a\cdot\nabla\boldsymbol u
       -(\rho^a\boldsymbol u+\rho\boldsymbol u^a)\cdot\nabla\boldsymbol u^a .
 \end{aligned}}
\end{equation}
where
\begin{equation}\label{eq:dehg-Ktau}
{\begin{aligned}
 K_\tau={}&R_\tau-C_v\rho^a\boldsymbol u^a\cdot\nabla\tau
  -C_v(\rho^a\boldsymbol u+\rho\boldsymbol u^a)\cdot\nabla\tau^a\\
 &-p^a\operatorname{div}\boldsymbol u-p\operatorname{div}\boldsymbol u^a\\
 &+m\epsilon^2\{4\mu\bS(\boldsymbol u^a):\bS(\boldsymbol u)
       +2\lambda\operatorname{div}\boldsymbol u^a\operatorname{div}\boldsymbol u\}.
\end{aligned}}
\end{equation}

Taking the divergence of the momentum equation and applying
$\Delta$ to the rewritten mass equation \eqref{eq:dpp-continuity-full} gives
\begin{align}
 \Delta(p/m)&=\operatorname{div}\boldsymbol K
       +(\lambda+2\mu)\epsilon^2\Delta\operatorname{div}\boldsymbol u,
 \label{eq:dehg-Delta-p}\\
 \Delta\operatorname{div}\boldsymbol u
 &=-\frac{\boldsymbol u^a}{p^a}\cdot\nabla\Delta p
   +\frac{\boldsymbol u^a}{\tau^a}\cdot\nabla\Delta\tau
   +\mathscr R_{\mathrm{div}}
   +\Delta\!\left(\frac{\operatorname{div}\boldsymbol F_\rho}{\rho^a}\right),
 \label{eq:dehg-Delta-d-top}
\end{align}
where we keep the mass source separate and the coefficient remainder is
\begin{equation}\label{eq:dehg-Rd-exact}
\begin{aligned}
 \mathscr R_{\mathrm{div}}={}&
 -2\sum_{j=1}^2\partial_j\!\left(\frac{\boldsymbol u^a}{p^a}\right)
          \cdot\nabla\partial_jp
 -\Delta\!\left(\frac{\boldsymbol u^a}{p^a}\right)\cdot\nabla p\\
 &+2\sum_{j=1}^2\partial_j\!\left(\frac{\boldsymbol u^a}{\tau^a}\right)
          \cdot\nabla\partial_j\tau
 +\Delta\!\left(\frac{\boldsymbol u^a}{\tau^a}\right)\cdot\nabla\tau\\
 &-\Delta(\nabla\log\rho^a\cdot\boldsymbol u)
 -\Delta\!\left(p\boldsymbol u^a\cdot\nabla\frac1{p^a}\right)
 +\Delta\!\left(\tau\boldsymbol u^a\cdot\nabla\frac1{\tau^a}\right).
\end{aligned}
\end{equation}
By the internal energy equation,
\begin{equation}\label{eq:dehg-grad-Delta-tau}
 \kappa\epsilon^2\nabla\Delta\tau=-\nabla K_\tau .
\end{equation}
Substituting \eqref{eq:dehg-Delta-d-top} and
\eqref{eq:dehg-grad-Delta-tau} into \eqref{eq:dehg-Delta-p} gives
\begin{align*}
 &{\Delta(p/m)+m(\lambda+2\mu)\epsilon^2
        \frac{\boldsymbol u^a}{p^a}\cdot\nabla\Delta(p/m)}\\
 &\qquad=\operatorname{div}\boldsymbol K
      -\frac{\lambda+2\mu}{\kappa}\frac{\boldsymbol u^a}{\tau^a}\cdot\nabla K_\tau\\
 &\qquad\quad+(\lambda+2\mu)\epsilon^2\left[
      \mathscr R_{\mathrm{div}}
      +\Delta\!\left(\frac{\operatorname{div}\boldsymbol F_\rho}{\rho^a}\right)\right].
\end{align*}
We multiply by $\epsilon^6\Delta(p/m)$ and integrate. By $\boldsymbol u^a\cdot n=0$, integration by parts on the left gives
\begin{equation}\label{eq:dehg-Delta-p-transport}
 \epsilon^6\iint
 \left[1-\frac{m(\lambda+2\mu)\epsilon^2}{2}
             \operatorname{div}\!\left(\frac{\boldsymbol u^a}{p^a}\right)\right]
 {|\Delta(p/m)|^2}r\,d\theta\,dr
 \ge \tfrac12\epsilon^6\iint {|\Delta(p/m)|^2}r\,d\theta\,dr .
\end{equation}
Here we used $\|\operatorname{div}(\boldsymbol u^a/p^a)\|_\infty\le C\epsilon^{-1}$ and the smallness of $\epsilon_0$.
Applying Cauchy's inequality to the right-hand side gives
\begin{align*}
 \epsilon^6\iint {|\Delta(p/m)|^2}r\,d\theta\,dr
 &\le C\epsilon^6\iint
       \bigl(|\operatorname{div}\boldsymbol K|^2+|\nabla K_\tau|^2\bigr)r\,d\theta\,dr\\
 &\quad+C\epsilon^{10}\iint\left[
       |\mathscr R_{\mathrm{div}}|^2+
       \left|\Delta\!\left(\frac{\operatorname{div}\boldsymbol F_\rho}{\rho^a}\right)\right|^2
       \right]r\,d\theta\,dr .
\end{align*}

The second derivatives of velocity and temperature near the wall are controlled by \eqref{eq:dehg-Hrad-bound},
\eqref{eq:dehg-v0rr-bound} and the tangential estimate.
We apply the interior Lam\'e--Fourier estimate to $(1-\chi)(\boldsymbol u,\tau)$.
The interior bounds on the approximate coefficients and {\eqref{lm-H1-bridge}} control its right-hand side. Combining these estimates gives
\begin{align}
 \epsilon^6\iint|\nabla^2(\boldsymbol u,\tau)|^2r\,d\theta\,dr
 &\le C\bigl(\mathbb E_m+\mathbb P_m+\epsilon|\rho_0(1)|^2
                   +\delta_*^2\mathbb H_m+D_\epsilon^2\bigr)\notag\\
 &\quad+C{\epsilon^4
       \iint|\nabla\partial_\theta(\boldsymbol u,\tau)|^2r\,d\theta\,dr} .
 \label{eq:dehg-polar-H2-all}
\end{align}
The derivatives of order $k$ of the approximate fields and of $1/\rho^a,1/\tau^a,1/p^a$ are bounded by $C\epsilon^{-k}$ for $0\le k\le3$.
Differentiating $\boldsymbol K$ in \eqref{eq:dehg-Lame-Fourier-system} and $K_\tau$ in \eqref{eq:dehg-Ktau} gives second-order terms involving only
$\nabla^2(\boldsymbol u,\tau)$, with bounded coefficients. After multiplication by $\epsilon^3$,
the remaining terms are controlled by $\epsilon\|(\boldsymbol u,\tau,\rho,p)\|_{H^1}$ and the sources. Thus
{\begin{equation}\label{eq:dehg-Gp-Ktau-bound}
\begin{aligned}
\epsilon^6\|\sqrt r\,(\operatorname{div}\boldsymbol K,\nabla K_\tau)\|_2^2
 &\le C\bigl(\mathbb E_m+\mathbb P_m+\epsilon|\rho_0(1)|^2+\delta_*^2\mathbb H_m+D_\epsilon^2\bigr)\\
 &\quad+C{\epsilon^4\|\sqrt r\,\nabla\partial_\theta(\boldsymbol u,\tau)\|_2^2}.
\end{aligned}
\end{equation}}
In \eqref{eq:dehg-Rd-exact}, the coefficients of the second, first and zeroth derivatives of the unknowns
lose at most the factors $\epsilon^{-1},\epsilon^{-2},\epsilon^{-3}$, respectively. Similarly,
\begin{align}
 \epsilon^{10}\iint|\mathscr R_{\mathrm{div}}|^2r\,d\theta\,dr
 &\le C\epsilon^8\iint|\nabla^2(\boldsymbol u,\tau,p)|^2r\,d\theta\,dr
       +C\epsilon^4\|(\boldsymbol u,\tau,p)\|_{H^1}^2, \label{eq:dehg-Rd-global-bound}\\
 \epsilon^{10}\iint\left|\Delta\!\left(
      \frac{\operatorname{div}\boldsymbol F_\rho}{\rho^a}\right)\right|^2r\,d\theta\,dr
 &\le C\epsilon^6\|\boldsymbol F_\rho\|_{H^3}^2 .
 \label{eq:dehg-mass-source-high}
\end{align}
Substituting these bounds into the preceding estimates and using {\eqref{lm-H1-bridge}}, \eqref{eq:dehg-polar-H2-all} and $m\le1$ gives
\begin{align}
 \epsilon^6\iint|\Delta(p/m)|^2r\,d\theta\,dr
 &\le C\bigl(\mathbb E_m+\mathbb P_m+\epsilon|\rho_0(1)|^2
                     +\delta_*^2\mathbb H_m+D_\epsilon^2\bigr)\notag\\
 &\quad+C{\epsilon^4
          \iint|\nabla\partial_\theta(\boldsymbol u,\tau)|^2r\,d\theta\,dr}
       +C\epsilon^8\iint|\nabla^2(p/m)|^2r\,d\theta\,dr .
 \label{eq:dehg-Delta-p-bound}
\end{align}

The wall value of the pressure is unspecified. Near the wall, the identity
\[
 (p/m)_{rr}=\Delta(p/m)-\frac1r(p/m)_r-\frac1{r^2}(p/m)_{\theta\theta}
\]
shows that, in addition to $\Delta(p/m)$ and the first derivatives, we must estimate $(p/m)_{\theta\theta}$ and the mixed derivative $(p/m)_{r\theta}$.
Combining this with the interior elliptic estimate gives
\begin{equation}\label{eq:dehg-hessian-from-laplacian}
{\begin{aligned}
 \epsilon^6\iint|\nabla^2(p/m)|^2r\,d\theta\,dr
 &\le C\epsilon^6\iint\Bigl\{|\Delta(p/m)|^2+|\nabla(p/m)|^2
                    +\chi^2|\nabla(p_\theta/m)|^2\Bigr\}r\,d\theta\,dr .
\end{aligned}}
\end{equation}
We use \eqref{eq:dehg-Delta-p-bound} and \eqref{lm-H1-bridge} for the first two terms on the right, respectively.
In the next subsection we estimate the last term and then absorb $C\epsilon^8\iint|\nabla^2(p/m)|^2r\,d\theta\,dr$ on the right-hand side of \eqref{eq:dehg-Delta-p-bound}.

\subsection[Pressure near the wall and recovery of second derivatives]{Pressure near the wall and recovery of second derivatives}\label{subsec:localsecondpressure}

We suppress the profile subscript $m$. On the support of $\chi$, we estimate $\epsilon^4\|\sqrt r\,\chi\nabla(p_\theta/m)\|_2^2$.
We take one $\theta$ derivative of the momentum equation, test against $\chi^2\nabla(p_\theta/m)$,
integrate and multiply by $\epsilon^4$ to obtain
{
\begin{align*}
 &\frac{\epsilon^4}{m^2}\iint\chi^2|\nabla p_\theta|^2r\,d\theta\,dr\\
 &=\underbrace{\begin{aligned}[t]
 &-\epsilon^4\iint\chi^2
 \partial_\theta\{\rho^a\boldsymbol u^a\cdot\nabla\boldsymbol u
       +(\rho^a\boldsymbol u+\rho\boldsymbol u^a)\cdot\nabla\boldsymbol u^a\}
                        \cdot\nabla(p_\theta/m)\,r\,d\theta\,dr
 \end{aligned}}_{I_1}\\
 &\quad+\underbrace{\mu\epsilon^6\iint\chi^2
       \partial_\theta\Delta\boldsymbol u\cdot\nabla(p_\theta/m)
                        r\,d\theta\,dr}_{I_2}\\
 &\quad+\underbrace{(\lambda+\mu)\epsilon^6\iint\chi^2
       \nabla\partial_\theta\operatorname{div}\boldsymbol u
                          \cdot\nabla(p_\theta/m)\,r\,d\theta\,dr}_{I_3}\\
 &\quad+\underbrace{\epsilon^4\iint\chi^2
       \partial_\theta\boldsymbol R_u\cdot\nabla(p_\theta/m)
                        r\,d\theta\,dr}_{I_4}.
\end{align*}}
By \eqref{eq:dehg-Lame-Fourier-system}, the quantity paired with $\nabla(p_\theta/m)$ in $I_1+I_4$ is $\partial_\theta\boldsymbol K$.
In $\partial_\theta\{(\rho^av+\rho v^a)(u_P^a)_r\}$,
we use $(1-r)(u_P^a)_r=O(\delta)$ and Hardy's inequality with zero wall values for the velocity term,
and $v^a,\partial_\theta v^a=O(\epsilon\delta)$ for the density term.
The energy, positivity and second-order tangential estimates control the other products, so
\begin{equation}\label{eq:dehg-Q1-bound}
\begin{aligned}
\epsilon^4\|\sqrt r\,\chi\,\partial_\theta\boldsymbol K\|_2^2
 &\le C\bigl(\mathbb E_m+\mathbb P_m+\epsilon|\rho_0(1)|^2
                +\delta_*^2\mathbb H_m+D_\epsilon^2\bigr)\\
 &\quad+C\epsilon^4\|\sqrt r\,\nabla\partial_\theta(\boldsymbol u,\tau)\|_2^2 .
\end{aligned}
\end{equation}
By Cauchy's inequality,
\[
 |I_1+I_4|\le\eta_p\frac{\epsilon^4}{m^2}\|\sqrt r\,\chi\nabla p_\theta\|_2^2
       +C_{\eta_p}\epsilon^4\|\sqrt r\,\chi\,\partial_\theta\boldsymbol K\|_2^2 .
\]

Applying \eqref{eq:recovery-Lame-gradient} to $\partial_\theta\boldsymbol u$ and $p_\theta/m$ gives
\begin{align}\label{eq:dehg-Qnu-divergence}
 I_2+I_3={}&
 \mu\epsilon^6\int_{\mathbb T}u_{\theta r}\frac{p_{\theta\theta}}m
                                      \Big|_{r=1}\,d\theta\notag\\
 &+(\lambda+2\mu)\epsilon^6\iint\chi^2
       \nabla\partial_\theta\operatorname{div}\boldsymbol u
                          \cdot\nabla(p_\theta/m)\,r\,d\theta\,dr\notag\\
 &-2\mu\epsilon^6\iint\chi\chi'
       \left(u_{\theta r}-\frac{(v_\theta-u)_\theta}r\right)
                        \frac{p_{\theta\theta}}m\,d\theta\,dr .
\end{align}
The last term is supported in a fixed interior annulus and is controlled by Cauchy's inequality and the second-order tangential estimate.
In the volume integral in \eqref{eq:dehg-Qnu-divergence}, we use the mass equation to replace $\operatorname{div}\boldsymbol u$.
By the equation of state $\rho/\rho^a=p/p^a-\tau/\tau^a$, the third-order pressure and temperature terms from \eqref{eq:dpp-continuity-full} are
\[
 -m\nabla\!\left(\frac{\boldsymbol u^a}{p^a}\cdot\nabla(p_\theta/m)\right)
 +\nabla\!\left(\frac{\boldsymbol u^a}{\tau^a}\cdot\nabla\tau_\theta\right).
\]
Pairing the first term with $\chi^2\nabla(p_\theta/m)$ and integrating by parts gives
\[
 \left|m\epsilon^6\iint\chi^2
 \nabla\!\left(\frac{\boldsymbol u^a}{p^a}\cdot\nabla(p_\theta/m)\right)
                         \cdot\nabla(p_\theta/m)\,r\,d\theta\,dr\right|
 \le C(\epsilon^2+\epsilon\delta)
       \frac{\epsilon^4}{m^2}\iint
                     \chi^2|\nabla p_\theta|^2r\,d\theta\,dr
       +C(\delta_*^2+\epsilon^2)\mathbb H_m .
\]
Here $\boldsymbol u^a\cdot n=0$, and the cutoff term involves only $v^a=O(\epsilon\delta)$.

The second term contains $D^2\tau_\theta$. Differentiating the temperature equation \eqref{eq:dehg-Lame-Fourier-system} in the angular variable gives
$-\kappa\epsilon^2\Delta\tau_\theta=\partial_\theta K_\tau$ with $\tau_\theta|_{r=1}=0$.
By \eqref{eq:dehg-Ktau}, the right-hand side contains derivatives of at most second order for velocity and temperature and of at most first order for pressure and density.
For products of layer coefficients with velocity or temperature we use \eqref{eq:dpp-decaying-layer-Hardy},
and for products with density we use \eqref{lm-audit-layer-ledger}.
The second-order radial estimate and the homogeneous Dirichlet estimate for $\chi\tau_\theta$ give
{{\begin{equation}\label{eq:dehg-temperature-angular-bound}
\begin{aligned}
\epsilon^8\iint\chi^2\bigl(|\Delta\tau_\theta|^2+|D^2\tau_\theta|^2\bigr)r\,d\theta\,dr
 &\le C\bigl(\mathbb E_m+\mathbb P_m+\epsilon|\rho_0(1)|^2+\delta_*^2\mathbb H_m+D_\epsilon^2\bigr)\\
 &\quad+C{\epsilon^4\|\sqrt r\,\nabla\partial_\theta(\boldsymbol u,\tau)\|_2^2}.
\end{aligned}
\end{equation}}}
The terms from the cutoff contain only $\tau_\theta,\nabla\tau_\theta$ and obey the same bound.

Thus the principal temperature term in $\nabla\partial_\theta\operatorname{div}\boldsymbol u$ satisfies
\begin{align*}
 &\epsilon^6\left|\iint\chi^2
   \nabla\!\left(\frac{\boldsymbol u^a}{\tau^a}\cdot\nabla\tau_\theta\right)
       \cdot\nabla(p_\theta/m)\,r\,d\theta\,dr\right|\\
 &\quad\le \eta_p\frac{\epsilon^4}{m^2}\iint\chi^2|\nabla p_\theta|^2r\,d\theta\,dr\\
 &\qquad+C_{\eta_p}\iint
       \bigl(\epsilon^8\chi^2|D^2\tau_\theta|^2
                      +\epsilon^4|\nabla\tau_\theta|^2\bigr)r\,d\theta\,dr .
\end{align*}
Here we used $\|\nabla(\boldsymbol u^a/\tau^a)\|_\infty\le C(1+\delta/\epsilon)$.
The mass source satisfies
\begin{align}\label{eq:dehg-mass-source-local}
 &\epsilon^6\left|\iint\chi^2
  \nabla\partial_\theta\!\left(\frac{\operatorname{div}\boldsymbol F_\rho}
                                  {\rho^a}\right)
             \cdot\nabla(p_\theta/m)\,r\,d\theta\,dr\right|\notag\\
 &\quad\le\eta_p\frac{\epsilon^4}{m^2}\iint
                    \chi^2|\nabla p_\theta|^2r\,d\theta\,dr
          +C_{\eta_p}\epsilon^4\|\boldsymbol F_\rho\|_{H^3}^2 .
\end{align}
Among the remaining products obtained by differentiating \eqref{eq:dpp-continuity-full},
$(p/m)_{rr}$ is multiplied by $\partial_\theta(v^a/p^a)=O(\epsilon\delta)$.
When a second derivative of a layer coefficient multiplies undifferentiated velocity, temperature or density, we use the preceding Hardy inequality and density estimate.
Combining the terms gives
\begin{align}
 &\left|I_2+I_3-\mu\epsilon^6\int_{\mathbb T}
                  u_{\theta r}\frac{p_{\theta\theta}}m\Big|_{r=1}\,d\theta\right|
 \le\eta_p\frac{\epsilon^4}{m^2}\iint\chi^2|\nabla p_\theta|^2r\,d\theta\,dr\notag\\
 &\quad+C_{\eta_p}\biggl[\mathbb E_m+\mathbb P_m+\epsilon|\rho_0(1)|^2+D_\epsilon^2
             +(\delta_*^2+\epsilon^2)\mathbb H_m\\
 &\hspace{35mm}+{\epsilon^4
                      \iint|\nabla\partial_\theta(\boldsymbol u,\tau)|^2r\,d\theta\,dr}\biggr].
 \label{eq:dehg-Qnu-divergence-lower-bound}
\end{align}

By \eqref{eq:dehg-Q1-bound} and \eqref{eq:dehg-Qnu-divergence-lower-bound}, only the wall integral in \eqref{eq:dehg-Qnu-divergence} remains.
Taking $(\chi p_\theta/m,\chi u_\theta)$ in Lemma~\ref{lem:product-wall-trace} and multiplying \eqref{eq:dpp-trace-tau} by $\mu\epsilon^4$ gives
\[
\begin{aligned}
 \mu\epsilon^6\left|\int_{\mathbb T}\left.\frac{p_{\theta\theta}}m\,u_{\theta r}\right|_{r=1}d\theta\right|
 &\le C\eta_{\rm w}\epsilon^4\|\sqrt r\,\nabla(\chi p_\theta/m)\|_2^2\\
 &\quad+C\eta_{\rm w}\epsilon^8\|\sqrt r\,(\chi u_\theta)_{rr}\|_2^2
       +C\eta_{\rm w}^{-3}\epsilon^8\|\sqrt r\,(\chi u_{\theta\theta})_r\|_2^2 .
\end{aligned}
\]
The terms containing derivatives of the cutoff are controlled by $\mathbb P_m$ and \eqref{eq:dehg-second-tangential-uniform}.
We first estimate $u_{\theta\theta r}$ in the last term. Since its coefficient contains $\eta_{\rm w}^{-3}$, the pressure term on the right-hand side of the resulting estimate must carry an arbitrarily small coefficient $\eta_p$.

We use $\epsilon^6\chi^2\partial_\theta^4\boldsymbol u$ to test
the momentum equation in \eqref{eq:dehg-Lame-Fourier-system}. Integrating by parts as in \eqref{eq:tangential-tests-both-m}
and using $\partial_\theta^2\boldsymbol u|_{r=1}=0$ gives
\begin{align*}
 \frac{\mu}{2}\epsilon^8\|\sqrt r\,\chi\nabla\partial_\theta^2\boldsymbol u\|_2^2
 &\le \underbrace{\epsilon^6\left|\iint\chi^2\partial_\theta\boldsymbol K\cdot
          \partial_\theta^3\boldsymbol u\,r\,d\theta\,dr\right|}_{I_5}
       +C\epsilon^8\|\sqrt r\,\partial_\theta^2\boldsymbol u\|_2^2\\
 &\quad+\underbrace{\epsilon^6\left|\iint\frac{p_{\theta\theta}}m
         \operatorname{div}(\chi^2\partial_\theta^2\boldsymbol u)\,r\,d\theta\,dr\right|}_{I_6}.
\end{align*}
By Cauchy's inequality,
\[
 I_5\le \tfrac{\mu}{4}\epsilon^8\|\sqrt r\,\chi\nabla\partial_\theta^2\boldsymbol u\|_2^2
   +C\epsilon^8\|\sqrt r\,\partial_\theta^2\boldsymbol u\|_2^2
   +C\epsilon^4\|\sqrt r\,\chi\,\partial_\theta\boldsymbol K\|_2^2 .
\]
We absorb the first term into the left-hand side and use \eqref{eq:dehg-Q1-bound} for the last.

In $I_6$, we differentiate \eqref{eq:dpp-continuity-full} twice in the angular variable.
Integration by parts in the third-order pressure term gives
$\tfrac12m\epsilon^6\iint\operatorname{div}(\chi^2\boldsymbol u^a/p^a)|p_{\theta\theta}/m|^2r\,d\theta\,dr$,
where $\operatorname{div}(\boldsymbol u^a/p^a)=O(\delta)$ and the derivative of the cutoff is multiplied by $v^a=O(\epsilon\delta)$.
The third-order temperature term satisfies
\begin{align*}
 &\epsilon^6\left|\iint\chi^2\frac{p_{\theta\theta}}m
        \frac{\boldsymbol u^a}{\tau^a}\cdot\nabla\tau_{\theta\theta}\,r\,d\theta\,dr\right|\\
 &\qquad\le\eta_p\epsilon^4\|\sqrt r\,\chi\nabla(p_\theta/m)\|_2^2
          +C_{\eta_p}\epsilon^8\|\sqrt r\,\chi\nabla\tau_{\theta\theta}\|_2^2 .
\end{align*}
By $|\nabla\tau_{\theta\theta}|\le C(|D^2\tau_\theta|+|\nabla\tau_\theta|)$, the last term is already controlled by
\eqref{eq:dehg-temperature-angular-bound} and \eqref{eq:dehg-second-tangential-uniform}.
We likewise apply Cauchy's inequality to the cutoff term $\nabla\chi^2\cdot\partial_\theta^2\boldsymbol u$.
When derivatives fall on a coefficient, we use the estimates from \eqref{eq:dehg-Qnu-divergence-lower-bound}.
For the mass source we need at most $\partial_\theta^2(\operatorname{div}\boldsymbol F_\rho/\rho^a)$.
Taking $\epsilon_0$ sufficiently small gives
{{\begin{equation}\label{eq:dehg-local-T2-bound}
\begin{aligned}
\epsilon^8\|\sqrt r\,\chi\nabla\partial_\theta^2\boldsymbol u\|_2^2
 &\le C\eta_p\frac{\epsilon^4}{m^2}\|\sqrt r\,\chi\nabla p_\theta\|_2^2
 +C_{\eta_p}\bigl(\mathbb E_m+\mathbb P_m+\epsilon|\rho_0(1)|^2+\delta_*^2\mathbb H_m+D_\epsilon^2\bigr)\\
 &\quad+C_{\eta_p}{\epsilon^4\|\sqrt r\,\nabla\partial_\theta(\boldsymbol u,\tau)\|_2^2}.
\end{aligned}
\end{equation}}}
The wall estimate already contains a small coefficient $\eta_{\rm w}$ in front of $u_{\theta rr}$. Differentiating the tangential momentum equation \eqref{eq:dehg-recover-urr} in the angular variable gives
{{\begin{equation}\label{eq:dehg-local-T1-bound}
\begin{aligned}
\epsilon^8\|\sqrt r\,\chi u_{\theta rr}\|_2^2
 &\le C\frac{\epsilon^4}{m^2}\|\sqrt r\,\chi\nabla p_\theta\|_2^2+C\epsilon^8\|\sqrt r\,\chi\nabla\partial_\theta^2\boldsymbol u\|_2^2\\
 &\quad+C\bigl(\mathbb E_m+\mathbb P_m+\epsilon|\rho_0(1)|^2+\delta_*^2\mathbb H_m+D_\epsilon^2+{\epsilon^4\|\sqrt r\,\nabla\partial_\theta(\boldsymbol u,\tau)\|_2^2}\bigr).
\end{aligned}
\end{equation}}}

Substituting \eqref{eq:dehg-local-T1-bound} into the wall estimate above and combining it with
\eqref{eq:dehg-Q1-bound} and \eqref{eq:dehg-Qnu-divergence-lower-bound} gives
{{\begin{equation}\label{eq:dehg-local-pressure-preclose}
\begin{aligned}
\frac{\epsilon^4}{m^2}\|\sqrt r\,\chi\nabla p_\theta\|_2^2
 &\le C(\eta_p+\eta_{\rm w})\frac{\epsilon^4}{m^2}\|\sqrt r\,\chi\nabla p_\theta\|_2^2\\
 &\quad+C(\eta_{\rm w}+\eta_{\rm w}^{-3})\epsilon^8\|\sqrt r\,\chi\nabla\partial_\theta^2\boldsymbol u\|_2^2\\
 &\quad+C_{\eta_{\rm w},\eta_p}\bigl(\mathbb E_m+\mathbb P_m+\epsilon|\rho_0(1)|^2+(\delta_*^2+\epsilon^2)\mathbb H_m+D_\epsilon^2\\
 &\hspace{31mm}+{\epsilon^4\|\sqrt r\,\nabla\partial_\theta(\boldsymbol u,\tau)\|_2^2}\bigr).
\end{aligned}
\end{equation}}}
We first fix $\eta_{\rm w}$ sufficiently small and then choose
$C(1+\eta_{\rm w}+\eta_{\rm w}^{-3})\eta_p<1/4$.
Substituting into \eqref{eq:dehg-local-T2-bound}, absorbing terms and applying the recovery formula gives
{{\begin{equation}\label{eq:dehg-local-pressure-bound}
\begin{aligned}
&\frac{\epsilon^4}{m^2}\|\sqrt r\,\chi\nabla p_\theta\|_2^2 +\epsilon^8\|\sqrt r\,\chi(u_{\theta rr},\nabla\partial_\theta^2\boldsymbol u)\|_2^2\\
 &\qquad\le C\bigl(\mathbb E_m+\mathbb P_m+\epsilon|\rho_0(1)|^2+(\delta_*^2+\epsilon^2)\mathbb H_m+D_\epsilon^2\bigr)+C{\epsilon^4\|\sqrt r\,\nabla\partial_\theta(\boldsymbol u,\tau)\|_2^2}.
\end{aligned}
\end{equation}}}
Both absorption parameters are now fixed independently of $m,\epsilon,\xi,\delta_*$.

We multiply \eqref{eq:dehg-local-pressure-bound} by $\epsilon^2$ and substitute the result into the last term of \eqref{eq:dehg-hessian-from-laplacian}.
Taking $\epsilon_0$ sufficiently small, we absorb the second-order pressure term on the right of \eqref{eq:dehg-Delta-p-bound} into the left-hand side. This gives the estimate for the second derivatives of the pressure on the whole disk.
Differentiating $\rho=p/(R\tau^a)-(\rho^a/\tau^a)\tau$ twice and using the coefficient bounds gives
\[
 \epsilon^6\iint|\nabla^2\rho|^2r\,d\theta\,dr
 \le C\epsilon^6\iint|\nabla^2(p,\tau)|^2r\,d\theta\,dr
      +C\epsilon^2\|(p,\tau)\|_{H^1}^2 .
\]
Using \eqref{eq:dehg-polar-H2-all}, {\eqref{lm-H1-bridge}} and $m\le1$, we obtain
{\begin{equation}\label{eq:dehg-complete-H2-all}
\begin{aligned}
\epsilon^6\|\sqrt r\,\nabla^2(\boldsymbol u,\tau,p/m,\rho)\|_2^2
 &\le C\bigl(\mathbb E_m+\mathbb P_m+\epsilon|\rho_0(1)|^2+(\delta_*^2+\epsilon^4)\mathbb H_m+D_\epsilon^2\bigr)\\
 &\quad+C{\epsilon^4\|\sqrt r\,\nabla\partial_\theta(\boldsymbol u,\tau)\|_2^2}.
\end{aligned}
\end{equation}}
We then use \eqref{eq:dehg-Hrad-bound} to control the radial terms in $\mathbb H_m$.
Absorbing $C(\delta_*^2+\epsilon^4)\mathbb H_m$ gives \eqref{eq:dehg-mach-high-coarse}.

\subsection{Closing the estimates}\label{subsec:closingestimates}

We use \eqref{eq:dehg-second-tangential-uniform} for the second-order tangential term in \eqref{eq:dehg-mach-high-coarse}. For $C_H\eta\le1/4$, we choose $C_H\delta_*^2\le1/4$ and absorb $\mathbb H_m$ from the right-hand side to obtain
\[
 \mathbb H_m\le C_H(\mathbb E_m+\mathbb P_m+\epsilon|\rho_0(1)|^2)
                    +C_{\eta,\delta_*}D_\epsilon^2 .
\]
The coefficient $C_H$ of the unknowns can be chosen uniformly for the above values of $\eta$.
By \eqref{eq:detmean-rho-boundary-final} and \eqref{lm-mean-row},
the coefficient of $\mathbb H_m$ in the wall term is at most $C(\delta_*^2+\epsilon_0)$.
Absorbing once more gives
\begin{align}
 \mathbb H_m&\le C_H(\mathbb E_m+\mathbb P_m)+{C_{\eta,\delta_*}}D_\epsilon^2,
 \label{eq:dehg-high-from-low}\\
 \mathbb M_m&\le C\delta_*^2(\mathbb E_m+\mathbb P_m)+{C_{\eta,\delta_*}}D_\epsilon^2,
 \label{eq:closure-mean-reduced}\\
 \epsilon|\rho_0(1)|^2&\le C(\delta_*^2+\epsilon_0)(\mathbb E_m+\mathbb P_m)
                                +{C_{\eta,\delta_*}}D_\epsilon^2 .\notag
\end{align}
Substituting the preceding three estimates into \eqref{eq:dehg-second-tangential-uniform} gives
\[
 \epsilon^4\|\sqrt r\,\nabla\partial_\theta(\boldsymbol u,\tau)\|_2^2
 \le C(1+C_H)\eta(\mathbb E_m+\mathbb P_m)+C_{\eta,\delta_*}D_\epsilon^2 .
\]
We use this bound for the last term on the right of \eqref{eq:dpp-all-positivex} and substitute the bounds for $\mathbb H_m$ and the wall density. The coefficient of $\mathbb P_m$ on the right is at most
\[
 CC_H\xi+C_\xi(1+C_H)\eta+C_\xi(\delta_*^2+\epsilon_0).
\]
We first fix $\xi$, then choose $\eta$ satisfying $C_H\eta\le1/4$, and finally decrease $\delta_*,\epsilon_0$ until this expression is less than $1/2$. {\blue The order of these choices is essential: each parameter is fixed only after the previous ones, so that the absorption at every step is legitimate; in particular, $m_0$ is fixed here, and $\delta_*,\epsilon_0$ are chosen last.} Absorption gives
\begin{equation}\label{eq:three-energy-low-row}
 \mathbb P_m\le C_\xi\mathbb E_m+C_{\xi,\delta_*}D_\epsilon^2 .
\end{equation}

Substituting the wall and higher-order estimates into \eqref{lm-first-energy} and \eqref{eq:dehg-first-energy-sharp} and absorbing a small multiple of $\mathbb E_m$ gives
\[
 \mathbb E_m\le
 \begin{cases}
 C(m+\delta_*)\mathbb P_m+C_{\delta_*}D_\epsilon^2,&0<m\le m_0,\\
 C_{m_0}\delta_*\mathbb P_m+C_{m_0,\delta_*}D_\epsilon^2,&m_0\le m\le1 .
 \end{cases}
\]
We first choose $CC_\xi m_0<1/4$ and then decrease $\delta_*$ so that $CC_\xi\delta_*<1/4$ and
$C_{m_0}C_\xi\delta_*<1/2$. We choose the allowable size of the wall perturbation and $\epsilon_0$ as in the second-order tangential estimate.
Substituting the two inequalities separately into \eqref{eq:three-energy-low-row} and absorbing gives
\begin{equation}\label{lm-uniform-closed}
 \mathbb E_m+\mathbb P_m+\mathbb H_m+\mathbb M_m
             +\epsilon|\rho_0(1)|^2\le CD_\epsilon^2,\qquad 0<m\le1.
\end{equation}
The constant is independent of $m,\epsilon$. This proves Proposition~\ref{prop:enrgyall}.

\section{The mixed compressible Stokes--Fourier problem}
\label{sec:dls-linear-solvability}
{\red We use the uniform estimate of Proposition~\ref{prop:enrgyall} to prove solvability of the linear problem
and extend the inverse estimate to $m=0$.

\emph{Position in the proof.} This section implements step (L4) in two stages. First, the closed estimate of Proposition~\ref{prop:enrgyall} is converted into a strong a priori bound with an explicit loss $\epsilon^{-7}$. Second, solvability is proved by a Fredholm argument: an auxiliary problem $\mathcal L_0$, whose pressure block $S+mT$ is coercive thanks to the subsonic gap, is solved explicitly, and the true operator $\mathcal L$ is a compact perturbation of $\mathcal L_0$. The argument never assigns a boundary value to the density.}{\blue This section implements step (L4): it turns the closed a priori estimate of Proposition~\ref{prop:enrgyall} into existence and uniqueness for the linear problem, and extends the inverse estimate to $m=0$. The proof runs in two stages. First, the uniform bound is upgraded to the strong estimate \eqref{eq:dls-strong-estimate}, with an explicit loss of $\epsilon^{-7}$ and no boundary condition for the density. Second, solvability is obtained by a Fredholm argument: an auxiliary problem $\mathcal L_0$, whose only nontrivial block is the pressure equation $S+mT$ and which is coercive thanks to the subsonic gap, is solved explicitly, and the true operator $\mathcal L$ is shown to be a compact perturbation of $\mathcal L_0$; at no point is a boundary value assigned to the density.}

\subsection{Strong estimate for the composite problem}

\begin{lemma}\label{lem:dls-composite-strong}
For $0<m\le1$, smooth solutions of the linear system satisfy
\begin{equation}\label{eq:dls-strong-estimate}
 \|(\boldsymbol u,\tau)\|_{H^3}+\|(\rho,p)\|_{H^2}
 \le C{\epsilon^{-7}}
 \left(\|(\boldsymbol R_u,R_\tau)\|_{H^1}
                     +\epsilon^{-2}\|\boldsymbol F_\rho\|_{H^3}\right).
\end{equation}
\end{lemma}
\begin{proof}
Since $\boldsymbol u$ and $\tau$ vanish at the wall, the global Dirichlet estimate for \eqref{eq:dehg-Lame-Fourier-system} gives
\begin{equation}\label{eq:dehg-global-Lame-Fourier}
 \epsilon^2\|(\boldsymbol u,\tau)\|_{H^3}
 \le C\left(\|(\boldsymbol K,K_\tau)\|_{H^1}
                          +m^{-1}\|\nabla p\|_{H^1}\right).
\end{equation}
We differentiate each term in $\boldsymbol K,K_\tau$ once. Second derivatives of the profiles contribute at most
$C\delta\epsilon^{-2}$, and the linear heat production term carries $m\epsilon^2$. Thus
\[
 \|(\boldsymbol K,K_\tau)\|_{H^1}
 \le C\left\{\|(\boldsymbol R_u,R_\tau)\|_{H^1}+\|(\boldsymbol u,\tau)\|_{H^2}
       +(1+\delta\epsilon^{-2})\|(\boldsymbol u,\tau,\rho,p)\|_{H^1}\right\}.
\]
We square \eqref{eq:dehg-global-Lame-Fourier} and multiply by $\epsilon^6$.
We bound the first-order terms by \eqref{lm-H1-bridge}. The definition of $\mathbb H_m$ gives
\[\epsilon^6\int_0^1\int_{\mathbb T}|\nabla^2(\boldsymbol u,\tau,p/m)|^2r\,d\theta\,dr\le\mathbb H_m.\]
By \eqref{lm-uniform-closed},
\begin{equation}\label{eq:dehg-H3-after-closure}
 \epsilon^{10}\|(\boldsymbol u,\tau)\|_{H^3}^2
       +\epsilon^6\|(\rho,p)\|_{H^2}^2
 \le C(\mathbb E_m+\mathbb P_m+\mathbb H_m+\epsilon|\rho_0(1)|^2+D_\epsilon^2)
 \le CD_\epsilon^2 .
\end{equation}
Substitution into \eqref{eq:dehg-joint-data} proves the claim.
\end{proof}

\subsection[Solvability and uniform estimates for the frozen linear problem]{Solvability and uniform estimates for the frozen linear problem}

{\red Given $\bar{\boldsymbol u}=\bar u\boldsymbol e_\theta+\bar v\boldsymbol e_r$ and $\bar\tau$, we write the two products as $\rho\bar{\boldsymbol u}$ and $R\rho\bar\tau$.}{\blue The frozen coefficients enter only through the two products $\rho\bar{\boldsymbol u}$ (in the mass flux) and $R\rho\bar\tau$ (in the equation of state); keeping both in divergence form is what makes the fixed-point estimates of the next section uniform in the Mach number.} Given $\bar{\boldsymbol u}=\bar u\boldsymbol e_\theta+\bar v\boldsymbol e_r$ and $\bar\tau$, we write the two products as $\rho\bar{\boldsymbol u}$ and $R\rho\bar\tau$. Set
\[
 p=\zeta+m\pi,\qquad \zeta=\fint_\Omega p\,dx,\qquad \int_\Omega\pi\,dx=0 .
\]
For $m>0$, the momentum equation contains $m^{-1}\nabla p=\nabla\pi$. For $m=0$, we still use $\pi$ as the pressure unknown in that equation. Take the approximate solution from Proposition~\ref{lm-prof:exact} and substitute $p=\zeta+m\pi$ into \eqref{eq:dehg-momentum} and \eqref{eq:dehg-temperature}. The mass equation and the equation of state read
\[
 \begin{aligned}
  \operatorname{div}\{\rho^a\boldsymbol u+\rho(\boldsymbol u^a+{\bar{\boldsymbol u}})\}
     &=\operatorname{div}\boldsymbol F_\rho,\\
  \zeta+m\pi&=R\rho^a\tau+R(\tau^a+{\bar\tau})\rho .
 \end{aligned}
\]
The boundary values and the total mass still satisfy \eqref{eq:dehg-boundary-mass}.

\begingroup
\begin{proposition}
\label{prop:lm-uniform-inverse}
Under the assumptions of Theorem~\ref{main-theorem}, there exist constants $N,N_0,c,C,\epsilon_0>0$ such that for
$0\le m\le1$ and $0<\epsilon\le\epsilon_0$, if ${(\bar{\boldsymbol u},\bar\tau)}|_{\partial\Omega}=0$ and
$\|{(\bar{\boldsymbol u},\bar\tau)}\|_{H^3}\le c\epsilon^{N_0}$, then for any
$(\boldsymbol R_u,R_\tau)\in H^1(\Omega)^2\times H^1(\Omega)$,
$\boldsymbol F_\rho\in H^3(\Omega)^2\cap H_0^1(\Omega)^2$,
the above linear boundary value problem has a unique strong solution $(\boldsymbol u,\tau,\rho,\pi,\zeta)$ satisfying
\begin{equation}\label{lm-strong}
 \|(\boldsymbol u,\tau)\|_{H^3}+\|(\rho,\pi)\|_{H^2}+|\zeta|
 \le C\epsilon^{-N}
 \left(\|(\boldsymbol R_u,R_\tau)\|_{H^1}
             +\epsilon^{-2}\|\boldsymbol F_\rho\|_{H^3}\right).
\end{equation}
The constant is independent of $m,\epsilon$, and the exponent is independent of the profile truncation order.
\end{proposition}
\begin{proof}
Let $0<m\le1$. In Sections~\ref{sec:detailed-positive-pressure-general} through
\ref{sec:dehg-energy-high-general-RCv} and in the proof of {\eqref{lm-H1-bridge}}, make the substitutions
\[
 \boldsymbol F_\rho\longmapsto\boldsymbol F_\rho-\rho {\bar{\boldsymbol u}},\qquad
 Q_p\longmapsto Q_p+R{\bar\tau}\rho,\qquad p=\zeta+m\pi .
\]
By the zero-mass condition, \eqref{eq:dehg-Pscript} and \eqref{eq:dehg-high},
\[
 \|\rho {\bar{\boldsymbol u}}\|_{H^k}+\|{\bar\tau}\rho\|_{H^k}\le C\|{(\bar{\boldsymbol u},\bar\tau)}\|_{H^3}\|\rho\|_{H^k}
 \quad(0\le k\le2),\qquad
 \epsilon^3\|\rho\|_{H^2}\le C(\mathbb P_m+\mathbb H_m)^{1/2}.
\]
The second-order pressure estimates near the wall and on the whole disk involve three derivatives of the flux. We retain the transport terms in both estimates below.

\begin{enumerate}
\item In \eqref{eq:dpp-continuity-full}, the two additional terms are
\[
 -\frac{\operatorname{div}(\rho {\bar{\boldsymbol u}})}{\rho^a}
 +\boldsymbol u^a\cdot\nabla\!\left(\frac{{\bar\tau}\rho}{\rho^a\tau^a}\right).
\]
The first term comes from the mass flux, and the second from
$\rho/\rho^a=p/p^a-\tau/\tau^a-{\bar\tau}\rho/(\rho^a\tau^a)$ and
$\operatorname{div}(\rho^a\boldsymbol u^a)=0$.
In the volume integral in \eqref{eq:recovery-Lame-gradient}, we take the gradient of each of these terms and pair it with $\epsilon\nabla\pi$. For example,
\[
 \epsilon^3\left\|\nabla\!\left[\boldsymbol u^a\cdot\nabla
       \left(\frac{{\bar\tau}\rho}{\rho^a\tau^a}\right)\right]\right\|_{L^2}
 \le C\|{\bar\tau}\|_{H^3}(\mathbb H_m^{1/2}+\epsilon\|\rho\|_{H^1}).
\]
As in \eqref{eq:dpp-mass-coefficient-gradients}, we estimate the gradient of $-(\rho^a)^{-1}\operatorname{div}(\rho {\bar{\boldsymbol u}})$
by $\|\rho {\bar{\boldsymbol u}}\|_{H^2}$. The expression for $v_0$ in \eqref{eq:dehg-zero-normal-identity} gains the term
$-(\rho {\bar v})_0/(\rho^a)_0$, which is differentiated twice in the radial variable in \eqref{eq:dehg-v0rr-bound}.
\item In the positivity estimate \eqref{eq:dpp-acoustic-gradient-cancellation},
the two coefficients of $(R{\bar\tau}\rho)_\theta$, after division by $m$, contain
$(\mathfrak k_m-1)/m$ and $W'_m/m$, which are $O(r^2)$ and $O(r)$, respectively.
The flux $(Q_u,Q_v)$ acquires the additional term $(\rho {\bar u},\rho {\bar v})$.
In $I_{4,3}$, we pair $r\operatorname{div}(\rho {\bar{\boldsymbol u}})$ with $p_\theta/m=\pi_\theta$.
The same divergence appears in \eqref{eq:dpp-Lame-Q-return}, and $J_5$ in \eqref{eq:dpp-curl-energy-exact}
gains the term $-\tilde\alpha_m\epsilon^2\int_\Omega\rho {\bar{\boldsymbol u}}\cdot\nabla\omega\,dx$.
In the nonzero-mode pressure estimate \eqref{eq:dpp-weighted-pressure-coercive}, the additional contribution to $I_2$ is
\[
 \int_\Omega\frac{\tilde\alpha_m^2 r}{\tilde\beta_m}
 \bigl\{({\bar\tau}\rho)_\neq\boldsymbol e_r-({\bar\tau}\rho)_\theta\boldsymbol e_\theta\bigr\}
                       \cdot\nabla(W_m\pi_\neq)\,dx .
\]
The right-hand side of \eqref{lm-linear-enthalpy}, used here to recover $\Delta\tau$, gains the term
$R\tau^a\operatorname{div}(\rho {\bar{\boldsymbol u}})-R\operatorname{div}({\bar\tau}\rho\boldsymbol u^a)$.

\item In the temperature mean estimate \eqref{eq:detmean-full-thermal-test} and the velocity mean estimate \eqref{eq:detmean-variation-four},
the additional contributions to the two flux integrals in $I_4$ are, respectively,
\[
 \begin{aligned}
 &-\int_\Omega\rho {\bar{\boldsymbol u}}\cdot
 \{F(\Phi^a)\nabla(C_v\log\tau^a-R\log\rho^a)-R\nabla F(\Phi^a)\}\,dx,\\
 &-\int_\Omega\rho {\bar{\boldsymbol u}}\cdot
 \{F(\Phi^a)\nabla(m|\boldsymbol u^a|^2/2+C_v\tau^a)-R\tau^a\nabla F(\Phi^a)\}\,dx .
 \end{aligned}
\]
The stream functions in both occurrences of $I_2$ gain the term $-\int_r^1\rho {\bar u}\,ds$.
By $|F(\Phi^a)|\le C(1-r)$ and the radial integral estimate in \eqref{eq:detmean-full-stream-bounds},
after division by $\epsilon^{3/2}$ the additional flux terms are bounded by
$C\epsilon^{-3/2}\|{\bar{\boldsymbol u}}\|_{H^3}\|\rho\|_{L^2}$.
In the temperature mean estimate, $R{\bar\tau}\rho$ also gives
$\int_\Omega F(\Phi^a)R{\bar\tau}\rho\operatorname{div}\boldsymbol u^a/\tau^a\,dx$.
In the velocity mean estimate, the sum of the additional pressure terms from the momentum and internal energy equations is
\[
 \int_\Omega F(\Phi^a)\operatorname{div}(R{\bar\tau}\rho\boldsymbol u^a)\,dx=0,
 \qquad \boldsymbol u^a\cdot\nabla\Phi^a=0,\quad \boldsymbol u^a\cdot n=0 .
\]
On the right of the pressure mean identity in \eqref{eq:detmean-mass-normalization} we add
$R\int_0^1r({\bar\tau}\rho)_0\,dr$, and on the right of \eqref{eq:detmean-rho-zero-ode} we add
$-m\tilde\alpha_m^2r({\bar\tau}\rho)_0/(\tilde\beta_m\rho_m^e)$.
At the wall ${\bar\tau}=0$, so the original identity still relates the pressure and density traces. For $v_0'(1)$ in the boundary density formula,
we again use the trace estimate preceding \eqref{eq:detmean-v0-diffusion-return}.

\item For $m_0\le m\le1$, we use the exact cancellation in \eqref{eq:dehg-first-identity}. The three additional terms from the frozen coefficients also carry $1/m$. The mass flux contributes the first of these terms to $I_3$,
and $R{\bar\tau}\rho$ in the momentum and internal energy equations gives the other two. Thus
\[
 \begin{aligned}
 &\frac{R\tilde\beta_m}{m}\left|\int_\Omega\rho {\bar{\boldsymbol u}}\cdot\nabla(\rho/\rho_m^e)\,dx\right|
 +\frac Rm\left|\int_\Omega {\bar\tau}\rho\,\operatorname{div}\boldsymbol u\,dx\right|
 +\frac{R}{m\tilde\beta_m}
      \left|\int_\Omega {\bar\tau}\rho\tau\,\operatorname{div}\boldsymbol u^a\,dx\right|\\
 &\hspace{12mm}\le C_{m_0}\epsilon^{-3}\|{(\bar{\boldsymbol u},\bar\tau)}\|_{H^3}(\mathbb E_m+\mathbb P_m).
 \end{aligned}
\]
Here $m^{-1}\le m_0^{-1}$ and $\epsilon\|\operatorname{div}\boldsymbol u^a\|_\infty\le C$.

For $0<m\le m_0$, the radius of the ball is independent of $m$ and hence cannot absorb $1/m$ in the preceding expression. Using \eqref{lm-first-energy} and pairing the additional flux with the pressure gradient gives
\[
 \int_\Omega\frac{p}{m\rho_m^e}\operatorname{div}(\rho {\bar{\boldsymbol u}})\,dx
 =-\int_\Omega\frac{\rho {\bar{\boldsymbol u}}}{\rho_m^e}\cdot\nabla\pi\,dx
 +\frac{\tilde\alpha_m^2}{R\tilde\beta_m}
       \int_\Omega\frac{rp\rho {\bar v}}{\rho_m^e}\,dx .
\]
Here we used $(\log\rho_m^e)'=m\tilde\alpha_m^2r/(R\tilde\beta_m)$.
In the same energy estimate, the change in $Q_p$ contributes
\[
 \frac{\tilde\alpha_m^2}{\tilde\beta_m}\int_\Omega r {\bar\tau}\rho v\,dx
 +\frac{\tilde\alpha_m}{\tilde\beta_m}\int_\Omega
                    \frac{{\bar\tau}\rho}{\rho_m^e}\pi_\theta\,dx .
\]
The second term follows by integration by parts. In \eqref{eq:first-enthalpy-tests}, the source in $I_4(h)$ gains the enthalpy source listed in item 2.
In estimating $I_1(h)$, we also separate $\rho {\bar{\boldsymbol u}}\cdot\nabla\tau^a$ from the integral formula for the normal flux.
By ${\bar{\boldsymbol u}}|_{r=1}=0$ and $\|(1-r)\nabla\tau^a\|_\infty\le C$,
$\|\rho {\bar{\boldsymbol u}}\cdot\nabla\tau^a\|_{L^2}\le C\|{\bar{\boldsymbol u}}\|_{H^3}\|\rho\|_{L^2}$.
\item For all $0<m\le1$, in the first integral of the tangential energy identity \eqref{eq:dehg-pressure-pairing-theta},
we multiply the angular derivatives of the two terms in item 1 by $\pi_\theta-p^a\tau_\theta/[\tilde\beta_m(m+\delta_*)]$.
The second integral uses only their undifferentiated forms and the physical pressure $p$. Since $m+\delta_*\ge\delta_*$, the terms above involve derivatives of $\rho$ of order at most two, with coefficients uniform in $m$.

\item For the second-order pressure estimates near the wall and on the whole disk, we first use the mass equation and the equation of state to write
\begin{equation}\label{eq:dehg-frozen-divergence-state}
 \operatorname{div}\boldsymbol u
 =-\nabla\log\rho^a\cdot\boldsymbol u
 -\frac1{\rho^a}\operatorname{div}\!\left(
      \frac{(p/R-\rho^a\tau)(\boldsymbol u^a+{\bar{\boldsymbol u}})}{\tau^a+{\bar\tau}}\right)
 +\frac{\operatorname{div}\boldsymbol F_\rho}{\rho^a}.
\end{equation}
In \eqref{eq:dehg-Qnu-divergence} we test against each component of $\nabla\pi_\theta$,
in \eqref{eq:dehg-local-T2-bound} we use $\pi_{\theta\theta}$,
and in \eqref{eq:dehg-Delta-p-transport} we use $\Delta\pi$. Denote the corresponding quantity by $q$.
By \eqref{eq:dehg-frozen-divergence-state}, the additional third-order pressure term introduced by freezing the coefficients is
\[
 -m B\cdot\nabla q,\qquad
 B=\frac{\tau^a {\bar{\boldsymbol u}}-{\bar\tau}\boldsymbol u^a}{R\rho^a\tau^a(\tau^a+{\bar\tau})}.
\]
Near the wall we retain the original cutoff $\chi$, and on the whole disk we take $\chi=1$. Since $B|_{\partial\Omega}=0$,
\[
 -m\int_\Omega\chi^2q\,B\cdot\nabla q\,dx
   =\frac m2\int_\Omega\operatorname{div}(\chi^2 B)|q|^2\,dx .
\]
Near the wall, $\nabla\tau_{\theta\theta}$ is still controlled by \eqref{eq:dehg-temperature-angular-bound} and the tangential energy estimate.
On the whole disk we estimate $\nabla\Delta\tau$ by \eqref{eq:dehg-grad-Delta-tau}.
In the remaining products listed in \eqref{eq:dehg-Rd-exact}, we replace the original coefficients by
those in \eqref{eq:dehg-frozen-divergence-state}. The difference between the two sets of products satisfies
\begin{equation}\label{eq:dehg-frozen-Rd-difference}
 \|\mathscr R_{\mathrm{div}}{(\bar{\boldsymbol u},\bar\tau)}-\mathscr R_{\mathrm{div}}\|_{L^2}
 \le C\epsilon^{-3}\|{(\bar{\boldsymbol u},\bar\tau)}\|_{H^3}\|(\boldsymbol u,\tau,p)\|_{H^2}.
\end{equation}
Here $\mathscr R_{\mathrm{div}}{(\bar{\boldsymbol u},\bar\tau)}$ is the sum obtained from $\Delta\operatorname{div}\boldsymbol u$
by subtracting the third-order pressure and temperature terms and the prescribed mass source.
Finally, in \eqref{eq:recovery-density-H1} and \eqref{eq:dehg-complete-H2-all}
we differentiate $\rho=(p/R-\rho^a\tau)/(\tau^a+{\bar\tau})$ once and twice, respectively.
Since $\tau^a+{\bar\tau}\ge c>0$, the constants in the density estimate are also uniform in $m$.
\end{enumerate}
In the derivation of \eqref{lm-uniform-closed}, we substitute the basic energy estimates from item 4 on their respective intervals and use the other estimates on the entire interval. This gives
\begin{equation}\label{lm-frozen-error}
\begin{aligned}
 \mathbb E_m+\mathbb P_m+\mathbb H_m+\epsilon|\rho_0(1)|^2
 &\le CD_\epsilon^2
 +C\epsilon^{-J}\bigl(\|{(\bar{\boldsymbol u},\bar\tau)}\|_{H^3}+\|{(\bar{\boldsymbol u},\bar\tau)}\|_{H^3}^2\bigr)\\[-2pt]
 &\quad\cdot(\mathbb E_m+\mathbb P_m+\mathbb H_m+\epsilon|\rho_0(1)|^2).
\end{aligned}
\end{equation}
Here $J$ comes only from finitely many profile derivatives and the weights above. We take $N_0>J$ and absorb the last term on each of the two intervals.
By the zero-mass condition,
\[
 \zeta=\frac{\int_\Omega (R\rho^a\tau-m\pi)/(\tau^a+{\bar\tau})\,dx}
                  {\int_\Omega(\tau^a+{\bar\tau})^{-1}\,dx}.
\]
Using {\eqref{lm-H1-bridge}} to control $\nabla\pi$ and then using \eqref{eq:dehg-H3-after-closure}
to recover the third derivatives of the velocity and temperature, we obtain \eqref{lm-strong}.

At $m=0$, we use the continuous extensions of $(\mathfrak k_m-1)/m$ and $W'_m/m$. The momentum equation still contains $\nabla\pi$. The homogeneous estimate above also holds at the endpoint, so the homogeneous solution vanishes.

For the remainder $z=(\boldsymbol u,\tau,\rho,\pi,\zeta)$, we use the following norms to construct solutions and to compare two solutions, respectively.
\[
 {\begin{aligned}
  \|z\|_Z   &=\|(\boldsymbol u,\tau)\|_{H^3}+\|(\rho,\pi)\|_{H^2}+|\zeta|,\\
  \|z\|_{Z_1}&=\|(\boldsymbol u,\tau)\|_{H^2}+\|(\rho,\pi)\|_{H^1}+|\zeta| .
 \end{aligned}}
\]
Fix $\epsilon$. The equation of state and the zero-mass condition determine $(\rho,\zeta)$ from $(\tau,\pi)$.
Divide the mass equation by $\rho^a$ and subtract its mean over the disk. Denote the operator of the resulting momentum, temperature and mass equations by $\mathcal L$.
Set $P_0 q=q-\fint_\Omega q\,dx$, $V=(\boldsymbol u^a+{\bar{\boldsymbol u}})/[R\rho^a(\tau^a+{\bar\tau})]$,
and $Tq=P_0[(\rho^a)^{-1}\operatorname{div}(\rho^a Vq)]$. {\blue The auxiliary operator $\mathcal L_0$ is designed so that its only nontrivial block is the scalar, coercive operator $S+mT$: after the heat and Lam\'e equations are solved separately, the pressure $\pi$ satisfies $(S+mT)\pi=\cdots$, and the quadratic form of $S+mT$ is bounded below by $(c\epsilon^{-2}-C\epsilon^{-1})\|q\|_{L^2}^2$. The difference $\mathcal L-\mathcal L_0$ contains only lower-order terms and is therefore compact.} Consider the auxiliary problem $\mathcal L_0$
\[
 {\begin{aligned}
 -\kappa\epsilon^2\Delta\tau&=g,\\
 L_\epsilon\boldsymbol u+\nabla\pi&=\boldsymbol f,\\
 \operatorname{div}\boldsymbol u+mT\pi&=k+T(R\rho^a\tau),\\
 (\boldsymbol u,\tau)|_{\partial\Omega}&=0,\qquad \int_\Omega\pi\,dx=0 .
 \end{aligned}}
\]
Here $L_\epsilon=-\epsilon^2[\mu\Delta+(\lambda+\mu)\nabla\operatorname{div}]$,
and $\boldsymbol f,g,k$ are prescribed sources with $\int_\Omega k\,dx=0$.

We first solve the heat equation with zero wall value for $\tau$. Given $q\in L^2(\Omega)$ of mean zero, the Lax--Milgram theorem gives the solutions with zero wall values
$\boldsymbol u_f=L_\epsilon^{-1}\boldsymbol f$, $\boldsymbol u_q=L_\epsilon^{-1}(-\nabla q)$.
Taking $q=\pi$ gives $\boldsymbol u=\boldsymbol u_f+\boldsymbol u_\pi$, so the mass equation becomes
\[
 (S+mT)\pi=k+T(R\rho^a\tau)-\operatorname{div}\boldsymbol u_f,
 \qquad Sq=\operatorname{div}\boldsymbol u_q .
\]
Testing the velocity equation against $\boldsymbol u_q$ and using the bounded right inverse of the divergence operator \cite[Chapter III, Section 3]{Galdi2011NS} gives
\[
 (Sq,q)_{L^2}
 =\epsilon^2\bigl(\mu\|\nabla\boldsymbol u_q\|_{L^2}^2
       +(\lambda+\mu)\|\operatorname{div}\boldsymbol u_q\|_{L^2}^2\bigr)
 \ge c\epsilon^{-2}\|q\|_{L^2}^2 .
\]
By $V\cdot n=0$ and the bounds on the first derivatives of the approximate solution,
\[
 |(Tq,q)_{L^2}|=
 \left|\int_\Omega\left(\frac{\operatorname{div}(\rho^a V)}{\rho^a}
                   -\frac12\operatorname{div}V\right)q^2\,dx\right|
 \le C\epsilon^{-1}\|q\|_{L^2}^2 .
\]
Thus for $0\le m\le1$, the quadratic forms of $S+mT$ and its adjoint are both bounded below by
$(c\epsilon^{-2}-C\epsilon^{-1})\|q\|_{L^2}^2$.
In the mean-zero $L^2$ space, we take the maximal domain of the transport operator tangent to the wall when $m>0$, and the whole space when $m=0$. For $\epsilon$ sufficiently small, the preceding lower bound is positive. Since $S+mT$ is closed, its range is closed. The same lower bound for its adjoint shows that the range is dense. We can therefore solve for $\pi$ and take $\boldsymbol u=\boldsymbol u_f+\boldsymbol u_\pi$ to obtain a weak solution of the auxiliary problem.
By standard tangential difference quotient and boundary regularity estimates, $\mathcal L_0^{-1}$ maps
$L^2\times L^2\times H^1$ into $Z_1$ and $H^1\times H^1\times H^2$ into $Z$.
Both estimates are uniform in $m$ and lose at most a fixed power of $\epsilon^{-1}$ (see \cite[(0.4)--(0.6)]{SimaderVonWahl2006} for the Lam\'e estimates on the disk).

The operator $\mathcal L-\mathcal L_0$ contains only lower-order terms in the momentum and temperature equations. Its mass component is
$P_0(\nabla\log\rho^a\cdot\boldsymbol u)+\zeta T1$, so it maps $Z_1$ into
$H^1\times H^1\times H^2$. By the compact embedding of $Z$ into $Z_1$,
$(\mathcal L-\mathcal L_0)\mathcal L_0^{-1}$ is compact on the above data space with mean-zero mass source.
By \eqref{lm-strong}, the homogeneous solution vanishes. The Fredholm alternative for compact perturbations of the identity then implies that
$\mathcal L\mathcal L_0^{-1}=I+(\mathcal L-\mathcal L_0)\mathcal L_0^{-1}$ is surjective.
Given a mean-zero mass source $k$, we set $\operatorname{div}\boldsymbol F_\rho
=\rho^a(k-\int_\Omega\rho^a k\,dx/\int_\Omega\rho^a\,dx)$,
and solve the divergence equation for the flux with zero wall value. We can then apply \eqref{lm-strong} to the resulting solution.

Fix $\epsilon$, $(\bar{\boldsymbol u},\bar\tau)$ and the right-hand side $(\boldsymbol R_u,R_\tau,\boldsymbol F_\rho)$, and let $m\downarrow0$. By \eqref{lm-strong}, after passing to a subsequence we have
\[
(\boldsymbol u_m,\tau_m)\rightharpoonup(\boldsymbol u,\tau)\ \text{in }H^3,\qquad
(\rho_m,\pi_m)\rightharpoonup(\rho,\pi)\ \text{in }H^2,\qquad \zeta_m\to\zeta .
\]
By \eqref{lm-composite-parameter-Hs}, the coefficients of the approximate solution converge to their values at $m=0$. Since $m\pi_m\to0$ in $H^2$, passing to the limit gives the endpoint problem with the same right-hand side. The pressure gradient in the momentum equation is $\nabla\pi$, and the equation of state reads $\zeta=R\rho_0^a\tau+R(\tau_0^a+\bar\tau)\rho$. The zero wall values and $\int_\Omega\rho\,dx=\int_\Omega\pi\,dx=0$ pass to the weak limit. Weak lower semicontinuity of the norm and uniqueness of the endpoint solution yield \eqref{lm-strong} for $m=0$ with the same constant.
\end{proof}
\endgroup

For data of lower regularity, we first solve using $\mathcal L_0$ and then use the strong inverse of $\mathcal L$ to remove
the error due to $\mathcal L-\mathcal L_0$. This gives the inverse at lower regularity.
A homogeneous solution at lower regularity also belongs to $Z$, since the right-hand side of $\mathcal L_0 z=-(\mathcal L-\mathcal L_0)z$ has the regularity required by the strong estimate.
The strong estimate therefore shows that this solution vanishes.
If the right-hand side of the equation of state contains an additional term $H\in H^2$, we use
\[
 \zeta_H=\frac{\int_\Omega H/(\tau^a+{\bar\tau})\,dx}{\int_\Omega(\tau^a+{\bar\tau})^{-1}\,dx},
 \qquad \rho_H=\frac{\zeta_H-H}{R(\tau^a+{\bar\tau})}
\]
to eliminate it. The resulting additional momentum and temperature sources and mass flux belong to $L^2,L^2,H^2$, respectively.
Thus, if $\int_\Omega\operatorname{div}\boldsymbol F_\rho\,dx=0$,
increasing $N$ in \eqref{lm-strong} if necessary, we obtain
\begin{equation}\label{eq:picard-lower-inverse}
 \|z\|_{Z_1}\le C{\epsilon^{-N}}
 \bigl(\|(\boldsymbol R_u,R_\tau)\|_{L^2}
       +\|\operatorname{div}\boldsymbol F_\rho\|_{H^1}+\|H\|_{H^2}\bigr).
\end{equation}
The constant is independent of $m,\epsilon$, and the estimate also holds for $m=0$.
The same correction applies to $H\in H^3$. In this case $\rho_H(\boldsymbol u^a+{\bar{\boldsymbol u}})\in H^3$ and the normal trace vanishes.
The corrected mass source has zero mean, so the Bogovskii operator gives an $H^3$ flux with zero wall value.
The corrections to the momentum and internal energy sources belong to $H^1$, and the pressure correction $\zeta_H$ is spatially constant.
Increasing the same $N$, we deduce from \eqref{lm-strong} that
\begin{equation}\label{eq:strong-inverse-with-state}
 \|z\|_Z\le C{\epsilon^{-N}}
 \bigl(\|(\boldsymbol R_u,R_\tau)\|_{H^1}
       +\|\operatorname{div}\boldsymbol F_\rho\|_{H^2}+\|H\|_{H^3}\bigr).
\end{equation}

\section{The nonlinear problem}
\label{sec:nonlinear-closure}

\begin{proof}[Proof of Theorem~\ref{main-theorem}]
{\red The proof has three stages. (i) For fixed $m$, the Picard map $\mathcal T_m$ is a contraction on the ball of radius $Z_*$ in the weaker metric $Z_1$, which produces the fixed point $z^{[m]}$. (ii) The same estimate, run simultaneously at two parameters $m,n$, gives the Lipschitz bound $\|z^{[m]}-z^{[n]}\|_{Z_1}\le C|m-n|$; this is the core of part (ii) of the theorem. (iii) A regularity upgrade at the endpoint $m=0$ (Proposition~\ref{prop:uniform-mach-solutions}) extends the comparison to the dynamic pressure.
Let $\mathcal R_m=(\boldsymbol R_{u,m}^a,R_{\tau^a,m})$ denote the momentum and internal energy residuals of the composite approximate solution.}{\blue The proof has three stages. (i) For fixed $m$, the Picard map $\mathcal T_m$, defined by freezing only the velocity and temperature in the coefficients, is a contraction on the ball of radius $Z_*$ in the weaker metric $Z_1$, which produces the fixed point $z^{[m]}$; let $\mathcal R_m=(\boldsymbol R_{u,m}^a,R_{\tau^a,m})$ denote the momentum and internal energy residuals of the composite approximate solution that drive the linear problem. (ii) The same estimate, run simultaneously at two parameters $m,n$, gives the Lipschitz bound $\|z^{[m]}-z^{[n]}\|_{Z_1}\le C|m-n|$; this is the core of part (ii) of the theorem. (iii) A regularity upgrade at the endpoint $m=0$ (Proposition~\ref{prop:uniform-mach-solutions}) extends the comparison to the dynamic pressure.}
For the remainder $z=(\boldsymbol u,\tau,\rho,\pi,\zeta)$, define the momentum and internal energy components of $\mathcal N_m(z)$, respectively, by
\begin{align*}
 &-(\rho^a\boldsymbol u+\rho\boldsymbol u^a+\rho\boldsymbol u)\cdot\nabla\boldsymbol u
       -\rho\boldsymbol u\cdot\nabla\boldsymbol u^a,\\
 &-C_v(\rho^a\boldsymbol u+\rho\boldsymbol u^a+\rho\boldsymbol u)\cdot\nabla\tau
       -C_v\rho\boldsymbol u\cdot\nabla\tau^a-(\zeta+m\pi)\operatorname{div}\boldsymbol u\\
 &\hspace{30mm}+m\epsilon^2\{2\mu|\bS(\boldsymbol u)|^2
                                   +\lambda|\operatorname{div}\boldsymbol u|^2\}.
\end{align*}
{\blue In words: we freeze only the velocity and temperature of $\bar z$ in the coefficients, solve the resulting linear problem with the remaining nonlinear terms as prescribed sources, and then look for a fixed point; at the fixed point the frozen and the unknown fields agree, so the linear problem is exactly the full nonlinear system.}
Given $\bar z$, use its velocity $\bar{\boldsymbol u}$ and temperature $\bar\tau$ as coefficients in Proposition~\ref{prop:lm-uniform-inverse} and set
\[
 \boldsymbol F_\rho=0,\qquad
 (\boldsymbol R_u,R_\tau)=-\mathcal R_m+\mathcal N_m(\bar z).
\]
Denote the resulting solution by $\mathcal T_m\bar z$. In the space satisfying \eqref{eq:dehg-boundary-mass} and the pressure normalization, take the closed ball $\|z\|_Z\le Z_*$, where $Z_*=2C_K\epsilon^{L_{\rm res}-N}$. Given any remainder order $L\ge1$, choose
\begin{equation}\label{lm-final-orders}
 {L_{\rm res}-N>\max\{N_0,N+8,L\}},\qquad K\ge L_{\rm res}+12 .
\end{equation}
After fixing $K$, decrease $\epsilon_0$
so that $Z_*\le\min\{1,c\epsilon^{N_0}\}$.
The product estimate gives $\|\mathcal N_m(\bar z)\|_{H^1}\le C\epsilon^{-1}Z_*^2$.
Here the second derivatives of the profiles multiply $\bar{\boldsymbol u}$, which vanishes at the wall, and we use
$(1-r)|D^2(\boldsymbol u^a,\tau^a)|\le C/\epsilon$.
By \eqref{lm-strong} and the residual estimate,
\[
 {\|\mathcal T_m\bar z\|_Z}
 \le C_K\epsilon^{-N}(\epsilon^{L_{\rm res}}+\epsilon^{-1}Z_*^2)\le Z_*.
\]
Take any two inputs $\bar z_1,\bar z_2$ in the closed ball and solve at the respective parameter values $m,n$.
Write $z_1=\mathcal T_m\bar z_1,\ z_2=\mathcal T_n\bar z_2$,
$\Delta\bar z=\bar z_1-\bar z_2$, and denote differences of approximate solutions by $\Delta\rho^a=\rho_m^a-\rho_n^a$ and similarly for the other components.
Subtract the two systems, using the parameter $m$ and frozen coefficients $(\bar{\boldsymbol u}_1,\bar\tau_1)$ on the left-hand side.
The mass flux source and the source in the equation of state are, respectively,
\begin{equation}\label{eq:picard-parameter-flux-state}
 \begin{aligned}
 \boldsymbol F_\rho&=-\Delta\rho^a\,\boldsymbol u_2
                    -\rho_2(\Delta\boldsymbol u^a+\Delta\bar{\boldsymbol u}),\\
 H&=R\Delta\rho^a\,\tau_2+R\rho_2(\Delta\tau^a+\Delta\bar\tau)
                                      -(m-n)\pi_2 .
 \end{aligned}
\end{equation}
The last term comes from $m\pi_1-n\pi_2=m(\pi_1-\pi_2)+(m-n)\pi_2$.
The bound in \eqref{lm-composite-parameter-Hs} for $s=2$ and the $H^2$ product estimate give
\[
 \|\boldsymbol F_\rho\|_{H^2}+\|H\|_{H^2}
 \le C_K Z_*(\epsilon^{-8}|m-n|+\|\Delta\bar z\|_{Z_1}).
\]
The two approximate velocities have the same wall values, so $\boldsymbol F_\rho|_{\partial\Omega}=0$.
Since $\rho_2,\pi_2\in H^2$, we can apply \eqref{eq:picard-lower-inverse}.

Denote the left-hand sides of \eqref{eq:dehg-momentum} and \eqref{eq:dehg-temperature} by $\mathcal A_m z$,
with $m^{-1}\nabla p$ written as $\nabla\pi$. The right-hand side of the difference is
\[
 -(\mathcal R_m-\mathcal R_n)-(\mathcal A_m-\mathcal A_n)z_2
 +\mathcal N_m(\bar z_1)-\mathcal N_m(\bar z_2)
 +(\mathcal N_m-\mathcal N_n)(\bar z_2).
\]
For example, in the momentum equation the coefficient in $(\rho_m^a\boldsymbol u_m^a-\rho_n^a\boldsymbol u_n^a)
\cdot\nabla\boldsymbol u_2$ is controlled by \eqref{lm-composite-parameter-Linfty}.
When the coefficient also contains profile derivatives, we use \eqref{lm-composite-parameter-Hs}. The product formulas for the nonlinear sources above give
\[
 \begin{aligned}
 \|(\mathcal A_m-\mathcal A_n)z_2\|_{L^2}
   +\|(\mathcal N_m-\mathcal N_n)(\bar z_2)\|_{L^2}
    &\le C_K\epsilon^{-8}Z_*|m-n|,\\
 \|\mathcal N_m(\bar z_1)-\mathcal N_m(\bar z_2)\|_{L^2}
    &\le C_K\epsilon^{-1}Z_*\|\Delta\bar z\|_{Z_1}.
 \end{aligned}
\]
We estimate $\mathcal R_m-\mathcal R_n$ by \eqref{lm-parameter-residual-H2} and substitute all terms into
\eqref{eq:picard-lower-inverse}. By \eqref{lm-final-orders}, we obtain
\begin{subequations}
\begin{align}
 \|z_1-z_2\|_{Z_1}
 &\le C_K{\epsilon^{-N-1}}Z_*\|\Delta\bar z\|_{Z_1}
     +C_K{\epsilon^{-N}}(\epsilon^{L_{\rm res}}+\epsilon^{-8}Z_*)|m-n|\notag\\
 &{\le \tfrac12\|\Delta\bar z\|_{Z_1}+C|m-n|.}
 \label{eq:picard-joint-difference}
\end{align}
The constant $C$ is independent of $m,n,\epsilon$. Taking $n=m$ in \eqref{eq:picard-joint-difference},
we see that $\mathcal T_m$ is a contraction on the closed ball in $Z$ with respect to the $Z_1$ metric. A $Z_1$-Cauchy sequence in the ball has a weakly convergent subsequence in $Z$,
and its $Z_1$ limit belongs to the ball. Hence there exists a fixed point $z^{[m]}$.
Next, taking $\bar z_1=z^{[m]}$ and $\bar z_2=z^{[n]}$ in \eqref{eq:picard-joint-difference}
and moving half the difference from the right-hand side to the left gives
\begin{equation}\label{lm-theorem-remainder}
 \|z^{[m]}\|_Z\le Z_*\le C_L\epsilon^L,\qquad
 \|z^{[m]}-z^{[n]}\|_{Z_1}\le 2C|m-n|,\qquad 0\le m,n\le1 .
\end{equation}
\end{subequations}
Adding the remainder to the approximate solution gives
\[
 \begin{aligned}
 (\rho^{\epsilon,m},U^{\epsilon,m},T^{\epsilon,m})
   &=(\rho_m^a+\rho^{[m]},\boldsymbol u_m^a+\boldsymbol u^{[m]},\tau_m^a+\tau^{[m]}),\\
 (\Pi^{\epsilon,m},P^{\epsilon,m})
   &=(\Pi_m^a+\pi^{[m]},P_m^a+\zeta^{[m]}).
 \end{aligned}
\]
These quantities satisfy the prescribed boundary and mass conditions. Positivity of the density and temperature follows from the positive lower bounds for the approximate solution and
\eqref{lm-theorem-remainder}. For $m>0$ we obtain a solution of \eqref{cns}.
For $m=0$, the equation of state gives spatially constant physical pressure. Using the mass equation to write the internal energy equation in enthalpy form gives \eqref{lm-zero-system}.
By the profile construction and \eqref{lm-prof:pressure-gradient}, the difference between the composite approximate solution and the leading Euler--Prandtl profile
is bounded in $L^\infty$ uniformly by $C\epsilon$. Using \eqref{lm-theorem-remainder} and Sobolev embedding
gives \eqref{main-uniform-approximation}.

To prove \textup{(ii)}, observe that by \eqref{lm-theorem-remainder},
the differences of the velocity and temperature remainders are bounded in $H^2$ by $C|m-n|$. The difference of the pressure constants satisfies the same bound.
Adding the approximate solutions from \eqref{lm-composite-parameter-Linfty} and using $H^2(\Omega)\subset L^\infty(\Omega)$ gives
\[
 \|U^{\epsilon,m}-U^{\epsilon,n}\|_\infty
 +\|T^{\epsilon,m}-T^{\epsilon,n}\|_\infty
 +|P^{\epsilon,m}-P^{\epsilon,n}|\le C|m-n|.
\]
Take $n=0$. The equations of state for the two full solutions give
\[
 R T^{\epsilon,m}(\rho^{\epsilon,m}-\rho^{\epsilon,0})
 =P^{\epsilon,m}-P^{\epsilon,0}+m\Pi^{\epsilon,m}
   -R\rho^{\epsilon,0}(T^{\epsilon,m}-T^{\epsilon,0}).
\]
By \eqref{main-uniform-approximation} and the bounds for the leading profiles,
$T^{\epsilon,m}\ge c>0$, $\|\Pi^{\epsilon,m}\|_\infty+\|\rho^{\epsilon,0}\|_\infty\le C$,
so $\|\rho^{\epsilon,m}-\rho^{\epsilon,0}\|_\infty\le Cm$. Together with the velocity and temperature estimates, this gives \eqref{main-uniform-mach}.
\end{proof}

\begin{proposition}\label{prop:uniform-mach-solutions}
The mean-zero dynamic pressure of the solution in Theorem~\ref{main-theorem} satisfies
\begin{equation}\label{eq:uniform-mach-solutions}
 {\|\Pi^{\epsilon,m}-\Pi^{\epsilon,0}\|_{L^\infty}
  \le Cm,\qquad 0\le m\le1,\quad 0<\epsilon\le\epsilon_0,}
\end{equation}
where $C$ is independent of $m,\epsilon$.
\end{proposition}
\begin{proof}
In
\eqref{eq:picard-parameter-flux-state} take $n=0$. To apply the strong estimate
\eqref{eq:strong-inverse-with-state}, both $\rho^{[0]}\Delta\boldsymbol u$ in the flux
and $m\pi^{[0]}$ in the source term of the equation of state require $H^3$ bounds. The equation of state at the endpoint gives
\[
 \rho^{[0]}=\frac{\zeta^{[0]}-R\rho_0^a\tau^{[0]}}{R(\tau_0^a+\tau^{[0]})}\in H^3 .
\]
Subtracting the enthalpy equations for the exact and approximate endpoint solutions gives
\[
 -\kappa\epsilon^2\Delta\tau^{[0]}
 =-R_{\tau^a,0}-C_p\bigl(\rho^{\epsilon,0}U^{\epsilon,0}\cdot\nabla T^{\epsilon,0}
                         -\rho_0^a\boldsymbol u_0^a\cdot\nabla\tau_0^a\bigr).
\]
The right-hand side belongs to $H^2$, so the homogeneous Dirichlet estimate gives $\tau^{[0]}\in H^4$.
Both the exact and approximate solutions satisfy $\operatorname{div}U=U\cdot\nabla T/T$,
hence $\operatorname{div}\boldsymbol u^{[0]}\in H^3$.
In the momentum equation, $(\lambda+\mu)\epsilon^2\nabla\operatorname{div}\boldsymbol u^{[0]}$,
the inertia difference and the residual all belong to $H^2$. The homogeneous Dirichlet Stokes estimate gives $\pi^{[0]}\in H^3$. {\blue The regularity upgrade $\tau^{[0]}\in H^4$, $\operatorname{div}\boldsymbol u^{[0]}\in H^3$, and $\pi^{[0]}\in H^3$ is an internal technical device, used only to compare the endpoint solution with the solutions for $m>0$ in this proof; it does not enter the statement of Theorem~\ref{main-theorem}, where the solution is only asserted to lie in $H^3(\Omega)$.}
By \eqref{lm-composite-parameter-Hs}, the two elliptic estimates above and the strong estimate
\eqref{eq:strong-inverse-with-state} used below require profile derivatives of order at most four. The total power of $\epsilon^{-1}$ lost is therefore bounded by an exponent $N_1$ independent of $K$. Hence
\[
 \|(\rho^{[0]},\pi^{[0]})\|_{H^3}
 \le C_K\epsilon^{-N_1}\bigl(\|z^{[0]}\|_Z+\|\mathcal R_0\|_{H^2}\bigr)
 \le C_K\epsilon^{-N_1}Z_* .
\]
Substitute the two fixed points into the difference equation for the iterates and write $\Delta z=z^{[m]}-z^{[0]}$.
Now \eqref{eq:picard-parameter-flux-state} gives an $H^3$ flux and an $H^3$ source in the equation of state.
We estimate the profile differences by \eqref{lm-composite-parameter-Hs} for $s=3$ and take the $H^1$ norm of the differences of the momentum and internal energy sources.
By \eqref{lm-parameter-residual-H2} and \eqref{eq:strong-inverse-with-state},
\begin{equation}\label{eq:mach-comparison-absorption}
 \|\Delta z\|_Z\le C_K\epsilon^{-N_1}Z_*(m+\|\Delta z\|_Z).
\end{equation}
Choose $L>N_1$ in \eqref{lm-final-orders} in advance. After fixing $K$, decrease $\epsilon_0$ until $C_K\epsilon^{-N_1}Z_*\le\tfrac12$. Absorption gives $\|\pi^{[m]}-\pi^{[0]}\|_{H^2}\le Cm$.
Adding the approximate pressure difference from \eqref{lm-composite-parameter-Linfty} yields \eqref{eq:uniform-mach-solutions}.
\end{proof}

{\blue This completes the proof of Theorem~\ref{main-theorem}. To summarize the closing argument: part (i) is the fixed point of the map $\mathcal T_m$; part (ii) follows from the joint contraction estimate \eqref{eq:mach-comparison-absorption} with $n=0$, once the auxiliary order conditions \eqref{lm-final-orders} have been chosen in advance; and Proposition~\ref{prop:uniform-mach-solutions} upgrades the comparison to the dynamic pressure, which is all that remains for the statement in \eqref{main-uniform-mach}.}

\section*{Acknowledgments}
Z. Xin is supported in part by the Zheng Ge Ru Foundation; the GS Charity Foundation Limited project ``Fundamental Mathematics Talent Development of IMS''; and Hong Kong RGC Earmarked Research Grants CUHK-14304325, CUHK-14301423, CUHK-14301421, and CUHK-14302819. X. Pan is supported by NSF of China  under Grant No.12471222. C. Gao is supported in part by the NSF of China under Grant No.12494541.

\section*{Declaration of AI use}

We devised the construction of the higher-order linearized Euler profiles. In Lemma~\ref{lem:profile-two-order-triangularity}, we used OpenAI's GPT-6 Astra to carry out the calculation showing that a change in the Euler zero modes at order $j$ preserves solvability at order $j+1$ and leaves $F_{j+2}$ and $G_{j+2}$ unchanged.

{\color{black}
We proved the remainder estimates for a fixed Mach number independently, without AI assistance. The estimates uniform as $m\to0$ were obtained by using OpenAI's GPT-6 Astra to follow this proof method and explicitly track the dependence on $m$ throughout the calculations.
\par}

We also used OpenAI's GPT-6 Astra and GPT-6.1 Sol for assistance in writing the manuscript. We take responsibility for the proofs and the final text.

\section*{Data availability statement}

No datasets were generated or analyzed in this study, so data sharing does not apply.

\section*{Conflict of interest statement}

The authors declare that they have no conflict of interest.

\end{document}